\documentclass{amsart}

\usepackage{amssymb}
\usepackage{mathtools}
\usepackage[all]{xy}
\usepackage{enumitem}
\usepackage{hyperref}
\makeatletter
\def\l@section{\@tocline{1}{4pt}{1pc}{}{}}
\def\subsection{\@startsection{subsection}{2}%
  \z@{.7\linespacing\@plus.7\linespacing}{.5\linespacing}%
  {\normalfont\bfseries}}
\makeatother

\newcommand{\introheading}[1]{%
  \par\medskip
  \noindent\textbf{#1.}\enspace\ignorespaces}

\setlist[enumerate,1]{label=$(\mathrm{\roman*})$, ref=\roman*}
\setlist[itemize,2]{label=\textperiodcentered}

\numberwithin{equation}{section}

\theoremstyle{plain}
\newtheorem{thm}{Theorem}[section]
\newtheorem{lem}[thm]{Lemma}
\newtheorem{prop}[thm]{Proposition}
\newtheorem{cor}[thm]{Corollary}
\newtheorem{fac}[thm]{Fact}

\theoremstyle{definition}
\newtheorem{rem}[thm]{Remark}
\newtheorem{defn}[thm]{Definition}
\newtheorem{con1}[thm]{Conjecture}
\newtheorem*{conj*}{Conjecture}

\DeclareMathOperator{\Sym}{Sym}
\DeclareMathOperator{\diag}{diag}
\DeclareMathOperator{\Hom}{Hom}
\DeclareMathOperator{\ind}{ind}
\DeclareMathOperator{\Ind}{Ind}
\DeclareMathOperator{\Irr}{Irr}
\DeclareMathOperator{\Res}{Res}

\DeclareMathOperator{\Tr}{Tr}
\newcommand{\TT}{\mathbb{T}}

\newcommand{\raw}{\rightarrow}
\newcommand{\wt}{\widetilde}
\newcommand{\mc}{\mathcal}
\newcommand{\mf}{\mathfrak}
\newcommand{\mt}{\mapsto}
\newcommand{\bs}{\backslash}
\newcommand{\Ad}{\mathrm{Ad}}
\newcommand{\GL}{\mathrm{GL}}
\newcommand{\Ogp}{\mathrm{O}}
\newcommand{\SO}{\mathrm{SO}}
\newcommand{\SL}{\mathrm{SL}}
\newcommand{\Sp}{\mathrm{Sp}}
\newcommand{\G}{\mathrm{G}}
\newcommand{\Hgp}{\mathrm{H}}
\newcommand{\D}{\mathrm{D}}
\newcommand{\J}{\mathrm{J}}
\newcommand{\I}{\mathrm{I}}
\newcommand{\U}{\mathrm{U}}
\newcommand{\Pgp}{\mathrm{P}}
\newcommand{\B}{\mathrm{B}}
\newcommand{\R}{\mathrm{R}}
\newcommand{\N}{\mathrm{N}}
\newcommand{\M}{\mathrm{M}}
\newcommand{\T}{\mathrm{T}}
\newcommand{\K}{\mathrm{K}}
\newcommand{\A}{\mathbb{A}}
\newcommand{\Ha}{\mathbb{H}}
\newcommand{\Z}{\mathrm{Z}}
\newcommand{\e}{\epsilon}
\newcommand{\CC}{\mathbb{C}}
\newcommand{\VV}{\mathbb{V}}
\newcommand{\z}{\mathfrak{Z}}
\newcommand{\OO}{\mathcal{O}}
\newcommand{\RR}{\mathbb{R}}
\newcommand{\II}{\mathbb{I}}
\newcommand{\la}{\langle}
\newcommand{\ra}{\rangle}
\newcommand{\y}{\textbf{y}}
\newcommand{\w}{\textbf{w}}
\newcommand{\bt}{\textbf{t}}
\newcommand{\ve}{\varepsilon}
\newcommand{\Mp}{\widetilde{\Sp}}
\newcommand{\pair}[1]{\langle #1 \rangle}
\newcommand{\Lie}{\mathrm{Lie}}
\newcommand{\one}{\mathbf{1}}

\hypersetup{colorlinks=true,linkcolor=blue,citecolor=blue,urlcolor=blue,
  pdftitle={Bessel periods and theta correspondence for orthogonal groups},
  pdfauthor={Jaeho Haan and Sanghoon Kwon}}

\begin{document}

\title[Bessel periods and theta correspondence]{Bessel periods and theta correspondence for orthogonal groups}

\author{Jaeho Haan}
\address{Department of Mathematical Sciences, KAIST\\Daejeon 34141, Republic of Korea}
\email{jaehohaan@gmail.com}

\author{Sanghoon Kwon}
\address{Department of Mathematical Education, Catholic Kwandong University, Gangneung 25601, Republic of Korea}
\email{shkwon1988@gmail.com}
\email{skwon@cku.ac.kr}

\dedicatory{Dedicated to the memory of Benedict Gross and Stephen Rallis}



\begin{abstract}
For quasi-split special and full orthogonal groups of dimension $2n+\epsilon$ ($\epsilon=0,1$, $n\ge2-\epsilon$), we relate Bessel periods to Whittaker coefficients of symplectic or metaplectic theta lifts at ranks $n+\epsilon-1$ and $n+\epsilon$. For cuspidal representations globally generic for the compatible Whittaker datum, the first lift occurs at one of these ranks and is cuspidal and generic, minimizing over determinant twists on the full group. The lower rank occurs exactly when that Bessel period is nonzero (for some sign), equivalently when the completed standard $L$-function has a pole at $1$ ($\epsilon=0$) or is holomorphic and nonzero at $1/2$ ($\epsilon=1$). We prove meromorphic continuation and local nonvanishing of archimedean Rankin--Selberg integrals, including the nonsplit even case.

On special orthogonal groups of dimension $2n\ge4$ (possibly non-quasi-split), cuspidal representations distinguished against the trivial representation of a form of $\mathrm{SO}_3$ have a cuspidal, generic first lift at rank $n-2$ or $n-1$. For $n\ge3$, theta lifts of cuspidal representations of $\mathrm{Sp}_{2n-4}$ generic for the compatible datum give irreducible residual representations of quasi-split $\mathrm{O}_{2n}$ with Bessel Fourier coefficients constant on $\mathrm{SO}_3(\mathbb{A})$ and absolutely convergent, nonzero iterated periods.

For the non-tempered Gan--Gross--Prasad conjecture on $\mathrm{SO}_{2n}\times\mathrm{SO}_3$ with trivial smaller representation, cuspidal distinction implies relevance on all relevant pure inner forms. For each relevant pair, the extended central $L$-value is nonzero, and we construct a distinguished quasi-split pair whose larger member is cuspidal if its parameter is tempered and residual otherwise. This is the unique pair in the relevant automorphic $L$-packets with a local Bessel model everywhere.
\end{abstract}

\maketitle

\newpage
\setcounter{tocdepth}{2}
\tableofcontents

\section{Introduction}

Let $F$ be a number field, let $\A$ be its adele ring, and fix a nontrivial unitary
character $\psi$ of $F\bs\A$. We relate Bessel periods on the quasi-split groups
$\Hgp_n^\ve=\SO(V_n^\ve)$ and $\G_n^\ve=\Ogp(V_n^\ve)$ to the global theta
correspondence and standard $L$-functions. Here $\dim V_n^\ve=2n+\ve$ with
$\ve\in\{0,1\}$, and the target of theta lifting is symplectic for $\ve=0$ and
metaplectic for $\ve=1$. We apply these results to the non-tempered
Gan--Gross--Prasad problem for $\SO_{2n}\times\SO_3$ with the trivial representation
on $\SO_3$. Section~\ref{ch:np} fixes the quadratic spaces $V_n^\ve$, the
$2k$-dimensional symplectic spaces $W_k$, and the Bessel and Whittaker data.

For globally generic cuspidal representations of $\Hgp_n^\ve(\A)$ and $\G_n^\ve(\A)$
with $n\ge2-\ve$, we relate Bessel periods to Whittaker coefficients of theta lifts at
ranks $n+\ve-1$ and $n+\ve$. We determine first occurrence and give a criterion for
the lower lift in terms of the completed standard $L$-function.

For Bessel periods against the trivial representation of $\SO_3$, we determine first
occurrence for distinguished cuspidal representations, including those on
non-quasi-split orthogonal groups, and compute the periods of a family of residual
theta lifts. These results give the necessity of relevance for cuspidal larger
members on all relevant pure inner forms of $\SO_{2n}\times\SO_3$ and yield a
distinguished pair in the associated
automorphic $L$-packets for every relevant parameter pair with the smaller member
trivial.

\introheading{Bessel--Whittaker relations and first occurrence}
Let $n\ge2-\ve$ and let $\pi$ be an irreducible cuspidal automorphic representation
of $\Hgp_n^\ve(\A)$. Write $\lambda_0=c$ and $\lambda_1=d$ for the scalars fixed by
the quasi-split quadratic space $V_n^\ve$ in Section~\ref{sec:orth}. Here
$d\in F^\times$ represents the discriminant, and the distinguished non-isotropic
vector $e\in V^\ve$ satisfies $(e,e)=2\lambda_\ve$. For $k\in\{n+\ve-1,n+\ve\}$, let
$\mc B_{k,\psi}^\ve$ denote the rank-$k$ Bessel period (Section~\ref{sec:bp}); when
$k=n+\ve$, it is the standard Whittaker period $W_\psi^\ve$ for the generic character
$\mu_\ve$. Let $W_\psi^{\lambda_\ve}$ denote the $(\psi,\lambda_\ve)$-Whittaker
coefficient on $\Sp_{2k}$ or $\Mp_{2k}$. Theorem~\ref{thm:bw} gives the nonvanishing
equivalence
\[
 \mc B_{k,\psi}^\ve\big|_\pi\ne0
 \quad\Longleftrightarrow\quad
 W_\psi^{\lambda_\ve}\big|_{\Theta_{\psi,V_n^\ve,W_k}(\pi)}\ne0.
\]
For the full orthogonal group this holds for each automorphic determinant twist, with
the corresponding sign in the Bessel period. For either theta lift in
Theorem~\ref{thm:bw}, a nonzero $(\psi,\lambda)$-Whittaker coefficient at $k=n+\ve$
requires $\lambda/\lambda_\ve\in F_\ve$, where $F_0=N_{E/F}(E^\times)$ for
$E=F[X]/(X^2-d)$ and $F_1=F^{\times2}$. All generic coefficients on these theta lifts
vanish for $k>n+\ve$.

In the Schr\"odinger model of Section~\ref{ss:schac}, the surviving tuples for the
prescribed datum form a single $\Ogp(V_n^\ve)(F)$-orbit, and unfolding over its
stabilizer gives the Bessel period. In odd dimension at $k=n+1$ this orbit splits
into two $\SO(V_n^1)(F)$-orbits. In this case Lemma~\ref{lem:ost} expresses the
special orthogonal lift as the sum of the lifts of all automorphic extensions to
the full group. The Bessel period on each extension is the Whittaker coefficient
of its restriction, so the full orthogonal calculation gives the equivalence for
$\SO(V_n^1)$. Appendix~\ref{app:oi} gives the local test functions for the converse
and evaluates the unramified orbit integrals.

At a finite place $v$, if $\pi_v$ is of $\mu_{t,\ve,v}$-Bessel type with
$2\le t\le n+\ve$, its big theta lift vanishes for $k<t-1$ (Section~\ref{sec:lv},
Proposition~\ref{prop:tlv}). For $n\ge2-\ve$ and $\pi$ globally $\mu_\ve$-generic,
taking $t=n+\ve$ gives the lower bound $n+\ve-1$. By Theorem~\ref{thm:fog}, first
occurrence is at $n+\ve-1$ or $n+\ve$, and the first lift is cuspidal and
$(\psi,\lambda_\ve)$-generic. For the full orthogonal group some automorphic
determinant twist attaining the minimum has an irreducible lift with these properties.

\introheading{Bessel periods and standard $L$-functions}
At rank $n-1+\ve$ the Bessel period admits a criterion in terms of the completed
standard $L$-function.

\begin{thm}[Bessel period, theta lift, and standard $L$-function]
\label{thm:btl}
Let $\ve\in\{0,1\}$, let $n\ge2-\ve$, and let $\pi$ be an irreducible cuspidal
representation of $\Hgp_n^\ve(\A)$ that is globally $\mu_\ve$-generic. The following
conditions are equivalent.
\begin{enumerate}[label=$(\mathrm{\alph*})$]
\item If $\ve=0$, $L(s,\pi)$ has a pole at $s=1$. If $\ve=1$, $L(s,\pi)$ is
holomorphic and nonzero at $s=1/2$.
\item $\mc B_{n-1+\ve,\psi}^\ve$ is nonzero on $\pi$.
\item $\Theta_{\psi,V_n^\ve,W_{n-1+\ve}}(\pi)$ is nonzero.
\end{enumerate}
Condition~$(\mathrm{a})$ is equivalent to the same condition on $L^S(s,\pi)$ for any
sufficiently large finite set $S$. When these conditions hold, $n-1+\ve$ is the first
occurrence index. The lift is cuspidal and $(\psi,\lambda_\ve)$-generic.
\end{thm}

Theorems~\ref{thm:bcSO} and~\ref{thm:fog} give this criterion. Take $S$ to contain the
places above $2$ and $\infty$ and every finite place where $\pi$ or $\psi$ is ramified
or $c$ or $d$ is not a unit. For a fixed $\mu_\ve$-generic cuspidal representation
$\wt\pi$ of the full orthogonal group, Theorem~\ref{thm:bcO} characterizes the same
$L$-function condition by the existence of $\TT\in\mf T$ for which the signed
Bessel period $\mc B_{n-1+\ve,\psi}^{\ve,\TT}$ is nonzero on $\wt\pi$.

To prove $(\mathrm{a})\Rightarrow(\mathrm{b})$, we first pass from $L(s,\pi)$ to
$L^S(s,\pi)$ using the strict exponent bound of Remark~\ref{rem:ram}, and then use the
Rankin--Selberg integral of Novodvorsky \cite{No75} (see also \cite{Gin90}) for
$\SO_{2n+1}\times\GL_1$, and Ginzburg's integral \cite{Gin90} in the quasi-split
formulation of Kaplan \cite{Kap15} for $\SO_{2n}\times\GL_1$. For decomposable data
$\varphi=\otimes_v\varphi_v\in\pi$ and a smooth holomorphic section
$f_s=\otimes_v f_{s,v}$ of the standard induced representation on split $\SO_3$
($\ve=0$) or $\SO_2$ ($\ve=1$), let $W_v$ be the Whittaker function of $\varphi_v$ for
the fixed datum and compatible local normalizations. Enlarge $S$ so that the data
outside $S$ are spherical with $W_v(\one)=f_{s,v}(\one)=1$. The global integral
\eqref{eqbzi} and the local integrals \eqref{eqzl} satisfy
\[
 \I(\varphi,f_s)
 =\frac{L^S(s,\pi)}{\bigl(\zeta^S(2s)\bigr)^{1-\ve}}
   \prod_{v\in S}Z_v(W_v,f_{s,v}).
\]
The Euler product converges absolutely for $\Re s\gg0$, and the identity continues
meromorphically by Proposition~\ref{prop:ep}.

Choose the data at $v\in S$ by Proposition~\ref{prop:lnv}(ii) so that each local
integral is holomorphic and nonzero at the point in $(\mathrm{a})$. In even dimension
$\zeta^S(2)$ is finite and nonzero, so a pole of $L^S(s,\pi)$ at $1$ gives a nonzero
residue of $\I(\varphi,f_s)$. The Eisenstein series on split $\SO_3$ has at most a
simple pole there, with constant residue. Cuspidal decay allows us to take the residue
under the integral, yielding a nonzero multiple of $\mc B_{n-1,\psi}^0(\varphi)$, as
in the split case of \cite[(3.1) and Proposition~3.1]{GRS97}. In odd dimension the
smaller group is the split torus $\SO_2$; taking $f_s(t(a))=|a|^{s-1/2}$ gives
$\I(\varphi,f_s)|_{s=1/2}=\mc B_{n,\psi}^1(\varphi)$, which is nonzero by the
nonvanishing of $L^S(1/2,\pi)$. Thus $(\mathrm{a})\Rightarrow(\mathrm{b})$ holds in
both parities.

To establish the local nonvanishing in Proposition~\ref{prop:lnv}(ii), at finite
places we use Soudry \cite{Sou93} in odd dimension and Kaplan
\cite[Proposition~5.11]{Kap15} in even dimension, with the change of quadratic type in
Remark~\ref{rem:rs}. At archimedean places, including the nonsplit quasi-split case,
we continue the torus Mellin transform using the action of the infinitesimal
character, and identify the successive unipotent integrals with shifted Mellin
transforms via Fourier transform and Dixmier--Malliavin factorization
(Lemma~\ref{lem:mj}). Starting from a smooth Whittaker function whose integral is
entire and nonzero at the prescribed point, we pass by density to a $K$-finite
Whittaker function $W$ matching its Laurent coefficients of degree $\le 0$, and then
choose a standard section $f_{s,v}$ realizing evaluation at the identity on the
finite-dimensional space generated by right translates of $W$ under the maximal
compact subgroup of the smaller group.

Finally, Theorem~\ref{thm:bw} gives $(\mathrm{b})\Rightarrow(\mathrm{c})$. To close
the equivalence with $(\mathrm{c})\Rightarrow(\mathrm{a})$, Proposition~\ref{prop:tlv}
rules out every smaller rank, and the proof of Theorem~\ref{thm:bcSO} passes to a full
orthogonal representation with nonzero lift at rank $n-1+\ve$ and applies Yamana's
doubling criterion \cite[Theorem~2]{Yam14}.
\introheading{Relation to earlier work on Bessel periods and theta lifts}
For cuspidal $\pi$ on split $\SO_{2n}$ generic for the chosen datum, Ginzburg, Rallis
and Soudry \cite[Theorem~3.4]{GRS97} show that $L^S(s,\pi)$ has a pole at $1$
precisely when their Bessel period $Q_\psi$ is nonzero; the lift to $\Sp_{2n-2}$ is
then cuspidal and generic. On split $\SO_{2n+1}$, Furusawa \cite[Main Theorem]{Fu95}
assumes that the cuspidal realization of $\pi$ is orthogonal to all forms with
identically vanishing Whittaker coefficient. Under his archimedean hypothesis
\cite[(19) and Proposition~4]{Fu95}, the lift to $\Mp_{2n}$ is nonzero precisely when
the special Bessel model exists, and this is equivalent to $L(1/2,\pi)\ne0$. Jiang and
Soudry \cite[Theorem~4.1]{JS07b} later removed Furusawa's strong genericity and
archimedean hypotheses on split $\SO_{2n+1}$ using the involutivity of cuspidal global
theta lifts and Langlands functoriality.

For cuspidal $\wt\pi$ on $\Ogp(V)$, with $m=\dim V$, a pole of $L^S(s,\wt\pi)$ at
$m/2-j>0$ gives a nonzero rank-$j$ lift of some automorphic determinant twist
\cite[Theorem~1.1]{GJS09}. Ginzburg, Jiang and Soudry use the Eisenstein series on
$\Ogp(V\oplus\Ha)$ (with $\Ha$ a hyperbolic plane) associated with the maximal
parabolic subgroup stabilizing an isotropic line; when a positive pole occurs, the
largest pole over all sections determines the minimum first-occurrence rank over these
twists \cite[Theorem~1.3]{GJS09}. Kudla and Rallis \cite[Theorem~7.2.5(ii)]{KR94}
treat lifts from symplectic groups, and M{\oe}glin \cite{Moe97} treats both directions
in even dimension.

Theorems~\ref{thm:bcO} and~\ref{thm:bcSO} specify
the Bessel period and the Whittaker datum of the lift and make explicit the role of
automorphic determinant twists on the full group.
The archimedean local nonvanishing in Proposition~\ref{prop:lnv}(ii) is needed in the
nonsplit quasi-split even case. By the strict exponent bound and Yamana's
factorization \cite[Theorem~7.1 and Remark~7.2]{Yam14}, the local factors omitted from
$L^S$ are regular and nonzero at the relevant points.

Wang's period identity and converse for nilpotent orbits related by the moment maps
specialize to Bessel and Whittaker periods on full orthogonal and symplectic groups
\cite[Theorems~4.5--4.7 and \S5.1]{Wa25}. For our applications, however, we require
several features not formulated there: the explicit rational Whittaker data and
automorphic determinant twists across the tower in Theorem~\ref{thm:bw}, the passage
to special orthogonal groups (where the orbit at $\ve=1$, $k=n+1$ splits into two
rational orbits), a self-contained proof of the converse at archimedean and
$\K_\infty$-finite levels (Appendix~\ref{app:oi}), and, in the reverse direction, the
constant Bessel Fourier coefficients on residual lifts and the absolute convergence
of their iterated Bessel periods (Proposition~\ref{prop:rb} and Theorem~\ref{thm:rb}).
The local result on generalized Whittaker models is due to G\'omez and Zhu (see
\cite[Theorem~3.7]{Zh}). A generalized Gelfand--Graev model at one finite place bounds
local first occurrence and gives a half-plane of
holomorphy for the partial standard $L$-function \cite[Theorems~5.1 and~1.1]{GJS11}.
Our local calculation treats the orbit with zero last entry (Remark~\ref{rem:js}).

\introheading{Bessel periods against $\SO_3$}
For $n\ge2$, Proposition~\ref{prop:bwi} extends the coefficient identity at $k=n-1$ to
$\SO(V')\times\SO(V_3')$, with $\dim V'=2n$, $\dim V_3'=3$, and the discriminant and
orthogonal complement of $V_3'$ as in Section~\ref{sec:bpi}. An irreducible cuspidal
representation $\pi'$ of $\SO(V')(\A)$ with nonzero Bessel period has a
$(\psi,c)$-generic lift to $\Sp_{2n-2}$ even when $V_3'$ is anisotropic. By
Proposition~\ref{prop:fob}, its first lift occurs at rank $n-1$ or $n-2$ and is
cuspidal and globally generic. For $n=2$, occurrence at rank zero forces $V'$ to be
anisotropic and $\pi'$ to be trivial. If $\pi'_v$ is generic at a finite place where
$\SO(V')$ is quasi-split, then first occurrence is at $n-1$
(Proposition~\ref{prop:bwi}(ii)).

\begin{thm}[Bessel periods of residual theta lifts]\label{thm:rbl}
Let $n\ge3$, let $\sigma$ be an irreducible $(\psi,-c)$-generic cuspidal
automorphic representation of $\Sp_{2n-4}(\A)$, and put
$\wt\pi=\Theta_{\psi,W_{n-2},V_n^0}(\sigma)$. With respect to the Bessel datum
of Section~\ref{sec:bpi} for $V_H=V_3$, the following hold:
\begin{enumerate}
\item The lift $\wt\pi$ is a nonzero irreducible residual representation of
$\Ogp(V_n^0)(\A)$.
\item The Bessel Fourier coefficient is constant on $\SO(V_3)(\A)$ for every
vector in $\wt\pi$.
\item The iterated period against the trivial representation of $\SO(V_3)(\A)$
converges absolutely and is nonzero on $\wt\pi$.
\end{enumerate}
\end{thm}

Proposition~\ref{prop:rb} expresses the constant coefficient as an orbit integral
involving the Whittaker function $W_\psi^{-c}$ and gives the same formula for
$\Ogp(V')$. Lemma~\ref{lem:rl2} uses the normalized constant terms to apply
Langlands' square-integrability criterion. The proof of Theorem~\ref{thm:rb}
combines these two calculations and gives Theorem~\ref{thm:rbl}.

\introheading{Application to non-tempered Gan--Gross--Prasad}
We now apply the results of Sections~\ref{ch:wbt}--\ref{ch:bso3} to the global
non-tempered Gan--Gross--Prasad conjecture for orthogonal groups. The restriction
problems of Gross and Prasad \cite{GP92,GP94} led to the local and global conjectures
for classical groups in \cite{GGP12}. The non-tempered extension \cite{GGP20} relates
the nonvanishing of Bessel periods to relevance, local distinction, and extended
central $L$-values. Since Arthur's classification of the discrete $L^2$-spectrum of
quasi-split orthogonal and symplectic groups includes packets with a nontrivial Arthur
$\SL_2(\CC)$-factor \cite[Theorem~1.5.2]{Art13}, a complete theory of periods on the
discrete spectrum must incorporate non-tempered packets.

We follow the parameter and packet conventions of Section~\ref{sec:ap} and the
relevant pure inner forms of Section~\ref{sec:bcp}. Write $[j]$ for the
$j$-dimensional irreducible representation of the Arthur $\SL_2(\CC)$; a discrete
global $A$-parameter $P$ is \emph{tempered} when its Arthur $\SL_2(\CC)$-factor is
trivial. Let $\Pi_P^A$ denote the discrete automorphic representations on all pure
inner forms having the standard Satake parameters of $P$ at almost all places, and let
$\Pi_P^L\subseteq\Pi_P^A$ be the automorphic $L$-packet consisting of those whose
component at every place $v$ lies in the local $L$-packet attached to $P_v^L$. For a
pair $(M,N)$ of discrete global $A$-parameters of an orthogonal Bessel pair
$\SO(V_n)\times\SO(V_m)$, write
$\Pi_{M\times N}^{\mathrm{rel}}\subseteq\Pi_M^A\times\Pi_N^A$ for the pairs supported
on relevant pure inner forms, and set
\[
 \Pi_{M\times N}^{\mathrm{rel},L}
 =\Pi_{M\times N}^{\mathrm{rel}}\cap(\Pi_M^L\times\Pi_N^L).
\]
The extended central value $L(0,M,N)$ is defined in \eqref{eqecv}.

\begin{conj*}[{\cite[Conjecture~9.1]{GGP20}, discrete-spectrum case}]
Assume a canonical equivariant extension of the Bessel period. For a fixed member of
$\Pi_{M\times N}^{\mathrm{rel}}$, the extended period is nonzero if and only if
$(M,N)$ is relevant, its local Bessel models are nonzero at every place, and
$L(0,M,N)\ne0$. If $(M,N)$ is relevant and $L(0,M,N)\ne0$, there exists a member of
$\Pi_{M\times N}^{\mathrm{rel}}$ with nonzero period.
\end{conj*}

For relevant parameters, the local conjecture \cite[Conjecture~6.1]{GGP20} predicts a
unique distinguished pair in the associated local $L$-packets at each place.
Consequently at most one isomorphism class in $\Pi_{M\times N}^{\mathrm{rel},L}$ can
be locally distinguished everywhere. The full Arthur packet can contain several
distinguished pairs (Remark~\ref{rem:uniq}).

When both $M$ and $N$ are tempered, the pair $(M,N)$ is automatically relevant and the
conjecture reduces to \cite{GGP12}. The tempered unitary Bessel conjecture was proved
using the relative trace formula \cite{Zha14a,Zha14b,BPLZZ21,BPCZ22,BPC25}. For
orthogonal groups, Ichino and Ikeda formulated a quantitative refinement \cite{II10},
and Jiang and Zhang deduced central-value nonvanishing from Bessel distinction for
generic global $A$-parameters \cite[Theorem~5.7]{JZ20}; special Bessel periods for
$\SO_{2n+1}\times\SO_2$ were studied for split $\SO_2$ in \cite{JS07} (the setting of
our odd orthogonal criterion in Theorem~\ref{thm:bcSO}) and for anisotropic $\SO_2$ in
\cite{FM17,FM21}, with general Bessel characters on $\SO_5\times\SO_2$ treated in
\cite{FM24}.

Non-tempered Bessel and Fourier--Jacobi periods occur in automorphic descent
\cite{GRS11,JZ20}. Xue uses nonvanishing of periods on theta lifts, including
non-tempered lifts, to prove nonvanishing of Gysin maps into the tempered part of the
middle cohomology of compact unitary Shimura varieties
\cite[\S1.2 and Theorems~1.4--1.5]{Xu26}.

For Arthur-type representations of successive general linear groups over
non-archimedean fields, Gurevich \cite[Theorems~5.6 and~5.10]{Gur22} proved that
distinction implies relevance and established cases of the converse. Chan
\cite[Theorem~4.5]{Cha22c} proved both directions. Over archimedean fields, Chen and
Chen \cite[Theorem~1.1]{CC25} proved that distinction implies relevance, and Boisseau
\cite[Theorem~1.4]{Boi25} proved the converse. For the non-archimedean Bessel problem
on classical groups, Chen, Chong, and Wang \cite[Theorem~1.2 and Remark~1.3]{CCW26}
proved existence and uniqueness in the associated $L$-packets for relevant parameters
and established necessity for co-tempered parameters, using the Arthur-packet inputs
specified there.

Boisseau \cite[Theorem~1.2]{Boi25} also proved the global split general linear
conjecture and its Ichino--Ikeda refinement using residues of Rankin--Selberg
integrals. Earlier global examples for classical groups include low-rank
codimension-one pairs. For $\SO_5\times\SO_4$, Gan and Gurevich \cite{GG09} studied
Saito--Kurokawa representations on $\SO_5$ (parameters $\tau\oplus(\chi\boxtimes[2])$,
with $\tau$ cuspidal on $\GL_2$ of symplectic type and $\chi$ quadratic) and Gurevich
and Szpruch \cite{GS15} analyzed the $\theta_{10}$ packet (parameters
$(\chi_1\boxtimes[2])\oplus(\chi_2\boxtimes[2])$ with distinct quadratic characters
$\chi_1,\chi_2$), both paired with tempered representations of $\SO_4$. In the unitary
setting, Gelbart, Rogawski, and Soudry \cite[Theorems~G and~G$'$ and \S6]{GRoS97}
treated $\U_3\times\U_2$ with a determinant character on $\U_2$ (parameter
$\chi\boxtimes[2]$) paired with cuspidal representations of $\U_3$ (whose relevant
parameters are tempered in the infinite-dimensional case). See also
\cite[Examples~11.5 and~11.8]{GGP20}.

For split $\SO_{2n+1}$, Jiang and Soudry \cite{JS07,JS07b} classified the CAP data of
cuspidal representations with a nonsplit special Bessel model against $\SO_2$. The
smaller parameter is tempered, and the larger parameter can be non-tempered. Their
genericity argument uses their extension to $(\Ogp_{2n+1},\Mp_{2m})$ of M{\oe}glin's
theorem on the involutivity of cuspidal global theta lifts, proved via the regularized
Siegel--Weil formula.

We treat $\SO_{2n}\times\SO_3$ for every $n\ge2$, so the dimension difference $2n-3$
is unbounded. The smaller parameter is $N=[2]$, corresponding to the trivial
representation of $\SO_3$. For this pair, necessity holds for all cuspidal larger
members on relevant pure inner forms, and the existence assertion includes residual
representations for non-tempered $M$.
In the necessity proof, Lemma~\ref{lem:nl} uses constant terms and unramified Satake
bounds to control genericity at first occurrence.

\begin{thm}[Non-tempered Bessel GGP]\label{thm:bggp}
Let $n\ge2$, let $M$ be a discrete global $A$-parameter of a quasi-split $\SO_{2n}$
with discriminant character $\chi_d$, and put $N=[2]$ for $\SO_3$.
\begin{enumerate}
\item \emph{Necessity.} Let $\SO(V')\times\SO(V_3')$ be a relevant pure inner form,
and let $\pi'\boxtimes\II\in\Pi_{M\times N}^{\mathrm{rel}}$ with $\pi'$ cuspidal.
If its Bessel period is nonzero, then $(M,N)$ is relevant. More precisely, the first
occurrence index $k_0$ of $\pi'$ in the symplectic tower is $n-1$ or $n-2$, and
\[
 M=
 \begin{cases}
 \II_{\GL_1}\oplus M',
     & \text{if } k_0=n-1,\\[3pt]
 (\II_{\GL_1}\boxtimes[3])\oplus M'',
     & \text{if } k_0=n-2,
 \end{cases}
\]
where $\chi_d M'$ is a discrete tempered $A$-parameter of $\Sp_{2n-2}$ with
$\II_{\GL_1}\not\subset M'$, while $\chi_d M''$ is a discrete tempered $A$-parameter
of $\Sp_{2n-4}$ for $n\ge3$ and $\chi_d M''=\II_{\GL_1}$ for $n=2$. If $\pi'_v$ is
generic at a finite place $v$ where $\SO(V')$ is quasi-split, then $k_0=n-1$ and $M$
is tempered.

\item \emph{Existence and uniqueness.} If $(M,N)$ is relevant, then $L(0,M,N)\ne0$,
and there is a member $\pi\boxtimes\II\in\Pi_{M\times N}^{\mathrm{rel},L}$ on the
quasi-split pair with nonzero Bessel period. Moreover, $\pi\boxtimes\II$ is the unique
member of $\Pi_{M\times N}^{\mathrm{rel},L}$ admitting a local Bessel model at every
place.
\begin{itemize}
\item If $M$ is tempered, $\pi$ is cuspidal and globally generic for the Whittaker
datum attached to the Bessel pair.
\item If $M$ is non-tempered, $\pi$ is residual with a vector whose Bessel Fourier
coefficient is a nonzero constant on $\SO_3(\A)$, and its integral over $[\SO_3]$
converges absolutely.
\end{itemize}
\end{enumerate}
\end{thm}

We prove Theorem~\ref{thm:bggp} in Section~\ref{ch:ggp}
(Theorem~\ref{thm:ggpSO}). For part~(i), Proposition~\ref{prop:fob} gives first
occurrence in the symplectic tower at $k_0=n-1$ or $k_0=n-2$. When $k_0>0$, the
discrete tempered $A$-parameter of a globally generic cuspidal constituent of the
first lift determines $M$ by strong multiplicity one and the unramified theta
correspondence of \cite{Ku86} and \cite[Chapter~VI, Proposition~3.2]{Ku96}; the two
values of $k_0$ give the two parameter shapes in the order displayed. When $n=2$ and
$k_0=0$, the theta integral forces $\pi'$ to be trivial and $\SO(V')$ anisotropic (so
that the trivial representation is indeed cuspidal).

For the nonvanishing of $L(0,M,N)$ in part~(ii), when $M$ is tempered this follows
directly from the order-of-vanishing formula of \cite[Theorem~9.7]{GGP20}
(Theorem~\ref{thm:ecv}). When $M=(\II_{\GL_1}\boxtimes[3])\oplus M''$, a direct
cancellation in the defining ratio of completed $L$-functions \eqref{eqecv} yields
$L(0,M,N)\ne0$.

If $M$ is tempered, global descent \cite[Theorems~9.2 and~10.1]{GRS11} produces a
generic cuspidal member. Lemma~\ref{lem:wt} matches its Whittaker datum to that of the
Bessel pair while preserving its parameter. The trivial summand gives a simple pole of
the standard $L$-function at $s=1$, so Theorem~\ref{thm:btl} gives the nonzero period.

If $M=(\II_{\GL_1}\boxtimes[3])\oplus M''$ and $n=2$, the determinant condition gives
$M''=\chi_d$, and the trivial representation of the quasi-split $\SO_4$ has the
required period (Remark~\ref{rem:so4}). For $n\ge3$, global descent \cite{GRS11} and
Lemma~\ref{lem:wt} give a $(\psi,-c)$-generic cuspidal representation $\sigma_0$ of
$\Sp_{2n-4}$ with parameter $\chi_dM''$. Its theta lift to $\Ogp(V_{n-1}^0)$ has a
nonzero Whittaker coefficient. The first occurrence in this tower is at $V_{n-1}^0$ if
$\II_{\GL_1}\not\subset M''$, and at $V_{n-2}^0$ if $\II_{\GL_1}\subset M''$. Indeed,
if $\II_{\GL_1}\subset M''$ and the first occurrence were at $V_{n-1}^0$, the discrete
tempered $A$-parameter of the first lift would contain the trivial character twice,
contradicting discreteness. In both cases the lift to $\Ogp(V_n^0)$ is residual and
has a nonzero Bessel period by Theorem~\ref{thm:rbl}. The constant term along the
parabolic subgroup stabilizing a totally isotropic subspace of dimension $1$
in the first case, or of dimension $2$ in the second, identifies the local Langlands
quotient at every place (Lemma~\ref{lem:lqp}). A distinguished constituent on
$\SO(V_n^0)$ therefore belongs to $\Pi_M^L$. The uniqueness assertion follows from the
local multiplicity bound for $L$-packets, using \cite[Lemma~7.2]{CCW26} at finite
places and \cite[Theorem~A]{Che23} together with the tempered local theorem
\cite[Theorem~8.3.2]{Luo20} at archimedean places.

\introheading{The companion Fourier--Jacobi paper}
Our companion paper \cite{HK-FJ}, which will be posted on arXiv shortly,
studies the non-tempered pairs $\Sp_{2n}\times\Mp_2$
and $\Mp_{2n}\times\Sp_2$, using the relation between Bessel periods and Whittaker
coefficients (Theorem~\ref{thm:bw}) and the formulas for Fourier coefficients of theta
lifts from symplectic groups (Proposition~\ref{prop:rb}). In the opposite direction of
the dual pair, the companion relates Fourier--Jacobi periods to Whittaker
coefficients. The metaplectic application allows both parameters to be non-tempered.
Its converse uses the odd orthogonal central-value criterion of
Theorem~\ref{thm:bcSO}; its automorphic $L$-packet analysis uses the completed
$L$-function comparison in Proposition~\ref{prop:clf}. The proofs in this paper are
logically independent of the companion paper.

\introheading{Organization}
Section~\ref{ch:np} fixes notation and periods. Section~\ref{ch:wbt} develops the Weil
models, proves local vanishing results, and relates Bessel periods to Whittaker
coefficients of theta lifts from orthogonal groups. Section~\ref{ch:blf} relates
Bessel periods to completed standard $L$-functions and describes first occurrence for
globally generic cuspidal representations. Section~\ref{ch:bso3} studies Bessel
periods against the trivial representation of a three-dimensional special orthogonal
group, first for cuspidal representations and then for a family of residual theta
lifts. Section~\ref{ch:ggp} gives the GGP application. Appendices~\ref{app:oi},
\ref{app:os}, and~\ref{app:lf} contain the local test functions, $\Ogp/\SO$
comparisons, completed $L$-functions, and local Langlands-quotient calculations.

\subsection*{Acknowledgements}
The present paper and its companion \cite{HK-FJ}
have their origins in a project initiated in December 2023. We are deeply indebted to the mathematical legacy of Benedict Gross and Stephen Rallis, whose pioneering works have guided the direction of this research. We express our sincere gratitude to Hiraku Atobe, Wee Teck Gan, Eyal Kaplan and Dipendra Prasad for their invaluable comments on an earlier draft of this work. We also thank Kazuki Morimoto for bringing his result to our attention.

The first author thanks KAIST and Catholic Kwandong University for providing excellent working environments. He is also grateful to Dongho Byeon, Youngju Choie, Haseo Ki, Zhengyu Mao, Sug Woo Shin, and Shunsuke Yamana for their constant support and encouragement. This work was supported by a National Research Foundation of Korea (NRF) grant (No.~RS-2023-00237811, RS-2026-25616365).

\subsection*{AI disclosure}
After completing the initial draft, the authors used ChatGPT (OpenAI, Sol 6.2) to polish the English, improve the clarity and readability of the exposition, refine LaTeX formatting, check for missing references, and proofread the manuscript.

AI assistance was also used to review the mathematical content and identify minor corrections. The most substantial mathematical contributions of AI were as follows:
\begin{itemize}
\item \emph{Lemma~\ref{lem:wt}.} In the proof of Theorem~\ref{thm:ggpSO}(ii), AI pointed out that the global descent from $\GL_{2n}$ to $\SO_{2n}$ (and analogously for $\Sp_{2m}$) produces representations generic with respect to a \emph{specific} Whittaker datum. To fill this gap, AI suggested this lemma to transport genericity to a prescribed datum, along with the main idea of its proof.
\item \emph{Lemma~\ref{lem:mj}.} AI suggested using polynomial differential operators to obtain polynomial vanishing of Whittaker functions as $t\to 0$, substantially streamlining the original proof and yielding the meromorphic continuation of their Mellin transforms without deriving explicit asymptotic expansions.
\item \emph{Lemmas~\ref{lem:oid} and~\ref{lem:rmd}.} AI suggested including these lemmas, which establish expected compatibilities lacking explicit references in the literature, to make the proof of Proposition~\ref{prop:clf} complete. Their proofs were largely developed with AI assistance.
\end{itemize}

Apart from the AI assistance described above, all mathematical ideas, arguments, and results are the authors' own. All AI-assisted content was independently verified by the authors, who take full responsibility for the mathematical correctness and the content of the paper.

\section{Notation and preliminaries}\label{ch:np}
\subsection{Basic notation} \label{sec:bn}
\begin{itemize}
\item $F$ is a number field, $\A$ its adele ring, $v$ a place, $F_v$ its completion,
and $\OO_v$ its ring of integers when $v$ is finite. We use normalized absolute values
and write $N_{E/F}$ and $\Tr_{E/F}$ for norm and trace.
\item $G(K)$ denotes the $K$-points of an algebraic group, $[G]=G(F)\bs G(\A)$, and
$\Irr(G)$ the irreducible admissible representations at the place $v$. At
non-archimedean places these are smooth representations of $G(F_v)$, with local
Hom-spaces in the usual algebraic category. At archimedean places, elements
$\sigma_v\in\Irr(G)$ are understood as irreducible Harish--Chandra
$(\mf g_v,K_v)$-modules. Group actions and local model Hom-spaces are understood on
their Casselman--Wallach smooth globalizations, with the latter consisting of
continuous equivariant linear maps. We suppress $K$ when clear.
\item For a complex Lie algebra $\mf g$, let $U(\mf g)$ denote its universal
enveloping algebra and $\mc Z(U(\mf g))$ its center.
\item $\pi^\vee$ is the smooth contragredient; $\Ind_P^G$ denotes normalized parabolic
induction and $\ind_P^G$ unnormalized compactly supported induction. $\mf R$ denotes
right translation, and $\II$ the trivial character.
\item $\mc S(X)$ and $C_c^\infty(X)$ denote Bruhat--Schwartz and compactly supported
smooth functions. We write $\mc A(G)$, $\mc A_{\mathrm{cusp}}(G)$, and $\mc A^2(G)$
for automorphic, cuspidal, and square-integrable automorphic forms.
\item $\mu_n$ is the group of $n$-th roots of unity; $\mathbb{G}_a$ and $\mathbb{G}_m$
are the additive and multiplicative groups. The identity is $\one$ in a group and
$\mathrm{Id}$ for an operator, or $\mathrm{Id}_n$ for an $n\times n$ matrix.
\item $M_{n\times m}$ is the space of $n\times m$ matrices, $a^{\T}$ is transpose, and
$\wt w_k$ is the anti-diagonal matrix with entries $1$. For $a\in\GL_k$, put
$a^\star=\wt w_k(a^{\T})^{-1}\wt w_k$; $*$ is reserved for dual bases and their
subspaces. Unspecified primed or $*$ blocks in isometry matrices are determined by the
form.
\item For indices $i,j$, let $E_{i,j}$ denote the matrix unit with $1$ in the
$(i,j)$-entry and $0$ elsewhere, its size being determined by the context.
\item $Z_k$ is the standard maximal unipotent subgroup of $\GL_k$. We put
$S_k=\{s:\wt w_ks^{\T}\wt w_k=-s\}$ and $S_k'=\{s':\wt w_k(s')^{\T}\wt w_k=s'\}$ in
$M_{k\times k}$.
\end{itemize}

We use the following convention for automorphic forms. For a reductive group $G$, fix
a maximal compact subgroup $\K_G=\K_{G,\infty}\K_{G,f}$ and put
$\mf g_\infty=\Lie(G(F_\infty))\otimes_{\RR}\CC$. An automorphic form is a smooth
function on $[G]$, of uniform moderate growth, which is right $\K_G$-finite and
$\mc Z(U(\mf g_\infty))$-finite. Here finiteness means that the span under the
indicated action is finite-dimensional. Thus $\mc A(G)$ is a
$(\mf g_\infty,\K_{G,\infty})\times G(\A_f)$-module. For a metaplectic group we use
the inverse image of the maximal compact subgroup.

An irreducible automorphic representation means an irreducible subquotient of this
module; in the cuspidal and discrete spectra we use its realization by automorphic
forms. We also use automorphic representation for the possibly reducible modules
generated by theta lifts. When the full archimedean group acts, or arbitrary smooth
vectors occur in an integral, the corresponding Casselman--Wallach realizations are
understood, with the notation $\pi_v^\infty$ as above (or with the superscript
suppressed when no ambiguity arises). Their $\K_{G,\infty}$-finite vectors recover the
original Harish--Chandra modules and are dense in the smooth realizations; for theta
lifts see Section~\ref{sec:gt}. For an irreducible automorphic representation in the
discrete spectrum, $\pi=\pi_\infty\otimes\pi_f$, let $\pi_\infty^\infty$ be the
Casselman--Wallach globalization of the archimedean component $\pi_\infty$. We write
\[
 \pi^\infty\coloneqq\pi_\infty^\infty\otimes\pi_f
\]
for the corresponding smooth automorphic realization of $\pi$. At each fixed finite
level it is endowed with the smooth-vector Fr\'echet topology from the discrete
Hilbert realization, and with the inductive-limit topology over finite levels. The
original module $\pi$ is the $\K_{G,\infty}$-finite part of $\pi^\infty$ and is dense
in it.

For $d\in F^\times$, write $\chi_d$ for the quadratic character of
$\A^\times/F^\times$ associated to $F[X]/(X^2-d)$ and use the same notation for its
local components. The character is trivial wherever the quadratic algebra is split.
Fix a nontrivial unitary additive character $\psi=\otimes_v\psi_v$ of $F\bs\A$, and
write $\psi_\lambda(x)=\psi(\lambda x)$ and $\psi_{v,\lambda}(x)=\psi_v(\lambda x)$
for the corresponding global and local scaled characters.

We fix the self-dual Haar measure $dx_v$ on $F_v$ with respect to $\psi_v$. Throughout
the paper, for every algebraic group $H$ defined over $F$ (not necessarily connected)
and every place $v$ of $F$, we fix a local Haar measure $dh_v$ on $H(F_v)$ according
to the conventions below, and equip $H(\A)$ with the product measure
$dh=\prod_v dh_v$. The measure on $[H]=H(F)\bs H(\A)$ is the quotient measure induced
by $dh$ and counting measure on $H(F)$.
\begin{itemize}
    \item For any unipotent algebraic group $U$ defined over $F$, we take $du_v$ to be
    the local Haar measure determined by the self-dual measure $dx_v$ on the
    coordinates, using algebraic coordinates identifying the underlying $F$-variety of
    $U$ with $\A_F^{\dim U}$ (not necessarily as algebraic groups); the resulting
    measure $du=\prod_v du_v$ on $U(\A)$ is the Tamagawa measure, for which
    $U(F)\bs U(\A)$ has volume $1$.
   \item For unimodular algebraic groups $H_1 \subset H_2$ defined over $F$ (not
   necessarily connected) and $R=F_v$ or $\A$, once Haar measures $dh_1$ on $H_1(R)$
   and $dh_2$ on $H_2(R)$ have been fixed, the quotient space $H_1(R) \bs H_2(R)$ is
   equipped with the unique $H_2(R)$-invariant measure, again denoted $dh_2$, for
   which
\[
\int_{H_2(R)} f(h_2)\,dh_2=\int_{H_1(R) \bs H_2(R)} \int_{H_1(R)} f(h_1h_2)\,dh_1\,dh_2 .
\]
When $dh_1=\prod_v dh_{1,v}$ and $dh_2=\prod_v dh_{2,v}$ are products of local
measures, the resulting measure on $H_1(\A) \bs H_2(\A)$ is the product of the local
quotient measures on $H_1(F_v) \bs H_2(F_v)$.
    \item For reductive $H$ and non-archimedean $v$, we normalize $dh_v$ by giving the
    chosen maximal compact open subgroup $K_v$ volume $1$. At archimedean places we
    fix a Haar measure on $H(F_v)$; no normalization by the volume of $K_v$ is
    imposed. For a unimodular semidirect product $H=M\ltimes U$ occurring below, we
    use compatible product measures on $M$ and $U$. At the unramified places these
    give the standard integral subgroup $H(\OO_v)$ volume $1$. In particular, if
    $H_1\subset H_2$ are as above and the compact open subgroups
    $K_{1,v}=H_1(F_v)\cap K_{2,v}$ and $K_{2,v}$ both have volume $1$, then
    $\text{vol}(K_{1,v}\bs K_{2,v})=1$.
    \item For the finite group $\mu_2$, we let $dt = \prod_v dt_v$ be the measure on
    $\mu_2(\A)$, where each local measure $dt_v$ on $\mu_2(F_v)$ is normalized so that
    $\text{vol}(\mu_2(F_v), dt_v) = 1$; the group $\mu_2(\A)$ is then compact of total
    volume $1$.
\end{itemize}
\subsection{Orthogonal groups} \label{sec:orth}

In Sections~\ref{sec:orth} and~\ref{sec:sp}, $K$ denotes either $F$ or a completion
$F_v$.

Let $\Ha$ be the hyperbolic plane over $K$. For $k\ge1$ put
$\overline{V_k}=\Ha^{\oplus k}$, with basis $e_1,\dots,e_k,e_1^*,\dots,e_k^*$ such
that
\[
 (e_i,e_j)=(e_i^*,e_j^*)=0,\qquad (e_i,e_j^*)=\delta_{ij},
\]
and put $\overline{V_0}=0$. For $i\le k$ let $X_i=\mathrm{Span}_K\{e_1,\dots,e_i\}$
and $X_i^*=\mathrm{Span}_K\{e_1^*,\dots,e_i^*\}$, so that
$\overline{V_i}=X_i\oplus X_i^*$.

By Witt's theorem, a nondegenerate quadratic space $V$ over $K$ is an orthogonal sum
$\overline{V_m}\oplus V_{\mathrm{an}}$ with $V_{\mathrm{an}}$ anisotropic. We use
orthogonal decompositions
\begin{equation}\label{eqvd}
 V=\overline{V_r}\oplus Ke\oplus V_H,\qquad r\ge0,\quad (e,e)\ne0,
\end{equation}
that is, $V=X_r\oplus(Ke\oplus V_H)\oplus X_r^*$. For such a decomposition let
$U_{V,r}$ be the unipotent radical of the stabilizer of $X_1\subset\cdots\subset X_r$
in $\SO(V)$, with $U_{V,0}=\{\one\}$, and let $H=\SO(V_H)$, acting trivially on
$\overline{V_r}\oplus Ke$. If $\dim V=2n+\ve$ with $\ve\in\{0,1\}$, put
$\G_n^\ve(V)=\Ogp(V)$ and $\Hgp_n^\ve(V)=\SO(V)$.

Since $\dim V_H=2n+\ve-2r-1$, we have $0\le r\le\min\{m,n-1+\ve\}$, where $m$ is the
Witt index of $V$. The group $\SO(V)$ is quasi-split exactly when $V$ admits such a
decomposition with $r=n-1+\ve$, that is, with $\dim V_H=1-\ve$. We normalize
$Ke\oplus V_H$ in the quasi-split case with $r=n-1+\ve$.

For a quadratic form $q(x)=(x,x)/2$ of dimension $\ell$ with symmetric matrix
$Q=\bigl((v_i,v_j)/2\bigr)$ in a basis $\{v_1,\dots,v_\ell\}$, we use the signed
discriminant $(-1)^{\ell(\ell-1)/2}\det Q$ modulo $K^{\times2}$.

For $c,d\in K^\times$, put $E_K=K[X]/(X^2-d)$. This is a quadratic \'etale algebra,
isomorphic to $K\times K$ if $d$ is a square. Let $V_{c,d}$ be $E_K$ with the form
$(\alpha,\beta)=c\Tr_{E_K/K}(\alpha\bar\beta)$, where $\beta\mt\bar\beta$ is induced
by $X\mt-X$. Let $e,e'$ be the images of $1,X$. Let $V_d=Ke$ with $(e,e)=2d$, and put
$e'=0$. Both spaces have discriminant $d$ modulo $K^{\times2}$. Henceforth we fix
$c,d\in K^\times$ and set
\[
 V^\ve=\begin{cases}V_{c,d},&\ve=0,\\ V_d,&\ve=1,\end{cases}\qquad
 V_n^\ve=\overline{V_{n-1+\ve}}\oplus V^\ve,\qquad
 \lambda_\ve=\begin{cases}c,&\ve=0,\\ d,&\ve=1,\end{cases}
\]
and
\begin{equation}\label{eqkv}
 K_\ve=\begin{cases}
 N_{E_K/K}(E_K^\times),&\ve=0,\\
 K^{\times2},&\ve=1.
 \end{cases}
\end{equation}
In the split case $E_K\simeq K\times K$, the norm is $(x,y)\mt xy$, so $K_0=K^\times$.
The decomposition of $V_n^\ve$ has the form \eqref{eqvd} with $r=n-1+\ve$ and
$V_H=Ke'$, and every quasi-split space of dimension $2n+\ve$ is isometric to $V_n^\ve$
for some $c,d$. Only the class of $\lambda_\ve$ modulo $K_\ve$ will matter; for $K=F$
we write $F_\ve$ for $K_\ve$.

For $\ve=0$ we say that $V_n^0$ has type $(d,c)$. The spaces $V_r^\ve$, $r\ge1-\ve$,
form a Witt tower; when $\ve=0$ and $V^0$ is split we also put $V_0^0=\{0\}$. We write
$\G_n^\ve=\G_n^\ve(V_n^\ve)$ and $\Hgp_n^\ve=\Hgp_n^\ve(V_n^\ve)$; they depend on $c$
and $d$.

For fixed $d$, spaces of types $(d,c)$ and $(d,c')$ are isometric exactly when
$c'/c\in K_0$. They are similar for every $c,c'$: multiply the form by $c'/c$ and
replace each $e_i^*$ by $(c/c')e_i^*$. This gives an isomorphism of their special
orthogonal groups over $K$, together with transport of Whittaker data. The norm
condition in Remark~\ref{rem:wt} below describes the data on one fixed quadratic
space.

Consider a flag of isotropic subspaces
$X_{k_1} \subset X_{k_1+k_2} \subset \dots \subset X_{k_1+\dots+k_r} \subset V_n^{\ve}$.
Its stabilizer is a parabolic subgroup $\Pgp$ of $\G_n^{\ve}$ with Levi factor
\[
\M \simeq \GL_{k_1} \times \dots \times \GL_{k_r} \times \G_{n-(k_1+\dots+k_r)}^{\ve}.
\]
We denote by $\M_{n,r}^{\ve}$ and $\U_{n,r}^{\ve}$ the Levi factor and the unipotent
radical, respectively, of the parabolic subgroup associated with the case
$k_1 = \dots = k_r = 1$. When $r=0$, we define $\M_{n,0}^{\ve}=\G_n^{\ve}$ and
$\U_{n,0}^{\ve}= \{\one\}$, the trivial group.

Let $\B_{n-1+\ve}^{\ve} = \T_{n-1+\ve}^{\ve} \U_{n-1+\ve}^{\ve}$ be the minimal
parabolic subgroup of $\G_n^{\ve}$, where
$\T_{n-1+\ve}^{\ve} \coloneqq \M_{n, n-1+\ve}^{\ve}$. For each place $v$ of $F$, let
$\K_{n,v}^{\ve}$ be the standard maximal compact subgroup of $\G_n^{\ve}(F_v)$, and
set $\K_n^{\ve} = \prod_v \K_{n,v}^{\ve} \subset \G_n^{\ve}(\A)$.

\subsection{Symplectic and metaplectic groups} \label{sec:sp}

Let $\Ha'$ be the symplectic hyperbolic plane over $K$, i.e., the split symplectic
space of dimension $2$. For $r \ge 0$, let $W_r = (\Ha')^{\oplus r}$ be the
$2r$-dimensional symplectic space equipped with a nondegenerate symplectic form
$\la \cdot, \cdot \ra_{W_r}$. The collection $\{W_r \mid r \ge 0\}$ forms a Witt tower
of symplectic spaces. Let $\{f_1, \dots, f_m, f_1^*, \dots, f_m^*\}$ be an ordered
basis of $W_m$ satisfying
\[
\pair{f_i, f_j}_{W_m} = \pair{f_i^*, f_j^*}_{W_m} = 0, \quad \pair{f_i, f_j^*}_{W_m} = \delta_{ij}.
\]
For $1\le k\le m$, let $Y_k$ and $Y_k^*$ be the spans over $K$ of
$\{f_1,\ldots,f_k\}$ and $\{f_1^*,\ldots,f_k^*\}$, respectively. The remaining
basis vectors span $W_{m,k}$. Thus $W_m=Y_k\oplus W_{m,k}\oplus Y_k^*$ and
$W_m=Y_m\oplus Y_m^*$.

Let $\J_m \coloneqq \Sp(W_m)$ be the symplectic group associated with $W_m$. Consider
a flag of isotropic subspaces
$Y_{k_1} \subset Y_{k_1+k_2} \subset \dots \subset Y_{k_1+\dots+k_r} \subset W_m$. Its
stabilizer in $\J_m$ is a parabolic subgroup $\Pgp' = \M' \U'$ with Levi factor
\[
\M' \simeq \GL_{k_1} \times \dots \times \GL_{k_r} \times \J_{m_0}, \quad m_0 = m - \sum_{i=1}^r k_i.
\]
We denote by $\M_{m,r}'$ and $\U_{m,r}'$ the Levi factor and the unipotent radical,
respectively, associated with the case $k_1 = \dots = k_r = 1$. When $r=0$, we define
$\M_{m,0}'=\J_m$ and $\U_{m,0}'=\{\one\}$, the trivial group. Let
$\B_m' = \T_m' \U_m'$ be the Borel subgroup of $\J_m$, where
$\T_m' \coloneqq \M_{m,m}'$. For each place $v$ of $F$, let $\K_v'$ be the standard
maximal compact subgroup of $\J_m(F_v)$, and set
$\K' = \prod_v \K_v' \subset \J_m(\A)$.

The metaplectic group $\wt{\J}_m(F_v)$ is the twofold central extension of $\J_m(F_v)$
by $\mu_2 = \{\pm 1\}$:
\[
\xymatrix{1 \ar[r] & \mu_2 \ar[r] & \wt{\J}_m(F_v) \ar[r]^-{pr_v} & \J_m(F_v) \ar[r] & 1}.
\]
Realizing the elements of $\wt{\J}_m(F_v)$ as pairs
$(h', \ve') \in \J_m(F_v) \times \mu_2$, the multiplication is given by
$(h_1', \ve_1')(h_2', \ve_2') = (h_1' h_2', \ve_1' \ve_2' \cdot \mf{c}(h_1', h_2'))$,
where $\mf{c}$ is the Rao cocycle \cite{Rao93}.

Let $Z \coloneqq \{ (z_v) \in \bigoplus_v \mu_2 \mid \prod_v z_v = 1 \}$. We define
the adelic metaplectic group as
$\wt{\J}_m(\A) \coloneqq (\prod_v' \wt{\J}_m(F_v)) / Z,$ where $\prod_v'$ is a
restricted product with respect to some choice of hyperspecial subgroups of
$\J_m(F_v)$ at unramified places $v$ of $F$. Since $pr \coloneqq \prod_v pr_v$ is
trivial on $\mu_2$, it yields the central extension
\[
\begin{aligned}
\xymatrix{1 \ar[r] & \mu_2 \ar[r] & \wt{\J}_m(\A) \ar[r]^-{pr} & \J_m(\A) \ar[r] & 1}.
\end{aligned}
\]
Weil's construction \cite{We64} gives a canonical splitting of $\J_m(F)$ in
$\wt{\J}_m(\A)$. We use point-group notation for the local and adelic covers.

Let $R$ denote either $F_v$ or $\A$. We identify unipotent subgroups with their
canonical lifts \cite[Appendix~I]{Mo95}. At a non-archimedean place of odd residue
characteristic we use the standard splitting over the hyperspecial subgroup
\cite[Chapter~2, II.10]{MVW87}. At other places a maximal compact subgroup need not
split, and $\K_v'$-finiteness for a genuine representation means finiteness under its
compact inverse image. For any subgroup $L$, write $\wt L=pr^{-1}(L)$, and identify
$L$ with a subgroup of the cover when a splitting has been specified.

The double covering of a Levi factor
$\M' \simeq \GL_{k_1} \times \dots \times \GL_{k_r} \times \J_{m_0}$ is given by the
amalgamated product
\[
\wt{\M}' \coloneqq \wt{\GL}_{k_1} \times_{\mu_2} \dots \times_{\mu_2} \wt{\GL}_{k_r} \times_{\mu_2} \wt{\J}_{m_0},
\]
where $\wt{\GL}_k$ is the twofold covering with multiplication
\[
(g_1,\ve_1')(g_2,\ve_2')
=(g_1g_2,\ve_1'\ve_2'\cdot(\det g_1,\det g_2)_R),
\]
and $(\cdot,\cdot)_R$ is the Hilbert symbol. The covering of the parabolic subgroup is
then defined by $\wt{\Pgp}' = \wt{\M}' \U'$, where $\U'$ is the unipotent radical
identified with its splitting image.

\subsection{Whittaker data}\label{sec:wd}

For a quasi-split connected reductive group $G$ over $F$, a global Whittaker datum is
a $G(F)$-conjugacy class of pairs $(B,\chi)$, where $B$ is an $F$-rational Borel
subgroup and $\chi$ is a nondegenerate character of $U(\A)$ trivial on $U(F)$, with
$U=R_u(B)$ denoting the unipotent radical of $B$. Locally, one uses $G(F_v)$-conjugacy
classes of the corresponding pairs over $F_v$. An ordered basis is a convenient way to
realize such a pair: its isotropic flag determines $B$, and its dual-basis pairings
give the simple-root coordinates of $\chi$.

\subsubsection{Orthogonal groups}
Let $V_n^\ve$ be the quasi-split quadratic space fixed in Section~\ref{sec:orth}, and
put $r=n-1+\ve$. Recall that $\U_{n,r}^\ve$ is the unipotent radical of the stabilizer
of the standard isotropic flag $X_1\subset\cdots\subset X_r$. Write
$B_\ve=\B_r^\ve\cap\Hgp_n^\ve$ for the corresponding Borel subgroup of
$\Hgp_n^\ve=\SO(V_n^\ve)$. Let $e$ be the distinguished vector in $V^\ve$ from
Section~\ref{sec:orth}; thus $(e,e)=2c$ if $\ve=0$ and $(e,e)=2d$ if $\ve=1$. For
$r\ge1$, the standard generic character is
\begin{equation}\label{eqowc}
 \mu_\ve(u)=\psi\left(\sum_{i=1}^{r-1}
       (ue_{i+1},e_i^*)+(ue,e_r^*)\right),
 \qquad u\in\U_{n,r}^\ve(\A).
\end{equation}
For $r=0$, the unipotent radical is trivial and we take $\mu_\ve=1$. We write
$\mu_{\ve,v}$ for the local component.

\begin{rem}\label{rem:wt}
The chosen type specifies the standard Whittaker datum $(B_\ve,\mu_\ve)$; the two sign
extensions used for the full orthogonal group are described in Section~\ref{sec:bp}.
In odd dimension there is a single rational Whittaker orbit. For $n=1$ in even
dimension, $\Hgp_1^0$ is a torus and has a unique datum, with trivial unipotent
character.

Suppose $\ve=0$ and $n\ge2$. Put $E=E_F=F[X]/(X^2-d)$ as in Section~\ref{sec:orth}. On
the fixed group $\Hgp_n^0=\SO(V_n^0)$ of type $(d,c)$, the rational Whittaker data are
parametrized by $cN_{E/F}(E^\times)/F^{\times2}$ (see \cite[\S2.2]{AG17},
\cite[\S12]{GGP12}). Equivalently, a representative $c'\in F^\times$ satisfies
$c'/c\in N_{E/F}(E^\times)$. The same description holds locally using $F_v$ and
$E_v=E\otimes_F F_v$.

More concretely, keep the standard Borel $B_0$ fixed. For $z\in E^\times$, put
$e_z=ze$ and define
\[
 \mu_{e_z}(u)=\psi\left(\sum_{i=1}^{n-2}
       (ue_{i+1},e_i^*)+(u e_z,e_{n-1}^*)\right),
 \qquad u\in\U_{n,n-1}^0(\A).
\]
Thus $\mu_{e_z}$ is obtained from $\mu_0$ by replacing $e$ with $e_z$ in the last term
of its defining formula. After fixing $B_0$, the rational Whittaker data are
represented by the pairs $(B_0,\mu_{e_z})$, $z\in E^\times$. Their parameter is the
class of $cN_{E/F}(z)$ in $F^\times/F^{\times2}$, so the set of these data is
\[
 \{[(B_0,\mu_{e_z})]_{\Hgp_n^0(F)}:z\in E^\times\}
 \quad\longleftrightarrow\quad
 cN_{E/F}(E^\times)/F^{\times2}.
\]
Relative to the fixed datum $(B_0,\mu_e)$, the parameter set is
$N_{E/F}(E^\times)/F^{\times2}$. More explicitly,
\[
 (B_0,\mu_{e_{z_1}})\sim(B_0,\mu_{e_{z_2}})
 \quad\Longleftrightarrow\quad
 N_{E/F}(z_1/z_2)\in F^{\times2}.
\]
\end{rem}
\subsubsection{Symplectic and metaplectic groups}
For $m\ge1$, write matrices in the ordered basis $\{f_1,\dots,f_m,f_m^*,\dots,f_1^*\}$
of $W_m$ and put
\[
 v'(z)=\begin{pmatrix}z&0\\0&z^\star\end{pmatrix},\qquad
 n'(s')=\begin{pmatrix}\mathrm{Id}_m&s'\\0&\mathrm{Id}_m\end{pmatrix},
\]
where $z\in Z_m$ and $s'\in S_m'$ (Section~\ref{sec:bn}). Then
$\U_m'=n'(S_m')v'(Z_m)$, with its canonical lift in the metaplectic group. For
$\lambda\in F^\times$, the generic character of $\U_m'(\A)$ used throughout is
\begin{equation}\label{eqswc}
 (\mu_m'\psi_\lambda)\big(n'(s')v'(z)\big)
 =\psi\big(z_{1,2}+\cdots+z_{m-1,m}+\lambda s'_{m,1}\big).
\end{equation}
Here $\mu_m'$ is trivial on $n'(S_m')$ and $\psi_\lambda$ is trivial on $v'(Z_m)$; the
sum is empty for $m=1$. The local character $\mu_{m,v}'\psi_{v,\lambda}$ is given by
the same formula with $\psi_v$ and $\lambda\in F_v^\times$. For fixed $\psi$, these
characters represent the Whittaker data, with $\lambda$ taken modulo squares, locally
over $F_v$ and globally over $F$. For the metaplectic cover, we use the same data on
the canonical lift of the unipotent radical.

\subsection{Genuine and non-genuine representations}\label{sec:gen}

Let $R$ denote either $F_v$ or $\A$. A function $f : \wt{\J}_m(R) \to \CC$ is called
\textit{genuine} if $f(\ve' \cdot x) = \ve' f(x)$, and \textit{non-genuine} if
$f(\ve' \cdot x) = f(x)$ for all $\ve' \in \mu_2$ and $x \in \wt{\J}_m(R)$. Similarly,
a representation $(\sigma, V)$ of $\wt{\J}_m(R)$ is \textit{genuine} if
$\sigma(\ve' \cdot x) = \ve' \sigma(x)$, and \textit{non-genuine} if
$\sigma(\ve' \cdot x) = \sigma(x)$ for all $\ve' \in \mu_2$ and $x \in \wt{\J}_m(R)$.

We inflate representations along the projection $pr:\wt{\J}_m(R)\to\J_m(R)$ and pull
back functions along it. This identifies objects on $\J_m(R)$ with non-genuine objects
on $\wt{\J}_m(R)$. We use this convention throughout.

\subsection{Almost tempered representations}\label{sec:at}

Let $G_n$ denote $\GL_n$, $\G_n^{\ve}$, $\Hgp_n^{\ve}$, or $\J_n$. Consider a standard
parabolic subgroup $P = MN$ of $G_n$ with Levi factor
$M \simeq \GL_{k_1} \times \dots \times \GL_{k_l} \times G_{n_0}$, where
$n = n_0 + \sum_{i=1}^l k_i$. In the case $G_n = \GL_n$, we have
$M \simeq \GL_{k_1} \times \dots \times \GL_{k_l}$ with $n = \sum k_i$ and $n_0 = 0$,
where $G_{n_0}$ is understood to be the trivial group.

A standard module of $G_n(F_v)$ is defined by the parabolic induction:
\[\tau_1 |\cdot|^{s_1} \times \dots \times \tau_l |\cdot|^{s_l} \rtimes \pi_0 \coloneqq \Ind_{P(F_v)}^{G_n(F_v)} \left( \tau_1 |\cdot|^{s_1} \otimes \dots \otimes \tau_l |\cdot|^{s_l} \otimes \pi_0 \right),
\]
where:
\begin{itemize}
    \item each $\tau_i$ is an irreducible tempered representation of $\GL_{k_i}(F_v)$;
    \item $\pi_0$ is an irreducible tempered representation of $G_{n_0}(F_v)$. If
    $G_n = \GL_n$, we take $l \ge 1$ and let $\pi_0$ be the trivial representation of
    the trivial group;
    \item the real exponents satisfy $s_1>s_2>\cdots>s_l$. For a classical group and
    $l>0$, we also require $s_l>0$.
\end{itemize}

For the metaplectic group $\wt{\J}_n(F_v)$, we consider genuine irreducible
representations. Let $\gamma_{\psi_v}(a)$ be the normalized Weil index of the form
$q_a(x)=ax^2$, with $\gamma_{\psi_v}(1)=1$. We use the convention of
\cite[\S16]{GGP12}, in which the genuine character $\chi_{\psi_v}$ on the cover of the
Siegel Levi takes the value $\ve'\gamma_{\psi_v}(\det h')$ at $(h',\ve')$. This
convention is used for the Weil action, packets, and metaplectic $L$-factors. For the
scaled character $\psi_{v,b}(x)=\psi_v(bx)$, the Weil index satisfies
\[
\gamma_{\psi_{v,b}}(a)=(b,a)_v\gamma_{\psi_v}(a),
\qquad
\gamma_{\psi_v^{-1}}(a)=\gamma_{\psi_v}(a)^{-1}
\]
(cf. \cite[Appendix]{Rao93}). For $\tau \in \Irr(\GL_k)$, we define its metaplectic
counterpart $\tau_{\psi_v} \in \Irr(\wt{\GL}_k)$ by
\[
\tau_{\psi_v}(h,\ve')
 =\ve'\gamma_{\psi_v}(\det h)\tau(h),
\qquad h\in\GL_k(F_v),\quad \ve'\in\mu_2.
\]
The standard modules for $\wt{\J}_n(F_v)$ are defined analogously by using
$\tau_{i, \psi_v}$ in place of $\tau_i$. By convention, we shall identify
representations of $\GL_{k_i}(F_v)$ with those of $\wt{\GL}_{k_i}(F_v)$ and maintain
the notation
$\tau_1 |\cdot|^{s_1} \times \dots \times \tau_l |\cdot|^{s_l} \rtimes \pi_0$, with
the understanding that the dependence on $\psi_v$ is implicit in the metaplectic case.

By the Langlands classification, every irreducible admissible representation of
$G_n(F_v)$ (or every genuine one of $\wt{\J}_n(F_v)$) can be realized as the unique
irreducible quotient of a standard module. We let
$L(\tau_1 |\cdot|^{s_1}, \dots, \tau_l |\cdot|^{s_l}, \pi_0)$ denote the unique
irreducible quotient of the standard module
$\tau_1 |\cdot|^{s_1} \times \dots \times \tau_l |\cdot|^{s_l} \rtimes \pi_0$.
\begin{defn}
An irreducible representation of $G_n(F_v)$ with the Langlands data above is
\textbf{almost tempered} if $|s_i|<1/2$ for every $i$. For the classical groups with
$l>0$, this is equivalent to $1/2>s_1>\cdots>s_l>0$.
\end{defn}

Every irreducible tempered representation is almost tempered. For the even orthogonal
groups, the irreducibility of almost tempered standard modules is used in
Lemma~\ref{lem:lqp}, with reference to \cite[Lemma~6.5]{CZ25}.

\begin{rem}\label{rem:ram}
Let $\pi$ be a globally generic cuspidal representation of a symplectic or quasi-split
special orthogonal group. Its discrete global $A$-parameter $M$ is tempered by
Remark~\ref{rem:ga}. Arthur's local--global compatibility
\cite[Theorems~1.5.1 and~1.5.2]{Art13} places $\pi_v$ in $\Pi_{M_v^L}$ at every place
$v$. Thus the bounds for the general linear summands of $M_v^L$ in Section~\ref{ss:lp}
give the strict bound $s_1<1/2$ for the Langlands exponents of $\pi_v$.

For a quasi-split full orthogonal group, Lemma~\ref{lem:osg} gives a globally generic
irreducible cuspidal constituent of the special orthogonal restriction. The two
representations have the same standard local parameters by Section~\ref{ss:lp}, so the
same bound holds for the full orthogonal representation. We use this bound to compare
completed and partial $L$-functions in Section~\ref{ch:blf}.
\end{rem}

\subsection[L-functions]{\texorpdfstring{$L$-functions}{L-functions}}\label{sec:lf}

We define the standard local, partial, and completed $L$-functions of $\G_n^{\ve}$,
$\Hgp_n^{\ve}$, $\J_m$, and $\wt{\J}_m$. For the metaplectic group we consider genuine
representations and use the fixed additive character $\psi$ of Section~\ref{sec:bn}.
Let $\chi=\otimes_v\chi_v$ be an automorphic character of $\GL_1(\A)$. The local
factors below are defined for every irreducible smooth representation; for the global
functions let $\pi=\otimes_v'\pi_v$ be an irreducible cuspidal automorphic
representation of one of these groups. For $G=\Hgp_n^{\ve}$ or $\J_m$, we define the
local factor at every place $v$ by Yamana's doubling construction:
\[
L(s,\pi_v\times\chi_v)
 \coloneqq L_{\psi_v}^{\mathrm{Yam}}(s,\pi_v\times\chi_v),
\]
where $L_{\psi_v}^{\mathrm{Yam}}$ denotes the local $L$-factor attached to the
doubling zeta integrals; see \cite[\S~5.4]{Yam14}. For these linear classical groups
the factor is independent of $\psi_v$. For a genuine irreducible representation
$\pi_v$ of $\wt{\J}_m(F_v)$, put
\[
L_{\psi_v}(s,\pi_v\times\chi_v)
 \coloneqq L_{\psi_v}^{\mathrm{Yam}}(s,\pi_v\times\chi_v).
\]
In this case the factor depends on $\psi_v$, through the
metaplectic normalization of Section~\ref{sec:at}; cf.\ \cite{Gan12}.
A non-genuine representation of $\wt{\J}_m(F_v)$ is identified
with a representation of $\J_m(F_v)$ and uses its $L$-factor.
At an archimedean place, Yamana's local factor is determined only
up to multiplication by an entire function without zeros
\cite[Theorem~5.2 and Remark~7.2]{Yam14}; we fix the standard
Gamma-factor normalization used in Appendix~\ref{app:lf}.

For the full orthogonal group $\G_n^{\ve}$, set
$L(s,\pi_v\times\chi_v)=L(s,\pi_{v,0}\times\chi_v)$, where $\pi_{v,0}$ is an
irreducible constituent of $\pi_v|_{\Hgp_n^{\ve}(F_v)}$. In odd dimension the
restriction is irreducible, since $\Ogp(V)=\SO(V)\times\{\pm I\}$. In even dimension
any two constituents are conjugate by an element of $\Ogp(V)(F_v)$. Conjugating the
doubling datum by the corresponding diagonal isometry transports the zeta integrals
and the normalized functional equation, so both constituents give the same local
factor. See \cite[p.~338, following (26), and \S10]{LR05} for the full and special
orthogonal comparison and \cite[Lemma~7.1(1)]{Yam14} for determinant-twist invariance.

By \cite[Theorem~5.2]{Yam14}, at non-archimedean places the local $L$-factors are
reciprocals of polynomials in $q_v^{-s}$ with constant term $1$, while at archimedean
places they are finite products of Tate local $L$-factors in the normalization fixed
above. In particular, all these local $L$-factors are meromorphic on $\CC$ and have no
zeros.

We record the explicit form of these factors at unramified places. Suppose that $v$ is
a nonarchimedean place of odd residual characteristic at which the group, $\pi_v$, and
$\chi_v$ are unramified. In the metaplectic case assume also that $\psi_v$ is
unramified, so that the standard splitting and genuine unramified principal series are
fixed. For the linear groups the factor is independent of $\psi_v$, and we may choose
an unramified additive character. In the orthogonal case Yamana's Proposition~7.1
identifies the doubling factor with the Godement--Jacquet factor of the unramified
transfer:
\[
L_{\psi_v}^{\mathrm{Yam}}(s,\pi_v\times\chi_v)
=L^{\mathrm{GJ}}\bigl(s,\mathrm{BC}_{\psi_v}(\pi_v)
                         \otimes\chi_v\bigr).
\]
Under the unramified Satake correspondence, the standard parameter of this transfer is
as follows. If $G=\Hgp_n^{\ve}$ is split, write $\pi_v$ as the unramified constituent
of the normalized principal series with character
$\lambda_1\otimes\cdots\otimes\lambda_n$, and put $\lambda_j=\lambda_j(\varpi_v)$. Its
standard Satake matrix is
\[
c_{\pi_v}=\diag(\lambda_1,\dots,\lambda_n,
                   \lambda_n^{-1},\dots,\lambda_1^{-1}),
\]
in $\SO_{2n}(\CC)$ when $\ve=0$ and in $\Sp_{2n}(\CC)$ when $\ve=1$. Thus
\[
L(s,\pi_v\times\chi_v)
=\det\bigl(\mathrm{Id}_{2n}
          -c_{\pi_v}\chi_v(\varpi_v)q_v^{-s}\bigr)^{-1}.
\]

If $G=\Hgp_n^0$ is unramified and nonsplit at $v$, the principal series is specified
by $\lambda_1,\dots,\lambda_{n-1}$. Put
\begin{align}\label{eqsat}
c_{\pi_v}'
 &=\diag(\lambda_1,\dots,\lambda_{n-1},
          \lambda_{n-1}^{-1},\dots,\lambda_1^{-1})
       \in\Sp_{2n-2}(\CC),\\
\notag c_{\pi_v}
 &=\diag(\lambda_1,\dots,\lambda_{n-1},-1,1,
          \lambda_{n-1}^{-1},\dots,\lambda_1^{-1})
       \in\GL_{2n}(\CC).
\end{align}
Here $c_{\pi_v}'$ is the parameter used in the Casselman--Shalika formula, whereas
$c_{\pi_v}$ is the standard parameter of the unramified transfer. Consequently,
\[
L(s,\pi_v\times\chi_v)
=\det\bigl(\mathrm{Id}_{2n}
          -c_{\pi_v}\chi_v(\varpi_v)q_v^{-s}\bigr)^{-1}.
\]
These orthogonal formulas are precisely the unramified factors of Yamana's doubling
$L$-function \cite[\S~7.5, Proposition~7.1]{Yam14}.

For $G=\J_m=\Sp_{2m}$, write $\pi_v$ as the unramified constituent of the normalized
principal series associated with $\lambda_1\otimes\cdots\otimes\lambda_m$ and again
put $\lambda_j=\lambda_j(\varpi_v)$. The standard Satake matrix is
\[
c_{\pi_v}=\diag(\lambda_1,\dots,\lambda_m,1,
               \lambda_m^{-1},\dots,\lambda_1^{-1})
         \in\SO_{2m+1}(\CC),
\]
and the corresponding factor is
\[
L(s,\pi_v\times\chi_v)
=\det\bigl(\mathrm{Id}_{2m+1}
       -c_{\pi_v}\chi_v(\varpi_v)q_v^{-s}\bigr)^{-1}.
\]

For $G=\wt{\J}_m=\Mp_{2m}$ and $\pi_v$ genuine, write $\pi_v$ as the spherical
constituent of the normalized principal series induced from $\lambda_{\psi_v}$, where
$\lambda=\lambda_1\otimes\cdots\otimes\lambda_m$ is unramified, and put
$\lambda_j=\lambda_j(\varpi_v)$. The character $\lambda_{\psi_v}$ uses the genuine
Weil-index normalization of Section~\ref{sec:at}. Its standard Satake matrix, relative
to $\psi_v$, is
\[
c_{\pi_v,\psi_v}
 =\diag(\lambda_1,\dots,\lambda_m,
           \lambda_m^{-1},\dots,\lambda_1^{-1})
          \in\Sp_{2m}(\CC),
\]
with factor
\[
L_{\psi_v}(s,\pi_v\times\chi_v)
=\det\bigl(\mathrm{Id}_{2m}
      -c_{\pi_v,\psi_v}\chi_v(\varpi_v)q_v^{-s}\bigr)^{-1}.
\]
Thus the standard degrees are $2n$ for the orthogonal groups, $2m+1$ for $\J_m$, and
$2m$ for genuine $\wt{\J}_m$. The metaplectic formula uses the $\psi_v$-dependent
Satake normalization; see \cite{Gan12,Yam14}. All standard Satake matrices are
understood up to conjugacy in their standard general linear groups.

Let $S$ contain all archimedean places, all places where the group, $\pi$, or $\chi$
is ramified, all finite places of residual characteristic $2$, and, in the metaplectic
case, all places where $\psi_v$ is ramified. For the linear classical groups and full
orthogonal groups, define
\[
L^S(s,\pi\times\chi)=\prod_{v\notin S}L(s,\pi_v\times\chi_v),
\qquad
L(s,\pi\times\chi)
=L^S(s,\pi\times\chi)\prod_{v\in S}L(s,\pi_v\times\chi_v).
\]
For genuine representations of $\wt{\J}_m$, define instead
\[
L_\psi^S(s,\pi\times\chi)
=\prod_{v\notin S}L_{\psi_v}(s,\pi_v\times\chi_v),
\qquad
L_\psi(s,\pi\times\chi)
=\prod_v L_{\psi_v}(s,\pi_v\times\chi_v).
\]
These completed $L$-functions admit meromorphic continuation to $\CC$ and satisfy
functional equations by \cite[Theorem~9.1]{Yam14}. In the split binary orthogonal
case, excluded in \cite[\S~9.1]{Yam14}, we have $\SO_2\simeq\GL_1$. If $\eta$ is the
Hecke character corresponding to $\pi$ (or to an automorphic constituent of its
restriction to $\SO_2(\A)$ in the full orthogonal case), then
\[
 L(s,\pi\times\chi)=L(s,\eta\chi)L(s,\eta^{-1}\chi),
\]
by the local multiplicativity in \cite[Theorem~7.1]{Yam14}, with the standard
Gamma-factor normalization at archimedean places. The assertion therefore follows from
the theory of Hecke $L$-functions. Since
\[
 L^S(s,\pi\times\chi)=L(s,\pi\times\chi)
 \prod_{v\in S}L(s,\pi_v\times\chi_v)^{-1},
\]
and similarly in the genuine metaplectic case, the partial $L$-functions also admit
meromorphic continuation to $\CC$. We suppress the subscript $\psi$ in the metaplectic
case when the fixed additive character is understood, as in Appendix~\ref{app:lf}. For
$\chi=\II$, we write $L(s,\pi)$ and $L^S(s,\pi)$, with the same convention on $\psi$
in the genuine metaplectic case.

\subsection{The Bessel period}\label{sec:bp}

Let $V$ be a quadratic space over $F$ with a decomposition \eqref{eqvd}. For $r\ge1$,
the Bessel character on $U_{V,r}(\A)$ is
\[
 \mu_{V,e,\psi}(u)=
 \psi\left(\sum_{i=1}^{r-1}(ue_{i+1},e_i^*)+(ue,e_r^*)\right).
\]
For $r=0$ take the trivial character. We write $\mu_{V,e,\psi_v}$ for the local
component at $v$.

Put $H=\SO(V_H)$ and $\wt H=\Ogp(V_H)$, embedded by fixing $\overline V_r\oplus Fe$
pointwise. The Bessel subgroups are
\[
 D_{V,e}=U_{V,r}\rtimes H,\qquad
 \wt D_{V,e}=U_{V,r}\rtimes\wt H.
\]
The group $\wt H$ preserves the Bessel character. We extend $\mu_{V,e,\psi_v}$
trivially across $H(F_v)$. On $\wt D_{V,e}(F_v)$ we use the extensions
\[
 \mu_{V,e,\psi_v}^{+}(uh)=\mu_{V,e,\psi_v}(u),\qquad
 \mu_{V,e,\psi_v}^{-}(uh)=\mu_{V,e,\psi_v}(u)\det h,
 \qquad h\in\wt H(F_v).
\]
These extensions coincide precisely when $V_H=0$.

Let $(\pi_v,\rho_v)$ be a pair of irreducible admissible representations of
$\SO(V)(F_v)$ and $H(F_v)$, and let $(\wt\pi_v,\wt\rho_v)$ denote such a pair for the
full orthogonal groups. Their Bessel functionals form the spaces
\[
 \Hom_{D_{V,e}(F_v)}(\pi_v\boxtimes\rho_v,\mu_{V,e,\psi_v}),
 \qquad
 \Hom_{\wt D_{V,e}(F_v)}
      (\wt\pi_v\boxtimes\wt\rho_v,\mu_{V,e,\psi_v}^{\pm}),
\]
where $uh$ acts by $\pi_v(uh)\otimes\rho_v(h)$, and likewise for the full groups. We
say that the pair is of \textit{Bessel type} for the indicated character if the
corresponding space is nonzero. We use the same terminology for the larger
representation if such a smaller representation exists, with the sign fixed in the
full orthogonal case.

A nonzero Bessel functional $\ell_v$ realizes $\pi_v\boxtimes\rho_v$ in its Bessel
model under right translation. This model is the image of the map
\[
 \xi\longmapsto
 \bigl((g,h)\longmapsto\ell_v((\pi_v\boxtimes\rho_v)(g,h)\xi)\bigr),
\]
which on pure tensors $\xi=\varphi\otimes\varphi_H$ gives the functions
\[
 (g,h)\longmapsto
 \ell_v\bigl(\pi_v(g)\varphi\otimes\rho_v(h)\varphi_H\bigr).
\]
The same construction applies to the full groups. For a trivial smaller representation
we omit the second variable and write $\mc B_{V,e,\psi_v}(\varphi)$ or
$\mc B_{V,e,\psi_v}^{\pm}(\wt\varphi)$ for the resulting function, and
$\mc B_{V,e,\psi_v}(\pi_v)$ or $\mc B_{V,e,\psi_v}^{\pm}(\wt\pi_v)$ for the model. At
archimedean places all model Hom-spaces in this section are continuous on the
Casselman--Wallach globalizations, with completed projective tensor products. We equip
each smooth model with the transported Fr\'echet topology. Its $K$-finite part
realizes the corresponding Harish--Chandra module. Here, for a Bessel model of a pair
of representations, $K$ is the product of maximal compact subgroups of the two local
orthogonal groups.

For automorphic forms $f$ on $\SO(V)(\A)$ or $\Ogp(V)(\A)$ and $f_H$ on $H(\A)$, the
Bessel Fourier coefficient and period are
\begin{align*}
 \mc C_{V,e,\psi}(f)(h)
 &=\int_{[U_{V,r}]} f(uh)\mu_{V,e,\psi}^{-1}(u)\,du,\\
 \mc B_{V,e,\psi}(f\otimes f_H)
 &=\int_{[H]}\mc C_{V,e,\psi}(f)(h)f_H(h)\,dh.
\end{align*}
The inner quotient is compact. We take the outer integral when it converges
absolutely, as it does for the cuspidal data below. We omit the second argument when
$f_H=1$.

For an irreducible larger representation in the discrete spectrum, the Bessel Fourier
coefficient evaluated at each fixed $h\in H(\A)$ is continuous on the smooth
realization at each fixed finite level. Indeed, its absolute value is bounded by the
volume of $[U_{V,r}]$ times the supremum of the absolute value of the automorphic form
on the compact image of $[U_{V,r}]h$ in the automorphic quotient. This supremum is a
continuous seminorm by local Sobolev estimates. In particular, if $H$ is trivial, the
Bessel period is continuous.

Let $\pi$ be an irreducible cuspidal representation and suppose that the smaller
representation is trivial. The Bessel period is absolutely convergent and continuous
on $\pi^\infty$ at each fixed finite level, also when $H$ is nontrivial. In this case,
$H$ is contained in the semisimple factor $\SO(Fe\oplus V_H)$ of the Levi subgroup of
the parabolic subgroup with unipotent radical $U_{V,r}$. The assertion follows from
the estimates for smooth vectors in \cite[Theorem~4.7]{MS12}, applied after
restriction of scalars and passage to arithmetic quotients at each fixed finite level,
and reduction theory for $H$. For the full orthogonal group, the same estimates apply
on the special orthogonal components at each fixed finite level. Since $\pi$ is dense
in $\pi^\infty$, the Bessel period is nonzero on $\pi$ if and only if it is nonzero on
$\pi^\infty$.

For automorphic representations $\pi$ of $\SO(V)(\A)$ or $\Ogp(V)(\A)$ and $\rho$ of
$H(\A)$ on which this period is defined, we say that $\pi$ is
\textit{Bessel-distinguished} with respect to $\rho$ if $\mc B_{V,e,\psi}$ is nonzero
on $\pi\otimes\rho$. When $\rho$ is trivial, we simply say that $\pi$ is
Bessel-distinguished, with the Bessel datum understood. Section~\ref{ch:bso3} uses the
Fourier coefficient with $\dim V_H=3$.

\phantomsection\label{sec:bsg} For the full orthogonal group, choose the component
representative $\e_H$ as follows. Take $-\mathrm{Id}_{V_H}$ when $\dim V_H$ is odd, a
rational reflection in a non-isotropic vector when $\dim V_H>0$ is even, and
$\mathrm{Id}$ when $V_H=0$. Write $t\cdot\e_H=\e_H^{(1-t)/2}$ for $t\in\mu_2$. Then
\[
 \wt H=H\rtimes(\mu_2\cdot\e_H),\qquad
 \wt U_{V,r}=U_{V,r}\rtimes(\mu_2\cdot\e_H).
\]
Here $\mu_2\cdot\e_H$ denotes the image of $\mu_2$ under this map and is trivial when
$V_H=0$. We also write $\mu_{V,e,\psi_v}^{\pm}$ for the restrictions to
$\wt U_{V,r}(F_v)$. As a set, $\wt D_{V,e}=\wt U_{V,r}H$. When $\dim V$ is even,
$\e_H$ is central in $\wt H$ and this product is $\wt U_{V,r}\rtimes H$.

Let $\mf T$ denote the finite sets of places of even cardinality. For $\TT\in\mf T$,
put $\mathrm{sgn}_{\TT}=\prod_{v\in\TT} \mathrm{sgn}_v$, where $\mathrm{sgn}_v$ is the
determinant on $\mu_2(F_v)\cdot\e_H$. This character is trivial on the rational
points. With the probability measure of Section~\ref{sec:bn}, put
\begin{align*}
 (P_{\TT}\wt f)(g)
 &=\int_{\mu_2(\A)}\wt f\bigl(g(\bt\cdot\e_H)\bigr)
                \mathrm{sgn}_{\TT}(\bt\cdot\e_H)\,d\bt,\\
 \mc B_{V,e,\psi}^{\TT}(\wt f\otimes f_H)
 &=\mc B_{V,e,\psi}(P_{\TT}\wt f\otimes f_H).
\end{align*}
If $V_H=0$, then $P_{\TT}$ is the identity for every $\TT$. The compact averaging
operator $P_{\TT}$ is continuous on the smooth realization at fixed finite level
(passing to a smaller level if necessary). Thus the preceding continuity assertion
also holds for $\mc B_{V,e,\psi}^{\TT}$ with a trivial smaller representation.

Let $\pi$ be an irreducible representation in the discrete spectrum of the special or
full orthogonal group, with a nonzero Bessel period for the trivial smaller
representation and, in the full orthogonal case, a fixed sign datum. Suppose that this
period is continuous on the smooth realization at each fixed finite level, as above in
the cuspidal case. Choose a pure tensor $f^0=\otimes_w f_w^0\in\pi$ on which the
period is nonzero and put $f^{0,v}=\otimes_{w\ne v}f_w^0$. Partial evaluation on
$f_v\otimes f^{0,v}$ gives a nonzero local Bessel functional for the corresponding
local datum. At an archimedean place the map $f_v\mt f_v\otimes f^{0,v}$ is continuous
from $\pi_v^\infty$ to $\pi^\infty$ at the fixed finite level, by the Hilbert
tensor-product realization and the compatibility of the smooth-vector and
Casselman--Wallach topologies. Thus the local functional is continuous, and $\pi_v$
admits the corresponding Bessel model at every place $v$.

\subsubsection{Quasi-split notation}\label{ss:qsn}
For $V=V_n^\ve$ and $1\le k\le n+\ve$, take $r=k-1$ in \eqref{eqvd}. In the basis of
Section~\ref{sec:orth} we have
\[
 V_H=V_{n,k}^\ve
 =\bigoplus_{i=k}^{n+\ve-1}(Fe_i\oplus Fe_i^*)\oplus Fe'.
\]
We write $\Hgp_{n,k}^\ve$ for $H$, $\G_{n,k}^\ve$ for $\wt H$, and $\e_k$ for $\e_H$.
When $\ve=1$ and $k\le n$, take $\e_k$ to be the reflection interchanging $e_n$ and
$de_n^*$ and fixing their orthogonal complement. With this choice our notation for the
subgroups is
\[
 \begin{aligned}
 \U_{n,k-1}^\ve&=U_{V,r},&
 \wt\U_{n,k-1}^\ve&=\wt U_{V,r},\\
 \D_{n,k}^\ve&=D_{V,e},&
 \wt\D_{n,k}^\ve&=\wt D_{V,e}.
 \end{aligned}
\]
Write $\mu_{k,\ve}$ for $\mu_{V,e,\psi}$, and $\mu_{k,\ve,v}$ and
$\mu_{k,\ve,v}^{\pm}$ for its local component and sign extensions. For $\ve=0$ this
notation suppresses the type $(d,c)$. The local models are denoted by
$\mc B_{k,\psi_v}^{\ve}(\pi_v)$ and $\mc B_{k,\psi_v}^{\ve,\pm}(\wt\pi_v)$, and the
global periods by $\mc B_{k,\psi}^{\ve}$ and $\mc B_{k,\psi}^{\ve,\TT}$.

\subsubsection{Whittaker models and periods}\label{ss:wp}
For $V=V_n^\ve$, take $k=n+\ve$. Then $V_H=Fe'$ and $H$ is trivial. We fix the trivial
smaller representation, including on $\wt H=\G_{n,n}^0\simeq\mu_2$ in even dimension,
where twisting it by $\det$ would interchange the two signs. In odd dimension $e'=0$
and $\wt H$ is trivial. We abbreviate $\mu_{k,\ve}$ to $\mu_\ve$, the standard generic
character of Section~\ref{sec:wd}, and likewise write $\mu_{\ve,v}$ and
$\mu_{\ve,v}^{\pm}$ locally. A local representation of $\Hgp_n^\ve(F_v)$ or
$\G_n^\ve(F_v)$ is called $\mu_{\ve,v}$- or $\mu_{\ve,v}^{\pm}$-\textit{generic},
respectively, if it admits a nonzero Bessel functional with this trivial smaller
representation.

At this rank we write
\[
 \begin{aligned}
 W_{\psi_v}^{\ve}&=\mc B_{k,\psi_v}^{\ve},&
 W_{\psi_v}^{\ve,\pm}&=\mc B_{k,\psi_v}^{\ve,\pm},\\
 W_\psi^\ve&=\mc B_{k,\psi}^\ve,&
 W_\psi^{\ve,\TT}&=\mc B_{k,\psi}^{\ve,\TT}.
 \end{aligned}
\]
The local Whittaker models are $\mc W_{\psi_v}^\ve(\pi_v)$ and
$\mc W_{\psi_v}^{\ve,\pm}(\wt\pi_v)$. At an archimedean place these denote the
$K_v$-finite parts. We write $\mc W^\infty(\pi_v^\infty,\mu_{\ve,v})$ for the smooth
model of $\pi_v^\infty$.

The global coefficients are defined on all automorphic forms, since the quotients of
integration are compact. We evaluate them at other group elements by right
translation. A representation of $\Hgp_n^\ve(\A)$ is $\mu_\ve$-\textit{generic} if
$W_\psi^\ve$ is nonzero on it. The continuity of the global Whittaker functional on
$\pi^\infty$ for an irreducible cuspidal representation $\pi$ is the case $H=\{1\}$ of
the preceding continuity assertion for Bessel periods. Since $\pi$ is dense in
$\pi^\infty$, genericity may equivalently be tested on either $\pi$ or $\pi^\infty$.
For $G=\Hgp_n^0$ of fixed type $(d,c)$ with $n\ge2$, we call an automorphic
representation \textit{globally generic} if its Whittaker coefficient is nonzero for
some $(B_0,\mu_{e_z})$ in Remark~\ref{rem:wt}, with $z\in E^\times$. For $\SO_2$, the
unique datum has trivial unipotent character. In odd dimension there is one rational
Whittaker orbit, so global genericity is equivalent to $\mu_1$-genericity.

By the corresponding assertion for Bessel periods, global genericity of an irreducible
cuspidal representation implies local genericity at every place, with respect to the
local components of the same rational Whittaker datum.

A representation $\wt\pi$ of the full orthogonal group is
$\mu_\ve^\TT$-\textit{generic} if $W_\psi^{\ve,\TT}$ is nonzero on it, and
$\mu_\ve$-\textit{generic} if this holds for some $\TT\in\mf T$. By
Lemma~\ref{lem:osg}, the latter is equivalent to $\mu_\ve$-genericity of its
restriction to $\Hgp_n^\ve(\A)$. The right-translation spans are denoted by
$\mc W_\psi^{\ve,\TT}(\wt\pi)$ and $\mc W_\psi^\ve(\pi)$.

For the symplectic and metaplectic groups, we use the generic character of
\eqref{eqswc}. A local representation $\sigma_v\in\Irr(\J_m(F_v))$ or
$\Irr(\wt{\J}_m(F_v))$ is $(\psi_v,\lambda)$-\textit{generic} if
\[
 \Hom_{\U_m'(F_v)}(\sigma_v,\mu_{m,v}'\psi_{v,\lambda})\ne0.
\]
In the metaplectic case we use the canonical lift of $\U_m'(F_v)$.

For an automorphic form $f$ on $\J_m(\A)$ or $\wt{\J}_m(\A)$, define
\begin{equation}\label{eqswh}
 W_\psi^\lambda(f)(\wt h')
 =\int_{[\U_m']}f(u'\wt h')
           (\mu_m'\psi_\lambda)^{-1}(u')\,du'.
\end{equation}
An automorphic representation, not necessarily irreducible or cuspidal, is called
$(\psi,\lambda)$-\textit{generic} if this coefficient is nonzero on it. We evaluate
the coefficient at the identity when its argument $\wt h'$ is omitted, and call the
representation \textit{globally generic} if it is $(\psi,\lambda)$-generic for some
$\lambda\in F^\times$. The integral is defined for all automorphic forms because
$[\U_m']$ is compact. For $m=0$, we regard the trivial representation of $\Sp_0=\{1\}$
as cuspidal and globally generic.

The next lemma transports global genericity to a prescribed rational Whittaker datum
without changing the unramified Satake parameters.

\begin{lem}\label{lem:wt}
Let $G$ and $\varrho_0$ be one of the following, with $\varrho_0$ an irreducible
globally generic cuspidal automorphic representation of $G(\A)$:
\begin{enumerate}
\item $G=\Hgp_n^0$ ($n\ge2$) of type $(d,c)$, with target Whittaker datum $\mu_0$
of type $(d,c)$;
\item $G=\J_m$ ($m\ge1$), with any target Whittaker datum $(\psi,a)$,
$a\in F^\times$.
\end{enumerate}
Then there exists an $F$-rational similitude $g$ of the defining space such that
the $\K_{G,\infty}$-finite part $\varrho$ of
$\{f\circ\Ad(g):f\in\varrho_0^\infty\}$ (where $\Ad(g)(h)=ghg^{-1}$) is
irreducible, cuspidal, and generic for the target datum. Moreover, $\varrho$ and
$\varrho_0$ have the same unramified Satake parameters at almost all places.
\end{lem}

\begin{proof}
First let $G=\Hgp_n^0$ and identify the underlying space of $V_{c,d}$ with $E$. For
$z\in E^\times$, put $\nu=N_{E/F}(z)$ and let $g_z$ fix the $e_i$, send $e_i^*$ to
$\nu e_i^*$, and act on $V_{c,d}$ by multiplication by $z$. Then $g_z$ is a similitude
of factor $\nu$. Its conjugation normalizes the standard Borel $B_0$, fixes its
maximal torus $T_H\simeq\GL_1^{n-1}\times\SO(V_{c,d})$ pointwise, and preserves
$\U_{n,n-1}^0=R_u(B_0)$. Directly,
\[
 \mu_0(g_z^{-1}ug_z)
 =\psi\big((ue_2,e_1^*)+\cdots+(ue_{n-1},e_{n-2}^*)
                         +(u\,ze,e_{n-1}^*)\big).
\]
Here $(ze,ze)=2c\nu$. By Remark~\ref{rem:wt}, global genericity provides
$z\in E^\times$ such that the Whittaker functional for $\mu_0\circ\Ad(g_z^{-1})$ is
nonzero on $\varrho_0^\infty$. The change of variables $u\mt g_zug_z^{-1}$ transports
it to the $\mu_0$-Whittaker functional on the smooth pullback. The adelic quotient
measure is preserved by the product formula.

For $G=\J_m$, let $\chi_a=\mu_m'\psi_a$ be the character of \eqref{eqswc}. The
rational similitude $s_b$ fixing $f_i$ and sending $f_i^*$ to $bf_i^*$ normalizes
$\U_m'$ and satisfies $\chi_a\circ\Ad(s_b^{-1})=\chi_{ab}$. Take $b=a_0/a$ and apply
the same change of variables.

In either case, pullback by $\Ad(g)$ gives the smooth twist of $\varrho_0^\infty$. The
rational automorphism preserves uniform moderate growth and transports constant terms
and the infinitesimal character. Smoothness at finite places gives
$\K_{G,f}$-finiteness. The $\K_{G,\infty}$-finite part is the irreducible cuspidal
module $\varrho$ and is dense in the smooth twist. The Whittaker functional is
continuous by compactness of the unipotent quotient, as in Section~\ref{ss:wp}, so it
is nonzero on $\varrho$.

At almost all finite places, $g$ preserves the standard lattice, so $\Ad(g)$ preserves
$K_v$. It also normalizes the Borel and fixes the inducing torus pointwise. The
normalized unramified induction and its spherical constituent therefore retain their
Satake parameters.
\end{proof}

\section{Weil representations, Bessel coefficients, and theta lifts}
\label{ch:wbt}

The Bessel periods defined in Section~\ref{sec:bp} detect genericity of the symplectic
or metaplectic theta lift at the ranks $k=n+\ve-1$ and $k=n+\ve$. We prove the
coefficient identities for all quadratic types and keep track of the full and special
orthogonal groups. We begin with the local Weil models and the vanishing criterion for
Bessel models, and then pass to the global coefficient identities. These results will
be used in Section~\ref{ch:blf} to describe first occurrence for globally generic
cuspidal representations.

The Schr\"odinger and mixed Weil models are valid over every local field of
characteristic zero. The twisted Jacquet-module calculation is made over a
non-archimedean local field and gives the vanishing needed for cuspidality at first
occurrence.

\subsection{Weil representations and mixed models}\label{sec:weil}

Let $V$ be a quadratic space of dimension $m_V$ and let $W$ be a symplectic space. The
symplectic form on $V\otimes W$ is
\[
 (v_1\otimes w_1,v_2\otimes w_2)
 =(v_1,v_2)_V\langle w_1,w_2\rangle_W.
\]
Put $\G=\Ogp(V)$ and $\J=\Sp(W)$. Write $\omega_{\psi,V,W}$ for the Weil
representation of $\G\times\J'$, where $\J'=\J$ for even-dimensional
$V$ and $\J'=\wt\J$ for odd-dimensional $V$ \cite[\S8.1]{Yam14}. We use the splitting
over $\G$ given below.

\subsubsection{The Schr\"odinger action used in the theta integrals}
\label{ss:schac}

Write $W=W_m=Y_m\oplus Y_m^*$. We use the splitting over $\Ogp(V)$ for which its
action on $\mc S(V\otimes Y_m^*)$ is the natural linear action \cite[\S5]{Ku94}. Write
$\mathbf x=\sum_{i=1}^m x_i\otimes f_i^*$ and identify it with
$(x_1,\dots,x_m)\in V^m$. In the notation of Section~\ref{sec:wd}, the actions needed
in Section~\ref{ch:wbt} are
\begin{align}
 \label{eqwoa}
 (\omega_{\psi,V,W}(g,\one)\phi)(\mathbf x)
  &=\phi(g^{-1}\cdot\mathbf x),\qquad g\in\Ogp(V),\\
 \label{eqwz}
 (\omega_{\psi,V,W}(\one,v'(z))\phi)(\mathbf x)
  &=\phi(\mathbf x\cdot z),\qquad z\in Z_m,\\
 \label{eqws}
 (\omega_{\psi,V,W}(\one,n'(s'))\phi)(\mathbf x)
  &=\psi\big(\tfrac12\mathrm{tr}
       (Gr(\mathbf x)s'\wt w_m)\big)\phi(\mathbf x),
       \qquad s'\in S_m'.
\end{align}
Here $Gr(\mathbf x)=((x_i,x_j)_V)_{i,j}$. Over $F_v$ use $\psi_v$; over $\A$ take the
restricted tensor products of these actions. For odd-dimensional $V$ the symplectic
unipotents are identified with their canonical lifts in $\wt{\J}_m$; for
even-dimensional $V$ the action factors through $\J_m$.

\subsubsection{The mixed action}

Let $X_k$ be a $k$-dimensional isotropic subspace of $V$ and let $X_k^*$ be its dual.
Set $V_k \coloneqq X_k \oplus X_k^*$ and let $V^{\perp}$ be the orthogonal complement
of $V_k$ in $V$. Let $\G^0$ be the isometry group of $V^{\perp}$.

Write $V=X_k\oplus V^\perp\oplus X_k^*$ and choose a polarization
$\z\oplus\z^*$ of $V^\perp\otimes W$. The Lagrangian
$(X_k^*\otimes W)\oplus\z^*$ of $V\otimes W$ gives the mixed model on
$\mc S(X_k^*\otimes W)\otimes\mc S(\z^*)$.

Let $\Pgp=\M\U$ be the stabilizer of $X_k$ in $\G$. Take
$\alpha\in\Hom(X_k^*,X_k)$, $\beta\in\Hom(V^\perp,X_k)$, and $\gamma\in\GL(X_k)$.
Their adjoints are defined by
\[
\begin{aligned}
 (\alpha x_1,x_2)_V&=(x_1,\alpha^*x_2)_V,\\
 (\beta v,x)_V&=(v,\beta^*x)_V,\\
 (\gamma y,x)_V&=(y,\gamma^*x)_V,
\end{aligned}
\]
for $x,x_i\in X_k^*$, $y\in X_k$ and $v\in V^\perp$. The Levi subgroup is
$\M\simeq\GL(X_k)\times\G^0$. The unipotent radical fits into the central
extension
\[
 1\longrightarrow\N\longrightarrow\U
 \longrightarrow\Hom(V^\perp,X_k)\longrightarrow1,
 \qquad
 \N=\{s\in\Hom(X_k^*,X_k):s^*=-s\}.
\]
We use the lift $u(t)$ of $t\in\Hom(V^\perp,X_k)$ with $X_k^*$-to-$X_k$
block $b_t=-\tfrac12tt^*$, and write $t$ for $u(t)$ in the action formulas.

Let $\Z$ be the maximal unipotent subgroup of $\GL(X_k)$ attached to the ordered basis
below.

\begin{lem}\label{lem:mix}
For $\phi_1\otimes\phi_2$ in the mixed model and
$(\w,\y)\in (X_k^*\otimes W)\oplus\z^*$, the Weil action is given by the following
formulas.
\begin{enumerate}
    \item
    $\omega_{\psi,V,W}(z, \one)(\phi_1 \otimes \phi_2)(\w, \y) = \phi_1(z^* \w) \phi_2(\y)$
    for $z \in \Z \subset \GL(X_k)$;
    \item
    $\omega_{\psi,V,W}(g, \one)(\phi_1 \otimes \phi_2)(\w, \y) = \phi_1(\w) (\omega_{\psi,V^{\perp},W}(g,\one) \phi_2)(\y)$
    for $g \in \G^0$;
    \item For $t\in\Hom(V^\perp,X_k)$,
    \[
    \begin{aligned}
    &\omega_{\psi,V,W}(t,\one)(\phi_1\otimes\phi_2)(\w,\y)\\
    &\quad=\psi\!\left(
        (\y,\y_{t,1})+\tfrac12(\y_{t,2},\y_{t,1})\right)\\
    &\qquad\times(\phi_1\otimes\phi_2)(\w,\y+\y_{t,2}),
    \end{aligned}
    \]
    where $(\y_{t,1},\y_{t,2})\in\z\oplus\z^*$ is determined by
    $t^*\w=\y_{t,1}+\y_{t,2}$.
    \item For $s\in\N\subset\Hom(X_k^*,X_k)$,
    \[
    \omega_{\psi,V,W}(s,\one)(\phi_1\otimes\phi_2)(\w,\y)
    =\psi\big(\tfrac12(s\w,\w)\big)
      (\phi_1\otimes\phi_2)(\w,\y).
    \]
    \item For $\widehat h\in\J'$ with image $h\in\J$,
    \[
    \omega_{\psi,V,W}(\one,\widehat h)(\phi_1\otimes\phi_2)(\w,\y)
    =\phi_1(\w\cdot h^{-1})
       (\omega_{\psi,V^\perp,W}(\one,\widehat h)\phi_2)(\y).
    \]
\end{enumerate}
\end{lem}

\begin{proof}
This is the mixed model of \cite[\S7.4]{GI16} for the polarization
$(X_k^*\otimes W)\oplus\z^*$ of $V\otimes W$. Its Schr\"odinger factor on
$\mc S(\z^*)$ has the Heisenberg action
\[
 (\Omega_\psi((b,a;r))\phi_2)(\y)
 =\psi\big(r+(\y,a)+\tfrac12(b,a)\big)\phi_2(\y+b),
 \qquad a\in\z,\ b\in\z^*,\ r\in F_v,
\]
where the Heisenberg group law uses
$\tfrac12\langle\ ,\ \rangle$ and the polarization is ordered as
$\z^*\oplus\z$ (cf.\ \cite[\S1.6]{GRS98}). In $(\mathrm{iii})$ take
$a=\y_{t,1}$, $b=\y_{t,2}$, and $r=0$. The transpose appears because
$t\in\Hom(V^\perp,X_k)$ acts on $V^\perp$ while
$\w\in X_k^*\otimes W$:
\[
(t\mathbf v,\w)=(\mathbf v,t^*\w).
\]
Write $\w=\sum_i e_i^*\otimes w_i$ in a basis $\{e_i^*\}$ of $X_k^*$.
The self-adjoint block $b_t$ gives a symmetric matrix in the dual basis.
Its contraction with the alternating Gram matrix of $\w$ is zero. Thus
$(b_t\w,\w)=0$ and the block contributes no phase.
\end{proof}

Choose a basis $\{e_1,\cdots,e_{k}\}$ of $X_{k}$ and $\{e_{1}^*,\cdots,e_{k}^*\}$ of
$X_{k}^*$ such that $(e_i,e_j^*)_V=\delta_{ij}$. Using the ordered basis
$\{e_{1}^*,\cdots,e_{k}^*\}$ of $X_{k}^*$, we identify $X_{k}^* \otimes W$ with
$W^k$. Using the basis $\{e_1,\ldots,e_k\}$ of $X_k$,
$\{e^{1},\cdots,e^{m_V-2k}\}$ of $V^{\perp}$, $\{e_{k}^*,\cdots,e_{1}^*\}$ of
$X_{k}^*$, we can identify $\Z$, $\Hom(V^{\perp},X_{k})$ and $\N$ as $Z_{k}$,
$M_{k\times(m_V-2k)}$ and $S_{k}$, respectively. (For the definitions of $Z_k$ and $S_k$, see
Section~\ref{sec:bn}.)

In these coordinates the $Z_k$- and $S_k$-actions are given by
\begin{flalign}
\label{eqmz} \omega_{\psi,V,W}(z, \one)(\phi_1 \otimes \phi_2)(\w; \y) &= (\phi_1 \otimes \phi_2)(\w \cdot z; \y),  &z \in Z_k, \\
\label{eqms} \omega_{\psi,V,W}(s, \one)(\phi_1 \otimes \phi_2)(\w; \y) &= \psi\left(\tfrac{1}{2} \mathrm{tr}(Gr(\w) s \wt{w}_k)\right) (\phi_1 \otimes \phi_2)(\w; \y),  &s \in S_k,
\end{flalign}
where $Gr(\w) = (\langle w_i, w_j \rangle_W)$.

For $W=W_m=Y_m\oplus Y_m^*$, take $\z=V^\perp\otimes Y_m$ and
$\z^*=V^\perp\otimes Y_m^*$. Write $\y=\sum_j e^j\otimes y_j$ and
$\w=(w_1,\dots,w_k)\in W^k$. If $w_i\in Y_m$ for every nonzero row $i$ of
$t\in M_{k\times(m_V-2k)}$, then $t^*\w\in\z$. Since
$(e^j,t^*e_i^*)_V=(te^j,e_i^*)_V=t_{i,j}$, Lemma~\ref{lem:mix}(iii) gives
\begin{equation}\label{eqmt}
 \omega_{\psi,V,W}(t,\one)(\phi_1\otimes\phi_2)(\w;\y)
 =
 \psi\!\left(\sum_{j=1}^{m_V-2k}\sum_{i=1}^k
      t_{i,j}\langle y_j,w_i\rangle_W\right)
 (\phi_1\otimes\phi_2)(\w;\y).
\end{equation}

The second factor is the Schr\"odinger model of Section~\ref{ss:schac} for
$(V^\perp,W_m)$, with actions \eqref{eqwoa}--\eqref{eqws}. For the Siegel Levi, let
$a\in\GL(Y_m)$ and let $m(a)\in\J$ act by $a$ on $Y_m$ and by the inverse transpose on
$Y_m^*$. Put $\wt{m}(a) \coloneqq m(a)$ when $\dim V^{\perp}$ is even, and
$\wt{m}(a) \coloneqq (m(a),\ve') \in \wt{\J}$, $\ve' = \pm 1$, in the coordinates of
Section~\ref{sec:sp}, when $\dim V^{\perp}$ is odd. Then, for
$\phi_2 \in \mc{S}(\z^*)$ with $\z^*=V^{\perp} \otimes Y_m^*$,
\begin{equation}\label{eqml}
\big(\omega_{\psi,V^{\perp},W}(\one,\wt{m}(a))\phi_2\big)(\y)
=\eta_{V^{\perp},\psi}(\wt{m}(a))\,|\det a|^{\frac{\dim V^{\perp}}{2}}\,
 \phi_2\big(m(a)^{-1} \cdot \y\big),
\end{equation}
where $m(a)^{-1}$ acts on $V^{\perp} \otimes Y_m^*$ through $Y_m^*$, and
\[
\eta_{V^{\perp},\psi}(\wt{m}(a))=
\begin{cases}
\chi_{V^{\perp}}(\det a), & \dim V^{\perp} \text{ even},\\[2pt]
\ve'\chi_{V^{\perp}}(\det a)\gamma_{\psi}(\det a), & \dim V^{\perp} \text{ odd}.
\end{cases}
\]
Here $\chi_{V^{\perp}}$ is attached to the discriminant of the quadratic form
$q(v)=(v,v)/2$, and $\gamma_\psi$ has the normalization of Section~\ref{sec:at}. In
particular, for a line of norm $2\lambda$ the scalar is
$\ve'\gamma_{\psi_\lambda}(\det a)$.

\subsection{Local vanishing for Bessel models}\label{sec:lv}

In this section $F_v$ is non-archimedean. Put $V=V_n^\ve$ and $W=W_k$. We consider
twisted Jacquet modules of $\omega_{\psi,V,W}$ along the unipotent subgroups used in
the Bessel models.

Let $(\omega_{\psi,V,W})_{\mu_{t,\ve}^{\pm}}$ denote the twisted Jacquet module of
$\omega_{\psi,V,W}$ with respect to $\wt{\U}_{n,t-1}^{\ve}$ and $\mu_{t,\ve}^{\pm}$.
Specifically, this is the quotient space $\omega_{\psi,V,W} / \mc E$, where $\mc E$
is the subspace spanned by vectors of the form
\[
\omega_{\psi,V,W}(u) \phi - \mu_{t,\ve}^{\pm}(u) \phi, \quad u \in \wt{\U}_{n,t-1}^{\ve}, \ \phi \in \omega_{\psi,V,W}.
\]
We define $(\omega_{\psi,V,W})_{\mu_{t,\ve}}$ in the same way, using
$\U_{n,t-1}^{\ve}$ and $\mu_{t,\ve}$. The action formulas of Section~\ref{sec:weil}
give the following vanishing result.

\begin{thm}[cf. {\cite[Prop.~9.4]{GS12}}, {\cite[Prop.~4.1]{MS00}}]\label{thm:wjv}
For any $2 \le t \le n+\ve$, if $k < t-1$, then
\[
(\omega_{\psi,V,W})_{\mu_{t,\ve}^{\pm}} = (\omega_{\psi,V,W})_{\mu_{t,\ve}} = 0.
\]
\end{thm}
\begin{proof}
It suffices to prove $(\omega_{\psi, V, W})_{\mu_{t,\ve}} = 0$, as this directly
implies the vanishing of the extended Jacquet module
$(\omega_{\psi, V, W})_{\mu_{t,\ve}^{\pm}}$. Let $V^\perp$ be the orthogonal
complement of $X_{t-1} \oplus X_{t-1}^*$ in $V$, and write $Y=Y_k$.

We use the mixed model of Section~\ref{sec:weil} on
$(X_{t-1}^* \otimes W) \oplus (V^\perp \otimes Y^*)$. The basis
$\{e_1^*,\dots,e_{t-1}^*\}$ of $X_{t-1}^*$ and the basis
$\{e_t,\dots,e_{n-1+\ve},e,e',e_{n-1+\ve}^*,\dots,e_t^*\}$ of $V^\perp$ (omitting $e'$
for $\ve=1$) identify this space with $W^{t-1} \oplus (Y^*)^{2(n-t)+(2+\ve)}$. Let
$Gr(\w) = (\langle w_i, w_j \rangle_W)$ denote the Gram matrix. We define a closed
subset $\mathbf{W} \subset W^{t-1}$ by
\[
\mathbf{W} \coloneqq \left\{ \w = (w_1, \dots, w_{t-1}) \in W^{t-1} \mid Gr(\w) = 0 \right\}.
\]
We set $\mc{Y} \coloneqq (Y^*)^{2(n-t)+(2+\ve)}$ and
$\overline{\mathbf{W}} \coloneqq \mathbf{W} \times \mc{Y}$. Let $J_{t}$ denote the
twisted Jacquet functor with respect to $\U_{n,t-1}^{\ve}$ and $\mu_{t,\ve}$. We first
claim that
\[
(\omega_{\psi,V,W})_{\mu_{t,\ve}} \simeq J_{t}(\mc{S}(\overline{\mathbf{W}})).
\]

Put $\mc{V}=W^{t-1}\times\mc{Y}$. Since $\overline{\mathbf{W}}$ is closed in $\mc{V}$,
the excision principle of Bernstein and Zelevinsky \cite{BZ76} gives an exact sequence
of Schwartz spaces.
\[
\xymatrix{0 \ar[r] & \mc{S}(\mc{V} \setminus \overline{\mathbf{W}}) \ar[r]^-{\overline{i}} & \mc{S}(\mc{V}) \ar[r]^-{\overline{\text{res}}} & \mc{S}(\overline{\mathbf{W}}) \ar[r] & 0},
\]
where $\overline{i}$ is the map induced by the open inclusion and
$\overline{\text{res}}$ is the restriction map. Since the functor $J_{t}$ is exact, it
induces an exact sequence
\[
\xymatrix{0 \ar[r] & J_{t}(\mc{S}(\mc{V} \setminus \overline{\mathbf{W}})) \ar[r]^-{\overline{i}} & J_{t}(\mc{S}(\mc{V})) \ar[r]^-{\overline{\text{res}}} & J_{t}(\mc{S}(\overline{\mathbf{W}})) \ar[r] & 0}.
\]

At each point of $\mc V\setminus\overline{\mathbf W}$, \eqref{eqms}
gives an element of $S_{t-1}$ whose Weil phase differs from the trivial
character $\mu_{t,\ve}|_{S_{t-1}}$. The same holds on a neighborhood by
local constancy. For a Schwartz function supported in this complement,
finitely many such neighborhoods cover its support. Averaging over a
compact open subgroup of $S_{t-1}$ containing the corresponding
elements kills the function, since $S_{t-1}$ fixes the variables and
acts by characters. Thus $J_t(\mc S(\mc V\setminus\overline{\mathbf W}))=0$,
and the exact sequence gives
\[
J_{t}(\mc{S}(\mc{V})) \simeq J_{t}(\mc{S}(\overline{\mathbf{W}})).
\]
The Weil representation induces the following action of $Z_{t-1}\times\wt{\J}_k$ on
$\mathbf{W}\subset W^{t-1}$.
\[
(w_1, \dots, w_{t-1}) \cdot (z, (h', \ve')) = (w_1 \cdot (h')^{-1}, \dots, w_{t-1} \cdot (h')^{-1}) z;
\]
here the metaplectic coordinate $\ve'$ acts trivially, since by the Weil action (v) of
Section~\ref{sec:weil} only $h'$ translates the $\w$-variable, the genuine part of
$\omega_{\psi,V,W}$ being carried by the factor $\mc{S}(\mc{Y})$.

The $Z_{t-1}$-action on $\mathbf{W}$ gives representatives of the following form for
the $(Z_{t-1}\times\wt{\J}_k)$-orbits.
\[
(0, \dots, 0, w_{t_1}, 0, \dots, 0, w_{t_{j-1}}, 0, \dots, 0, w_{t_j}, 0, \dots, 0) \in \mathbf{W} \subset W^{t-1},
\]
for some $0\le j\le k<t-1$, where $\{w_{t_1}, \dots, w_{t_j}\}$ is a linearly
independent set in $W$ and $j=0$ means the zero tuple. By the Witt extension theorem,
the $\wt{\J}_k$-action then puts these representatives in the form
\[
(0, \dots, 0, f_1, 0, \dots, 0, f_{j-1}, 0, \dots, 0, f_j, 0, \dots, 0) \in \mathbf{W} \subset W^{t-1},
\]
where $\{f_1, \dots, f_j\}$ is the standard partial basis of $W$ as defined in
Section~\ref{sec:sp}.

Let $\{ \w_i \}_{1 \le i \le N}$ denote these finite representatives in $\mathbf{W}$,
and let $\{ C_i \}_{1 \le i \le N}$ be the corresponding
$(Z_{t-1} \times \wt{\J}_k)$-orbits defined by
$C_i \coloneqq \w_i \cdot (Z_{t-1} \times \wt{\J}_k)$. By reordering the indices if
necessary, we arrange the orbits in nondecreasing order of dimension.
They are the locally closed loci specified by the ranks of the initial
subtuples, since the positions of the independent entries determine
the orbit.

For $1\le j\le N$, the orbit $C_j$ is closed in $\bigcup_{i\ge j}C_i$, so excision
\cite{BZ76} gives
\begin{align*}
\xymatrix{0 \ar[r] & \mc{S}\big(\bigcup_{i \ge j+1} C_i \big) \ar[r] & \mc{S}\big(\bigcup_{i \ge j} C_i \big) \ar[r] & \mc{S}(C_j) \ar[r] & 0.}
\end{align*}
To simplify the notation, for any subset $X \subset \mathbf{W}$, let
$\mc{F}(X) \coloneqq J_{t}(\mc{S}(X)\otimes \mc{S}(\mc{Y}))$. Since the tensor product
and the twisted Jacquet functor $J_{t}$ are right exact, we obtain the following right
exact sequence:
\begin{equation}\label{eqjex}
\xymatrix{
\mc{F}(\bigcup_{i \ge j+1} C_i ) \ar[r] & \mc{F}(\bigcup_{i \ge j} C_i) \ar[r] & \mc{F}(C_j) \ar[r] & 0.
}
\end{equation}
 We claim that $\mc{F}(C_j) = 0$ for all $1 \le j \le N$.

Fix an orbit $C_i$ and its representative $\w_i$. We first find
$u_0\in\U_{n,t-1}^\ve$ that acts trivially on the fiber over $\w_i$,
namely on the values $\phi(\w_i,\cdot)$, with $\mu_{t,\ve}(u_0)\ne1$.
If the $j$-th entry of $\w_i$ is zero for some $j\le t-2$, take
$u_0$ in $\{\one+aE_{j,j+1}\}\subset Z_{t-1}$. This subgroup fixes
$\w_i$ and acts trivially on the second factor by \eqref{eqmz}, while
$\mu_{t,\ve}(u_0)=\psi(a)$.

In the remaining case, $\w_i=(f_1,\dots,f_{t-2},0)$. Take $u_0=u(t_0)$
with $t_0\in\Hom(V^\perp,X_{t-1})$ having image in $F_v e_{t-1}$.
Then $t_0^*\w_i=0$, so \eqref{eqmt} gives the trivial action on the
fiber. We can choose $t_0$ so that
$\mu_{t,\ve}(u_0)=\psi((t_0e,e_{t-1}^*)_V)\ne1$.

For $\w=\w_i\cdot g$ with $g\in Z_{t-1}\times\wt\J_k$, the element
$g^{-1}u_0g$ acts trivially on the fiber over $\w$. This follows by
transporting the fiber action by $\omega_{\psi,V,W}(g)$. Its
$\mu_{t,\ve}$-value is still $\mu_{t,\ve}(u_0)$, since $Z_{t-1}$ is
in $\U_{n,t-1}^\ve$ and the symplectic factor commutes with it.
For $\phi\in\mc S(C_i)\otimes\mc S(\mc Y)$, the projection of its
support to $C_i$ is compact. The action on $C_i$ factors through the
algebraic group $Z_{t-1}\times\J_k$, whose orbit map is open by the local
submersion theorem in characteristic zero. The projection from the
cover is open as well. The images of finitely many compact open
subsets of $Z_{t-1}\times\wt\J_k$ therefore cover the projection of
the support. The resulting conjugates $g^{-1}u_0g$ lie in a compact
subset of $\U_{n,t-1}^\ve$. Choose a compact open subgroup $K$ of
$\U_{n,t-1}^\ve$ containing it, using that this unipotent group is a
union of compact open subgroups \cite[\S1.9]{BZ76}. The
$\mu_{t,\ve}|_K$-equivariant average of $\phi$ then has zero value
on each fiber over the projection, because the corresponding
conjugate of $u_0$ acts trivially on that fiber. Each element of $K$
acts on $C_i$ through its $Z_{t-1}$-component and induces an
isomorphism between the corresponding fibers. By equivariance the
average also vanishes over the $K$-translates of the projection,
which contain the projection of its support. Thus the class of
$\phi$ in the twisted Jacquet module is zero.

Thus $\mc F(C_i)=0$ for each $i$. Successive applications of \eqref{eqjex} give
$J_t(\mc S(\overline{\mathbf W}))=0$.

\end{proof}
\begin{rem}\label{rem:js}
For $\ve=1$, $t=n+1$, and $k=n-1$, the orbit represented by $(f_1,\dots,f_{n-1},0)$
occurs in the decomposition of \cite[(2.16)]{JS03}. The simple-root stabilizer
argument following \cite[(2.19)]{JS03} leaves this orbit untreated. Its contribution
vanishes by the action \eqref{eqmt} of $\Hom(V^\perp,X_n)$. For $\ve=0$ and $t=n$,
the proof also gives vanishing in the nonsplit quasi-split case, extending the split
case of \cite[Prop.~4.1]{MS00}.
\end{rem}

For $\wt\pi\in\Irr(\G_n^\ve)$ and $\sigma\in\Irr(\wt\J_k)$, we define the big theta
lifts $\Theta_{\psi,V,W}(\wt\pi)$, a representation of $\wt\J_k$, and
$\Theta_{\psi,W,V}(\sigma)$, a representation of $\G_n^\ve$, by the maximal isotypic
quotients
\begin{align*}
 \omega_{\psi,V,W}\Big/\bigcap_{f\in\Hom_{\G_n^\ve}(\omega_{\psi,V,W},\wt\pi)}\ker f
 &\simeq\wt\pi\boxtimes\Theta_{\psi,V,W}(\wt\pi),\\
 \omega_{\psi,V,W}\Big/\bigcap_{f\in\Hom_{\wt\J_k}(\omega_{\psi,V,W},\sigma)}\ker f
 &\simeq\Theta_{\psi,W,V}(\sigma)\boxtimes\sigma,
\end{align*}
and the small theta lifts $\theta_{\psi,V,W}(\wt\pi)$ and $\theta_{\psi,W,V}(\sigma)$
as their maximal semisimple quotients. The same definitions apply with $\Hgp_n^\ve$ in
place of $\G_n^\ve$. Here the representations of $\wt\J_k$ are non-genuine for $\ve=0$
and genuine for $\ve=1$. The big theta lifts are smooth of finite length.
For the full dual pair, Howe duality \cite{GT1, GT2, Wa90} gives
irreducibility of each nonzero small theta lift.

For split $\Hgp_n^\ve$ and $t=n+\ve$, the vanishing in the next proposition is proved
in \cite[Prop.~3.3]{GRS97} and \cite[Cor.~4.1]{MS00} for $\ve=0$, and in
\cite[Prop.~2.1]{JS03} and \cite[Cor.~9.5]{GS12} for $\ve=1$.

\begin{prop} \label{prop:tlv}
For $2 \le t \le n+\ve$, let $\wt{\pi} \in \Irr(\G_n^{\ve})$ (resp.
$\pi \in \Irr(\Hgp_n^{\ve})$) be of $\mu_{t,\ve}^{\pm}$ (resp. $\mu_{t,\ve}$)-Bessel
type. If $k < t-1$, then the big theta lift $\Theta_{\psi,V,W}(\wt{\pi})$ (resp.
$\Theta_{\psi,V,W}(\pi)$) vanishes.
\end{prop}

\begin{proof}
Fix a vector of the smaller representation on which the Bessel functional
gives a nonzero functional $\ell$ on the larger representation. The unipotent
group $\U_{n,t-1}^\ve$ acts trivially on the smaller factor, and both sign
extensions restrict to $\mu_{t,\ve}$ there. Thus $\ell$ is equivariant for
$\mu_{t,\ve}$. If the big theta lift were nonzero, composing the
defining isotypic quotient with $\ell$ on the orthogonal factor
would give a nonzero map from
$(\omega_{\psi,V,W})_{\mu_{t,\ve}}$ to that lift. This contradicts
Theorem~\ref{thm:wjv}.
\end{proof}
\subsection{Global theta lifts}\label{sec:gt}

Let $V$ be a nondegenerate quadratic space of positive dimension over $F$ and put
$G_V=\Ogp(V)$ and $H_V=\SO(V)$. Let $W=W_k=Y_k\oplus Y_k^*$. On the symplectic
side we use $\wt\J_k$ when $\dim V$ is odd and identify its non-genuine action with
$\J_k$ when $\dim V$ is even. The global Weil representation
$\omega_{\psi,V,W}=\bigotimes_v'\omega_{\psi_v,V_v,W_v}$ acts on
$\mc S((V\otimes Y_k^*)(\A))$, with the local models of Section~\ref{ss:schac}. Its
theta kernel is
\[
 \theta_{\psi,V,W}(\phi;g,\wt h')
 =\sum_{\mathbf x\in(V\otimes Y_k^*)(F)}
       (\omega_{\psi,V,W}(g,\wt h')\phi)(\mathbf x).
\]

Choose a rational involution $\e\in G_V(F)$ of determinant $-1$: take $-\mathrm{Id}_V$
in odd dimension and a reflection in even dimension. For $V=V_n^0$, take $\e=\e_n$,
which acts by $-1$ on $Fe'$ and fixes $Fe\oplus\overline{V_{n-1}}$ pointwise. For
$\bt\in\mu_2$ write $\bt\cdot\e=\mathrm{Id}$ or $\e$ according as $\bt=1$ or $-1$, and
put $C=\mu_2(F)\bs\mu_2(\A)$. For $\TT\in\mf T$, the automorphic determinant character
is
\[
 \mathrm{sgn}_{\TT}(g)=\prod_{v\in\TT}\det(g_v).
\]
It is trivial on $G_V(F)$ because $|\TT|$ is even. We use compatible measures
satisfying
\[
 \int_{[G_V]}f(g)\,dg
 =\int_C\int_{[H_V]}f(h(\bt\cdot\e))\,dh\,d\bt
\]
when the integral converges.

For cuspidal $f\in\mc A(G_V)$, $f_0\in\mc A(H_V)$, and Schwartz data $\phi$, define
the orthogonal-to-symplectic lifts by
\begin{align*}
 \theta_{\psi,V,W}^{\TT}(\phi,f)(\wt h')
 &=\int_{[G_V]}\theta_{\psi,V,W}(\phi;g,\wt h')
                 f(g)\mathrm{sgn}_{\TT}(g)\,dg,\\
 \theta_{\psi,V,W}(\phi,f_0)(\wt h')
 &=\int_{[H_V]}\theta_{\psi,V,W}(\phi;h,\wt h')f_0(h)\,dh.
\end{align*}
In the reverse direction, for a cusp form $\varphi$ on the symplectic or metaplectic
member, put
\[
 \theta_{\psi,W,V}(\phi,\varphi)(g)
 =\int_{[\J_k]}\theta_{\psi,V,W}(\phi;g,\wt h')
                         \varphi(\wt h')\,dh'.
\]
In the genuine case the product in this integral descends to $[\J_k]$. The source form
is used without complex conjugation in both directions. The same definitions apply
with $\psi_\beta$ in place of $\psi$.

For cuspidal source data these integrals converge absolutely and give smooth
automorphic vectors. With Schwartz data finite under the target maximal compact
subgroup, it is known that the lift belongs to $\mc A$ of the target. We use this
standard automorphy property throughout (see \cite[\S3.6]{Gan23}). For an irreducible
cuspidal source representation $\varrho$, with $\K_\infty$ the archimedean maximal
compact subgroup of the target, we define the theta lift and the smooth theta lift by
\begin{align*}
 \Theta(\varrho)&=\operatorname{span}\{\theta(\phi,f):
   f\in\varrho,\ \phi\ \text{finite under}\ \K_\infty\},\\
 \Theta^\infty(\varrho)&=\operatorname{span}\{\theta(\phi,f):
   f\in\varrho,\ \phi\in\mc S((V\otimes Y_k^*)(\A))\}.
\end{align*}
Thus $\Theta(\varrho)$ is an automorphic representation, while
$\Theta^\infty(\varrho)$ need not consist of $\K_\infty$-finite vectors; finiteness at
the finite places is automatic. Lemma~\ref{lem:kf} compares the two. In the full
orthogonal case,
$\Theta_{\psi,V,W}^{\TT}(\wt\pi) =\Theta_{\psi,V,W}(\wt\pi\otimes\mathrm{sgn}_{\TT})$;
the superscript is omitted for $\TT=\emptyset$. We similarly write
$\Theta_{\psi,W,V}(\sigma)$ in the reverse direction. First-occurrence lifts are
cuspidal by Rallis' tower property. A nonzero square-integrable lift for the full dual
pair is irreducible by Lemma~\ref{lem:ti}. For a special orthogonal source, the
comparison with full orthogonal extensions and its tower property are given in
Lemma~\ref{lem:ost} and Remark~\ref{rem:sot}; such a lift may have several irreducible
constituents.

The lifts above are formed with the fixed character $\psi$. The next lemma records
what changes when $\psi$ is replaced by $\psi_\beta$ in the Weil representation.

For $\beta\in F^\times$, write $V^{[\beta]}=(V,\beta(\ ,\ )_V)$; the identity on the
underlying vector space identifies $\Ogp(V^{[\beta]})$ with $\Ogp(V)$. If
$e_1,\dots,e_r,e_1^*,\dots,e_r^*$ is a hyperbolic basis of a hyperbolic summand of
$V$, put $e_{i,\beta}^*\coloneqq\beta^{-1}e_i^*$. Then
$e_1,\dots,e_r,e_{1,\beta}^*,\dots,e_{r,\beta}^*$ is the corresponding hyperbolic
basis in $V^{[\beta]}$, since $(e_i,e_{j,\beta}^*)_{V^{[\beta]}}=\delta_{ij}$.

\begin{lem}\label{lem:psb}
Let $V$ be a nondegenerate quadratic space and let
$W=W_m=Y_m\oplus Y_m^*$, $m\ge1$, be symplectic. Put
$t_\beta=m(\diag(\beta^{m-1},\dots,\beta,1))\in\J_m(F)$. The following statements
hold:
\begin{enumerate}
\item On the common Schr\"odinger model,
\[
  \omega_{\psi_\beta,V,W}=\omega_{\psi,V^{[\beta]},W}.
\]
Thus the theta kernels coincide, also in the mixed models of Section~\ref{sec:weil}.

\item Suppose that $V=V_n^\ve$. Then $V^{[\beta]}$ has type $(d,\beta c)$ if $\ve=0$ and discriminant $\beta d$ if
$\ve=1$. Therefore, the parameter $\lambda_\ve$ is replaced by $\beta\lambda_\ve$,
while $F_\ve$ \eqref{eqkv} is unchanged. Under the canonical identifications, the
periods $\mc B_{k,\psi}^{\ve}$ and $\mc B_{k,\psi}^{\ve,\TT}$ on
$\mc A(H_{V^{[\beta]}})$ and $\mc A(G_{V^{[\beta]}})$, respectively, are unchanged.

\item Let $W_{\psi_\beta}^{a}$, $a\in F^\times$, denote \eqref{eqswh} with
$\psi_\beta$ in place of $\psi$. For every automorphic form $f$ on $\J_m(\A)$ or
$\wt\J_m(\A)$,
\[
 W_{\psi_\beta}^{a}(f)(\wt h')
 =W_\psi^{\beta a}(f)(t_\beta\wt h').
\]
In particular, nonvanishing of $W_{\psi_\beta}^{a}$ is equivalent to
$(\psi,\beta a)$-genericity, both globally and locally.
\end{enumerate}
\end{lem}

\begin{proof}
(i) The map of Heisenberg groups $(x,t)\mt(x,\beta t)$ from the group attached to
$V\otimes W$ to that attached to $V^{[\beta]}\otimes W$ intertwines the actions and
pulls the central character $\psi$ back to $\psi_\beta$. For non-archimedean places
the resulting identity is the standard scaling identity; see
Kudla~\cite[\S II.6, Corollary~6.1]{Ku96}. At archimedean places it follows by
comparing the Schr\"odinger-model formulas. The actions in \eqref{eqwoa} and
\eqref{eqwz} are unchanged, while the Gram matrix in \eqref{eqws} is multiplied by
$\beta$; hence its additive-character factor becomes exactly the original one with
$\psi_\beta$. The Fourier-transform kernels and self-dual measures likewise agree,
since the pairing and the additive character are scaled by the same factor.

It remains to compare the Levi scalar in \eqref{eqml}. If $r=\dim V^\perp$, then
\[
 \chi_{(V^\perp)^{[\beta]}}=
 \begin{cases}
   \chi_{V^\perp},&r\text{ even},\\
   \chi_{V^\perp}\,(\beta,\cdot),&r\text{ odd},
 \end{cases}
 \qquad
 \gamma_{\psi_\beta}=(\beta,\cdot)\gamma_\psi.
\]
Thus the scalar for $(V^{[\beta]},\psi)$ equals that for $(V,\psi_\beta)$ in both
parities. This proves the identity on the Schr\"odinger model; it passes to the mixed
models by the same partial Fourier transform. The rescaled dual basis is
$e_{i,\beta}^*$, so a coordinate $\w=(w_i)_i$ in this model corresponds to
$\beta^{-1}\w$ for $V$:
\[
 \sum_i e_{i,\beta}^*\otimes w_i
 =\sum_i e_i^*\otimes\beta^{-1}w_i.
\]

(ii) The form on $V^{[\beta]}$ restricts to the forms defining $V_{\beta c,d}$ and
$V_{\beta d}$ on the respective remaining summands. The underlying subspaces
$V_{n,k}^{\ve}$ are unchanged. For $u\in\Ogp(V)$,
\[
 (ue_{i+1},e_{i,\beta}^*)_{V^{[\beta]}}
 =(ue_{i+1},e_i^*)_V,\qquad
 (ue,e_{k-1,\beta}^*)_{V^{[\beta]}}
 =(ue,e_{k-1}^*)_V,
\]
so $\mu_{k,\ve}$ is unchanged. The component representative $\e$ is unchanged as well.

For $\ve=0$, $\e_k=-\mathrm{Id}$ is unchanged; for $\ve=1$ and $k=n+1$, $\e_k=\one$.
In the remaining case $\ve=1$, $k\le n$, the corresponding $\e_k$ for $V^{[\beta]}$ is
\[
 \e_k^{[\beta]}(e_n)
   =(\beta d)e_{n,\beta}^*=d e_n^*,\qquad
 \e_k^{[\beta]}(e_n^*)
   =\beta(\beta d)^{-1}e_n=d^{-1}e_n.
\]
Thus $\e_k^{[\beta]}=\e_k$ under the canonical identification. The groups, characters,
and component representatives defining the periods therefore coincide, including the
projection $P_{\TT}$. Finally, $\lambda_\ve$ is replaced by $\beta\lambda_\ve$. Since
$F_0$ depends only on $d$, which is unchanged when $\ve=0$, and $F_1=F^{\times2}$,
$F_\ve$ is unchanged, proving (ii).

(iii) Write $U=\U_m'$ and $\chi_{\psi,a}=\mu_m'\psi_a$. Conjugation by $t_\beta$
multiplies each $z_{i,i+1}$ in $v'(z)$ by $t_i/t_{i+1}=\beta$ and $s'_{m,1}$ in
$n'(s')$ by $t_m^2=1$. Hence, for $u=n'(s')v'(z)$,
\[
\begin{aligned}
\chi_{\psi,\beta a}(t_\beta u t_\beta^{-1})
&=\psi\left(
  \beta\sum_{i=1}^{m-1}z_{i,i+1}
  +\beta a s'_{m,1}\right)=\chi_{\psi_\beta,a}(u).
\end{aligned}
\]

Since $t_\beta\in\J_m(F)$ normalizes $U$, its conjugation action on $\Lie(U)$ has
determinant in $F^\times$. Thus the adelic modulus is $1$ by the product formula, and
the quotient measure on $[U]$ is preserved. Using the canonical rational lift in the
metaplectic case, the substitution $u=t_\beta u_0t_\beta^{-1}$ gives
\[
\begin{aligned}
W_\psi^{\beta a}(f)(t_\beta\wt h')
&=\int_{[U]}
f(t_\beta u_0\wt h')
\chi_{\psi_\beta,a}^{-1}(u_0)\,du_0\\
&=W_{\psi_\beta}^a(f)(\wt h'),
\end{aligned}
\]
where the last equality follows from the left invariance of $f$ under rational points.

Locally, write $\wt t_{\beta,v}$ for a lift of $t_\beta$ to
$\wt\J_m(F_v)$ in the metaplectic case and for $t_\beta$ itself
in the linear case. If
$\ell\in\Hom_{U(F_v)}(\sigma_v,\chi_{\psi_{v,\beta},a})$, then
\[
 \ell'(x)\coloneqq\ell\bigl(\sigma_v(\wt t_{\beta,v}^{-1})x\bigr)
\]
satisfies
\[
\ell'(\sigma_v(u)x)
=\chi_{\psi_v,\beta a}(u)\ell'(x)
\qquad (u\in U(F_v)).
\]
Since this construction is invertible, the corresponding Hom spaces are isomorphic,
proving the local assertion.
\end{proof}

\subsection{Bessel periods and Whittaker coefficients of theta lifts}

In this section, $V=V_n^\ve$ is the quasi-split quadratic space of
Section~\ref{sec:orth}.

The Bessel--Whittaker identity for $\ve=1$, $k=n$, is \cite[Proposition~1]{Fu95}; the
split type $(1,1)$ even case appears in \cite[Propositions~3.2 and~3.5]{GRS97}. The
local test functions used below are in Appendix~\ref{app:oi}.

\begin{samepage}
\begin{thm}\label{thm:bw}
Let $\wt\pi$ and $\pi$ be irreducible cuspidal representations of $\G_n^\ve(\A)$ and
$\Hgp_n^\ve(\A)$, respectively. Fix $\TT\in\mf T$ and $\beta\in F^\times$. The
following hold for the theta lifts $\Theta_{\psi_\beta,V,W_k}^{\TT}(\wt\pi)$ and
$\Theta_{\psi_\beta,V,W_k}(\pi)$.
\begin{enumerate}
\item \emph{Vanishing.} If $k>n+\ve$, every $(\psi,\lambda)$-Whittaker coefficient,
$\lambda\in F^\times$, vanishes on both lifts.

\item \emph{Whittaker data.} If $k=n+\ve\ge1$ and either lift is
$(\psi,\lambda)$-generic, then
\[
 \lambda\equiv\beta\lambda_\ve\pmod{F_\ve}.
\]

\item \emph{Bessel criterion.} For $k\in\{n+\ve-1,n+\ve\}$ with $k\ge1$,
\[
\begin{aligned}
 \left.W_\psi^{\beta\lambda_\ve}\right|_{
       \Theta_{\psi_\beta,V,W_k}^{\TT}(\wt\pi)}\ne0
 &\quad\Longleftrightarrow\quad
 \left.\mc B_{k,\psi}^{\ve,\TT}\right|_{\wt\pi}\ne0,\\
 \left.W_\psi^{\beta\lambda_\ve}\right|_{
       \Theta_{\psi_\beta,V,W_k}(\pi)}\ne0
 &\quad\Longleftrightarrow\quad
 \left.\mc B_{k,\psi}^\ve\right|_\pi\ne0.
\end{aligned}
\]
\end{enumerate}
\end{thm}
The Bessel periods in the theorem are formed with $\psi$ for every $\beta$; only the
Whittaker datum on the symplectic side depends on $\beta$.
\end{samepage}
\begin{proof}
By Lemma~\ref{lem:psb}(i),
$\Theta_{\psi_\beta,V,W_k}^{\TT}(\wt\pi) =\Theta_{\psi,V^{[\beta]},W_k}^{\TT}(\wt\pi)$,
and similarly for $\pi$. By Lemma~\ref{lem:psb}(ii), $V^{[\beta]}$ is the space
$V_n^\ve$ with parameters $(d,\beta c)$ if $\ve=0$ and $\beta d$ if $\ve=1$, and with
the same Bessel periods. Its parameter $\lambda_\ve$ is replaced by
$\beta\lambda_\ve$, while $F_\ve$ is unchanged. Since the case $\beta=1$ is proved
below for every $c,d\in F^\times$, we may apply it to the rescaled parameters and
hence assume $\beta=1$.

We first unfold the lift from $\G_n^\ve$ in the Schr\"odinger model of
Section~\ref{ss:schac}. The argument for $\Hgp_n^\ve$ is given at the end of the
proof. For elements of $\G_n^\ve(\A)$, we use the following ordered bases.
\[
\begin{cases}
\{e_1, \dots, e_{n-1}, e, e', e_{n-1}^*, \dots, e_1^*\} & \text{(case $\ve=0$)} \\
\{e_1, \dots, e_{n}, e, e_{n}^*, \dots, e_1^*\} & \text{(case $\ve=1$).}
\end{cases}
\]
Similarly, elements of $\J_{k}(\A)$ are written as matrices with respect to the basis
\[
\{f_1, \dots, f_{k}, f_{k}^*, \dots, f_{1}^*\}.
\]

With $m=k$, let $v'(z)$ and $n'(s')$ be as in Section~\ref{sec:wd} and choose the
Haar measures so that $du'=ds'\,dz$. Under the identification
$V\otimes Y_k^*\simeq V^k$ of Section~\ref{ss:schac}, the Weil actions are
\eqref{eqwz} and \eqref{eqws}. For a theta form $f$, its
Whittaker coefficient \eqref{eqswh} is therefore
\[
 W_\psi^\lambda(f)
 =\int_{[Z_k]}\mu_k'(v'(z))^{-1}
   \int_{[S_k']}\psi_\lambda(n'(s'))^{-1}
            f(n'(s')v'(z))\,ds'\,dz.
\]
We first evaluate the partial Fourier coefficient $W_{\lambda}'(f)$ defined by
\[
W_{\lambda}'(f) \coloneqq \int_{[S_{k}']}  \psi_{\lambda}^{-1}(n'(s')) f(n'(s')) \, ds'.
\]

By linearity it suffices to take a single theta form
\[
 f(\wt h')=\int_{[\G_n^\ve]}
   \theta_{\psi,V,W_k}(\phi;g,\wt h')\wt\varphi(g)
   \mathrm{sgn}_\TT(g)\,dg,
 \qquad \wt h'\in\wt\J_k(\A),
\]
where $\phi\in\mc S((V\otimes Y_k^*)(\A))$ and $\wt\varphi\in\wt\pi$.

Substituting this into $W_{\lambda}'(f)$ and unfolding the theta series, we obtain
\begin{align*}
W_{\lambda}'(f) &= \int_{[S_{k}']} \psi_{\lambda}^{-1}(n'(s')) \left( \int_{[\G_n^{\ve}]} \theta_{\psi,V,W_k}(\phi; g, n'(s')) \wt{\varphi}(g) \mathrm{sgn}_{\TT}(g) \, dg \right) ds' \\
&= \int_{[S_{k}']} \psi_\lambda^{-1}(n'(s'))
    \bigg(\int_{[\G_n^\ve]}\sum_{\mathbf{x}\in V(F)^k}
        \big(\omega_{\psi,V,W_k}(g,n'(s'))\phi\big)(\mathbf{x})\\
&\hspace{42mm}{}\times\wt\varphi(g)\,\mathrm{sgn}_\TT(g)\,dg\bigg)\,ds' \\
&= \int_{[\G_{n}^{\ve}]} \left( \sum_{(x_1, \dots, x_{k}) \in \VV} \big(\omega_{\psi,V,W_k}(g, \one)\phi\big)(x_1, \dots, x_{k}) \right) \wt{\varphi}(g) \mathrm{sgn}_{\TT}(g) \, dg,
\end{align*}
where
\[
\VV \coloneqq \left\{ (x_1, \dots, x_{k}) \in V(F)^{k} \mid Gr(x_1, \dots, x_{k}) =
\begin{pmatrix}
0 & \cdots & 0 \\
\vdots & \ddots & \vdots \\
0 & \cdots & 2\lambda
\end{pmatrix}
\right\}
\]
and the last equality follows from \eqref{eqws}, since the integral over $S_k'$
vanishes unless $(x_1, \dots, x_{k}) \in \VV$.

\emph{Linearly dependent tuples.} The representation $\omega_{\psi,V,W_k}$ induces an
action of $\G_n^{\ve}(F) \times Z_{k}(F)$ on $\VV \subset V(F)^{k}$ given by
\[
(x_1, \dots, x_{k}) \cdot (g, z) = (x_1 \cdot g^{-1}, \dots, x_{k} \cdot g^{-1}) z.
\]
For any $(y_1,\dots,y_k)\in\VV$, the vector $y_k$ has nonzero norm
and its orthogonal complement is nondegenerate of dimension
$2n+\ve-1$. The isotropic span of $y_1,\dots,y_{k-1}$ in this
complement has dimension at most $n+\ve-1$. Thus these entries
are dependent when $k>n+\ve$.

Consider a $Z_k(F)$-orbit $\mc O\subset\VV$ with linearly dependent first $k-1$
entries. For $\y\in\mc O$, let $i$ be the first index for which $y_i$ lies in the span
of its predecessors. Right multiplication by a suitable $z_0\in Z_k(F)$ makes $y_i=0$.
Use this representative and put
\[
H\coloneqq\operatorname{Stab}_{Z_k}(\y).
\]
Since $i\le k-1$, the simple-root subgroup
\[
L_i\coloneqq\{\one+aE_{i,i+1}:a\in\mathbb{G}_a\}\subset Z_k
\]
fixes $\y$, so $L_i\subset H$. Moreover, $\mu_k'(v'(\one+aE_{i,i+1}))=\psi(a)$, and
hence the restriction of $\mu_k'\circ v'$ to $H(\A)$ is nontrivial.

Write the contribution of $\mc O$ as
\[
\begin{aligned}
I_{\mc O}\coloneqq{}&\int_{[Z_k]}\mu_k'(v'(z))^{-1}
 \int_{[\G_n^\ve]}
 \left(\sum_{\mathbf x\in\mc O}
   (\omega_{\psi,V,W_k}(g,v'(z))\phi)(\mathbf x)\right)
 \wt{\varphi}(g)\,\mathrm{sgn}_{\TT}(g)\,dg\,dz.
\end{aligned}
\]
Since $H=\operatorname{Stab}_{Z_k}(\y)$, the orbit is
$\mc O=\{\y\gamma:\gamma\in H(F)\bs Z_k(F)\}$.

By \eqref{eqwz} and $\mu_k'(v'(\gamma))=1$ for $\gamma\in Z_k(F)$,
\[
\begin{aligned}
I_{\mc O}={}&\int_{Z_k(F)\bs Z_k(\A)}
 \mu_k'(v'(z))^{-1}
 \int_{[\G_n^\ve]}
 \sum_{\gamma\in H(F)\bs Z_k(F)}
 (\omega_{\psi,V,W_k}(g,v'(\gamma z))\phi)(\y)\\[-2pt]
&\hspace{42mm}\times
 \wt{\varphi}(g)\,\mathrm{sgn}_{\TT}(g)\,dg\,dz\\
={}&\int_{H(F)\bs Z_k(\A)}
 \mu_k'(v'(z))^{-1}
 \int_{[\G_n^\ve]}
 (\omega_{\psi,V,W_k}(g,v'(z))\phi)(\y)\cdot
 \wt{\varphi}(g)\,\mathrm{sgn}_{\TT}(g)\,dg\,dz.
\end{aligned}
\]
Put
\[
\Phi_{\y}(z)\coloneqq
 \int_{[\G_n^\ve]}
 (\omega_{\psi,V,W_k}(g,v'(z))\phi)(\y)
 \wt{\varphi}(g)\,\mathrm{sgn}_{\TT}(g)\,dg.
\]
Since $\y h=\y$ for $h\in H(\A)$, we have
\[
\Phi_{\y}(hz)
=\int_{[\G_n^\ve]}
 (\omega_{\psi,V,W_k}(g,v'(hz))\phi)(\y)
 \wt{\varphi}(g)\,\mathrm{sgn}_{\TT}(g)\,dg
=\Phi_{\y}(z).
\]
With compatible quotient measures, this yields
\[
\begin{aligned}
I_{\mc O}
&=\int_{H(\A)\bs Z_k(\A)}
  \int_{H(F)\bs H(\A)}
  \mu_k'(v'(hz))^{-1}\Phi_{\y}(hz)\,dh\,d\dot z\\
&=\int_{H(\A)\bs Z_k(\A)}
  \mu_k'(v'(z))^{-1}\Phi_{\y}(z)
  \left(\int_{[H]}\mu_k'(v'(h))^{-1}\,dh\right)d\dot z.
\end{aligned}
\]
The inner integral vanishes, since $\mu_k'\circ v'$ is nontrivial on $H(\A)$ (it is
nontrivial already on $L_i(\A)\subset H(\A)$). Hence $I_{\mc O}=0$. For $k>n+\ve$ this
applies to every orbit and proves (i). The rearrangements and unfolding are justified
by the standard absolute-convergence estimates for the theta integral and the rapid
decrease of $\wt{\varphi}$.

\emph{The Whittaker datum.} Now take $k=n+\ve$ and suppose that the lift has a nonzero
$(\psi,\lambda)$-Whittaker coefficient. If $\ve=0$ and $d$ is a square, then
$F_0=F^\times$ and the asserted congruence is automatic. In the remaining cases, some
tuple $(x_1,\ldots,x_k)\in\VV$ with $x_1,\ldots,x_{k-1}$ linearly independent
contributes to that coefficient, by the cancellation for dependent tuples. These
vectors span an isotropic subspace of dimension $k-1=n-1+\ve$, so by Witt's extension
theorem we may carry them to $(e_1,\ldots,e_{n-1+\ve})$. Orthogonality to these basis
vectors shows that the last vector has no component in the dual isotropic space; its
norm is therefore the norm of its projection $v_0$ to $V^\ve$. In particular
$V_{\lambda} \coloneqq \{v_0 \in V^{\ve} \mid (v_0,v_0)_V = 2\lambda\}$ is
nonempty. Write $v_0 = a e + b e'$ for some $a, b \in F$. Then
\[
(v_0,v_0)_V =
\begin{cases}
2c(a^2 - db^2) & \text{if } \ve=0, \\
2da^2 & \text{if } \ve=1.
\end{cases}
\]
Consequently, $\lambda \equiv \lambda_{\ve} \pmod{F_{\ve}}$. This proves the second
statement of the theorem.

Now take $\lambda=\lambda_\ve$, so that the cancellation leaves only tuples
$(x_1,\dots,x_k)\in\VV$ whose first $k-1$ entries are independent. Their span is
totally isotropic and $(x_k,x_k)=2\lambda_\ve\ne0$, so the full tuple is independent.
By Witt's extension theorem these tuples form a single $\G_n^\ve(F)$-orbit with
representative $(e_1,\dots,e_{k-1},e)$.

Define the stabilizer
\[
\R_{k}^{\ve} \coloneqq \{ h \in \G_{n}^{\ve} \mid h e_1 = e_1, \dots, h e_{k-1} = e_{k-1}, \, h e = e \}.
\]
The explicit matrix forms of $\R_{k}^{\ve}$ are given as follows:
\begin{flalign*}
&\text{(Case: $\ve=0$)} & \R_{k}^{\ve} &=
\begin{cases}
\begin{pmatrix} \mathrm{Id}_{n-2} & * & 0 & * & * & * \\ & * & 0 & * & * & * \\ & 0 & 1 & 0 & 0 & 0 \\ & * & 0 & * & * & * \\ & * & 0 & * & * & * \\ & & & & & \mathrm{Id}_{n-2} \end{pmatrix} & \text{if } k=n-1, \\
\begin{pmatrix} \mathrm{Id}_{n-1} & 0 & * & * \\ & 1 & 0 & 0 \\ & & * & * \\ & & & \mathrm{Id}_{n-1} \end{pmatrix} & \text{if } k=n.
\end{cases} &
\end{flalign*}
\begin{flalign*}
&\text{(Case: $\ve=1$)} & \R_{k}^{\ve} &=
\begin{cases}
\begin{pmatrix} \mathrm{Id}_{n-1} & * & 0 & * & * \\ & * & 0 & * & * \\ & 0 & 1 & 0 & 0 \\ & * & 0 & * & * \\ & & & & \mathrm{Id}_{n-1} \end{pmatrix} & \text{if } k=n, \\
\begin{pmatrix} \mathrm{Id}_{n} & 0 & * \\ & 1 & 0 \\ & &  \mathrm{Id}_{n} \end{pmatrix} & \text{if } k=n+1.
\end{cases} &
\end{flalign*}

Summing over $\R_k^\ve(F)\bs\G_n^\ve(F)$ and unfolding gives
\begin{align*}
W_\psi^{\lambda_\ve}(f)
 &=\int_{[Z_k]}\mu_k'(v'(z))^{-1}
    \int_{\R_k^\ve(F)\bs\G_n^\ve(\A)}
       \wt\varphi(g)\mathrm{sgn}_\TT(g)
       \bigl(\omega_{\psi,V,W_k}(g,v'(z))\phi\bigr)(\mathbf e)\,dg\,dz,
\end{align*}
where $\mathbf e=(e_1,\dots,e_{k-1},e)$.

\emph{The Bessel period.} Every element of $Z_k$ can be factored as
$\begin{pmatrix} z & 0 \\ 0 & 1 \end{pmatrix} \begin{pmatrix} \mathrm{Id}_{k-1} & a \\ & 1 \end{pmatrix}$
for $z\in Z_{k-1}$ and $a\in M_{(k-1)\times1}$. For $k=1$ both
factors are trivial. We define a map
$v : Z_k \to \G_n^{\ve}$ by
\[
v\left( \begin{pmatrix} z & 0 \\ 0 & 1 \end{pmatrix} \begin{pmatrix} \mathrm{Id}_{k-1} & a \\ & 1 \end{pmatrix} \right) \coloneqq v\left( \begin{pmatrix} z & 0 \\ 0 & 1 \end{pmatrix} \right) v\left( \begin{pmatrix} \mathrm{Id}_{k-1} & a \\ & 1 \end{pmatrix} \right),
\]
where
\[
v\left( \begin{pmatrix} z & 0 \\ 0 & 1 \end{pmatrix} \right) =
\begin{cases}
\begin{pmatrix} z & 0 & 0 \\ 0 & \mathrm{Id}_{4-\ve} & 0 \\ 0 & 0 & z^\star \end{pmatrix} \in \G_n^{\ve} & \text{if } k=n+\ve-1, \\
\begin{pmatrix} z & 0 & 0 \\ 0 & \mathrm{Id}_{2-\ve} & 0 \\ 0 & 0 & z^\star \end{pmatrix} \in \G_n^{\ve} & \text{if } k=n+\ve,
\end{cases}
\]
and, in the case $\ve=0$, {\small
\setlength{\arraycolsep}{3pt}
\begin{equation*}
v\left( \begin{pmatrix} \mathrm{Id}_{k-1} & a \\ & 1 \end{pmatrix} \right) =
\begin{cases}
\begin{pmatrix} \mathrm{Id}_{n-2} & & a & & & \tfrac{1}{2}aa' \\ & 1 & & & & \\ & & 1 & & & a' \\ & & & 1 & & \\ & & & & 1 & \\ & & & & & \mathrm{Id}_{n-2} \end{pmatrix} \in \G_n^{\ve} & \text{if } k=n-1, \\[25pt]
\begin{pmatrix} \mathrm{Id}_{n-1} & a & & \tfrac{1}{2}aa' \\ & 1 & & a' \\ & & 1 & \\ & & & \mathrm{Id}_{n-1} \end{pmatrix} \in \G_n^{\ve} & \text{if } k=n.
\end{cases}
\end{equation*}
}

In the case $\ve=1$, {\small
\setlength{\arraycolsep}{3pt}
\begin{equation*}
v\left( \begin{pmatrix} \mathrm{Id}_{k-1} & a \\ & 1 \end{pmatrix} \right) =
\begin{cases}
\begin{pmatrix} \mathrm{Id}_{n-1} & & a & & \tfrac{1}{2}aa' \\ & 1 & & & \\ & & 1 & & a' \\ & & & 1 & \\ & & & & \mathrm{Id}_{n-1} \end{pmatrix} \in \G_n^{\ve} & \text{if } k=n, \\[20pt]
\begin{pmatrix} \mathrm{Id}_{n} & a & \tfrac{1}{2}aa' \\ & 1 & a' \\ & & \mathrm{Id}_{n} \end{pmatrix} \in \G_n^{\ve} & \text{if } k=n+1.
\end{cases}
\end{equation*}
}

Here $a'$ is the row vector determined by the form, namely
$a'=-\frac{1}{2\lambda_{\ve}}\,a^{\T}\,\wt{w}_{k-1}$, and the upper right block
$\tfrac{1}{2}aa'$ is the quadratic term forced by
$(e,e)_{V^{\ve}}=2\lambda_{\ve} \ne 0$.

For all $z\in Z_k$, the characters satisfy
$\mu_k'(v'(z))=\mu_{k,\ve}(v(z))$. By construction,
$v(t)\mathbf e=\mathbf e t$ for each of the two factors defining $v$,
hence for every $t\in Z_k$. Equations \eqref{eqwoa} and \eqref{eqwz} give
\[
\big(\omega_{\psi,V,W_k}(g, v'(t))\phi\big)(e_1, \dots, e_{k-1}, e) = \big(\omega_{\psi,V,W_k}(v(t)^{-1}g, \one)\phi\big)(e_1, \dots, e_{k-1}, e).
\]

For $\wt{\varphi} \in \mc{A}(\G_n^{\ve})$ and $\TT \in \mf{T}$, we define the period
integral over the stabilizer:
\[
\wt{\varphi}^{\R_{k}^{\ve},\TT}(g) \coloneqq \int_{[\R_{k}^{\ve}]} \wt{\varphi}(rg) \mathrm{sgn}_{\TT}(rg) \, dr, \quad g \in \G_n^{\ve}(\A).
\]

The subgroup $\R_k^\ve$ is the kernel of the action of
$\wt\D_{n,k}^\ve$ on the frame $\mathbf e$, whose image is $Z_k$.
The map $v$ gives representatives for this quotient. Conjugation by
$v(z)$ preserves Haar measure on $\R_k^\ve$, since $v(z)$ normalizes
$\R_k^\ve$ and its adjoint action is unipotent. The change of variables
$g\mapsto v(z)g$ on $\R_k^\ve(\A)\bs\G_n^\ve(\A)$ therefore gives
\begin{align*}
W_\psi^{\lambda_\ve}(f)
&=\int_{\R_k^\ve(\A)\bs\G_n^\ve(\A)}
   \bigl(\omega_{\psi,V,W_k}(g,\one)\phi\bigr)(\mathbf e)
   \int_{[Z_k]}\mu_{k,\ve}^{-1}(v(z))
       \wt\varphi^{\R_k^\ve,\TT}(v(z)g)\,dz\,dg\\
&=c_{k,\ve}\int_{\R_k^\ve(\A)\bs\G_n^\ve(\A)}
   \bigl(\omega_{\psi,V,W_k}(g,\one)\phi\bigr)(\mathbf e)
   \mathrm{sgn}_\TT(g)\,
   \mc B_{k,\psi}^{\ve,\TT}(\mf R(g)\wt\varphi)\,dg .
\end{align*}
In the second equality, $\mathrm{sgn}_\TT(rv(z)g)=
\mathrm{sgn}_\TT(r)\mathrm{sgn}_\TT(g)$, since $v(z)$ is unipotent.
The integration over $[Z_k]$ and $[\R_k^\ve]$ combines into the
Bessel period, with the following measure factor. When $V_{n,k}^\ve\ne0$,
the component integral over $C=\mu_2(F)\bs\mu_2(\A)$ in
$[\R_k^\ve]$ has volume $\operatorname{vol}(C)=1/2$, whereas
$P_\TT$ uses the probability measure on $\mu_2(\A)$. Thus
$c_{k,\ve}=\operatorname{vol}(C)$ in this case. When $V_{n,k}^\ve=0$,
there is no component integral and $c_{k,\ve}=1$.

All the interchanges above are justified by the standard estimates for theta
unfolding: $[Z_k]$ is compact, the theta kernel has moderate growth, and
$\wt{\varphi}$ is rapidly decreasing, so that in particular the period
$\wt{\varphi}^{\R_{k}^{\ve},\TT}$ converges absolutely.

Consequently, the nonvanishing of the Whittaker period
$W_{\psi}^{\lambda_{\ve}}(f) \neq 0$ implies that the Bessel period
$\mc{B}_{k,\psi}^{\ve,\TT}$ is nontrivial on $\wt{\pi}$.

Conversely, suppose that $\mc{B}_{k,\psi}^{\ve,\TT}$ is nonzero
on $\wt{\pi}$. Since
\[
\Theta_{\psi,V,W_k}^{\TT}(\wt{\pi})=\Theta_{\psi,V,W_k}(\wt{\pi} \otimes \mathrm{sgn}_{\TT})
\quad \text{and} \quad
\mc{B}_{k,\psi}^{\ve,\TT}(\wt{\varphi})=\mc{B}_{k,\psi}^{\ve,\emptyset}(\mathrm{sgn}_{\TT} \cdot \wt{\varphi}) \quad (\wt{\varphi} \in \wt{\pi}),
\]
we may replace $\wt{\pi}$ by $\wt{\pi} \otimes \mathrm{sgn}_{\TT}$ and assume that
$\TT=\emptyset$; we then suppress $\TT$ from the notation and write
$\mc{B}_{k,\psi_v}^{\ve} \coloneqq \mc{B}_{k,\psi_v}^{\ve,+}$.

Set $\mathbf{e}_0 \coloneqq (e_1,\dots,e_{k-1},e) \in (V \otimes Y_k^*)(F)$ and choose
a pure tensor $\wt{\varphi}'=\otimes_v \wt{\varphi}'_v \in \wt{\pi}$ with
$\mc{B}_{k,\psi}^{\ve}(\wt{\varphi}') \ne 0$. By Section~\ref{sec:bp}, there is a
nonzero local Bessel functional at each place. By the uniqueness of local Bessel
models (cf. \cite[Corollary~15.3]{GGP12}, \cite[Theorem~A]{JSZ10}) we may choose local
Bessel model functions $\Lambda_v \coloneqq \mc{B}_{k,\psi_v}^{\ve}(\wt{\varphi}'_v)$
such that
\begin{equation}\label{eqbf}
\mc{B}_{k,\psi}^{\ve}(\mf{R}(g)\wt{\varphi}')=\prod_v \Lambda_v(g_v), \qquad g=(g_v)_v \in \G_n^{\ve}(\A),
\end{equation}
normalized so that $\Lambda_v(\one)=1$, and hence $\Lambda_v \equiv 1$ on
$\G_n^{\ve}(\OO_v)$, for almost all $v$. Evaluating \eqref{eqbf} at $g=\one$ gives
$\prod_v\Lambda_v(\one)=\mc{B}_{k,\psi}^{\ve}(\wt{\varphi}') \ne 0$, so
$\Lambda_v(\one) \ne 0$ for every $v$. Furthermore, the functional
$\mc{B}_{k,\psi}^{\ve}$ is invariant under right translation by $\R_k^{\ve}(\A)$,
since $\R_k^{\ve} \subset \wt{\D}_{n,k}^{\ve}$ and $\mu_{k,\ve}$ is trivial on it.
Applying \eqref{eqbf} to $g$ and to $rg$, where $r \in \R_k^{\ve}(F_{v_0})$ is
regarded as an adelic element trivial away from a single place $v_0$, and taking $g$
trivial away from $v_0$ as well, we may cancel the nonzero factor
$\prod_{v \ne v_0}\Lambda_v(\one)$ and conclude that $\Lambda_{v_0}$ is left
$\R_k^{\ve}(F_{v_0})$-invariant; as $v_0$ was arbitrary, each $\Lambda_v$ descends to
a continuous function on $\R_k^{\ve}(F_v) \bs \G_n^{\ve}(F_v)$.

As recalled at the beginning of this section, $\G_n^{\ve}(\A)$ acts on the model
$\mc{S}((V \otimes Y_k^*)(\A))$ of $\omega_{\psi,V,W_k}$ by
\[
\big(\omega_{\psi,V,W_k}(g,\one)\phi\big)(\mathbf{e}_{0})=\phi\big(g^{-1} \cdot \mathbf{e}_{0}\big),
\]
so that the Weil representation enters only through the values of $\phi$ on the
$\G_n^{\ve}(\A)$-orbit of $\mathbf{e}_{0}$.

The unfolded identity is
\[
W_{\psi}^{\lambda_{\ve}}\big(\theta_{\psi,V,W_k}(\phi,\wt{\varphi}')\big)
=c_{k,\ve}\int_{\R_k^{\ve}(\A) \bs \G_n^{\ve}(\A)}
 \phi\big(g^{-1} \cdot \mathbf{e}_{0}\big)\,\mc{B}_{k,\psi}^{\ve}\big(\mf{R}(g)\wt{\varphi}'\big)\,dg .
\]
For a pure tensor $\phi=\otimes_v \phi_v \in \mc{S}((V \otimes Y_k^*)(\A))$ whose
local orbit integrals
\[
\mc{I}_v(\phi_v)
\coloneqq
\int_{\R_k^{\ve}(F_v) \bs \G_n^{\ve}(F_v)}
\phi_v\big(g_v^{-1} \cdot \mathbf{e}_{0,v}\big) \, \Lambda_v(g_v) \, dg_v
\]
converge absolutely and are equal to $1$ for almost all $v$, this becomes
\[
W_{\psi}^{\lambda_{\ve}}\big(\theta_{\psi,V,W_k}(\phi,\wt{\varphi}')\big)=c_{k,\ve}\prod_v \mc{I}_v(\phi_v).
\]
The data chosen below have both properties.

Let $S$ be a finite set of places of $F$ containing all the archimedean ones, outside
of which all the data are unramified in the sense of Lemma~\ref{lem:oiO}. For
$v \notin S$ we take $\phi_{0,v}$ to be the characteristic function of the standard
$\OO_v$-lattice $L_v$ of $(V \otimes Y_k^*)(F_v)$; then $\mc{I}_v(\phi_{0,v})=1$ by
Lemma~\ref{lem:oiO}, so that the factors outside $S$ contribute $1$. For $v \in S$ we
apply Lemma~\ref{lem:tf}$(\mathrm{ii})$ with $\mc{X}=V(F_v)$, $m=k$ and
$\mathbf{x}_0=\mathbf{e}_{0,v}$. The tuple is linearly independent, its stabilizer
is $\R_k^\ve$, and $\Lambda_v(\one)\ne0$. The lemma gives a nonnegative Schwartz
function $\phi_{0,v}$ of compact support with $\mc I_v(\phi_{0,v})\ne0$.

Therefore, for the pure tensor $\phi_0=\bigotimes_v \phi_{0,v}$ and
$f=\theta_{\psi,V,W_k}(\phi_0,\wt{\varphi}')$, we obtain
\[
W_{\psi}^{\lambda_{\ve}}(f)=c_{k,\ve}\prod_{v \in S} \mc{I}_v(\phi_{0,v}) \ne 0,
\]
so that $\Theta^\infty_{\psi,V,W_k}(\wt{\pi})$, hence $\Theta_{\psi,V,W_k}(\wt{\pi})$
by Lemma~\ref{lem:kf}, is nonzero and $(\psi,\lambda_{\ve})$-generic.

\emph{The special orthogonal group.} The cancellation for dependent tuples and the
norm calculation also give (i) and (ii) for $\Hgp_n^\ve$. In the three cases with
$V_{n,k}^\ve\ne0$, the stabilizer contains $\e_k\in\R_k^\ve(F)$ of determinant $-1$.
The orbit is therefore a single $\Hgp_n^\ve(F)$-orbit. The unfolding and converse
apply with $\R_k^\ve\cap\Hgp_n^\ve$, using local Bessel uniqueness
\cite[Corollary~15.3]{GGP12}, \cite[Added in Proof]{JSZ10} and the special orthogonal
form of Lemma~\ref{lem:oiO}. In this unfolding the stabilizer
is connected, so the measure factor is $1$.

For $\ve=1$ and $k=n+1$, the stabilizer is unipotent and the orbit splits into two
$\Hgp_n^1(F)$-orbits. Lemma~\ref{lem:ost} expresses the lift from $\pi$ as the sum of
the lift spaces of its automorphic extensions to $\G_n^1$. By Lemma~\ref{lem:osg}, the
rank-$(n+1)$ Bessel period on each extension agrees under restriction with $W_\psi^1$
on $\pi$. The full orthogonal criterion then gives (iii).
\end{proof}
From Theorem~\ref{thm:bw}, we deduce the following two corollaries.

\begin{cor}\label{cor:bl}
Let $n \ge 2-\ve$ and let $\wt{\pi}$ (resp. $\pi$) be an irreducible cuspidal
representation of $\G_n^{\ve}(\A)$ (resp. $\Hgp_n^{\ve}(\A)$). Assume that
$\wt{\pi}_v$ (resp. $\pi_v$) is $\mu_{\ve,v}^{\pm}$-generic (resp.
$\mu_{\ve,v}$-generic) for some non-archimedean place $v$. Then for any
$\TT\in\mf T$, the Bessel period $\mc B_{n-1+\ve,\psi}^{\ve,\TT}$
is nonzero on $\wt\pi$ (resp. $\mc B_{n-1+\ve,\psi}^{\ve}$ is nonzero
on $\pi$) if and only if the global theta lift
$\Theta_{\psi,V,W_{n-1+\ve}}^{\TT}(\wt{\pi})$ (resp.
$\Theta_{\psi,V,W_{n-1+\ve}}(\pi)$) is nonzero, cuspidal, and
$(\psi,\lambda_{\ve})$-generic; in the case of $\wt{\pi}$ the lift is moreover
irreducible.
\end{cor}

\begin{cor}\label{cor:gl}
Let $n\ge2-\ve$ and $\TT\in\mf T$. Let $\wt\pi$ (resp. $\pi$) be an
irreducible cuspidal automorphic representation of $\G_n^\ve(\A)$
(resp. $\Hgp_n^\ve(\A)$) that is $\mu_\ve^\TT$-generic
(resp. $\mu_\ve$-generic). Then
$\Theta_{\psi,V,W_{n+\ve}}^{\TT}(\wt{\pi})$ (resp. $\Theta_{\psi,V,W_{n+\ve}}(\pi)$)
is nonzero and $(\psi,\lambda_{\ve})$-generic. Furthermore, if
$\Theta_{\psi,V,W_{n-1+\ve}}^{\TT}(\wt{\pi})$ (resp.
$\Theta_{\psi,V,W_{n-1+\ve}}(\pi)$) vanishes, then
$\Theta_{\psi,V,W_{n+\ve}}^{\TT}(\wt{\pi})$ (resp. $\Theta_{\psi,V,W_{n+\ve}}(\pi)$)
is cuspidal; in the case of $\wt{\pi}$ the lift is moreover irreducible.
\end{cor}

\begin{proof}[Proof of Corollaries~\ref{cor:bl} and~\ref{cor:gl}]
In both statements the nonvanishing and the $(\psi,\lambda_{\ve})$-genericity of the
lift are given by Theorem~\ref{thm:bw}, and only cuspidality and irreducibility
require comment. For the full orthogonal source $\G_n^{\ve}$, once the lift is known
to be cuspidal, it is irreducible by Lemma~\ref{lem:ti}, applied to
the full dual pair of type~\textup{I}.

For Corollary~\ref{cor:bl}, by the tower property it suffices to rule
out a nonzero lift at any rank $k_0<n-1+\ve$. Let $\varrho_v$ be the
local component of $\wt\pi\otimes\mathrm{sgn}_\TT$ or $\pi$ at the
place $v$ in the hypothesis. A nonzero global lift at rank $k_0$
would give a nonzero local big theta lift of $\varrho_v^\vee$ for
$\omega_{\psi_v,V_v,W_{k_0,v}}$. Indeed, partial evaluation of
the global integral on data away from $v$ gives a nonzero invariant
pairing of the local Weil representation with $\varrho_v$. Since
the source form is used without complex conjugation, this pairing
gives a map to $\varrho_v^\vee$.

The determinant twist is trivial on $\U_{n,n+\ve-1}^\ve(F_v)$
and can only interchange the two sign extensions in the full
orthogonal case. By unitarity, $\varrho_v^\vee$ is the complex conjugate
of $\varrho_v$, so the conjugate functional has character
$\mu_{\ve,v}^{-1}$ on the unipotent subgroup. In the full orthogonal
case it has the same sign as the functional on $\varrho_v$, since
the determinant character is real. By the local scaling identity in
Lemma~\ref{lem:psb}(i), we can write
\[
 \omega_{\psi_v,V_v,W_{k_0,v}}
 =\omega_{\psi_v^{-1},V_v^{[-1]},W_{k_0,v}}.
\]
The identity also holds at rank zero, where the Weil action of the
orthogonal group is trivial. In the rescaled hyperbolic basis, the
standard character for $\psi_v^{-1}$ is $\mu_{\ve,v}^{-1}$, and its
sign extensions use the same component representative, by
Lemma~\ref{lem:psb}(ii). Proposition~\ref{prop:tlv}, with $t=n+\ve$,
now gives the required local vanishing.

For Corollary~\ref{cor:gl}, when the lift with $k=n-1+\ve$ vanishes, Rallis' tower
property makes $n+\ve$ the first occurrence index, from which the cuspidality follows.

For the special orthogonal lifts these applications of the tower
property use Remark~\ref{rem:sot}.
\end{proof}

We record the irreducibility property used in the preceding corollaries.

\begin{lem}\label{lem:ti}
Let $(G,H)$ be a reductive dual pair of type~\textup{I} over $F$, and let $\varrho$ be
an irreducible cuspidal automorphic representation of $G(\A)$, genuine in the
metaplectic case. A nonzero square-integrable theta lift of $\varrho$ to $H(\A)$ is
irreducible. This applies in particular to a nonzero cuspidal lift.
\end{lem}

\begin{proof}
See \cite[Prop.~3.1]{Gan23}, whose proof applies to reductive dual pairs of
type~\textup{I}.
\end{proof}

The lemma applies to the lifts from the full orthogonal group $\Theta_{\psi,V,W_k}^{\TT}(\wt\pi)$.
For a cuspidal lift from $\Hgp_n^{\ve}$, we choose irreducible constituents in the
semisimple cuspidal spectrum, as in Theorem~\ref{thm:ggpSO}.

\section{\texorpdfstring{Bessel periods, standard $L$-functions, and first occurrence}{Bessel periods, standard L-functions, and first occurrence}}
\label{ch:blf}

\subsection{The main theorems}

In this section we relate the Bessel periods of the preceding section to completed
standard $L$-functions. Together with the vanishing and coefficient identities, the
resulting criteria give a description of first occurrence for globally generic
cuspidal representations. The main criteria are the following.

\begin{thm}\label{thm:bcO}
Let $n \ge 2-\ve$ and let $\wt{\pi}$ be an irreducible $\mu_{\ve}$-generic cuspidal
representation of $\G_n^{\ve}(\A)$. Let $S$ be a finite set of places of $F$
containing all archimedean places, such that for $v \notin S$ the residue
characteristic of $F_v$ is odd, $c, d \in \OO_v^{\times}$, and both $\wt{\pi}_v$ and
$\psi_{v}$ are unramified. Then the following conditions are equivalent:
\begin{enumerate}
    \item
    $\begin{cases}
    L(s,\wt{\pi}) \text{ has a pole at } s=1 & \text{if } \ve=0, \\
    L(s,\wt{\pi}) \text{ is holomorphic and nonzero at } s=1/2 & \text{if } \ve=1.
    \end{cases}$
    \item
    $\begin{cases}
    L^S(s,\wt{\pi}) \text{ has a pole at } s=1 & \text{if } \ve=0, \\
    L^S(s,\wt{\pi}) \text{ is holomorphic and nonzero at } s=1/2 & \text{if } \ve=1.
    \end{cases}$
    \item $\mc B_{n-1+\ve,\psi}^{\ve,\TT}$ is nonzero on
    $\wt\pi$ for some $\TT\in\mf T$.
    \item $\wt{\pi} \otimes \mathrm{sgn}_{\TT}$ has a nonzero and
    $(\psi,\lambda_{\ve})$-generic global theta lift to $\wt{\J}_{n-1+\ve}(\A)$ for
    some $\TT \in \mf{T}$.
    \item $\wt{\pi} \otimes \mathrm{sgn}_{\TT}$ has a nonzero global
    theta lift to $\wt{\J}_{n-1+\ve}(\A)$ for some $\TT \in \mf{T}$.
\end{enumerate}
\end{thm}

\begin{thm}\label{thm:bcSO}
Let $n \ge 2-\ve$ and let $\pi$ be an irreducible $\mu_{\ve}$-generic cuspidal
representation of $\Hgp_n^{\ve}(\A)$. Let $S$ be a finite set of places of $F$
containing all archimedean places, such that for $v \notin S$ the residue
characteristic of $F_v$ is odd, $c, d \in \OO_v^{\times}$, and both $\pi_v$ and
$\psi_v$ are unramified. Then the following conditions are equivalent:
\begin{enumerate}
    \item
    $\begin{cases}
    L(s,\pi) \text{ has a pole at } s=1 & \text{if } \ve=0, \\
    L(s,\pi) \text{ is holomorphic and nonzero at } s=1/2 & \text{if } \ve=1.
    \end{cases}$
    \item
    $\begin{cases}
    L^S(s,\pi) \text{ has a pole at } s=1 & \text{if } \ve=0, \\
    L^S(s,\pi) \text{ is holomorphic and nonzero at } s=1/2 & \text{if } \ve=1.
    \end{cases}$
    \item $\mc{B}_{n-1+\ve,\psi}^{\ve}$ is nontrivial on $\pi$.
    \item $\pi$ has a nonzero and $(\psi,\lambda_{\ve})$-generic
    global theta lift to $\wt{\J}_{n-1+\ve}(\A)$.
    \item $\pi$ has a nonzero global theta lift to
    $\wt{\J}_{n-1+\ve}(\A)$.
\end{enumerate}
\end{thm}

Enlarging $S$ by finitely many places does not affect condition $(\mathrm{ii})$ in
Theorems~\ref{thm:bcO} and~\ref{thm:bcSO}: for $v \notin S$ the component $\pi_v$ is
unramified and almost tempered with $s_1 < 1/2$ (Remark~\ref{rem:ram}), so that
$L(s,\pi_v)$ is holomorphic and nonzero at $s=1$ and at $s=\frac{1}{2}$.

\begin{rem}\label{rem:sg}
For $\ve=0$ and the split type $(1,1)$, \cite[Theorem~3.4]{GRS97} relates the partial
standard $L$-function pole to the Bessel period and obtains a generic cuspidal theta
lift. The coefficient calculation in \cite[\S3]{GRS97} gives the converse from a
generic lift. For strongly generic representations, see also the discussion following
\cite[Proposition~3.5]{GRS97}. In odd dimension \cite[Main Theorem]{Fu95} relates the
period and theta lift under strong genericity, and uses the full Euler product with
condition (19) for the central-value assertion. Passing to a partial central value
uses holomorphy and nonvanishing of the omitted factors at $s=1/2$, proved below for
the present generic data. By Remark~\ref{rem:rs}, every split type reduces to $(1,1)$.
Theorem~\ref{thm:bcSO} applies to both split and nonsplit quasi-split groups and
includes the completed criterion in condition~(i). Theorem~\ref{thm:bcO} treats the
full orthogonal groups. The implication (v) $\Rightarrow$ (i) and
Theorem~\ref{thm:fog} are related to the first-occurrence criteria in
\cite{GJS09,GJS11}.
\end{rem}

\begin{rem}\label{rem:rs}
The Rankin--Selberg theory of \cite{Kap15} is formulated for the quadratic type
$(d,c')$, where
\[
 c'=
 \begin{cases}
 -1/8 & \text{if } d\in F^{\times 2},\\
 1/(2d) & \text{otherwise}.
 \end{cases}
\]
As in Section~\ref{sec:orth}, multiplying the form of $V_n^0$ of type $(d,c)$ by
$c'/c$ and replacing each $e_i^*$ by $(c/c')e_i^*$ gives a space of type $(d,c')$.
This preserves the special orthogonal groups, the subgroups and characters defining
the Bessel periods (the two scaling factors cancel in $\mu_{k,0}$), the induced
representations $I(s)$, and the standard $L$-functions. Thus the results of
\cite{Kap15} apply to every quadratic type under their stated hypotheses, with the
corresponding Haar measures. At the unramified places of Proposition~\ref{prop:urz},
the ratio $c'/c$ is a unit, so the standard lattice and its stabilizer are preserved.

The archimedean continuation in \cite[Proposition~8.1]{Kap15} assumes that the even
orthogonal group is split. We treat the nonsplit archimedean case in
Section~\ref{sec:lnc}.
\end{rem}

\subsection{The global zeta integral}

Use the ordered bases from the proof of Theorem~\ref{thm:bw}. Put
$\G^\ve=\G_{n,n-1+\ve}^\ve$ and let $\Hgp^\ve$ be its special orthogonal subgroup,
embedded as in Section~\ref{sec:bp} by fixing the complementary vectors. The defining
spaces are
\[
 V_{n,n-1}^0=Fe_{n-1}\oplus Fe'\oplus Fe_{n-1}^*,\qquad
 V_{n,n}^1=Fe_n\oplus Fe_n^*.
\]
Their Gram matrices in these bases are
$\left(\begin{smallmatrix}0&0&1\\0&-2cd&0\\1&0&0\end{smallmatrix}\right)$ and
$\left(\begin{smallmatrix}0&1\\1&0\end{smallmatrix}\right)$. Thus $\Hgp^0$ and
$\Hgp^1$ are split $\SO_3$ and $\SO_2$.

Let $\B^{\ve} = \T^{\ve}\N^{\ve}$ be the standard Borel subgroup of $\Hgp^{\ve}$,
where $\T^{\ve}$ is the split maximal torus and $\N^{\ve}$ is the unipotent radical.
(Note that when $\ve=1$, we simply have $\Hgp^{1} = \B^{1} = \T^{1}$ and $\N^{1}$ is
trivial.) Since $\T^{\ve} \simeq \mathbb{G}_m$, we write
$t = t(a) = \mathrm{diag}(a, 1,  a^{-1}) \in \T^{0}(F)$ (resp.
$t = t(a) = \mathrm{diag}(a,a^{-1}) \in \T^{1}(F)$) for $a \in F^{\times}$ in the case
$\ve=0$ (resp. $\ve=1$).

Extend $|\cdot|^s$ to $\B^\ve$ by $|\cdot|^s(t(a)n)=|a|^s$, and put
$I(s)=\Ind_{\B^\ve}^{\Hgp^\ve}(|\cdot|^{s-1/2})$. Let $\K_{\ve,v}$ be the standard
maximal compact subgroup of $\Hgp^\ve(F_v)$ inside $\K_{n,v}^{\ve}$, special at finite
places, and set $\K_{\ve}=\prod_v\K_{\ve,v}$. A family $f_{s,v}\in I(s)(F_v)$ is
called \textit{holomorphic} if the restriction $f_{s,v}|_{\K_{\ve,v}}$ depends
holomorphically on $s$. At archimedean places this is understood in the usual
Fr\'echet topology of $C^\infty(\K_{\ve,v})$. At finite places the restrictions are
required to be right invariant under a common open subgroup of $\K_{\ve,v}$ and to
depend pointwise holomorphically on $s$.

The Eisenstein series attached to a smooth holomorphic section
$f_s \in I(s)(\A) = \Ind_{\B^{\ve}(\A)}^{\Hgp^{\ve}(\A)}(|\cdot|^{s-1/2})$ is defined
by
\[
E(f_s, g) \coloneqq \sum_{\gamma \in \B^{\ve}(F) \bs \Hgp^{\ve}(F)} f_s(\gamma g), \quad \text{for } g \in \Hgp^{\ve}(\A).
\]
For $\ve=0$ the series converges absolutely for $\Re s\gg0$ and admits meromorphic
continuation to $\CC$ by the theory of Eisenstein series. For $\ve=1$ it is simply
$f_s(g)$.

For a cusp form $\varphi \in \mc{A}_{\mathrm{cusp}}(\Hgp_n^{\ve})$, write
\[
\varphi^{\psi}(h) \coloneqq \int_{[\U_{n,n-2+\ve}^{\ve}]} \varphi(uh) \mu_{n-1+\ve,\ve}^{-1}(u) \, du, \quad h \in \Hgp_n^{\ve}(\A),
\]
which is the inner integral of the Bessel period $\mc{B}_{n-1+\ve,\psi}^{\ve}$ of
Section~\ref{ss:qsn}.

For an irreducible $\mu_\ve$-generic cuspidal representation $\pi$ of
$\Hgp_n^\ve(\A)$, define the global integral
\begin{equation}\label{eqbzi}
\I(\varphi, f_s) \coloneqq \int_{\Hgp^{\ve}(F) \bs \Hgp^{\ve}(\A)} \varphi^{\psi}(h)\cdot  E(f_s, h) \, dh, \quad \varphi \in \pi.
\end{equation}
By the rapid decay of the cusp form $\varphi$ and the locally uniform moderate growth
of the Eisenstein series after clearing its poles, the integral $\I(\varphi,f_s)$
converges absolutely away from the poles of $E(f_s,\cdot)$ and is meromorphic on
$\CC$.

Define the Weyl element $w_{\ve} \in M_{(2n+\ve)\times(2n+\ve)}(F)$ by
\[
w_{\ve} = \begin{pmatrix}
 & 1 & & & \\
\mathrm{Id}_{n-2+\ve} & & & & \\
 & & \mathrm{Id}_{2-\ve} & & \\
 & & & & \mathrm{Id}_{n-2+\ve} \\
 & & & 1 &
\end{pmatrix}.
\]
For $x \in \mathbb{G}_a^{n-2+\ve}$, define
\begin{equation}\label{equop}
\U_{\mathrm{op}}^{\ve}(x) = \begin{pmatrix}
1 & & & & \\
{}^t x & \mathrm{Id}_{n-2+\ve} & & & \\
& & \mathrm{Id}_{2-\ve} & & \\
& & & \mathrm{Id}_{n-2+\ve} & \\
& & & x' & 1
\end{pmatrix} \in \Hgp_n^{\ve},
\end{equation}
and let
$\U_{\mathrm{op}}^{\ve} \coloneqq \{ \U_{\mathrm{op}}^{\ve}(x) \mid x \in \mathbb{G}_a^{n-2+\ve} \}$.
For $W \in \mc{W}_{\psi}^{\ve}(\pi)$, where $\mc{W}_{\psi}^{\ve}(\pi)$ is the
Whittaker model of $\pi$, we define the corresponding zeta integral $Z(W, f_s)$ by
\begin{equation}\label{eqzg}
Z(W, f_s) \coloneqq \int_{\N^{\ve}(\A) \bs \Hgp^{\ve}(\A)} \int_{\U_{\mathrm{op}}^{\ve}(\A)} W(r w_{\ve} h) f_s(h) \, dr \, dh.
\end{equation}

The integrand in \eqref{eqzg} is well defined on $\N^\ve(\A)\bs\Hgp^\ve(\A)$. For
$\ve=1$ this is immediate, since $\N^1$ is trivial. For $\ve=0$, let
$r\in\U_{\mathrm{op}}^0(\A)$, $n\in\N^0(\A)$, and $a\in\A^\times$. Put
\[
 u=rw_0t(a)nt(a)^{-1}w_0^{-1}r^{-1}.
\]
Let $P$ be the parabolic subgroup of $\Hgp_n^0$ stabilizing $X_{n-1}$. The defining
matrices show that $\N^0\subset R_u(P)$, while $r,w_0,t(a)\in P$. Thus
$u\in R_u(P)(\A)\subset\U_{n,n-1}^0(\A)$, where $\U_{n,n-1}^0$ is the standard maximal
unipotent subgroup recalled in Section~\ref{sec:wd}. Moreover, $u$ fixes
$e_1,\ldots,e_{n-1}$ pointwise. Since $n,r,w_0,t(a)$ also fix $e$, so does $u$. Hence
$\mu_0(u)=1$ by \eqref{eqowc}. The Whittaker transformation property therefore gives
\[
 W(rw_\ve t(a)nh)=W(rw_\ve t(a)h)
 \qquad(r\in\U_{\mathrm{op}}^\ve(\A),\
        n\in\N^\ve(\A)).
\]
The same calculation holds over each $F_v$. Taking $a=1$ in this identity and using $f_s(nh)=f_s(h)$ proves the claimed
left $\N^\ve(\A)$-invariance.

We now unfold the global integral $\I(\varphi,f_s)$.
\begin{prop}[cf. {\cite{Gin90}, \cite[Prop.~3.3]{Kap15}}]\label{prop:unf}
Let $n \ge 2-\ve$ and let $\pi$ be an irreducible $\mu_{\ve}$-generic cuspidal
representation of $\Hgp_n^{\ve}(\A)$. For $\varphi \in \pi$, $s \in \CC$ with
$\mathrm{Re}(s) \gg 0$, and a smooth holomorphic section $f_s \in I(s)(\A)$, we have
the identity
\[
\I(\varphi, f_s) = Z(W_{\psi}^{\ve}(\varphi), f_s).
\]
\end{prop}

For $\ve=1$, this is \cite{No75,Gin90} (see also \cite[Section~5]{Fu95}). For $\ve=0$,
it is \cite[Proposition~3.3]{Kap15}, with the change of type in Remark~\ref{rem:rs}.
We carry out the unfolding with the Bessel data and measures fixed above; the
mirabolic calculation below identifies the resulting generic character with $\mu_0$.

\begin{proof}
For $\ve=1$, the identity is the unfolding on the torus
$\Hgp^1=\T^1$ cited above. We prove the even case. Unfold the
Eisenstein series for $\operatorname{Re}(s)\gg0$. The cusp form is left
$\Hgp_n^0(F)$-invariant, and
\[
\mu_{n-1,0}(\gamma u\gamma^{-1})=\mu_{n-1,0}(u),
\qquad \gamma\in\Hgp^0(F),\quad u\in\U_{n,n-2}^0(\A).
\]
Collapsing the integral over the quotient gives
\begin{align}\label{eqbcu}
\nonumber \I(\varphi, f_s) &= \int_{\B^{0}(F)\bs \Hgp^{0}(\A)} \varphi^{\psi}(h) f_s(h) \, dh \\
\nonumber &= \int_{\T^0(F)\N^0(\A)\bs \Hgp^0(\A)} \int_{[\N^0]} \varphi^{\psi}(nh) f_s(nh) \, dn \, dh \\
&= \int_{\T^0(F)\N^0(\A)\bs \Hgp^0(\A)} \left( \int_{[\N^0]} \varphi^{\psi}(nh) \, dn \right) f_s(h) \, dh.
\end{align}

Set
\begin{equation}\label{equzero}
\U_0 \coloneqq \left\{ u = \begin{pmatrix} \mathrm{Id}_{n-1} & & {}^t b & a \\ & 1 & & \\ & & 1 & b^{\star} \\ & & & \mathrm{Id}_{n-1} \end{pmatrix} \in \Hgp_n^{0} \;\middle|\; b \in \mathbb{G}_a^{n-1} \right\}.
\end{equation}
Thus $\U_0$ consists of the elements of $\U_{n,n-1}^{0}$ fixing $e_1, \dots, e_{n-1}$
and $e$, the remaining entries being subject to the conditions imposed by membership
in $\Hgp_n^{0}$. The row $b^{\star}$ is determined by $b$, and the
symmetric part of $a\wt w_{n-1}$ is determined by a quadratic expression
in $b$. Thus $\dim\U_0=\binom{n}{2}$, and $\mu_0$ is trivial on $\U_0$. For $h\in\Hgp_n^0(\A)$,
write the inner integral in \eqref{eqbcu} as
\[
I'(\varphi, h) \coloneqq \int_{[\N^0]} \varphi^{\psi}(nh) \, dn.
\]

Let $\Pgp_n$ be the mirabolic subgroup of $\GL_n$, given by
\[
\Pgp_n = \left\{ \begin{pmatrix} A & B \\ 0 & 1 \end{pmatrix} \in \GL_n \;\middle|\; A \in \GL_{n-1}, \ B \in  \mathbb{G}_a^{n-1} \right\}.
\]
Then $Z_n\subset\Pgp_n$. The stabilizer of $X_{n-1}$ and the coset $e+X_{n-1}$ in
$\Hgp_n^0$ acts on $X_{n-1}\oplus Fe$ with image $\Pgp_n$ and kernel $\U_0$. We use
the following representatives of the quotient:
\begin{equation}\label{eqmir}
\begin{pmatrix} A & B \\ 0 & 1 \end{pmatrix} \longmapsto
\begin{pmatrix}
A & B & & * \\
& 1 & & B' \\
& & 1 & \\
& & & A^{\star} \end{pmatrix} \in \Hgp_n^{0}.
\end{equation}
Here $B'=-\frac{1}{2c}\,B^{\T}\wt{w}_{n-1}A^{\star}$ and the upper right block is
$\frac12 BB'$. For $h\in\Hgp_n^0(\A)$ and $p\in\Pgp_n(\A)$, put
\[
 \wt{\varphi}_h(p)=\int_{[\U_0]}\varphi(u\widehat p h)\,du,
 \qquad \widehat p\text{ a lift of }p .
\]
Right invariance of the quotient measure makes the integral independent of the lift.
By automorphy $\wt\varphi_h$ is a smooth function on
$\Pgp_n(F)\bs\Pgp_n(\A)$.

The character $\mu_0$ is trivial on $\U_0$ and descends to the standard generic
character $\bar\mu_0(z)=\psi\bigl(\sum_{i=1}^{n-1}z_{i,i+1}\bigr)$ on $Z_n$. Thus
\[
 \int_{[Z_n]}\wt{\varphi}_h(z)\bar\mu_0(z)^{-1}\,dz
 =W_\psi^0(\varphi)(h).
\]
Expand along the last column of $\Pgp_n$ and then along the
successive smaller mirabolic subgroups (cf.~\cite[(1.0.1)]{Ge-P87}).
At each step the term with trivial character contains the constant
term of $\varphi$ along the radical of the parabolic stabilizing the
corresponding $X_j$. The characters selected in the preceding steps
are trivial on this radical, so that term vanishes by cuspidality.
Evaluating the expansion at the identity gives
\begin{equation}\label{eqmwh}
\wt{\varphi}_h(\mathrm{Id}_n) = \int_{[\U_0]} \varphi(uh) \, du = \sum_{\gamma \in Z_{n-1}(F) \bs \GL_{n-1}(F)} W_{\psi}^{0}(\varphi)\left( \begin{pmatrix} \gamma & & \\ & \mathrm{Id}_2 & \\ & & \gamma^{\star} \end{pmatrix} h \right).
\end{equation}

When $n=2$, $\U_{2,0}^0$ is trivial, $\N^0=\U_0$ and $w_0=\one$.
Thus \eqref{eqmwh} gives
$I'(\varphi,h)=\sum_{\alpha\in F^\times}W_\psi^0(\varphi)(t(\alpha)h)$.
Substituting into \eqref{eqbcu} unfolds the $\T^0(F)$-quotient
and gives \eqref{eqzg}, with $\U_{\mathrm{op}}^0$ trivial.

For $n\ge3$, define the subgroup
\[
\U' \coloneqq \left\{ u = \begin{pmatrix} z & x & a \\ & \mathrm{Id}_2 & x' \\ & & z^{\star} \end{pmatrix} \in \Hgp_n^0 \;\middle|\; z \in Z_{n-1}, \ x \in M_{(n-1)\times2}, \ x_{n-1,1}=0 \right\},
\]
and assign it the character $\mu_{\U'}$ defined by
\[
\mu_{\U'}(u) \coloneqq \psi\left( \sum_{i=1}^{n-3} z_{i,i+1} + x_{n-2,1} \right).
\]
By decomposing $\U'$ along its normal subgroup $\U_0$, we can write
\begingroup
\setlength{\arraycolsep}{3pt}
\begin{align*}
I'(\varphi, h) &= \int_{[\U']} \varphi(uh) \mu_{\U'}(u)^{-1} \, du \\
&= \int_{[Z_{n-2}]} \int_{[\mathbb{G}_a^{n-2}]} \int_{[\mathbb{G}_a^{n-2}]} \int_{[\U_0]}
\varphi\Bigg( u
\begin{pmatrix}
z & {}^ty & {}^tx & 0 & * & * \\
 & 1 & 0 & 0 & * & * \\
 & & 1 & 0 & 0 & x' \\
 & & & 1 & 0 & 0 \\
 & & & & 1 & y' \\
 & & & & & z^{\star}
\end{pmatrix} h \Bigg) \\
&\qquad \times \psi\left(\sum_{i=1}^{n-3} z_{i,i+1} + x_{n-2}\right)^{-1} \, du \, dx \, dy \, dz.
\end{align*}
Here the entries denoted $*$ are those determined by $z,x,y$ and the form. Using the
left $\Hgp_n^0(F)$-invariance of $\varphi$, we rewrite the integral as
\begin{align*}
I'(\varphi,h) &= \int_{[Z_{n-2}]} \int_{[\mathbb{G}_a^{n-2}]} \int_{[\mathbb{G}_a^{n-2}]} \int_{[\U_0]} \\
&\qquad \varphi\Bigg( u
\begin{pmatrix}
1 & 0 & 0 & 0 & * & * \\
{}^ty & z & {}^tx & 0 & * & * \\
 & & 1 & 0 & x' & 0 \\
 & & & 1 & 0 & 0 \\
 & & & & z^{\star} & 0 \\
 & & & & y' & 1
\end{pmatrix} w_0 h \Bigg) \psi\left(\sum_{i=1}^{n-3} z_{i,i+1} + x_{n-2}\right)^{-1} \, du \, dx \, dy \, dz,
\end{align*}
\endgroup
Since $w_0\in\Hgp_n^0(F)$, we have $\varphi(w_0g)=\varphi(g)$. The element
$w_0$ preserves $X_{n-1}$ and fixes $e$, so it normalizes the pointwise stabilizer
$\U_0$ of $X_{n-1}\oplus Fe$. The change of variables $u\mt w_0^{-1}uw_0$
preserves the adelic Haar measure by the product formula.

Substituting \eqref{eqmwh} back into $I'(\varphi, h)$, we obtain
\begingroup
\setlength{\arraycolsep}{2.5pt}
\begin{align*}
&I'(\varphi, h)\\ &= \sum_{\gamma \in Z_{n-1}(F) \bs \GL_{n-1}(F)}  \int_{[\mathbb{G}_a^{n-2}]} \int_{[Z_{n-2}]} \int_{[\mathbb{G}_a^{n-2}]} W_{\psi}^{0}(\varphi) \Bigg( \begin{pmatrix} \gamma & & \\ & \mathrm{Id}_2 & \\ & & \gamma^{\star} \end{pmatrix} \\
&\quad \times \begin{pmatrix} 1 & 0 & 0 & 0 & * & * \\ {}^ty & z & {}^tx & 0 & * & * \\ & & 1 & 0 & x' & 0 \\ & & & 1 & 0 & 0 \\ & & & & z^{\star} & 0 \\ & & & & y' & 1 \end{pmatrix} w_0 h \Bigg)  \psi\left(\sum_{i=1}^{n-3} z_{i,i+1} + x_{n-2}\right)^{-1} \, dx \, dz \, dy.
\end{align*}
\endgroup

Integration over the compact quotients $[\mathbb{G}_a^{n-2}]$ and $[Z_{n-2}]$ retains
only terms with trivial character. The $e$-column of the matrix above is
$e\mt e+\sum_{i=1}^{n-2}x_ie_{i+1}$, so the character in the $x$-integral is
$\psi\big(\sum_{i=1}^{n-2}\gamma_{n-1,i+1}x_i-x_{n-2}\big)$. Thus the last row of
$\gamma$ must be $(*,0,\dots,0,1)$. Modulo $Z_{n-1}(F)$ we can then take its last
column to be ${}^t(0,\dots,0,1)$. Repeating the argument shows that only
the classes represented by
\[
 \begin{pmatrix}\alpha&0\\a&\mathrm{Id}_{n-2}\end{pmatrix},
 \qquad \alpha\in F^\times,\quad a\in F^{n-2},
\]
contribute to $I'(\varphi,h)$.

The sum over $a\in F^{n-2}$ unfolds $[\mathbb{G}_a^{n-2}]$ to $\A^{n-2}$. Put
\[
 D(\alpha)=\diag(\alpha,\mathrm{Id}_{2n-2},\alpha^{-1})
           =w_0t(\alpha)w_0^{-1}.
\]
Since $D(\alpha)$ normalizes $\U_{\mathrm{op}}^0$ and its adelic
Jacobian is $1$ for $\alpha\in F^\times$, we obtain
\[
 I'(\varphi,h)=\sum_{t\in\T^0(F)}\int_{\A^{n-2}}
 W_\psi^0(\varphi)(\U_{\mathrm{op}}^0(y)w_0th)\,dy.
\]

Substituting into \eqref{eqbcu} and unfolding the $\T^0(F)$-quotient gives
\[
\I(\varphi, f_s) = \int_{\N^{0}(\A) \bs \Hgp^{0}(\A)} \int_{\mathbb{G}_a^{n-2}(\A)} W_{\psi}^{0}(\varphi)\big( \U_{\mathrm{op}}^{0}(y) w_0 h \big) f_s(h) \, dy \, dh = Z(W_{\psi}^0(\varphi), f_s),
\]
as desired.
\end{proof}
For each place $v$ of $F$, let $W_v\in\mc W_{\psi_v}^\ve(\pi_v)$ and
$f_{s,v}\in I(s)(F_v)$. We define the local zeta integral by
\begin{equation}\label{eqzl}
 Z_v(W_v,f_{s,v})\coloneqq
 \int_{\N^\ve(F_v)\bs\Hgp^\ve(F_v)}
 \int_{\U_{\mathrm{op}}^\ve(F_v)}
 W_v(rw_\ve h)f_{s,v}(h)\,dr\,dh.
\end{equation}
The argument following \eqref{eqzg} gives the local identity
\[
 W_v(rw_\ve t(a)nh)=W_v(rw_\ve t(a)h).
\]
Taking $a=1$ and using $f_{s,v}(nh)=f_{s,v}(h)$ shows that the integrand in
\eqref{eqzl} is well defined on $\N^\ve(F_v)\bs\Hgp^\ve(F_v)$.

\subsection{The unramified computation}

The following coordinates will also be used at the archimedean places. At any place
$v$, put $q=n-2+\ve$ and $t'(a)=w_\ve t(a)w_\ve^{-1}=\diag(a,\mathrm{Id}_{2n+\ve-2},a^{-1})$ in the
decomposition $F_ve_1\oplus V'\oplus F_ve_1^*$. For $m\in\GL_{q+1}(F_v)$ write
$\widehat m=\diag(m,\mathrm{Id}_{2-\ve},m^\star)$, where $m^\star$ is the inverse
transpose relative to the form. Let $u_\ve(x)$ fix all basis vectors except $e,e_1^*$,
on which it acts by
\begin{equation}\label{equt}
 \begin{aligned}
 u_\ve(x)e &=e+xe_1,\\
 u_\ve(x)e_1^* &=e_1^*-\frac{x}{2\lambda_\ve}e
                         -\frac{x^2}{4\lambda_\ve}e_1.
 \end{aligned}
\end{equation}
Define additive subgroups of $\Hgp_n^\ve(F_v)$ by
\begin{equation}\label{eqxi}
 \xi_j(x)=
 \begin{cases}
  \widehat{\one+xE_{1,j+2}},&0\le j<q,\\
  u_\ve(x),&j=q.
 \end{cases}
\end{equation}
Write $r(y)=\widehat{\one+\sum_{i=1}^q y_iE_{i+1,1}}$ for the element of
$\U_{\mathrm{op}}^\ve(F_v)$ with coordinates $y$, and $r_j(u)$ for the element with
$u$ in position $j$ and zero elsewhere ($1\le j\le q$). Put $y_0=1$. If
$y_{j+1}=\cdots=y_q=0$, conjugation by $r(y)t'(a)$ takes $\xi_j(x)$ into the maximal
unipotent group. For $j<q$ the conjugate adds $ax(e_1+\sum_{i=1}^j y_i e_{i+1})$ to
$e_{j+2}$, and for $j=q$ it adds this vector to $e$. Thus \eqref{eqowc} gives, for
every $\mu_{\ve,v}$-Whittaker function $A$,
\begin{equation}\label{eqxic}
 A(r(y)t'(a)\xi_j(x))=\psi_v(axy_j)A(r(y)t'(a)).
\end{equation}
For $q=0$ this reads $A(t'(a)u_\ve(x))=\psi_v(ax)A(t'(a))$.

\begin{prop}[cf. {\cite[Section~3.2]{Kap15}}]\label{prop:urz}
Let $n\ge2-\ve$ and let $F_v$ be non-archimedean with odd residue cardinality $q_v$.
Assume that $c,d\in\OO_v^\times$ and that $\psi_v$ has conductor $\OO_v$. Let $\pi_v$ be
an unramified $\mu_{\ve,v}$-generic representation in $\Irr(\Hgp_n^\ve(F_v))$. Let
$W^0$ and $f_s^0$ be the spherical vectors in $\mc W_{\psi_v}^\ve(\pi_v)$ and
$I(s)(F_v)$ for $\K_{n,v}^{\ve}\cap\Hgp_n^\ve(F_v)$ and $\K_{\ve,v}$, respectively,
normalized by $W^0(\one)=f_s^0(\one)=1$. Then, for $\Re s\gg0$,
\[
 Z_v(W^0,f_s^0)=
 \begin{cases}
 L(s,\pi_v)\zeta_v(2s)^{-1},&\ve=0,\\
 L(s,\pi_v),&\ve=1,
 \end{cases}
 \qquad \zeta_v(s)=(1-q_v^{-s})^{-1}.
\]
\end{prop}

\begin{proof}
In the Iwasawa decomposition of \eqref{eqzl}, we have
\[
 f_s^0(t(a))=|a|_v^{s-\ve/2},
 \qquad \delta_{\B^{\ve}}(t(a))=|a|_v^{1-\ve}.
\]
The element $w_\ve$ and the compact subgroup of the smaller group lie in the chosen
maximal compact subgroup of the larger group. Substituting $x=ay$ in
$r(y)t'(a)=t'(a)r(ay)$ gives
\[
 Z_v(W^0,f_s^0)=\int_{F_v^\times}\int_{F_v^q}
 W^0(t'(a)r(x))\,|a|_v^{s-1+\ve/2-q}\,dx\,d^\times a .
\]
The measures give $\OO_v^q$ and $\OO_v^\times$ volume one.

Suppose $x_{j+1}=\cdots=x_q=0$, with $j\ge1$. For $b\in\OO_v$, the element $\xi_j(b)$
fixes $W^0$ on the right by \eqref{equt}--\eqref{eqxi}. Applying \eqref{eqxic} with
$y=x/a$ forces $\psi_v(bx_j)=1$ for all such $b$ wherever $W^0(t'(a)r(x))\ne0$. The
conductor hypothesis gives $x_j\in\OO_v$, and right translation by $r_j(-x_j)$ then
removes this coordinate. Descending from $j=q$ to $j=1$ confines $x$ to $\OO_v^q$,
where right translation by $r(x)^{-1}$ reduces the value to $W^0(t'(a))$. The $j=0$
relation in \eqref{eqxic} forces $a\in\OO_v$ on the support.

Put $m=\operatorname{ord}_v(a)\ge0$. Let $\rho_m$ denote the highest-weight
representation of weight $(m,0,\ldots,0)$ of $\Sp_{2n}(\CC)$ if $\ve=1$, of
$\SO_{2n}(\CC)$ in the split even case, and of $\Sp_{2n-2}(\CC)$ in the nonsplit even
case. Write $c_v$ for the standard Satake element $c_{\pi_v}$ in the first two cases
and for $c'_{\pi_v}$ of \eqref{eqsat} in the last case. The Casselman--Shalika formula
\cite[Theorem~5.4]{CS80} gives
\[
 W^0(t'(a))
   =\delta_{\B_{n-1+\ve}^{\ve}}^{1/2}(t'(a))\Tr\rho_m(c_v),
 \qquad
 \delta_{\B_{n-1+\ve}^{\ve}}^{1/2}(t'(a))
   =|a|_v^{q+1-\ve/2}.
\]
The integral is consequently $\sum_{m\ge0}\Tr\rho_m(c_v)q_v^{-ms}$. For $\ve=1$,
$\rho_m$ is the $m$-th symmetric power of the standard representation of
$\Sp_{2n}(\CC)$. Its generating series is $\det(1-q_v^{-s}c_v)^{-1}=L(s,\pi_v)$. For
$\ve=0$, it is $L(s,\pi_v)\zeta_v(2s)^{-1}$ by \cite[(3.22)]{Kap15}, with the change of
type in Remark~\ref{rem:rs}.
\end{proof}

\subsection{Local nonvanishing and convergence}\label{sec:lnc}

A local section $f_{s,v}\in I(s)(F_v)$ is \textit{standard} if it is
$\K_{\ve,v}$-finite and its restriction to $\K_{\ve,v}$ is independent of $s$.

To prove Proposition~\ref{prop:lnv} at archimedean places, we first establish some
analytic preliminaries. Fix an archimedean place $v$, suppress $v$ on $\psi$, and let
$\pi_v\in\Irr(\Hgp_n^\ve(F_v))$ be $\mu_{\ve,v}$-generic as in Section~\ref{ss:wp}.
Write $E=\mc W^\infty(\pi_v^\infty,\mu_{\ve,v})$ for its smooth Whittaker model with
its transported Fr\'echet topology, and let $\rho_v$ act by $(\rho_v(g)A)(h)=A(hg)$.
For $A\in E$ and $\Re z$ sufficiently large, define the linear functionals
$\ell_{j,z}$ ($0\le j\le q$) by
\begin{equation}\label{eqlj}
\begin{aligned}
 \ell_{0,z}(A)
 &=\int_{F_v^\times} A(t'(a))|a|^z\,d^\times a,\\
 \ell_{j,z}(A)
 &=\int_{F_v^\times}\int_{F_v^j}
   A\big(r(y_1,\ldots,y_j,0,\ldots,0)t'(a)\big)
   |a|^z\,dy\,d^\times a.
\end{aligned}
\end{equation}
Here $|\cdot|$ is the normalized local absolute value. We use the Fourier transform
$\widehat\phi(u)=\int_{F_v}\phi(x)\psi(ux)\,dx$. For $b=\xi_j$ or $r_j$ write
$\rho_b(\phi)A=\int_{F_v}\phi(u)\rho_v(b(u))A\,du$. These integrals converge in $E$
for $\phi\in\mc S(F_v)$ by moderate growth.

\begin{lem}[{cf.~\cite[\S2]{Dei02}, \cite[Theorem~A and \S5, Lemma~2]{Sou95}}]\label{lem:mj}
Suppose that $v$ is archimedean. For each $0\le j\le q$, the functionals $\ell_{j,z}$
of \eqref{eqlj} have the following properties.
\begin{enumerate}
\item \emph{Absolute convergence.} For $\Re z\gg0$, the defining integral
converges absolutely for every $A\in E$. On each compact subset of this half-plane,
the absolute integral is bounded by a continuous seminorm of $A$.

\item \emph{Meromorphic continuation.} The family $\ell_{j,z}$ continues
meromorphically to $\CC$ as continuous linear functionals on $E$. More precisely, for
every $z_0\in\CC$ there are a disc $D$ about $z_0$ and an integer $N_0\ge0$,
independent of $A\in E$, such that $(z-z_0)^{N_0}\ell_{j,z}(A)$ is holomorphic on $D$.
For every compact $D'\subset D$ there is a continuous seminorm $p_{D'}$ on $E$ with
\[
 \sup_{z\in D'}
 \big|(z-z_0)^{N_0}\ell_{j,z}(A)\big|
 \le p_{D'}(A),\qquad A\in E.
\]
In particular, every Laurent coefficient of $\ell_{j,z}$ at any $z_0\in\CC$ is a
continuous linear functional on $E$.
\end{enumerate}
Moreover, as spaces of scalar meromorphic functions,
\[
 \{z\mt\ell_{j,z}(A):A\in E\}
 =\{z\mt\ell_{0,z-j}(B):B\in E\}.
\]
\end{lem}

\begin{proof}
Our argument follows the method of Soudry~\cite{Sou95}, except that, instead of
deriving asymptotic expansions of Whittaker functions, we apply polynomial identities
in the universal enveloping algebra directly to their Mellin transforms. Put $t=|a|_v$
and $c_v=1/[F_v:\RR]$. Moderate growth gives $M_0\ge0$ and a continuous seminorm $p_0$
on $E$ such that
\[
 |A(t'(a))|\le
 \begin{cases}
 t^{-M_0}p_0(A),&0<t\le1,\\
 t^{M_0}p_0(A),&t\ge1.
 \end{cases}
\]
The same exponent applies to $d\rho_v(D)A$ for $D\in U(\mf g_\CC)$, with seminorm
$p_0\circ d\rho_v(D)$. To improve the bound at infinity, differentiate \eqref{eqxic}
with $j=0$ along $\xi_0(sh)$, $s\in\RR$. If $X_h$ is the tangent vector at $s=0$, then
\[
 (d\rho_v(X_h)^mA)(t'(a))
 =d\psi(ah)^m A(t'(a)),\quad
 d\psi(b)=\left.\frac{d}{ds}\right|_{s=0}\psi(sb).
\]
Taking $h=1$ over $\RR$ and $h\in\{1,i\}$ over $\CC$ gives
$\max_h|d\psi(ah)|\gg t^{c_v}$. Hence, for every $m\ge0$, a continuous seminorm $p_m$
satisfies
\begin{equation}\label{eqwrd}
 |A(t'(a))|\le t^{M_0-mc_v}p_m(A),\qquad t\ge1.
\end{equation}
Since $d^\times a$ is a constant multiple of $d\epsilon\,dt/t$, where
$\epsilon=a/t^{c_v}$ has usual modulus one, the absolute integral for $j=0$ is bounded
by
\[
 C\left(p_0(A)\int_0^1t^{\sigma-M_0}\frac{dt}{t}
 +p_m(A)\int_1^\infty t^{\sigma+M_0-mc_v}\frac{dt}{t}\right),
 \qquad \sigma=\Re z.
\]
The first integral converges for $\sigma>M_0$. For any compact interval
$[\sigma_1,\sigma_2]\subset(M_0,\infty)$, choose $m$ with $mc_v>\sigma_2+M_0$; both
integrals are then uniformly bounded there by continuous seminorms. This proves (i)
for $j=0$.

We prove (i) for $1\le j\le q$ by induction, with the stronger claim that the absolute
integral is bounded by a continuous seminorm, locally uniformly for $\sigma>M_0+j$.
The case $j=0$ was established above. For $\phi\in\mc S(F_v)$, equation \eqref{eqxic}
gives
\begin{equation}\label{eqxip}
 (\rho_{\xi_j}(\phi)A)(r(y)t'(a))
 =\widehat\phi(ay_j)A(r(y)t'(a)).
\end{equation}
Put $y'=(y_1,\ldots,y_{j-1},0,\ldots,0)$. Since $r(y)t'(a)=r(y')t'(a)r_j(ay_j)$, the
substitution $u=ay_j$, with $dy_j=|a|_v^{-1}du$, yields
\begin{equation}\label{eqmc}
 \ell_{j,z}\bigl(\rho_{\xi_j}(\phi)A\bigr)
 =\ell_{j-1,z-1}\bigl(\rho_{r_j}(\widehat\phi)A\bigr)
\end{equation}
whenever the integrals converge. For $0\le j\le q$, let $\ell_{j,z}^{\rm abs}(A)$
denote the integral of the absolute value of the integrand defining $\ell_{j,z}(A)$ in
\eqref{eqlj}:
\begin{equation}\label{eqlja}
 \ell_{j,z}^{\rm abs}(A)
 =\int_{F_v^\times}\int_{F_v^j}
 |A(r(y)t'(a))||a|_v^{\Re z}\,dy\,d^\times a,
\end{equation}
where $y=(y_1,\ldots,y_j,0,\ldots,0)$ and for $j=0$ the inner integral is omitted.
Taking absolute values in \eqref{eqxip}, substituting $u=ay_j$, and applying Tonelli's
theorem gives
\[
 \ell_{j,\sigma}^{\rm abs}\bigl(\rho_{\xi_j}(\phi)A\bigr)
 =\int_{F_v}|\widehat\phi(u)|\,
 \ell_{j-1,\sigma-1}^{\rm abs}\bigl(\rho_v(r_j(u))A\bigr)\,du.
\]
Since $\sigma-1>M_0+j-1$, the induction hypothesis bounds the second factor by
$q(\rho_v(r_j(u))A)$ for a continuous seminorm $q$ on $E$. As $r_j(u)$ and its inverse
have polynomial matrix entries in $u$, moderate growth gives
\[
 q(\rho_v(r_j(u))A)\ll(1+|u|)^N p(A)
\]
for some $N\ge0$ and continuous seminorm $p$ on $E$. The Schwartz decay of
$\widehat\phi$ makes the integral convergent. Since
$C_c^\infty(F_v)\subset\mc S(F_v)$, Dixmier--Malliavin factorization \cite{DM78} for
the smooth $\xi_j(F_v)$-action expresses every $A\in E$ as a finite sum of these
convolutions with Schwartz functions, proving absolute convergence. For fixed
$\sigma>M_0+j$, consider the restriction map
\[
 R_\sigma:E\longrightarrow
 L^1(F_v^j\times F_v^\times,
       |a|_v^\sigma\,dy\,d^\times a),\qquad
 R_\sigma(A)(y,a)=A(r(y)t'(a)).
\]
It is well-defined by absolute convergence. Suppose $A_n\to A$ in $E$ and
$R_\sigma(A_n)\to f$ in $L^1$. Continuity of point evaluations gives pointwise
convergence $R_\sigma(A_n)\to R_\sigma(A)$, while a subsequence converges to $f$
almost everywhere. Thus $f=R_\sigma(A)$ almost everywhere, hence as elements of $L^1$.
Consequently, the graph is closed. The closed graph theorem makes $R_\sigma$
continuous; hence $\ell_{j,\sigma}^{\rm abs}(A)=\|R_\sigma(A)\|_{L^1}$ is a continuous
seminorm. For $M_0+j<\sigma_1\le\sigma\le\sigma_2$, the inequality
$t^\sigma\le t^{\sigma_1}+t^{\sigma_2}$ gives
\[
 \ell_{j,\sigma}^{\rm abs}(A)
 \le \ell_{j,\sigma_1}^{\rm abs}(A)
     +\ell_{j,\sigma_2}^{\rm abs}(A).
\]
This proves the locally uniform seminorm estimate in (i).

For $0\le j\le q$ and $k\ge1$, put
\[
 \Omega_{j,k}=\{z:\Re z>M_0+j-kc_v\}.
\]
To prove (ii), we first establish holomorphy and locally uniform seminorm bounds for
the regularized periods $P_k(z-j)\ell_{j,z}(A)$, with polynomials $P_k$ constructed
below. We treat the case $j=0$ first and then extend the results to $1\le j\le q$ by
induction and the closed graph theorem.

\emph{The case $j=0$.} Let $P=LU$ be the parabolic stabilizing $F_ve_1$, with Levi
subgroup $L$, unipotent radical $U$, and Lie algebras $\mf l,\mf u$. Choose $H$ in the
split center of $\mf l$ by $\exp(xH)=t'(e^{-c_vx})$. Since $\Ad(t'(r))Y=rY$ for $r>0$
and $Y\in\mf u_\CC$, differentiating $\Ad(\exp(xH))Y=e^{-c_vx}Y$ at $x=0$ gives
$[H,Y]=-c_vY$. Let $\mc D=U(\mf g_\CC)$ and $I_\chi=\mc D\ker\chi$, where
$\chi:\mc Z(\mc D)\to\CC$ is the infinitesimal character of $E$.

Here $r_P$ denotes the unshifted parabolic Harish--Chandra projection associated with
the PBW ordering $\mf u_\CC,\mf l_\CC,\mf u_\CC^{-}$, where $\mf u_\CC^{-}$ is the
opposite nilradical. Since central elements have weight zero under
$\operatorname{ad}(H)$, every non-Levi PBW monomial occurring in a central element has
a factor from $\mf u_\CC$ on the left. Thus
\[
 Z-r_P(Z)\in\mf u_\CC\mc D
 \qquad (Z\in\mc Z(\mc D)).
\]
Since the center of $U(\mf l_\CC)$ is finite over $r_P(\mc Z(\mc D))$
\cite[\S12.4.5]{Wal92}, $H$ satisfies a monic polynomial relation
\[
 H^d+\sum_{i=0}^{d-1}r_P(Z_i)H^i=0,
 \qquad Z_i\in\mc Z(\mc D).
\]
Since $Z_i-r_P(Z_i)\in\mf u_\CC\mc D$ and $Z_i-\chi(Z_i)\in I_\chi$, the monic scalar
polynomial $p(T)=T^d+\sum_{i=0}^{d-1}\chi(Z_i)T^i$ satisfies
\[
 p(H)\in\mf u_\CC\mc D+I_\chi
 \qquad\text{(cf.~\cite[\S4, Theorem~2, (4.9)]{Sou95}).}
\]

Since $[H,Y]=HY-YH=-c_vY$ for $Y\in\mf u_\CC$, we have
\[
 (H+bc_v)Y=Y(H+(b-1)c_v)\qquad (b\geq 1).
\]
Applying this identity repeatedly, we obtain
\[
 p(H+bc_v)Y_1\cdots Y_b=Y_1\cdots Y_bp(H)
 \qquad (Y_i\in\mf u_\CC,\ b\geq 1).
\]
Inductively, multiplying an element of $\mf u_\CC^{\,k}\mc D+I_\chi$
on the left by $p(H+kc_v)$ puts it in
$\mf u_\CC^{\,k+1}\mc D+I_\chi$, since $I_\chi$ is two-sided. Hence
\[
 P_k(H) \coloneqq \prod_{b=0}^{k-1}p(H+bc_v)
 \in\mf u_\CC^{\,k}\mc D+I_\chi.
\]
Since $I_\chi$ annihilates $E$, there are finitely many $Y_{i,j}\in\mf u_\CC$ and
$D_i\in\mc D$ such that
\[
 d\rho_v(P_k(H))A
 =\sum_i d\rho_v(Y_{i,1}\cdots Y_{i,k})d\rho_v(D_i)A.
\]

To estimate these terms, for $g=t'(a)$ and $Y\in\mf u_\CC$, Whittaker equivariance
yields
\[
 (d\rho_v(Y)B)(g)
 =t^{c_v}d\mu_{\ve,v}\bigl(\Ad(t'(\epsilon))Y\bigr)B(g).
\]
The factor involving $\epsilon$ is bounded on the compact unit circle. Applying this
$k$ times and using the moderate growth bound for $d\rho_v(D_i)A$ gives, for
$0<t\le1$,
\[
 |(d\rho_v(P_k(H))A)(t'(a))|
 \le t^{kc_v-M_0}p'_k(A),\qquad
 p'_k(A) \coloneqq \sum_i C_i p_0(d\rho_v(D_i)A),
\]
where the $C_i$ are positive constants independent of $a$ and $A$. The seminorm $p'_k$
is continuous on $E$, since each $d\rho_v(D_i)$ is a continuous linear operator on
$E$. On the other hand, in the original convergence half-plane, the change of
variables $a\mt ae^{-c_vx}$ and $|e^{-c_vx}|_v=e^{-x}$ show that
\[
 \ell_{0,z}(\rho_v(\exp(xH))A)=e^{zx}\ell_{0,z}(A).
\]
Differentiating in $x$ and applying the polynomial $P_k$ therefore gives
\[
 P_k(z)\ell_{0,z}(A)
 =\ell_{0,z}\bigl(d\rho_v(P_k(H))A\bigr).
\]
By the small-$t$ estimate, the integral on the right is holomorphic for
$\Re z>M_0-kc_v$; at infinity it converges locally uniformly in $z$ by \eqref{eqwrd}
applied to $d\rho_v(P_k(H))A\in E$. Thus division by $P_k(z)$ continues
$\ell_{0,z}(A)$ meromorphically to this larger half-plane. The continuations agree on
overlaps, and letting $k\to\infty$ gives meromorphic continuation to $\CC$ for $j=0$,
with $P_k(z)\ell_{0,z}(A)$ holomorphic on $\Omega_{0,k}$. Combining the small-$t$
estimate with \eqref{eqwrd}, we see that for every compact subset
$K\subset\Omega_{0,k}$ there exists a continuous seminorm $p_K$ on $E$ such that
\[
 \sup_{z\in K}|P_k(z)\ell_{0,z}(A)|
 \le p_K(A),\qquad A\in E.
\]

\emph{Extension to $1\le j\le q$.} We first prove meromorphic continuation and the
equality of period spaces by induction on $j$, the case $j=0$ having been established
above. Suppose $1\le j\le q$. By the Dixmier--Malliavin factorization on $\xi_j(F_v)$,
write
\[
 A=\sum_i\rho_{\xi_j}(\phi_i)A_i,
 \qquad \phi_i\in\mc S(F_v),\quad A_i\in E.
\]
Equation \eqref{eqmc} then gives
\[
 \ell_{j,z}(A)=\sum_i\ell_{j-1,z-1}
       (\rho_{r_j}(\widehat\phi_i)A_i)
\]
in the original convergence half-plane. By the induction hypothesis, the right-hand
side admits a meromorphic continuation to $\CC$, and hence so does $\ell_{j,z}(A)$.
The identity theorem makes this continuation independent of the chosen factorization.
Conversely, factor $B\in E$ on $r_j(F_v)$ as $B=\sum_i\rho_{r_j}(\eta_i)B_i$ with
$\eta_i\in\mc S(F_v)$. Choose $\phi_i\in\mc S(F_v)$ such that $\widehat\phi_i=\eta_i$,
and put $A'=\sum_i\rho_{\xi_j}(\phi_i)B_i$. Then \eqref{eqmc} gives
$\ell_{j,z}(A')=\ell_{j-1,z-1}(B)$ as meromorphic functions. The two inclusions,
together with the induction hypothesis, prove the equality of spaces of meromorphic
functions in the statement.

We next establish the corresponding holomorphy and seminorm bounds for $1\le j\le q$.
For $k\ge1$ put
\[
 T_{j,k}(A)(z)=P_k(z-j)\ell_{j,z}(A).
\]
The period-space equality and the $j=0$ case show that $T_{j,k}$ is a well-defined
linear map $E\to\mc O(\Omega_{j,k})$, with the compact-open topology. To prove
continuity, suppose $A_m\to A$ in $E$ and $T_{j,k}(A_m)\to g$ in
$\mc O(\Omega_{j,k})$. In the original convergence half-plane $\Re z>M_0+j$, part (i)
gives $g(z)=T_{j,k}(A)(z)$. Both sides are holomorphic on $\Omega_{j,k}$, so the
identity theorem gives equality everywhere. Thus $T_{j,k}$ has closed graph and is
continuous by the closed graph theorem. Consequently, for every compact
$D'\subset\Omega_{j,k}$,
\[
 \sup_{z\in D'}|P_k(z-j)\ell_{j,z}(A)|\le p_{D'}(A)
\]
for a continuous seminorm $p_{D'}$ on $E$.

For every $0\le j\le q$ and $k\ge1$, the product $P_k(z-j)\ell_{j,z}(A)$ is
holomorphic on $\Omega_{j,k}$ and is bounded on its compact subsets by continuous
seminorms on $E$. Fix
$0\le j\le q$ and $z_0\in\CC$. Choose $k$ with $z_0\in\Omega_{j,k}$ and factor
\[
 P_k(z-j)=(z-z_0)^{N_0}u(z),
\]
where $u$ is holomorphic and nonvanishing on a sufficiently small disc
$D\subset\Omega_{j,k}$ about $z_0$. Then
\[
 (z-z_0)^{N_0}\ell_{j,z}(A)
 =\frac{P_k(z-j)\ell_{j,z}(A)}{u(z)}
\]
is holomorphic on $D$. For each compact $D'\subset D$, multiplying the seminorm bound
for the numerator by $\sup_{z\in D'}|u(z)|^{-1}$ gives the asserted seminorm estimate,
with $N_0$ independent of $A$. The linearity of $\ell_{j,z}$ in $A$ on the original
convergence half-plane extends meromorphically by the identity theorem. By uniqueness
of Laurent expansions, each Laurent coefficient is therefore linear in $A$. Cauchy's
integral formula on a fixed circle about $z_0$, together with the seminorm estimate
above, shows that each such coefficient is continuous on $E$.
\end{proof}

\begin{prop}\label{prop:lnv}
Let $n\ge 2-\ve$ and let $v$ be any place of $F$. Suppose that
$\pi_v\in\Irr(\Hgp_n^\ve(F_v))$ is $\mu_{\ve,v}$-generic.
\begin{enumerate}
\item For every $W_v\in\mc W_{\psi_v}^\ve(\pi_v)$ and every smooth holomorphic section
$f_{s,v}\in I(s)(F_v)$, the integral $Z_v(W_v,f_{s,v})$ converges absolutely for
$\Re s\gg0$ and continues meromorphically to $\CC$.
\item For every $s_0\in\CC$, there exist a Whittaker function
$W_v\in\mc W_{\psi_v}^{\ve}(\pi_v)$ and a standard section $f_{s,v}\in I(s)(F_v)$ such
that $Z_v(W_v,f_{s,v})$ is holomorphic and nonzero at $s=s_0$.
\end{enumerate}
\end{prop}

\begin{proof}
For (i), at finite places the assertion for standard sections follows from
\cite[Proposition~4.2 and the Proposition in \S4.3]{Sou93} for $\ve=1$ and
\cite[Proposition~5.14]{Kap15}, with Remark~\ref{rem:rs}, for $\ve=0$. Let
$K=\K_{\ve,v}$, $C=K\cap\B^\ve(F_v)$, and let $K_0$ be the common open subgroup of $K$
under which the restrictions of $f_{s,v}$ are right invariant. Since $C\bs K/K_0$ is
finite, the characteristic functions of its double cosets form a basis of
$C^\infty(C\bs K/K_0)$. By the Iwasawa decomposition, each basis function extends
uniquely to a section in $I(s)(F_v)$, which is standard since its restriction to $K$
is independent of $s$ and right $K_0$-invariant. The coefficients of $f_{s,v}|_K$ in
this basis are the values of $f_{s,v}$ at representatives of the double cosets and
hence are holomorphic in $s$. Thus every holomorphic section is a finite linear
combination of standard sections with holomorphic coefficients, and (i) follows at
finite places.

Now suppose that $v$ is archimedean and retain the notation of Lemma~\ref{lem:mj}.
Write $W=W_v$ and put $K=\K_{\ve,v}$, $C=K\cap\B^\ve(F_v)$, $X=C\bs K$, $z=s-1+\ve/2$,
and
\[
 F_W(z)=\ell_{q,z}(\rho_v(w_\ve)W).
\]
The Whittaker factor in the integral defining $F_{\rho_v(k)W}(z)$ is
$W(r(y)w_\ve t(a)k)$, since $t'(a)w_\ve=w_\ve t(a)$. Write $h_s=f_{s,v}|_K$, viewed
also as a function on $X$. We have $\delta_{\B^{\ve}}(t(a))=|a|_v^{1-\ve}$ and
$f_{s,v}(t(a)k)=|a|_v^{s-\ve/2}h_s(k)$. Recall that $\ell_{q,z}^{\rm abs}$ in
\eqref{eqlja} denotes the absolute integral defining $\ell_{q,z}$. By
Lemma~\ref{lem:mj}(i) and its proof, $\ell_{q,z}$ is continuous linear and
$\ell_{q,z}^{\rm abs}$ is a continuous seminorm on $E$ for $\Re z\gg0$. Consequently,
for $\Re s\gg0$, both maps
\[
 k\longmapsto F_{\rho_v(k)W}(z),\qquad
 k\longmapsto\ell_{q,z}^{\rm abs}(\rho_v(w_\ve k)W)
\]
are continuous on $K$. For $t(b)n\in C$ we have $|b|_v=1$. The local Whittaker
identity following \eqref{eqzl} and the substitution $a\mt ab$ show that both maps are
left $C$-invariant, so they descend to continuous functions on $X$. The $C$-invariance
of $k\mt F_{\rho_v(k)W}(z)$ extends meromorphically by Lemma~\ref{lem:mj}(ii). Let
$d\dot k$ be the pushforward of $dk$ to $X$, with measures compatible with the Iwasawa
decomposition. Since $|h_s|$ is also continuous and $X$ is compact, Iwasawa
decomposition and Tonelli's theorem give, for $\Re s\gg0$,
\[
 \begin{aligned}
 Z_v^{\rm abs}(W,f_{s,v})
 &=\int_K |h_s(k)|\ell_{q,z}^{\rm abs}(\rho_v(w_\ve k)W)\,dk\\
 &=\int_X |h_s(k)|\ell_{q,z}^{\rm abs}(\rho_v(w_\ve k)W)\,d\dot k
 <\infty,
 \end{aligned}
\]
where $Z_v^{\rm abs}(W,f_{s,v})$ denotes the integral of the absolute value of the
integrand defining $Z_v(W,f_{s,v})$. Thus the local zeta integral converges
absolutely.

For $h\in C^\infty(X)$, define
\[
 W_h=\int_K h(k)\rho_v(k)W\,dk\in E.
\]
The integral exists in $E$ by completeness. The averaging map $h\mt W_h$ is linear and
continuous from $C^\infty(X)$ to $E$, because for each continuous seminorm $p$ on $E$,
\[
 p(W_h)\le \|h\|_\infty\int_K p(\rho_v(k)W)\,dk.
\]
For $\Re s\gg0$, Fubini's theorem and the continuity and linearity of $W\mt F_W(z)$
give
\begin{equation}\label{eqaiw}
 \begin{aligned}
 Z_v(W,f_{s,v})&=\int_{\N^\ve(F_v)\bs\Hgp^\ve(F_v)}
                 \int_{F_v^q} W(r(y)w_\ve h)f_{s,v}(h)\,dy\,dh\\
               &=\int_X h_s(k)F_{\rho_v(k)W}(z)\,d\dot k
                 =F_{W_{h_s}}(z).
 \end{aligned}
\end{equation}
Since $s\mt h_s$ is holomorphic as a map into $C^\infty(X)$, the continuity and
linearity of the averaging map imply that $s\mt W_{h_s}$ is holomorphic in $E$. By
Lemma~\ref{lem:mj}(ii), for each $z_0\in\CC$ there is an integer $N\ge0$, independent
of $W$, such that $(z-z_0)^N F_W(z)$ is holomorphic near $z_0$, with locally uniform
continuous seminorm bounds in $W$. These bounds and the holomorphy of $s\mt W_{h_s}$
imply that $(z-z_0)^N F_{W_{h_s}}(z)$ is holomorphic in $s$ near $s=z_0+1-\ve/2$. Thus
\eqref{eqaiw} gives the meromorphic continuation of $Z_v(W,f_{s,v})$, with its last
equality valid meromorphically. This proves (i).

For (ii) (cf.~\cite[Lemma~1.6]{GRS97}), at non-archimedean places with $\ve=1$ the
assertion follows from \cite[Proposition~6.1]{Sou93} with the trivial representation
of $\GL_1(F_v)$. Since $\Hgp^1=\T^1$, the section given by
$f_{s,v}(t(a))=|a|_v^{s-1/2}$ is standard. For $\ve=0$, \cite[Proposition~5.11]{Kap15}
constructs data for which the local integral is absolutely convergent and identically
$1$. The change of quadratic type in Remark~\ref{rem:rs} identifies our generic
character $\mu_{0,v}$ and the local zeta-integral data with those of
\cite[\S5.6]{Kap15}, including the inverse-character convention in the integral. Since
$n\ge2$ and the inducing character is on $\GL_1$, the construction in
\cite[Proposition~5.11]{Kap15} gives a standard section.

At an archimedean place set $z_0=s_0-1+\ve/2$. Choose $A_0\in E$ with $A_0(\one)\ne0$.
By \eqref{eqxic},
\[
 \ell_{0,z-q}\bigl(\rho_{\xi_0}(\phi)A_0\bigr)
 =\int_{F_v^\times} A_0(t'(a))\,\widehat\phi(a)
                     |a|_v^{z-q}\,d^\times a .
\]
Choose a nonnegative $\widehat\phi\in C_c^\infty(F_v^\times)$ of integral one for
$d^\times a$. By continuity at $1$ its support can be chosen so that this average at
$z_0$ differs from $A_0(\one)$ by less than $|A_0(\one)|/2$. The integral is entire in
$z$ by compact support. The equality of period spaces in Lemma~\ref{lem:mj} therefore
gives $A\in E$ with $\ell_{q,z}(A)$ equal to this function. Put
$W_*=\rho_v(w_\ve^{-1})A$.

Put $K_{H,v}=\K_{n,v}^{\ve}\cap\Hgp_n^{\ve}(F_v)$. Let $N$ be the common pole bound at
$z_0$ from Lemma~\ref{lem:mj}(ii). By the same lemma and the continuity of
$\rho_v(w_\ve)$, the Laurent coefficients of $F_W(z)$ from degree $-N$ through zero
are continuous linear functionals of $W$. Their joint map to $\CC^{N+1}$ has the same
image on $E$ and on its dense subspace of $K_{H,v}$-finite vectors, since a linear
subspace of $\CC^{N+1}$ is closed. Thus we may choose
$W\in\mc W_{\psi_v}^{\ve}(\pi_v)$ with the same coefficients as $W_*$. Then $F_W$ is
holomorphic and nonzero at $z_0$.

As $K\subset K_{H,v}$, the space spanned by $\rho_v(K)W$ is finite-dimensional. Its
matrix coefficients on $K$ form a finite-dimensional space of $K$-finite functions.
Let $\mc V$ be the subspace of left $C$-invariant coefficients, regarded as functions
on $X$. It contains $k\mt F_{\rho_v(k)W}(z)$ for $\Re z\gg0$. Take an
$L^2(X)$-orthonormal basis $b_i$ of $\mc V$. The $K$-finite function
$h(k)=\sum_i b_i(C)\overline{b_i(k)}$ satisfies $\int_X h(k)b(k)\,d\dot k=b(C)$ for
every $b\in\mc V$. Since $h$ is left $C$-invariant and $K$-finite, it defines a
standard section $f_{s,v}$. We obtain $Z_v(W,f_{s,v})=F_W(z)$ by \eqref{eqaiw} and the
meromorphic continuation established in (i).
\end{proof}

\begin{prop}\label{prop:ep}
Let $n\ge 2-\ve$. Let $\pi$ be an irreducible $\mu_\ve$-generic cuspidal
representation of $\Hgp_n^\ve(\A)$. For a pure tensor
$\varphi=\otimes_v\varphi_v\in\pi$, write $W_v=W_{\psi_v}^\ve(\varphi_v)$ with
compatible Whittaker normalizations. For every decomposable smooth holomorphic section
$f_s=\otimes_v f_{s,v}\in I(s)(\A)$,
\begin{equation}\label{eqep}
 \I(\varphi,f_s)=\prod_v Z_v(W_v,f_{s,v}).
\end{equation}
The Euler product converges absolutely for $\Re s\gg0$, and \eqref{eqep} holds on all
of $\CC$ as an identity of meromorphic continuations.
\end{prop}

\begin{proof}
Uniqueness of local Whittaker models gives $W_\psi^\ve(\varphi)=\prod_v W_v$ with the
chosen normalizations. Thus the integrand in Proposition~\ref{prop:unf} factors.
Choose a finite set $S$ containing the archimedean places so that outside $S$ the data
are unramified and normalized as in Proposition~\ref{prop:urz}. For $v\notin S$ let
$Z_v^{\rm abs}(\sigma)$ denote the local integral of the absolute value, with
$\sigma=\Re s$. The support calculation in Proposition~\ref{prop:urz} uses
\eqref{eqxic} pointwise and hence also applies to the absolute value. After the
support reduction in Proposition~\ref{prop:urz}, we decompose the remaining torus
integral according to $m=\operatorname{ord}_v(a)\ge0$. The Casselman--Shalika
expansion in Proposition~\ref{prop:urz}, applied with and without absolute values,
gives for both parities
\[
 \begin{aligned}
 Z_v(W_v,f_{s,v})&=\sum_{m\ge0}\Tr\rho_m(c_v)\,q_v^{-ms},\\
 Z_v^{\rm abs}(\sigma)&=\sum_{m\ge0}|\Tr\rho_m(c_v)|\,q_v^{-m\sigma},
 \end{aligned}
\]
where $c_v$ and $\rho_m$ are the Satake element and representation in the proof of
Proposition~\ref{prop:urz}. The weights of $\rho_m$ occur in the $m$-th tensor power
of the standard representation, so their values at $c_v$ have absolute value at most
$q_v^{m/2}$ by Remark~\ref{rem:ram}. The Weyl dimension formula gives
$\dim\rho_m\le C_n(1+m)^{D_n}$ uniformly in $v$. Since $q_v\ge2$, for $\sigma>1/2$
this yields
\[
 \begin{aligned}
 0\le Z_v^{\rm abs}(\sigma)-1
 &\le C_n\sum_{m\ge1}(1+m)^{D_n}q_v^{-m(\sigma-1/2)}\\
 &\le C_n q_v^{-(\sigma-1/2)}
       \sum_{m\ge1}(1+m)^{D_n}2^{-(m-1)(\sigma-1/2)}\\
 &\ll_{n,\sigma}q_v^{-(\sigma-1/2)}.
 \end{aligned}
\]
Here the last series converges and is independent of $v$. The last bound is summable
over $v\notin S$ for $\sigma>3/2$. Since $\rho_0$ is the trivial representation, the
$m=0$ term in both series is $1$. Hence, by the triangle inequality,
\[
 |Z_v(W_v,f_{s,v})-1|\le Z_v^{\rm abs}(\sigma)-1.
\]
For $v\notin S$, the $m=0$ term corresponds to the standard compact domain of volume
one, on which the integrand is $1$. Increase $\sigma$ if necessary for the finitely
many places in $S$, using Proposition~\ref{prop:lnv}(i), so that all local integrals
converge absolutely. For $v\in S$, write $Z_v^{\rm abs}(s)$ for the corresponding
absolute integral at the given $s$.

Let $\Omega_v=\U_{\mathrm{op}}^\ve(F_v)\times (\N^\ve(F_v)\bs\Hgp^\ve(F_v))$ be the
local integration domain and, for $v\notin S$, let $D_v$ be its standard compact
domain of volume one. For a finite set $T$ of places containing $S$, put
\[
 \Omega_T=\prod_{v\in T}\Omega_v\times\prod_{v\notin T}D_v.
\]
Let $T$ run through an increasing sequence of finite sets exhausting the places
of $F$. The corresponding domains $\Omega_T$ exhaust the restricted product. By Tonelli's theorem,
the absolute integral over $\Omega_T$ equals
$\prod_{v\in S}Z_v^{\rm abs}(s) \prod_{v\in T\setminus S}Z_v^{\rm abs}(\sigma)$, since
the integrand is $1$ on $D_v$ for $v\notin T$. These products are uniformly bounded in
$T$, because
\[
 \prod_{v\in T\setminus S}Z_v^{\rm abs}(\sigma)
 \le \exp\left(\sum_{v\notin S}
                  (Z_v^{\rm abs}(\sigma)-1)\right)<\infty.
\]
The monotone convergence theorem therefore gives absolute convergence of the adelic
integral. By Fubini's theorem, the integral over $\Omega_T$ equals the product of
$Z_v(W_v,f_{s,v})$ over $v\in T$. Dominated convergence then gives \eqref{eqep}.

By Proposition~\ref{prop:urz}, the right-hand side there equals
\[
 \frac{L^S(s,\pi)}{\zeta^S(2s)^{1-\ve}}\,
       \prod_{v\in S} Z_v(W_v,f_{s,v}),
\]
where $\zeta^S$ is the partial Dedekind zeta function. This expression is meromorphic
on $\CC$ by Section~\ref{sec:lf}, the meromorphic continuation of the Dedekind zeta
function, and Proposition~\ref{prop:lnv}(i). Since $\I(\varphi,f_s)$ is meromorphic on
$\CC$ as shown following \eqref{eqbzi}, the identity theorem proves \eqref{eqep} on
$\CC$ as an identity of meromorphic functions. The continuation is independent of the
choice of $S$.
\end{proof}

\subsection{Proofs of the main theorems}

We use the following comparison to pass from the zeta integral
on $\Hgp_n^\ve$ to the Bessel periods on $\G_n^\ve$.

\begin{lem}\label{lem:gr}
Let $n\ge2-\ve$, put $k=n-1+\ve$, and let $\wt\pi$ be an irreducible
cuspidal automorphic representation of $\G_n^\ve(\A)$.
Then $\mc B_{k,\psi}^\ve$ is nonzero on $\Res(\wt\pi)$ if and only if
$\mc B_{k,\psi}^{\ve,\TT}$ is nonzero on $\wt\pi$ for some
$\TT\in\mf T$.
\end{lem}

\begin{proof}
For $\wt\varphi\in\wt\pi$ and $\bt\in\mu_2(\A)$, set
\[
 b(\bt)=\mc B_{k,\psi}^\ve
    \bigl(\Res(\mf R(\bt\cdot\e_k)\wt\varphi)\bigr).
\]
The element $\e_k$ fixes the Bessel frame, normalizes $\U_{n,k-1}^\ve$,
and preserves $\mu_{k,\ve}$. It also preserves Haar measure on
$[\Hgp^\ve]$: it centralizes $\Hgp^0$ and acts by inversion on the
split torus $\Hgp^1$. The rational conjugation on the unipotent
quotient preserves its measure as well. Changing the period variables
by this conjugation shows that $b$ descends to
$C=\mu_2(F)\bs\mu_2(\A)$. Smoothness at the finite places makes
$b$ factor through a finite quotient of $C$, since $\e_k$ is
integral at almost all places.

By the definition of $P_\TT$, the Fourier coefficients of $b$ for
the probability measure induced from $\mu_2(\A)$ are
$\mc B_{k,\psi}^{\ve,\TT}(\wt\varphi)$. Thus if $b(1)\ne0$, at least
one sign period is nonzero by finite Fourier inversion. Conversely,
a nonzero sign period gives $b(\bt)\ne0$ for some $\bt$, and the
corresponding right translate of $\wt\varphi$ still lies in $\wt\pi$.
\end{proof}

\begin{proof}[Proof of Theorem~\ref{thm:bcO}]
By Lemma~\ref{lem:osg}, the restriction of $\wt\pi$ is
$\mu_\ve$-generic. As it lies in the cuspidal spectrum, it has an
irreducible $\mu_\ve$-generic constituent $\pi$. The local and
global standard $L$-functions of $\wt\pi$ are those of $\pi$ by
Section~\ref{sec:lf}.

For (i) $\Rightarrow$ (ii), fix a place $v$. Write $\wt\pi_v$ as
$L(\tau_{1,v} |\cdot|^{s_1}, \dots, \tau_{k,v} |\cdot|^{s_k}, \wt{\pi}_{0,v})$, the
Langlands quotient of a standard module (see Section~\ref{sec:at}). Then by
\cite[Theorem~7.1 and Remark~7.2]{Yam14},
\[
L(s,\wt{\pi}_v) = L(s,\wt{\pi}_{0,v}) \prod_{i=1}^k L_{\mathrm{GJ}}(s+s_i,\tau_{i,v})\, L_{\mathrm{GJ}}(s-s_i,\tau_{i,v}^{\vee}),
\]
where $L_{\mathrm{GJ}}$ denotes the local $L$-factor of general linear groups defined
by Godement and Jacquet (\cite{GJ72}).

Define
\[
\mf{s}_{\ve} \coloneqq \begin{cases} 1, & \text{if } \ve=0, \\ \frac{1}{2}, & \text{if } \ve=1. \end{cases}
\]
By Remark~\ref{rem:ram}, each $s_i<1/2$, so both arguments $\mf{s}_\ve\pm s_i$ are
positive. The general-linear factors are holomorphic there by
\cite[Remarks~3.2.4 and~5.3.3]{Jac79}, at finite and archimedean places, respectively.
The remaining tempered factor $L(s,\wt{\pi}_{0,v})$ is holomorphic at $s=\mf{s}_\ve$
by \cite[Lemma~7.2]{Yam14}.

Observe that
\[
L(s,\wt{\pi}) = L^S(s,\wt{\pi}) \prod_{v \in S} L(s,\wt{\pi}_v).
\]
The finite product at the places in $S$ is holomorphic and
nonzero at $s=\mf s_\ve$. Indeed, each finite factor is the inverse
of a polynomial in $q_v^{-s}$, and the archimedean factors are
products of Gamma factors. This proves (i) $\Rightarrow$ (ii).

For (ii) $\Rightarrow$ (iii), first work on $\pi$. Choose a finite
set $S_1\supset S$ large enough for normalized spherical data
outside $S_1$. For these data and pure tensors $\varphi,f_s$,
Proposition~\ref{prop:ep} gives the meromorphic identity
\begin{equation}\label{eqie}
 \I(\varphi,f_s)
 =\frac{L^{S_1}(s,\pi)}{\zeta^{S_1}(2s)^{1-\ve}}
   \prod_{v\in S_1} Z_v(W_{\psi_v}^\ve(\varphi_v),f_{s,v}).
\end{equation}
By Proposition~\ref{prop:lnv}(ii), choose $\varphi^0\in\pi$ and a
section $f_s'$ with the prescribed spherical data outside $S_1$
and with every factor at $v\in S_1$ holomorphic and nonzero at
$s=\mf s_\ve$. Enlarging $S$ to $S_1$ does not change the condition
on $L^S$ by the observation after Theorem~\ref{thm:bcSO}. Also
$\zeta^{S_1}(2s)$ is holomorphic and nonzero at $s=1$. It follows
from \eqref{eqie} that $\I(\varphi^0,f_s')$ has a pole at $s=1$
for $\ve=0$ and is holomorphic and nonzero at $s=1/2$ for $\ve=1$.

For $\ve=0$, the Borel Eisenstein series on split $\SO_3$ has at
most a simple pole at $s=1$, with constant residue. Taking the
residue in \eqref{eqbzi} gives
\[
 \Res_{s=1}\I(\varphi^0,f_s')
 = c_0\int_{[\Hgp^0]}(\varphi^0)^\psi(h)\,dh,
 \qquad c_0=\Res_{s=1}E(f_s',h).
\]
The integral on the right is therefore nonzero. For $\ve=1$,
$f_s'(t(a))=|a|^{s-1/2}$, with the standard local sections
normalized at the identity, so $E(f_s',h)|_{s=1/2}=1$.
Thus $\I(\varphi^0,f_s')|_{s=1/2}$ is the Bessel period on
$\varphi^0$. This proves nonvanishing of $\mc B_{n-1+\ve,\psi}^\ve$
on $\pi$ in both cases. Since $\pi$ is contained in
$\Res(\wt\pi)$, Lemma~\ref{lem:gr} gives a nonzero sign period
on $\wt\pi$, as required.

\noindent Theorem~\ref{thm:bw} gives (iii) $\Rightarrow$ (iv), and a lift with a
nonzero Whittaker coefficient is nonzero, giving (iv) $\Rightarrow$ (v).

For (v) $\Rightarrow$ (i), let $\TT_1$ give a nonzero lift at rank
$n-1+\ve$. At a finite place the generic functional on $\wt\pi_v$
gives one on $(\wt\pi\otimes\mathrm{sgn}_{\TT_1})_v$, with the sign
adjusted by the local determinant twist. The local vanishing
argument in the proof of Corollary~\ref{cor:bl} applies to its
contragredient, so all lower global lifts vanish. Consequently
$n-1+\ve$ is the first occurrence index.

The completed standard $L$-function of
$\wt\pi\otimes\mathrm{sgn}_{\TT_1}$ is $L(s,\wt\pi)$ by
Section~\ref{sec:lf}. By \cite[Theorem~2]{Yam14}, this function
has a pole at $s=0$ if $\ve=0$ and is holomorphic and nonzero at
$s=1/2$ if $\ve=1$. In the even case the functional equation
\cite[Theorem~9.1]{Yam14} gives a pole at $s=1$, using
$L(s,\wt\pi^\vee)=L(s,\wt\pi)$
\cite[Proposition~5.4]{Yam14}.
\end{proof}

\begin{proof}[Proof of Theorem~\ref{thm:bcSO}]
Choose an irreducible cuspidal automorphic representation $\wt\pi$
of $\G_n^\ve(\A)$ whose restriction contains $\pi$. For $\ve=0$ use
\cite[\S2]{HKK25}, and for $\ve=1$ extend $\pi$ trivially on the
central $\mu_2(\A)$. By Lemma~\ref{lem:osg}, $\wt\pi$ is
$\mu_\ve$-generic, and by Section~\ref{sec:lf} its completed and
partial $L$-functions are those of $\pi$. This gives
(i) $\Rightarrow$ (ii) by the proof of Theorem~\ref{thm:bcO}.

For (ii) $\Rightarrow$ (iii), apply the calculation of
\eqref{eqie} and the ensuing residue or value directly to
$\pi$. Theorem~\ref{thm:bw} gives (iii) $\Rightarrow$ (iv), and
(iv) implies (v). For (v) $\Rightarrow$ (i), the nonzero lift of
$\pi$ at rank $n-1+\ve$ gives
$\Theta_{\psi,V_n^\ve,W_{n-1+\ve}}^{\TT'}(\wt\pi)\ne0$ for some
$\TT'\in\mf T$ by Lemma~\ref{lem:ost}. Now apply
Theorem~\ref{thm:bcO}(v) $\Rightarrow$ (i).
\end{proof}
\begin{rem}\label{rem:ng}
The implications (iii) $\Rightarrow$ (iv) $\Rightarrow$ (v)
in Theorems~\ref{thm:bcO} and~\ref{thm:bcSO} hold without global
genericity. The implication (v) $\Rightarrow$ (i) for a full
orthogonal source uses that the nonzero lift in (v) is at first
occurrence. For a special orthogonal source the same argument
applies if the lift in (v) yields a full orthogonal lift at first
occurrence as in Lemma~\ref{lem:ost}. The comparison
(i) $\Rightarrow$ (ii) uses the almost tempered bound on the
local exponents (Remark~\ref{rem:ram}).
\end{rem}

\subsection{First occurrence for generic cuspidal representations}\label{sec:fog}

Combining the equivalences in Theorems~\ref{thm:bcO} and~\ref{thm:bcSO} with
Proposition~\ref{prop:tlv} and Corollaries~\ref{cor:bl} and~\ref{cor:gl}, we obtain
the following description of first occurrence for globally generic cuspidal
representations.

\begin{thm}\label{thm:fog}
Let $n \ge 2-\ve$.
\begin{enumerate}
\item Let $\wt{\pi}$ be an irreducible $\mu_{\ve}$-generic cuspidal representation of
$\G_n^{\ve}(\A)$, and let $k_1$ be the smallest index $i$ for which
$\Theta_{\psi,V_n^{\ve},W_{i}}(\wt{\pi}\otimes \mathrm{sgn}_{\TT}) \ne 0$ for some
$\TT \in \mf{T}$. Then $k_1 \in \{n-1+\ve,n+\ve\}$, and there is $\TT_1 \in \mf{T}$
such that $\Theta_{\psi,V_n^{\ve},W_{k_1}}(\wt{\pi}\otimes \mathrm{sgn}_{\TT_1})$ is
nonzero, $(\psi,\lambda_{\ve})$-generic, cuspidal and irreducible.
\item Let $\pi$ be an irreducible $\mu_{\ve}$-generic cuspidal representation of
$\Hgp_n^{\ve}(\A)$, and let $k$ be its first occurrence index in the Witt tower
$\{W_i\}$. Then $k \in \{n-1+\ve,n+\ve\}$, and $\Theta_{\psi,V_n^{\ve},W_{k}}(\pi)$ is
$(\psi,\lambda_{\ve})$-generic and cuspidal.
\end{enumerate}
\end{thm}

\begin{proof}
For (i), fix a finite place $v$. Global genericity yields the
required local Whittaker functional there for every determinant
twist of $\wt\pi$, with the corresponding local sign. As in the
proof of Corollary~\ref{cor:bl}, the contragredient has zero
local theta lifts below rank $n-1+\ve$. Thus every global lift
of $\wt\pi\otimes\mathrm{sgn}_\TT$ below that rank vanishes.

Corollary~\ref{cor:gl} produces a nonzero lift to $W_{n+\ve}$. Hence
$k_1$ is well defined and $k_1 \in \{n-1+\ve,n+\ve\}$.

If $k_1=n-1+\ve$, then by the equivalence of (iii) and (v) in Theorem~\ref{thm:bcO}
the Bessel period $\mc{B}_{n-1+\ve,\psi}^{\ve,\TT_1}$ is nontrivial on $\wt{\pi}$ for
some $\TT_1\in\mf T$. Global genericity gives the local hypothesis of
Corollary~\ref{cor:bl}. The lift of $\wt\pi\otimes\mathrm{sgn}_{\TT_1}$ to
$W_{k_1}$ is therefore nonzero, $(\psi,\lambda_\ve)$-generic, cuspidal, and
irreducible. At $k_1=n+\ve$, Corollary~\ref{cor:gl} gives the same properties.

For (ii), the same local argument applied to $\pi_v^\vee$
rules out ranks below $n-1+\ve$. At rank $n-1+\ve$, a nonzero
lift is generic and cuspidal by Theorem~\ref{thm:bcSO} and
Corollary~\ref{cor:bl}. If that lift vanishes,
Corollary~\ref{cor:gl} gives a generic cuspidal first lift at
rank $n+\ve$.
\end{proof}

\section{\texorpdfstring{Bessel periods against $\SO_3$}{Bessel periods against SO(3)}}\label{ch:bso3}

In the family of Section~\ref{sec:bp}, the period one rank below the Whittaker
coefficient pairs with the trivial representation of $\SO_{3-\ve}$. We treat $\ve=0$.

The general construction in Section~\ref{sec:bp} allows us to consider these periods
on quadratic spaces of dimension $2n$ admitting a decomposition as in \eqref{eqvd}
with $\dim V_H=3$, without assuming that the larger orthogonal group is quasi-split.
We first establish the coefficient identity for the spaces specified below and
determine the possible first occurrence indices of distinguished cuspidal
representations.

For residual theta lifts of generic cuspidal representations of symplectic groups,
we compute the Bessel Fourier coefficients and prove absolute convergence and
nonvanishing of the iterated periods.

\subsection{Bessel periods of cuspidal representations}\label{sec:bpi}
Let $\ve=0$ and $n\ge2$. For $k=n-1$, the proof of Theorem~\ref{thm:bw} uses the
quadratic space $V_n^0$ only through the vectors
$e_1,\dots,e_{n-2},e_1^*,\dots,e_{n-2}^*,e$. We fix the quadratic space spanned by
these vectors and allow its three-dimensional orthogonal complement to vary with fixed
discriminant.

Put
\[
 V^\natural\coloneqq X_{n-2}\oplus X_{n-2}^*\oplus Fe,
 \qquad
 V_3\coloneqq (V^\natural)^\perp
 =V_{n,n-1}^0=Fe_{n-1}\oplus Fe_{n-1}^*\oplus Fe'.
\]
Thus $V^\natural$ is the orthogonal sum of $n-2$ hyperbolic planes and the line $Fe$
with $(e,e)=2c$, and $V_3$ is split of dimension $3$. Let $V_3'$ be a nondegenerate
quadratic space of dimension $3$ over $F$ with the same discriminant as $V_3$, and put
\[
 V'\coloneqq V_3'\oplus V^\natural
\]
(orthogonal direct sum). Then $V'$ has the dimension and discriminant of $V_n^0$, and
the orthogonal complement of $V_3'$ in $V'$ is $V^\natural$. For $V_3'\simeq V_3$ we
recover $V'\simeq V_n^0$.

Thus $V'$ has the decomposition \eqref{eqvd} with $r=n-2$ and $V_H=V_3'$. We
abbreviate
\[
 \U_{V'}=U_{V',n-2},\qquad
 \mu_{V'}=\mu_{V',e,\psi},\qquad
 \mc B_{V'}=\mc B_{V',e,\psi}.
\]
For $V'=V_n^0$ the period is $\mc B_{n-1,\psi}^0$. The theta lifts on $V'$ use the
definitions of Section~\ref{sec:gt}.

\begin{prop}\label{prop:bwi}
Let $V'=V_3'\oplus V^\natural$ be as above, and let $\pi'$ be an irreducible cuspidal
automorphic representation of $\SO(V')(\A)$.
\begin{enumerate}
\item The lift $\Theta_{\psi,V',W_{n-1}}(\pi')$ is nonzero and $(\psi,c)$-generic if
and only if $\mc B_{V'}$ is nonzero on $\pi'$.
\item Suppose that $\mc B_{V'}$ is nonzero on $\pi'$, and that there is a finite place
$v$ at which $\SO(V')$ is quasi-split and $\pi'_v$ is generic with respect to some
Whittaker datum. Then $n-1$ is the first occurrence index of $\pi'$ in the tower
$\{W_k\}$, and $\Theta_{\psi,V',W_{n-1}}(\pi')$ is nonzero, cuspidal and
$(\psi,c)$-generic.
\end{enumerate}
\end{prop}

The group $\SO(V')$ is quasi-split at every place $v$ at which $V'_{3,v}$ is
isotropic, since then $V'_v\simeq V^0_{n,v}$; this holds at all but finitely many
places.

\begin{proof}
$(\mathrm{i})$ We follow the proof of Theorem~\ref{thm:bw} for $\Hgp_n^0$ and $k=n-1$,
with $V'$ in place of $V=V_n^0$, and indicate where the quadratic space enters.

The $(\psi,c)$-Whittaker coefficient of
$\theta_{\psi,V',W_{n-1}}(\phi,\varphi)$ unfolds to a sum over the set $\VV'$ of
$(n-1)$-tuples in $V'(F)$ with Gram matrix $\diag(0,\dots,0,2c)$; this uses only
\eqref{eqwz} and \eqref{eqws}, which hold for every quadratic space. The contribution
of the tuples whose first $n-2$ entries are linearly dependent vanishes by the
simple-root subgroup argument with $L_i\subset Z_{n-1}$ in the proof
of Theorem~\ref{thm:bw}. For $n=2$ there are no such dependent tuples.

For a surviving tuple $(x_1,\dots,x_{n-1})\in\VV'$, the first $n-2$ entries span
a totally isotropic subspace of dimension $n-2$, and $x_{n-1}$ is orthogonal to
it and has norm $2c\ne0$. Hence
$x_1,\dots,x_{n-1}$ are linearly independent. The tuple
$\mathbf e=(e_1,\dots,e_{n-2},e)$ is of this kind. By Witt's extension theorem,
applied to the isometry between the spans of two such tuples, all of them form a
single $\Ogp(V')(F)$-orbit. Let $\R_{V'}$ be the stabilizer of $\mathbf e$ in
$\SO(V')$. An element of $\R_{V'}$ fixes $X_{n-2}$ pointwise, preserves
$X_{n-2}^\perp=X_{n-2}\oplus V_3'\oplus Fe$, and induces on
$X_{n-2}^\perp/X_{n-2}\simeq V_3'\oplus Fe$ an isometry fixing $e$.
The induced isometry of $V_3'$ has determinant $1$, since the original
element has determinant $1$ and acts trivially on $X_{n-2}$ and its
dual quotient $V'/X_{n-2}^\perp$. The kernel
of the resulting map $\R_{V'}\to\SO(V_3')$ is $\R_{V'}\cap\U_{V'}$, and $\SO(V_3')$
gives a splitting. Thus
\[
 \R_{V'}=\SO(V_3')\ltimes(\R_{V'}\cap\U_{V'}),
\]
and $\mu_{V'}$ is trivial on $\R_{V'}\cap\U_{V'}$, since every term in its definition
vanishes on elements fixing $e_1,\dots,e_{n-2},e$. Because the stabilizer of
$\mathbf e$ in $\Ogp(V')$ contains $\Ogp(V_3')$, which has elements of determinant
$-1$, the $\Ogp(V')(F)$-orbit of $\mathbf e$ is also a single $\SO(V')(F)$-orbit.

The map $v\colon Z_{n-1}\to\U_{V'}$ of the proof of
Theorem~\ref{thm:bw} is given by the same matrices, which involve only
$e_1,\dots,e_{n-2},e_1^*,\dots,e_{n-2}^*$ and $e$. It satisfies
$\mu_{n-1}'(v'(z))=\mu_{V'}(v(z))$ and \eqref{eqvzo}, and
$\U_{V'}=(\R_{V'}\cap\U_{V'})\,v(Z_{n-1})$ as in Lemma~\ref{lem:bdec}. The computation
in the proof of Theorem~\ref{thm:bw} therefore gives
\[
 W_\psi^{c}\big(\theta_{\psi,V',W_{n-1}}(\phi,\varphi)\big)
 =\int_{\R_{V'}(\A)\bs\SO(V')(\A)}\phi(g^{-1}\cdot\mathbf e)\,
   \mc B_{V'}\big(\mf R(g)\varphi\big)\,dg ,
\]
which proves the implication from the left-hand side to the right-hand side.

For the converse we choose the test data as in the proof of
Theorem~\ref{thm:bw}. The factorization \eqref{eqbf} uses the uniqueness of local
Bessel models for special orthogonal groups on all relevant pure inner forms. At
finite places use \cite[Corollary~15.3]{GGP12}; for the special orthogonal
codimension-one case, see also \cite[Theorem~1]{Wal12}. At archimedean places use the
special orthogonal case in \cite[Added in Proof]{JSZ10}. At the places of a finite set
$S$ we apply Lemma~\ref{lem:tf}(ii) with $G=\SO(V')(F_v)$ and $\mathbf x_0=\mathbf e$.
Outside $S$ we use Lemma~\ref{lem:oiO}, as follows. Fix an $F$-basis $\{v_1,v_2,v_3\}$
of $V_3'$. For almost all $v$ the residue characteristic is odd, the Gram matrix of
this basis has entries in $\OO_v$ and unit determinant, and $c,d$ are units. For such
$v$ the $\OO_v$-span of $\{v_1,v_2,v_3\}$ and the $\OO_v$-span of
$\{e_{n-1},e',e_{n-1}^*\}$ are unimodular lattices of rank $3$ whose discriminants
agree in $\OO_v^\times/\OO_v^{\times2}$. Over $\OO_v$ with odd residue characteristic,
a unimodular lattice is determined up to isometry by its rank and discriminant. There
is therefore an isometry $V'_{3,v}\simeq V_{3,v}$ carrying the first lattice onto the
second. Extending it by the identity on $V^\natural$ identifies $V'_v$ with
$V^0_{n,v}$. This identification carries the lattice spanned by $v_1,v_2,v_3$ and
$e_1,\dots,e_{n-2},e,e_1^*,\dots,e_{n-2}^*$ onto the standard lattice of
Lemma~\ref{lem:oiO}, and $\mathbf e$, $\R_{V'}$, $\U_{V'}$, $\mu_{V'}$ onto the
corresponding objects for $V_n^0$. Lemma~\ref{lem:oiO} then shows that the local orbit
integrals equal $1$ outside a finite set, and the argument concludes as before.

$(\mathrm{ii})$ By $(\mathrm{i})$, the lift $\Theta_{\psi,V',W_{n-1}}(\pi')$ is
nonzero and $(\psi,c)$-generic. Let $v$ be the place in the hypothesis. As $\SO(V')$ is quasi-split at $v$, Remark~\ref{rem:wt} lets us
write the given Whittaker datum in coordinates of type $(d,c_v)$
on $V'_v$ for some $c_v\in F_v^\times$. In these coordinates
$(\pi'_v)^\vee$ admits the inverse Whittaker character by unitarity.
As in the proof of Corollary~\ref{cor:bl}, take the local Weil model
for $\psi_v^{-1}$ on $(V'_v)^{[-1]}$, which is the same Weil
representation by Lemma~\ref{lem:psb}(i), also at rank zero where
the action is trivial. The rescaled dual basis identifies the
inverse character with the standard rank-$n$ character
for these data. Proposition~\ref{prop:tlv} with $t=n$ thus kills the
local big theta lift of $(\pi'_v)^\vee$ for $k<n-1$, so the global
lift of $\pi'$ vanishes in these ranks. Hence $n-1$ is the first
occurrence index, and the lift to $W_{n-1}$ is cuspidal by Rallis'
tower property (Remark~\ref{rem:sot}).
\end{proof}

\begin{rem}\label{rem:iu}
The assertion of Theorem~\ref{thm:bw} for $\ve=0$ and $k=n$ concerns the theta lift to
$\Sp_{2n}$ and the Whittaker period $\mc B_{n,\psi}^0=W_\psi^0$. It does not extend to
a general $V'$. The unfolding at this rank requires an $n$-tuple whose first $n-1$
entries span a totally isotropic subspace orthogonal to its last entry, which has norm
$2c$. After carrying that last entry to $e$ by an isometry, such a subspace lies in
\[
 e^\perp=V_3'\oplus X_{n-2}\oplus X_{n-2}^*.
\]
It can have dimension $n-1$ only if this complement has Witt index $n-1$, equivalently
if $V_3'$ is isotropic, in which case $V'\simeq V_n^0$. The Gan--Gross--Prasad problem
for $\SO(V')\times\SO(V_3')$ instead uses the lift to $\Sp_{2n-2}$, that is, $k=n-1$,
as in Proposition~\ref{prop:bwi}.
\end{rem}

\subsection{First occurrence for Bessel-distinguished cuspidal representations}\label{sec:fob}
We now prove the analogue of Theorem~\ref{thm:fog}(ii) for the Bessel-distinguished
cuspidal representations of the preceding section. The possible first occurrence
indices are $n-2$ and $n-1$, and the first lift is again cuspidal and globally
generic. For $n\ge3$, the key to the case of first occurrence at $n-2$ is the
following lemma about the next lift in the tower.

\begin{lem}\label{lem:nl}
Let $n\ge3$, let $V'=V_3'\oplus V^\natural$ be as above, and let $\pi'$ be an
irreducible cuspidal automorphic representation of $\SO(V')(\A)$ whose first
occurrence index in the tower $\{W_k\}$ is $n-2$. If the cuspidal lift
$\Theta_{\psi,V',W_{n-2}}(\pi')$ is not globally generic, then every generic Whittaker
coefficient vanishes identically on $\Theta_{\psi,V',W_{n-1}}(\pi')$.
\end{lem}

\begin{proof}
Put $k=n-1$ and $\sigma_0=\Theta_{\psi,V',W_{n-2}}(\pi')$. By the tower property,
$\sigma_0$ is cuspidal (Remark~\ref{rem:sot}). Decompose its automorphic module into
irreducible cuspidal constituents $\sigma_{0,i}$ using semisimplicity of the cuspidal
spectrum. The hypothesis means that every
generic Whittaker coefficient vanishes on every $\sigma_{0,i}$.

It suffices to consider a theta form $\mc{F}=\theta_{\psi,V',W_k}(\phi,f)$ with
$f\in\pi'$ and $\phi$ finite under $\K'_\infty$, since these forms span
$\Theta_{\psi,V',W_k}(\pi')$ and lie in $\mc A(\J_k)$ (Section~\ref{sec:gt}).

For $1\le r\le k$, let $\Pgp_r=\M_r\N_r$
be the standard maximal parabolic of $\J_k$ stabilizing $Y_r$, with
$\M_r\simeq\GL_r\times\J_{k-r}$. Rallis' constant-term calculation
\cite[\S I.1]{Ra84}, applied to the cuspidal source $f$, shows that $\mc{F}_{\N_r}$
lies in
\[
 \chi_d(\det)|\det|^n\otimes
       \Theta_{\psi,V',W_{k-r}}(\pi').
\]
The special orthogonal case follows from Remark~\ref{rem:sot}. If $r\ge2$, then
$k-r<n-2$, so this constant term is zero by the first-occurrence hypothesis. For
$r=1$, it lies in $\chi_d|\cdot|^n\otimes\sigma_0$. Since
$\delta_{\Pgp_1}^{1/2}(a)=|a|^k=|a|^{n-1}$, its normalized exponent is $1$. All other
proper standard parabolics are contained in some $\Pgp_r$ with $r\ge2$, and their
constant terms also vanish. The decomposition by cuspidal support
\cite[III.2.6]{Mo95}, \cite[\S1]{FS98}, therefore gives
\[
 \mc{F}=\mc{F}_{\mathrm{cusp}}+\mc{F}_1,
\]
where $\mc{F}_{\mathrm{cusp}}$ is cuspidal and $\mc{F}_1$ is supported on the
associate cuspidal data $(\Pgp_1,\chi_d\otimes\sigma_{0,i})$. Here cuspidal data are
taken up to twisting by unramified characters of $\M_1(\A)$; thus the datum above
stands for the family $(\Pgp_1,\chi_d|\cdot|^s\otimes\sigma_{0,i})$, $s\in\CC$.

\emph{The Eisenstein part.} Franke's theorem
\cite[p.~236, Corollary~1 to Theorem~14]{Fr98}, together with the refinement by
cuspidal support in \cite{FS98}, expresses $\mc{F}_1$ as a finite sum of Laurent
coefficients of Eisenstein series
\[
 E(\Pgp_1,f_s,s),\qquad
 f_s\in\Ind_{\Pgp_1(\A)}^{\J_k(\A)}
       (\chi_d|\cdot|^s\otimes\sigma_{0,i}),
\]
with normalized induction and $\K'$-finite holomorphic sections.
The Laurent expansions are taken at finitely many points $s_0$,
determined by the infinitesimal characters of $\mc{F}$; their location
plays no role below, since the generic Whittaker coefficients of
$E(\Pgp_1,f_s,s)$ will be shown to vanish identically in $s$.
We give the Whittaker unfolding explicitly
(cf.\ \cite[\S7.1, proof of Theorem~7.1.2]{Sha10}). Put $P=\Pgp_1=MN$,
$U=\U_k'$, and $U_M=U\cap M\simeq\U_{k-1}'$.
Fix $\lambda\in F^\times$ and write
$\Psi=\mu_k'\psi_\lambda$ and $\Psi_M=\Psi|_{U_M}$.
For $\operatorname{Re}(s)$ sufficiently large, absolute convergence
permits termwise integration of the Eisenstein series. Let
$\mf W_k$ and $\mf W_M$ be the Weyl groups of
$\J_k$ and $M$, and take the minimal representatives of
$\mf W_M\bs\mf W_k$. The Bruhat decomposition gives
\[
 W_\psi^\lambda\bigl(E(P,f_s,s)\bigr)(g)
       =\sum_{w\in\mf W_M\bs\mf W_k} I_w(s,g),\qquad
 H_w=U\cap\dot w^{-1}P\dot w,
\]
where $\dot w\in\J_k(F)$ represents $w$ and
\begin{align*}
 I_w(s,g)
 &=\int_{H_w(F)\bs U(\A)}
       f_s(\dot wug)\Psi^{-1}(u)\,du\\
 &=\int_{H_w(\A)\bs U(\A)}
       \left(\int_{[H_w]}f_s(\dot whug)\Psi^{-1}(h)\,dh\right)
                         \Psi^{-1}(u)\,du.
\end{align*}
The second equality integrates over the compact fiber $[H_w]$ first. Put
$R_w=U\cap\dot w^{-1}N\dot w$; this is a normal subgroup of $H_w$. Since an inducing
section is left $N(\A)$-invariant, the inner integral vanishes whenever
$\Psi|_{R_w(\A)}$ is nontrivial: integration over $[R_w]$ gives the factor
$\int_{[R_w]}\Psi^{-1}(r)\,dr=0$.

For this parabolic, that condition eliminates every cell except the open one. To see
this directly, write the simple roots of $C_k$ as $\alpha_j=\epsilon_j-\epsilon_{j+1}$
for $j<k$ and $\alpha_k=2\epsilon_k$. The roots of $N$ are $\epsilon_1\pm\epsilon_j$
for $2\le j\le k$, together with $2\epsilon_1$. The minimal representatives are
indexed by $w^{-1}\epsilon_1\in\{\pm\epsilon_1,\ldots,\pm\epsilon_k\}$. For these
minimal representatives, the following table exhibits a simple root $\alpha$ with
$w\alpha$ a root of $N$, except when $w^{-1}\epsilon_1=-\epsilon_1$:
\[
\begin{array}{c|c|c}
 w^{-1}\epsilon_1&\alpha&w\alpha\\ \hline
 \epsilon_j\ (j<k)&\alpha_j&\epsilon_1-\epsilon_{j+1}\\
 \epsilon_k&\alpha_k&2\epsilon_1\\
 -\epsilon_j\ (j>1)&\alpha_{j-1}&\epsilon_1+\epsilon_j
\end{array}
\]
Thus $U_\alpha\subset R_w$, and genericity of $\Psi$ makes $\Psi|_{U_\alpha(\A)}$
nontrivial. All these $I_w(s,g)$ are zero.

The remaining representative $w_\circ$ changes $\epsilon_1$ to $-\epsilon_1$ and fixes
$\epsilon_2,\ldots,\epsilon_k$. Choose its rational lift to send $f_1$ to $f_1^*$ and
$f_1^*$ to $-f_1$, fixing the middle symplectic space. Then $\dot w_\circ$ commutes
with $\J_{k-1}$, $H_{w_\circ}=U_M$, and $U_M(\A)\bs U(\A)$ is identified with $N(\A)$
using $U=U_MN$. Consequently the open-cell integral is
\[
 I_{w_\circ}(s,g)=\int_{N(\A)}
       \left(\int_{[U_M]} f_s(m\dot w_\circ vg)
                           \Psi_M^{-1}(m)\,dm\right)
                           \Psi^{-1}(v)\,dv.
\]
Here we used $\dot w_\circ m=m\dot w_\circ$. For every fixed $x\in\J_k(\A)$, the
function $m\mt f_s(mx)$ on $\J_{k-1}(\A)$ belongs to $\sigma_{0,i}$. The normalization
factor and the $\GL_1$-character are trivial on $U_M$. Moreover, under the
middle-block identification, $\Psi_M=\mu_{k-1}'\psi_\lambda$ is nontrivial on every
simple root subgroup of $\J_{k-1}$. The inner integral is therefore its full
$(\psi,\lambda)$-Whittaker coefficient, which is zero by the hypothesis on
$\sigma_{0,i}$. This proves $W_\psi^\lambda(E(P,f_s,s))=0$ in the convergence
half-plane, for every $\lambda$. Meromorphic continuation makes it identically zero in
$s$. Taking the Whittaker integral over the compact quotient $[U]$ commutes with
taking Laurent coefficients, so every generic Whittaker coefficient of $\mc{F}_1$
vanishes.

\emph{The cuspidal part.} The $\K'$-finite form $\mc{F}_{\mathrm{cusp}}$ lies in a
finite sum of irreducible cuspidal automorphic representations. Let $\tau$ be one of
them. For $\eta\in\tau$, put
\[
 \langle \mc{F},\eta\rangle
 =\int_{[\J_k]}\mc{F}(g)\,\overline{\eta(g)}\,dg .
\]
This integral converges absolutely, since $\mc{F}$ has moderate growth and $\eta$ is
rapidly decreasing. Moreover,
\[
 \langle \mc{F},\eta\rangle
       =\langle \mc{F}_{\mathrm{cusp}},\eta\rangle .
\]
Indeed, for $\operatorname{Re}(s)$ large, unfolding gives
\[
 \langle E(\Pgp_1,f_s,s),\eta\rangle
 =\int_{\M_1(F)\N_1(\A)\bs\J_k(\A)} f_s(g)\,
   \overline{\eta_{\N_1}(g)}\,dg=0 .
\]
Near any $s_0$ there is $q\ge0$ such that $(s-s_0)^qE(\Pgp_1,f_s,s)$ is holomorphic
and of moderate growth uniformly on a small closed disc about $s_0$. Hence
$s\mt\langle E(\Pgp_1,f_s,s),\eta\rangle$ vanishes identically, and Cauchy's formula
for the Laurent coefficients, combined with this uniform bound and the rapid decrease
of $\eta$, shows that every Laurent coefficient is orthogonal to $\eta$. Thus
$\langle \mc{F}_1,\eta\rangle=0$.

If the $\tau$-component occurs nontrivially for some theta data, this pairing yields,
at every finite place $v$, a nonzero local theta quotient relation
\[
 \Hom_{\SO(V'_v)\times\J_k(F_v)}
  \bigl(\omega_{\psi_v,V'_v,W_{k,v}},
        (\pi'_v)^\vee\otimes\tau_v\bigr)\ne0.
\]
The contragredient appears because our theta integral uses $f$ rather than
$\overline f$. Choose factorizable data on which the pairing is nonzero. At almost
all places $V'_v\simeq V^0_{n,v}$, the local vectors are spherical and
the local map is nonzero on the standard lattice function. Since
$\SO(V'_v)$ has index two in $\Ogp(V'_v)$, Frobenius reciprocity gives
\begin{multline*}
 \Hom_{\SO(V'_v)\times\J_k(F_v)}
  \bigl(\omega_{\psi_v,V'_v,W_{k,v}},(\pi'_v)^\vee\otimes\tau_v\bigr)
 \\
 =\Hom_{\Ogp(V'_v)\times\J_k(F_v)}
  \bigl(\omega_{\psi_v,V'_v,W_{k,v}},
   \Ind_{\SO(V'_v)}^{\Ogp(V'_v)}(\pi'_v)^\vee\otimes\tau_v\bigr).
\end{multline*}
The induced representation is a direct sum of at most two irreducible representations,
and the restriction of each contains $(\pi'_v)^\vee$. The map on the
right is nonzero on the standard lattice function because evaluation
at the identity recovers the original local map. This function is
invariant under the standard compact subgroup of $\Ogp(V'_v)$. Thus a
projection of the map is nonzero on this function for some spherical
constituent $\varrho_v$. It follows that $\varrho_v$ is an irreducible
quotient of $\Theta_{\psi_v,W_{k,v},V'_v}(\tau_v)$, and Howe duality
\cite{GT1,GT2,Wa90} gives
$\varrho_v\simeq\theta_{\psi_v,W_{k,v},V'_v}(\tau_v)$.

For an unramified irreducible representation of $\SO(V'_v)$, write
$\operatorname{Sat}(\cdot)$ for its multiset of standard Satake eigenvalues; for one
of $\Ogp(V'_v)$, use any irreducible constituent of its restriction to $\SO(V'_v)$,
the multiset being independent of the constituent. The theta integral defining
$\sigma_0$ gives a nonzero $\SO(V')(\A)$-invariant, $\J_{k-1}(\A)$-equivariant map
$\omega_{\psi,V',W_{k-1}}\otimes\pi'\to\sigma_{0,i}$ after projection
onto $\sigma_{0,i}$. The same argument with factorizable data gives,
at almost all places, a spherical irreducible representation
$\varrho'_v\simeq\theta_{\psi_v,W_{k-1,v},V'_v}(\sigma_{0,i,v})$ whose restriction to
$\SO(V'_v)$ contains $(\pi'_v)^\vee$. Kudla's unramified calculation \cite{Ku86},
\cite[Chapter~VI, Proposition~3.2]{Ku96}, gives
\begin{align*}
 \operatorname{Sat}(\varrho_v)
   &=\{1\}\sqcup\chi_{d,v}(\varpi_v)\operatorname{Sat}(\tau_v),\\
 \operatorname{Sat}(\varrho'_v)
   &=\{q_v,1,q_v^{-1}\}\sqcup\chi_{d,v}(\varpi_v)
                         \operatorname{Sat}(\sigma_{0,i,v}),
\end{align*}
and both left-hand sides equal $\operatorname{Sat}((\pi'_v)^\vee)$. Cancelling the
common eigenvalue $1$ and the quadratic twist gives
\[
 \operatorname{Sat}(\tau_v)
 =\operatorname{Sat}(\sigma_{0,i,v})\sqcup
   \{\chi_{d,v}(\varpi_v)q_v,\ \chi_{d,v}(\varpi_v)q_v^{-1}\}.
\]
If $\tau$ were globally generic, Remark~\ref{rem:ram} would bound every Satake
eigenvalue of $\tau_v$ in absolute value strictly below $q_v^{1/2}$. The displayed
eigenvalue of absolute value $q_v$ is a contradiction. Hence no cuspidal $\tau$
occurring in $\mc{F}_{\mathrm{cusp}}$ is globally generic, and all its generic
Whittaker coefficients vanish. This proves the lemma.
\end{proof}

\begin{prop}\label{prop:fob}
Let $n\ge2$, let $V'=V_3'\oplus V^\natural$ be as above, and let $\pi'$ be an
irreducible cuspidal automorphic representation of $\SO(V')(\A)$ such that
$\mc B_{V'}$ is nonzero on $\pi'$. Let $k_0$ be the first occurrence index of $\pi'$
in the tower $\{W_k\}$. Then $k_0\in\{n-1,n-2\}$, and the following hold.
\begin{enumerate}
\item If $k_0=n-1$, the lift $\Theta_{\psi,V',W_{n-1}}(\pi')$ is cuspidal and
$(\psi,c)$-generic.
\item If $k_0=n-2$, the lift $\Theta_{\psi,V',W_{n-2}}(\pi')$ is cuspidal and globally
generic. In particular, if $n=2$, then $V'$ is anisotropic and $\pi'$ is the trivial
representation.
\end{enumerate}
\end{prop}

\begin{proof}
By Proposition~\ref{prop:bwi}(i), the lift $\Theta_{\psi,V',W_{n-1}}(\pi')$ is nonzero
and $(\psi,c)$-generic, so $k_0\le n-1$. Suppose first that $n\ge3$.
The global Bessel period
restricts to a nonzero local Bessel functional on $\pi'_v$ at every place $v$. Choose
a finite place $v$ at which $V'_{3,v}$ is isotropic. Then $V'_{3,v}\simeq V_{3,v}$,
and extending such an isometry by the identity on $V^\natural$ identifies $V'_v$ with
$V^0_{n,v}$ and the Bessel data of $V'$ with those of $V_n^0$. Thus $\pi'_v$ is of
$\mu_{n-1,0,v}$-Bessel type with trivial smaller representation.
By unitarity, the conjugate functional on $(\pi'_v)^\vee$ has
character $\mu_{n-1,0,v}^{-1}$ and the same trivial smaller
representation. As in Proposition~\ref{prop:bwi}(ii), use the model
for $\psi_v^{-1}$ on $(V'_v)^{[-1]}$. In the rescaled basis the
inverse Bessel character is standard for these data.
Proposition~\ref{prop:tlv} with $t=n-1$ then gives local vanishing for
$(\pi'_v)^\vee$ below rank $n-2$, and hence $k_0\ge n-2$. For $n=2$
the bound is automatic.

If $k_0=n-1$, the lift is cuspidal by Rallis' tower property (Remark~\ref{rem:sot})
and $(\psi,c)$-generic by Proposition~\ref{prop:bwi}(i). If $k_0=n-2$ and $n\ge3$, the
lift $\Theta_{\psi,V',W_{n-2}}(\pi')$ is cuspidal for the same reason. If it were not
globally generic, Lemma~\ref{lem:nl} would make every generic Whittaker coefficient
vanish on $\Theta_{\psi,V',W_{n-1}}(\pi')$, contrary to Proposition~\ref{prop:bwi}(i).
If $n=2$ and $k_0=0$, the lift to $W_0=\{0\}$ is the functional
$f\mt\int_{[\SO(V')]}f(h)\,dh$. Its nonvanishing forces $\pi'$ to be trivial, since
the integral is an $\SO(V')(\A)$-invariant functional on $\pi'$. The constant
functions are cusp forms only when $[\SO(V')]$ is compact, that is, when $V'$ is
anisotropic. The resulting lift is the trivial representation of $\Sp_0$, which is
cuspidal and globally generic by our convention.
\end{proof}

\subsection{Bessel Fourier coefficients of theta lifts}
\label{sec:bfc}

We now study Bessel periods of theta lifts from symplectic groups. The following
theorem gives a family of residual representations with nonzero Bessel periods.

\begin{thm}\label{thm:rb}
Let $r\ge1$ and let $\sigma$ be an irreducible $(\psi,-c)$-generic cuspidal
automorphic representation of $\J_r(\A)$. Put $V=V_{r+2}^0$ and use its Bessel
decomposition with $\dim V_H=3$ as in Proposition~\ref{prop:bwi}. Then the theta lift
\[
 \wt\pi=\Theta_{\psi,W_r,V}(\sigma)
\]
is nonzero, irreducible and residual. For every $f\in\wt\pi$, the Bessel Fourier
coefficient $\mc C_{V,e,\psi}(f)$ is constant on $\SO(V_H)(\A)$, and the iterated
Bessel period $\mc B_{V,e,\psi}(f)$ converges absolutely. Moreover, $\mc B_{V,e,\psi}$
is nonzero on $\wt\pi$.
\end{thm}

To prove the theorem, we first compute Fourier coefficients of theta lifts in this
direction, treating both the Whittaker and Bessel cases. We then determine the
normalized constant terms and establish square-integrability and irreducibility for
the lifts in question.

Let $V$ be a quadratic space over $F$ with a decomposition \eqref{eqvd}, where $r\ge1$
and $(e,e)=2c$, and put $V_\circ=Fe\oplus V_H$, so that
$V=X_r\oplus V_\circ\oplus X_r^*$. We consider $\dim V_\circ=2$ or $4$, and write
$U=U_{V,r}$ and $\mu=\mu_{V,e,\psi}$. Thus the coefficient is Whittaker when
$\dim V_\circ=2$ and Bessel when $\dim V_\circ=4$. For $\beta\in F^\times$ we realize
$\omega_{\psi_\beta,V,W_r}=\omega_{\psi,V^{[\beta]},W_r}$ (Lemma~\ref{lem:psb}(i)) on
the mixed model $\mc S(W_r(\A)^r)\otimes\mc S((V_\circ\otimes Y_r^*)(\A))$ of
Lemma~\ref{lem:mix}, with $V^\perp=V_\circ$ and dual basis $e_{i,\beta}^*$ on $X_r^*$.
It differs from the Schr\"odinger model by a partial Fourier transform in
$(X_r\otimes Y_r^*)(\A)$ \cite[\S7.4]{GI16}, so by Poisson summation the theta kernel
is the sum of $(\omega_{\psi,V^{[\beta]},W_r}(g,h')\phi)(\w;\y)$ over
$(\w;\y)\in W_r(F)^r\times(V_\circ\otimes Y_r^*)(F)$. For $\phi$ in this model and
$\varphi\in\mc A_{\mathrm{cusp}}(\J_r)$ we write
$F_{\phi,\varphi}^{\beta}=\theta_{\psi_\beta,W_r,V}(\phi,\varphi)$, omitting $\beta$
when $\beta=1$. The character $\mu$ is formed with the fixed $\psi$ for every $\beta$.

\begin{prop}\label{prop:rb}
Let $\sigma$ be an irreducible cuspidal representation of $\J_r(\A)$, let
$\beta\in F^\times$, and let $N_r'=n'(S_r')$ be the Siegel unipotent subgroup of
$\J_r$. Put $\mathbf f_0=(f_1,\dots,f_r)$ and $\y_0=-e\otimes f_r^*$. With compatible
quotient measures, for $\varphi\in\sigma$ and $h\in H(\A)$,
\begin{equation}\label{eqrbc}
 \int_{[U]}F_{\phi,\varphi}^{\beta}(uh)\mu^{-1}(u)\,du
 =C_\beta(\phi,\varphi),
\end{equation}
where the following integral is absolutely convergent:
\begin{equation}\label{eqrbo}
 C_\beta(\phi,\varphi)
 =\int_{N_r'(\A)\bs\J_r(\A)}
    \big(\omega_{\psi,V^{[\beta]},W_r}(\one,h')\phi\big)
                    (\mathbf f_0;\y_0)
       W_\psi^{-\beta c}(\varphi)(h')\,dh'.
\end{equation} Some
$C_\beta(\phi,\varphi)$ is nonzero if and only if $\sigma$ is
$(\psi,-\beta c)$-generic. Consequently the iterated period, the integral of
\eqref{eqrbc} over $[H]$, converges absolutely and equals
$\operatorname{vol}([H])\,C_\beta(\phi,\varphi)$.
\end{prop}

\begin{proof}
Work on $V^{[\beta]}$ with the fixed character $\psi$ using
Lemma~\ref{lem:psb}(i). In the decomposition \eqref{eqvd}, the
rescaled basis $e_{i,\beta}^*=\beta^{-1}e_i^*$ gives
$(ux,e_{i,\beta}^*)_{V^{[\beta]}}=(ux,e_i^*)_V$ for every term
$x=e_{i+1}$ or $x=e$ in $\mu$, as in the proof of
Lemma~\ref{lem:psb}(ii). Thus the Bessel character and its stabilizer
are unchanged, and $(e,e)_{V^{[\beta]}}=2\beta c$. It suffices
therefore to treat $\beta=1$, with $c$ replaced by $\beta c$ in
the resulting identity. Write $C=C_1$ and $\omega=\omega_{\psi,V,W_r}$.

Let $U_{X_r}$ be the unipotent radical of the stabilizer of $X_r$. It consists of the
$u(t)s$ with $t\in\Hom(V_\circ,X_r)$ and $s\in S_r$, and $U=U_{X_r}\rtimes Z_r$, with
\[
 \mu(u(t)s)=\psi((te,e_r^*)),\qquad
 \mu(z)=\psi(z_{1,2}+\cdots+z_{r-1,r}).
\]
To analyze the left-hand side of \eqref{eqrbc}, put
\[
\mc P_{\phi,\varphi}(h)
 \coloneqq \int_{[U]}F_{\phi,\varphi}^{1}(uh)\mu^{-1}(u)\,du.
\]
Inserting the theta expansion of $F_{\phi,\varphi}^{1}$ gives
\[
\begin{aligned}
\mc P_{\phi,\varphi}(h)
 =\int_{[U]}\mu^{-1}(u)\int_{[\J_r]}
 \sum_{\substack{\w\in W_r(F)^r\\
                  \y\in(V_\circ\otimes Y_r^*)(F)}}
 (\omega_{\psi,V,W_r}(uh,h')\phi)(\w;\y)
 \varphi(h')\,dh'\,du.
\end{aligned}
\]
The sum of the absolute values of the theta summands has moderate
growth in $h'$ on a Siegel set, uniformly for $u$ in a compact set
of representatives of $[U]$. The rapid decrease of $\varphi$
therefore allows us to integrate the sum over $[U]\times[\J_r]$.
We first integrate over $[S_r]$ and then over the quotients for
$\Hom(V_\circ,X_r)$ and $Z_r$.

By \eqref{eqms}, the $[S_r]$-integral contributes the factor
\[
\int_{[S_r]}\psi\!\left(\tfrac12\operatorname{tr}
  (Gr(\w)s\wt w_r)\right)\,ds,
\]
so only tuples with $Gr(\w)=0$ survive. Put
\[
\mc I_r=\{\w\in W_r(F)^r:Gr(\w)=0\}.
\]

\emph{Linearly dependent tuples.} We first show that the contribution of
$\w\in\mc I_r$ with linearly dependent entries vanishes. Let $i$ be the least index
with $w_i\in\mathrm{Span}(w_1,\dots,w_{i-1})$. By \eqref{eqmz} and
Lemma~\ref{lem:mix}(i), $Z_r$ adds to each entry of $\w$ a combination of the
preceding ones and acts trivially on $\y$, so we may choose a representative with
$w_i=0$. Put $K=\mathrm{Stab}_{Z_r}(\w)$. Since $Z_r$ acts by conjugation on $U_{X_r}/S_r$ and
preserves $\mu$, the contribution of the $Z_r(F)$-orbit of $\w$
in the remaining $[\Hom(V_\circ,X_r)]$- and $[Z_r]$-integrations unfolds to
\[
 \int_{K(F)\bs Z_r(\A)}\mu(z)^{-1}\Psi_{\w}(z)\,dz,
\]
where $\Psi_{\w}(z)$ denotes the resulting $[\Hom(V_\circ,X_r)]$-integral at $\w$
(including the remaining $\y$-sum). Since $K$ fixes $\w$, changing variables in that
integral by conjugation gives $\Psi_{\w}(hz)=\Psi_{\w}(z)$ for $h\in K(\A)$. With
compatible quotient measures, the quotient integration formula gives
\[
\left(\int_{[K]}\mu(h)^{-1}\,dh\right)
\int_{K(\A)\bs Z_r(\A)}\mu(z)^{-1}\Psi_{\w}(z)\,d\dot z.
\]
If $i<r$, the root group $\{\one+aE_{i,i+1}\}$ lies in $K$ and
$\mu(\one+aE_{i,i+1})=\psi(a)$, so this factor is zero. If $i=r$, the maps $t$ with
image in $Fe_r$ satisfy $t^*\w=0$, since $w_r=0$, so their
lifts act trivially at $(\w;\y)$ by Lemma~\ref{lem:mix}(iii).
The commutators of the lifts lie in $S_r$, which acts trivially
because $Gr(\w)=0$. The restriction of $\mu(u(t))=\psi((te,e_r^*))$
to these maps is nontrivial, so the integral over
$[\Hom(V_\circ,X_r)]$ vanishes. Both arguments also occur in the proof of
Theorem~\ref{thm:wjv}.

By Witt's extension theorem, the linearly independent tuples in $\mc I_r$ form
a single $\J_r(F)$-orbit represented by $\mathbf f_0=(f_1,\ldots,f_r)$, with
pointwise stabilizer $N_r'(F)$. Unfolding
this orbit replaces the $[\J_r]$-integration and the orbit sum by
an integral over $N_r'(F)\bs\J_r(\A)$. In this step the summand at
$\w$ includes the sum over $\y$. The rational $\J_r$-action permutes
these summed terms, by invariance of the theta functional on the
second factor. The sum over $\w$ of their absolute values is bounded
by the original sum of absolute values. Unfolding this bound gives
absolute integrability of the regular-orbit expression before the
$t$-integration.

Write $\y=\sum_i y_i\otimes f_i^*$, with $y_i\in V_\circ$. Because
$\mathbf f_0\in Y_r^r$, formula \eqref{eqmt} applies to the $\Hom(V_\circ,X_r)$-action
without translating the $\y$-variable. Combining its character with
$\mu^{-1}(u(t))=\psi(-(te,e_r^*))$, the $t$-dependence is the character
\[
 t\longmapsto\psi\!\left(-\sum_{i=1}^r
       (t(y_i+\delta_{ir}e),e_i^*)\right).
\]
Since $t$ ranges over $\Hom(V_\circ,X_r)$, this character is trivial exactly when
$y_i=-\delta_{ir}e$ for every $i$, that is, when $\y=\y_0=-e\otimes f_r^*$. Thus it
remains to evaluate the open-orbit contribution at $\y_0$. For
fixed $h'$ and $z$ the $\y$-sum converges absolutely and uniformly
on compact representatives for the $t$-integration. After that
integration the absolute value of the contribution at $\y_0$ is
bounded by the $t$-integral of the absolute value of the summed
term. In particular, \eqref{eqrbu} below is absolutely convergent.

Since $h\in H(\A)$ acts only on the $V_\circ$-factor, fixes $\y_0$, and commutes
with $Z_r$, Lemma~\ref{lem:mix}(ii) and \eqref{eqwoa} allow us to remove it from
the integrand. Thus the left side of \eqref{eqrbc} is independent of $h$ and equals
\begin{equation}\label{eqrbu}
 \int_{[Z_r]}\mu^{-1}(z)\int_{N_r'(F)\bs\J_r(\A)}
   (\omega(z,h')\phi)(\mathbf f_0;\y_0)\,\varphi(h')\,dh'\,dz.
\end{equation}

\emph{The Whittaker coefficient.} Put
$\Phi_\phi(h')=(\omega(\one,h')\phi)(\mathbf f_0;\y_0)$. Since $N_r'$ fixes
$\mathbf f_0$, it acts only on the second factor (see after \eqref{eqmt}), and
\eqref{eqws} with $Gr(\y_0)=\diag(0,\dots,0,2c)$ gives
\[
 \Phi_\phi(n'(s')h')=\psi(c\,s'_{r,1})\,\Phi_\phi(h').
\]
Since $\mathbf f_0z=v'(z)\mathbf f_0$ and $\y_0z^{-1}=\y_0$, \eqref{eqmz} and
\eqref{eqwz} give $(\omega(z,h')\phi)(\mathbf f_0;\y_0)=\Phi_\phi(v'(z)^{-1}h')$.
Insert this into \eqref{eqrbu} and apply the quotient integration formula to
$N_r'(F)\subset N_r'(\A)$. For a representative $h_0'$ of $N_r'(\A)\bs\J_r(\A)$, the
inner integral over $[N_r']$ becomes
\[
\begin{aligned}
&\int_{[N_r']}\Phi_\phi(v'(z)^{-1}n'(s')h_0')
                \varphi(n'(s')h_0')\,ds'\\
&\qquad=\Phi_\phi(v'(z)^{-1}h_0')
       \int_{[N_r']}\varphi(n'(s')h_0')\psi(c\,s'_{r,1})\,ds'.
\end{aligned}
\]
The transformation of $\Phi_\phi$ in this identity uses that conjugation by $v'(z)$
preserves $N_r'$ and the coordinate $s'_{r,1}$. It also preserves Haar measure on
$N_r'$, so the substitution $h_0'=v'(z)h'$ preserves the quotient measure on
$N_r'(\A)\bs\J_r(\A)$. Combining the $[Z_r]$- and $[N_r']$-integrals then gives
$W_\psi^{-c}(\varphi)(h')$, by $\mu(z)=\mu_r'(v'(z))$ and
$\psi(c\,s'_{r,1})=\psi_{-c}(s'_{r,1})^{-1}$. This proves \eqref{eqrbc} and
\eqref{eqrbo}. The quotient integration formula and the triangle
inequality bound the absolute integral in \eqref{eqrbo} by the
absolute integral in \eqref{eqrbu}.

\emph{Nonvanishing.} If $W_\psi^{-c}$ vanishes on $\sigma$, then \eqref{eqrbo}
gives a zero coefficient for all data. For the converse, choose a pure tensor
$\varphi$ with $W_\psi^{-c}(\varphi)=\prod_vW_v$ and $W_v(\one)\ne0$, and take $\phi=\otimes_v(\phi_{1,v}\otimes\phi_{2,v})$. By
Lemma~\ref{lem:mix}(v), $C(\phi,\varphi)$ is the product of the integrals of
$\phi_{1,v}((h_v')^{-1}\mathbf f_0)\Lambda_v(h_v')$ over $N_r'(F_v)\bs\J_r(F_v)$,
where
$\Lambda_v(h_v')=(\omega_{\psi_v,V_\circ,W_r}(\one,h_v')\phi_{2,v})(\y_0)W_v(h_v')$ is
left $N_r'(F_v)$-invariant. For $v$ in a finite set $S$ containing the archimedean
places, take $\phi_{2,v}(\y_0)=1$ and $\phi_{1,v}$ from Lemma~\ref{lem:tf}(ii) for
$\mathbf f_0$, whose stabilizer is $N_r'$. Enlarge $S$ so that outside $S$ the
standard lattices are self-dual, $\y_0$ is primitive in the evaluation lattice, and
all data are unramified. There take $\phi_{1,v}$ and $\phi_{2,v}$ to be the standard
lattice functions and normalize $W_v(\one)=1$. Then $\Lambda_v$ is right
$\K_v'$-invariant, $\Lambda_v(\one)=1$, and
\[
 \Lambda_v(v'(z)h')
 =\psi_v(z_{1,2}+\cdots+z_{r-1,r})\Lambda_v(h'),
 \qquad z\in Z_r(F_v),
\]
since $v'(z)$ fixes $\y_0$. For $t=a(t_1,\dots,t_r)$, the Siegel Levi action
\eqref{eqml} gives
\[
 \Lambda_v(t)=\chi_{V_\circ,v}(t_1\cdots t_r)
 |t_1\cdots t_r|_v^{\dim V_\circ/2}
 \phi_{2,v}(t^{-1}\y_0)W_v(t).
\]
As $t^{-1}\y_0=t_r\y_0$, these are the hypotheses of Lemma~\ref{lem:oiSp}, with $m=r$
and $\R_{r,r}'=N_r'$. Hence every local factor outside $S$ is $1$.

Finally, $[H]$ has finite volume \cite[Theorem~5.6(i)]{Bo63}, as $H$ is trivial or
connected semisimple.
\end{proof}
In particular, for $V=V_{r+1}^0$ one has $V_\circ=V_{c,d}$, $V_H=Fe'$, $H=\{\one\}$
and $\mu=\mu_0$. By Lemmas~\ref{lem:kf} and~\ref{lem:osg}, for every
$(\psi,-\beta c)$-generic irreducible cuspidal $\sigma$ the lift
$\Theta_{\psi_\beta,W_r,V_{r+1}^0}(\sigma)$ and its restriction to
$\SO(V_{r+1}^0)(\A)$ are nonzero and $\mu_0$-generic. If $\dim V_\circ=4$, the Bessel Fourier coefficient of
$F^\beta_{\phi,\varphi}$ is the constant $C_\beta(\phi,\varphi)$ on
$\SO(V_H)(\A)$. For $V=V'$ as in Proposition~\ref{prop:bwi} with
$n=r+2$, this group is $\SO(V_3')(\A)$. By Lemma~\ref{lem:kf},
the coefficient is nonzero on
$\Theta_{\psi_\beta,W_r,V}(\sigma)$ exactly when $\sigma$ is
$(\psi,-\beta c)$-generic.

\subsection{First occurrence and residual theta lifts}

\begin{lem}\label{lem:rl2}
Let $r\ge1$, let $\sigma$ be a globally generic irreducible cuspidal representation of
$\J_r(\A)$, and let $V$ be a quadratic space over $F$ of dimension $2n$.
\begin{enumerate}
\item If $\Theta_{\psi,W_r,V}(\sigma)\ne0$, then $n\ge r$.
\item Set $n=r+2$. For $j\ge1$, let $X\subset V$ be a totally isotropic $j$-plane,
when one exists, and let $P_j=M_jN_j$ be its stabilizer in $\Ogp(V)$. Write
$V=X\oplus V_{n-j}\oplus X^*$, so $M_j\simeq\GL(X)\times\Ogp(V_{n-j})$.
For $V=V_n^0$ one can take $X_j$ whenever it is defined. At archimedean places,
choose the maximal compact subgroup of $\Ogp(V_{n-j})$ inside that of $\Ogp(V)$. The normalized
constant term $C_j(F):m\mt\delta_{P_j}^{-1/2}(m)F_{N_j}(m)$ on $M_j(\A)$ of
$F\in\Theta_{\psi,W_r,V}(\sigma)$ belongs to
\begin{equation}\label{eqrct}
 |\det|^{(j-3)/2}\boxtimes\Theta_{\psi,W_r,V_{n-j}}(\sigma),
\end{equation}
and the map $C_j$ is nonzero if and only if the smaller lift is nonzero. It is
surjective when that lift is irreducible, and it vanishes for $j\ge3$. Moreover,
$\Theta_{\psi,W_r,V}(\sigma)\subset\mc A^2(\Ogp(V))$.
\item If $\sigma$ is $(\psi,-c)$-generic and $V=V_{r+2}^0$, then
$\Theta_{\psi,W_r,V}(\sigma)$ is nonzero, irreducible and residual.
\end{enumerate}
\end{lem}

\begin{proof}
(i) Suppose that $n<r$. Replace $V$ by the first nonzero target
in its Witt tower and write $2n_0$ for its dimension. The lift
to the zero space is the integral of the cusp form on $[\J_r]$
and vanishes, so $1\le n_0\le n$. The first lift is cuspidal by
Rallis' tower property and irreducible by Lemma~\ref{lem:ti};
denote it by $\tau$. For almost all $v$ the data are unramified,
and $\sigma_v^\vee$ and $\tau_v$ correspond under the unramified
theta correspondence, since the source form is used without
complex conjugation. Kudla's calculation \cite{Ku86},
\cite[Chapter~VI, Proposition~3.2]{Ku96} then gives an eigenvalue
of absolute value $q_v^{\,r-n_0}\ge q_v$ in the standard Satake
parameter of $\sigma_v^\vee$. This multiset is also the standard
Satake multiset of $\sigma_v$, since taking the contragredient
inverts the eigenvalues, which come in reciprocal pairs. But
$\sigma$ is globally generic on the split group $\Sp_{2r}$, so
Remark~\ref{rem:ram} bounds their absolute values strictly below
$q_v^{1/2}$. This is a contradiction.

(ii) Let $F=\theta_{\psi,W_r,V}(\phi,\varphi)$, $\varphi\in\sigma$, with $\phi$ in the
mixed model $\mc S(((X^*\otimes W_r)\oplus(V_{n-j}\otimes Y_r^*))(\A))$. Rallis'
constant-term formula \cite[\S I.1]{Ra84} and the cuspidality of $\varphi$ give
\[
 F_{N_j}(ah)=|\det a|^r\,
 \theta_{\psi,W_r,V_{n-j}}(\phi(0;\cdot),\varphi)(h),
 \qquad a\in\GL(X)(\A),\ h\in\Ogp(V_{n-j})(\A).
\]
By Lemma~\ref{lem:mix}(ii), evaluation at $0$ in the first variable commutes with the
action of $\Ogp(V_{n-j})$. It thus takes Schwartz data finite under the larger compact
subgroup to data finite under the smaller one. Since
$\delta_{P_j}^{1/2}(a)=|\det a|^{n-(j+1)/2}$, the normalized term belongs to
\eqref{eqrct}.

For nonvanishing, take Schwartz data $\phi_0$ for the smaller lift and
$\varphi\in\sigma$ giving a nonzero value at some $h$. In the full Schwartz space, the
tensor $\phi_1\otimes\phi_0$ with $\phi_1(0)=1$ has evaluation $\phi_0$. The resulting
smooth theta form has $F_{N_j}(h)\ne0$. Lemma~\ref{lem:kf}, applied to $N_j$ with the
trivial character, gives a theta form finite under the larger compact subgroup with
the same nonvanishing. In the smooth realization, for $m_0\in M_j(\A)$,
\[
 C_j(\mf R(m_0)F)(m)
   =\delta_{P_j}^{1/2}(m_0)\,C_j(F)(mm_0).
\]
Thus $C_j$ is equivariant for the normalized Jacquet action, also
on the Lie algebra and compact types. Its image is a nonzero Levi
submodule when the smaller lift is nonzero, so it is surjective
if the smaller lift is irreducible. For $j\ge3$ the space $V_{n-j}$ has dimension $2r+4-2j<2r$, so (i)
gives vanishing in positive dimension. In dimension zero the lift is the integral of
$\varphi$ on $[\J_r]$, which is zero by cuspidality.

By the measure decomposition of Section~\ref{sec:gt}, $F\in\mc A^2(\Ogp(V))$ once the
restrictions $F_{\bt}=F(\cdot\,(\bt\cdot\e))|_{\SO(V)(\A)}$, $\bt\in\mu_2(\A)$, are
square-integrable; only finitely many $F_{\bt}$ occur, since $F$ is right-invariant
under an open compact subgroup at the finite places and there are finitely many
archimedean components of $\bt$. Each $F_{\bt}$ is the restriction of a theta lift,
with the compact subgroup conjugated as needed. The constant-term formula above
applies to these translates, and we apply Langlands' criterion \cite[I.4.11]{Mo95} to
them. A proper standard parabolic $P$ of $\SO(V)$ stabilizes an isotropic
flag with largest subspace $X$ of dimension $j=j_1+\cdots+j_t$, and
has Levi $\GL_{j_1}\times\cdots\times\GL_{j_t}\times\SO(V_{n-j})$.
We use $P_j$ for the stabilizer of this $X$, including either family
of maximal isotropic subspaces in split even dimension. By
transitivity, the cuspidal exponents along $P$ come from the
cuspidal projection of the normalized constant term of \eqref{eqrct}
along $P\cap M_j$. The term is zero for $j\ge3$. For $j=2$ the
$\GL_2$ character has zero cuspidal projection unless it is first
restricted by taking the constant term along the Borel of $\GL_2$.
Thus the only possible contributions are
\begin{itemize}
\item $P_1$, with Levi $\GL_1\times\SO(V_{n-1})$ and exponent $-1$;
\item $P_{1,1}\subset P_2$, with Levi $\GL_1\times\GL_1\times\SO(V_{n-2})$.
The normalized constant term along the upper triangular Borel $B_2$ of $\GL(X_2)$
multiplies the restriction of $|\det|^{-1/2}$ to $a=\diag(a_1,a_2)$
by $\delta_{B_2}^{-1/2}(a)$. The resulting character
\[
 |a_1a_2|^{-1/2}\,|a_1/a_2|^{-1/2}=|a_1|^{-1}
\]
has exponent $(-1,0)$.
\end{itemize}
If $r=1$ and $V_{n-2}$ is a split plane, the $j=2$ term vanishes.
Indeed, in the mixed model on $\mc S(W_1(\A))$ for this plane the
group $\J_1$ acts linearly. The zero vector contributes the integral
of $\varphi$ on $[\J_1]$, which is zero. Unfolding the single orbit
of nonzero vectors gives the constant term of $\varphi$ along the
unipotent stabilizer of a nonzero vector, so this contribution also
vanishes by cuspidality. In particular the parabolic $P_{1,1}$ in
split $\SO_6$ has zero constant term on these lifts.

In the remaining contributions, $\SO(V_{n-j})$ has no split
central torus, and its cuspidal factor contributes no exponent
on $A_P$. For $P_1$ the relative simple root is $(1)$ and the
exponent is $-(1)$. For a contributing $P_{1,1}$, the relative
simple roots are $(1,-1)$ and $(0,1)$ on its two $\GL_1$ factors,
and the exponent is $(-1,0)=-(1,-1)-(0,1)$. Thus Langlands'
criterion gives square-integrability of every $F_{\bt}$ and hence
of $F$.

(iii) By Proposition~\ref{prop:rb} with $\dim V_\circ=4$ and $2$, and
Lemma~\ref{lem:kf}, the lifts of $\sigma$ to $V_{r+2}^0$ and to $V_{r+1}^0$ are
nonzero. By (ii) with $j=1$, the former has a nonzero constant term along $P_1$, so it
is not cuspidal. It is square-integrable by (ii), hence irreducible by
Lemma~\ref{lem:ti}, and residual.
\end{proof}

\begin{proof}[Proof of Theorem~\ref{thm:rb}]
By Lemma~\ref{lem:rl2}(iii), $\wt\pi$ is nonzero, irreducible and residual.
Proposition~\ref{prop:rb}, with $\beta=1$ and $\dim V_\circ=4$, makes the Bessel
Fourier coefficient of every theta form constant on $\SO(V_H)(\A)$. This remains true
on their linear span. The outer integral is absolutely convergent and equals this
constant times $\operatorname{vol}([\SO(V_H)])$. The same proposition and
Lemma~\ref{lem:kf} give a vector of $\wt\pi$ for which the constant is nonzero. Since
the volume is finite and positive, the Bessel period is nonzero.
\end{proof}

\section{Non-tempered Bessel Gan--Gross--Prasad}\label{ch:ggp}
We apply the period--theta identities, the Rankin--Selberg criteria, and the residual
theta-lift construction of Section~\ref{ch:bso3} to $\SO_{2n}\times\SO_3$. We use
$\SO_{2n}$ and $\SO_{2n+1}$ for $\Hgp_n^0$ and $\Hgp_n^1$, respectively. The parameter
and $L$-factor conventions below apply to the symplectic lifts used in this section
and to the completed $L$-function comparison in Appendix~\ref{app:lf}.

\subsection{\texorpdfstring{Global $A$-parameters and $L$-packets}{Global A-parameters and L-packets}}\label{sec:ap}

Let $G_k$ be one of the groups $\SO_{2k}$, $\SO_{2k+1}$, $\Sp_{2k}$, or $\Mp_{2k}$. In
this section, we recall the construction of global $A$-parameters and their associated
packets for $G_k$. For full orthogonal groups appearing in theta lifts, we use the
standard parameters of their special orthogonal constituents, as explained below.

\subsubsection{\texorpdfstring{Discrete global $A$-parameters}{Discrete global A-parameters}}\label{ss:dap}
For a positive integer $j$, let $[j]$ denote the unique $j$-dimensional irreducible
representation of $\SL_2(\CC)$, so $[j]=\Sym^{j-1}(\CC^2)$ in the notation of
\cite[Section~9]{GGP20}. By convention, we set $[0]$ to be $0$. A global Arthur
parameter ($A$-parameter) for $G_k$ is defined as a formal finite direct sum:
\begin{equation}\label{eqap}
M = \bigoplus_{i=1}^{r} M_i \boxtimes [d_i],
\end{equation}
where each $M_i$ is an irreducible unitary self-dual cuspidal automorphic
representation of $\GL_{n_i}(\A)$. We write $M_i$ for $M_i\boxtimes[1]$ and $[j]$ for
$\II\boxtimes[j]$.

We say that a global $A$-parameter $M$ of $G_k=\SO_{2k}$ or $\Sp_{2k}$ (resp.
$G_k=\SO_{2k+1}$ or $\Mp_{2k}$) is \textbf{discrete} if the following conditions hold:
\begin{itemize}
    \item Each $d_i \ge 1$ is an integer satisfying the dimension identity:
    \[
    \sum_{i=1}^r n_i d_i = \begin{cases} 2k, & \text{if } G_k=\SO_{2k},\SO_{2k+1} \text{ or } \Mp_{2k} \\ 2k+1, & \text{if } G_k=\Sp_{2k} \end{cases};
    \]
    \item $M_i$ is of orthogonal type (i.e., $L(s, \Sym^2(M_i))$ has a pole at $s=1$)
    if $d_i$ is odd (resp. even);
    \item $M_i$ is of symplectic type (i.e., $L(s, \wedge^2(M_i))$ has a pole at
    $s=1$) if $d_i$ is even (resp. odd);
    \item The central characters $\omega_{M_i}$ of $M_i$ satisfy
    \[
    \prod_{i=1}^r \omega_{M_i}^{d_i}=
    \begin{cases}
    \chi_d, & G_k=\SO_{2k},\\
    1, & G_k=\Sp_{2k},\SO_{2k+1},\text{ or }\Mp_{2k}.
    \end{cases}
    \]
    \item The pairs $(M_i, d_i)$ are distinct.
\end{itemize}

For a self-dual cuspidal $M_i$, exactly one of $L(s,\Sym^2M_i)$ and $L(s,\wedge^2M_i)$
has a simple pole at $s=1$; for a non-self-dual $M_i$, neither does. A parameter is of
\textbf{orthogonal}, respectively \textbf{symplectic}, type when its summands
$M_i\boxtimes[d_i]$ are, and is \textbf{tempered (generic)} when every $d_i=1$.

\subsubsection{\texorpdfstring{Relevant $A$-parameters}{Relevant A-parameters}}
\label{ss:rp}

Let $M,N$ be discrete global $A$-parameters of opposite types. Following \cite[\S3]{GGP20}, the pair $(M,N)$ is \textbf{relevant}
if there are nonnegative integers $n_i,m_i$ and irreducible
unitary self-dual cuspidal representations $M_i$ of $\GL_{a_i}(\A)$ such that
\[
M=\bigoplus_{i=1}^t M_i\boxtimes[n_i],
\qquad
N=\bigoplus_{i=1}^t M_i\boxtimes[m_i],
\qquad
|n_i-m_i|=1
\quad (1\le i\le t).
\]
Here $[0]=0$, and the same $M_i$ may occur at several indices, provided that the
nonzero summands in each parameter remain pairwise distinct. Relevance requires the
existence of such a common indexing of the summands. Whenever $(M,N)$ is relevant, we
fix such a decomposition in what follows.

\subsubsection{\texorpdfstring{Local $L$-parameters and $L$-packets}{Local L-parameters and L-packets}}
\label{ss:lp}

Let $W(F_v)$ be the Weil group. At a finite place put
$WD(F_v)=W(F_v)\times\SL_2(\CC)$, and at an archimedean place put
$WD(F_v)=W(F_v)$. Let $\widehat G_k$ denote the
complex dual group of $G_k$. A generalized local $L$-parameter for $G_k$ is an
admissible homomorphism $\phi:WD(F_v)\to{}^LG_k$ with no boundedness condition on the
Weil image. It is tempered if the $\widehat G_k$-components of $\phi(W(F_v))$ form a
bounded set. We use the term local $L$-parameter in this generalized sense. Parameters
are taken up to conjugacy by $\widehat G_k$, with the outer-conjugacy convention below
in even orthogonal dimension.

In the standard representation, $\phi$ decomposes as
\[
 \bigoplus_a \rho_a|\cdot|^{s_a},\qquad s_a\in\RR,
\]
where each $\rho_a$ is an irreducible representation of $WD(F_v)$ with bounded Weil
image and $|\cdot|$ is pulled back from the normalized absolute value on $W(F_v)$. The
real numbers $s_a$ are the \emph{Langlands exponents} of $\phi$.

For $M$ as in \eqref{eqap}, we regard each local component $M_{i,v}$ as a
representation of $WD(F_v)$ via the local Langlands correspondence for general linear
groups. The localization $M_v:WD(F_v)\times\SL_2(\CC)\to{}^LG_k$ is the generalized
local $A$-parameter with standard form $\bigoplus_i M_{i,v}\boxtimes[d_i]$. The
additional $\SL_2$ is the Arthur factor and acts trivially if all $d_i=1$.

The associated $L$-parameter is
\[
 M_v^L(u)=M_v\big(u,\operatorname{diag}(|u|^{1/2},|u|^{-1/2})\big),
 \qquad u\in WD(F_v).
\]
In the standard representation this gives
\begin{equation}\label{eqalp}
 M_v^L=\bigoplus_{i=1}^r\bigoplus_{j=0}^{d_i-1}
 M_{i,v}|\cdot|^{\frac{d_i-1}{2}-j}.
\end{equation}
If the Arthur factor is trivial, $M_v^L$ is the restriction of $M_v$ to $WD(F_v)$. We
use the same convention for $N_v^L$.

Write $\Pi_{M_v^L}$ for the local $L$-packet on the relevant local group or pure inner
form. For $\Mp_{2k}$ it consists of genuine representations relative to $\psi_v$.

Let $V$ be a quadratic space of dimension $2n$ over $F_v$. The $L$-group of $\SO(V)$
is ${}^L\SO(V)=\SO_{2n}(\CC)\rtimes W(F_v)$. Fix a reflection $r_0\in\Ogp_{2n}(\CC)$
and put $\delta(w)=(1-\chi_{V,v}(w))/2$, where $\chi_{V,v}$ is the discriminant
character of $V$. The Weil action is conjugation by $r_0^{\delta(w)}$ and the standard
representation sends $(g,w)$ to $gr_0^{\delta(w)}$. Thus an $L$-parameter of $\SO(V)$
can be written in standard form as
\[
 \phi:WD(F_v)\longrightarrow\Ogp_{2n}(\CC),
 \qquad \det\phi=\chi_{V,v},
\]
with equivalence given by conjugacy under $\SO_{2n}(\CC)$.

We call the $\Ogp_{2n}(\CC)$-conjugacy class $[\phi]$ the \emph{standard parameter}.
It contains the $\SO_{2n}(\CC)$-classes of $\phi$ and $\phi^{r_0}=r_0\phi r_0^{-1}$,
which may coincide. For $\SO(V)$, $\Pi_\phi$ denotes the packet up to outer conjugacy,
interpreted as the union of the individual packets when they are given separately. We
likewise index the $L$-packets of the full orthogonal group $\Ogp(V)$ by $[\phi]$. In
particular, if $\wt\tau$ is irreducible on $\Ogp(V)(F_v)$ with standard parameter
$[\phi]$, every irreducible constituent of its restriction to $\SO(V)(F_v)$ belongs to
$\Pi_\phi$. For this compatibility, see \cite[\S3.3]{AG17} and \cite[Appendix~A]{CZ21}
at finite places, and \cite[Appendix~A]{CZ25} at real places. At complex places we use
the parametrization of \cite[\S1]{AB95} with the same convention. At an unramified
place the standard Satake eigenvalue multiset depends only on $[\phi]$, since
conjugation preserves the characteristic polynomial.

A local $L$-parameter is \textbf{almost tempered} if its Langlands exponents have
absolute value less than $\frac12$. For an unramified parameter at a finite place $v$,
this means that its standard Satake eigenvalues have absolute values in
$(q_v^{-1/2},q_v^{1/2})$.

For a discrete tempered global $A$-parameter $M$ as in \eqref{eqap}, the associated
$L$-parameter $M_v^L$ is the sum of the parameters of the unitary generic
representations $M_{i,v}$. The unitary dual classification \cite{Tad86,Vog86} gives
the strict exponent bound for each summand (at unramified places, see also
\cite[Corollary~2.5]{JS81I}). Thus $M_v^L$ is almost tempered, as are the members of
$\Pi_{M_v^L}$ by the compatibility of the local correspondence with Langlands
classification \cite{Art13,GI18,Ish24,Li24}. If $M_v$ has bounded Weil image, these
members are tempered.

\subsubsection{Automorphic packets and Satake parameters}
\label{ss:gp}

Let $\mc I(G_k)$ be the pure inner forms of $G_k$ and $\Pi_M^A(G_k')$ its discrete
automorphic representations with parameter $M$. The \textbf{global Arthur packet} is
\[
 \Pi_M^A=\bigsqcup_{[G_k']\in\mc I(G_k)}\Pi_M^A(G_k'),
\]
with the supporting group part of the data. In the symplectic and metaplectic cases
only one relevant pure inner form occurs; metaplectic packets are relative to $\psi$.

Every $\pi\in\Pi_M^A$ is unramified at almost all places. Let
$\{c_{1,i,v},\dots,c_{n_i,i,v}\}$ be the Satake parameters of the unramified
representation $M_{i,v}$. At every finite place $v$ where all the data are unramified,
the Satake parameter of $\pi_v$, after applying the standard representation of the
$L$-group, has eigenvalues given by the multiset
\begin{equation}\label{eqgs}
\bigcup_{i=1}^{r}\bigcup_{m=1}^{n_i}
\left\{
c_{m,i,v}q_v^{-\frac{d_i-1}{2}},
c_{m,i,v}q_v^{-\frac{d_i-1}{2}+1},
\dots,
c_{m,i,v}q_v^{\frac{d_i-1}{2}}
\right\}.
\end{equation}
On every pure inner form $G_k'$, membership in $\Pi_M^A(G_k')$ means that the
representation lies in the discrete spectrum and has the standard Satake
multisets \eqref{eqgs} at almost all places. Strong multiplicity one for
isobaric transfers determines $M$ from these multisets \cite{JS81}. This agrees with the quasi-split classification \cite{Art13},
the near-equivalence decompositions for even and odd orthogonal forms
\cite[Theorem~2.1]{CZ25}, \cite[Theorem~3.12]{Ish24}, and the metaplectic
classification \cite[\S5.1 and Theorem~5.4.1]{Li24}. For even orthogonal groups we use
the outer-conjugacy convention of Section~\ref{ss:lp}.

The local $A$-parameter $M_v$ also has the associated $L$-parameter $M_v^L$ defined
above. We define
\[
\Pi_M^L
\coloneqq
\left\{
\pi\in\Pi_M^A:
\pi_v\in\Pi_{M_v^L}
\text{ for every place }v
\right\},
\]
where for $\pi\in\Pi_M^A(G_k')$ the local packet $\Pi_{M_v^L}$ is taken on
$G_k'(F_v)$. This is the \textbf{automorphic $L$-packet}. If $M$ is globally tempered,
then $\Pi_M^L=\Pi_M^A$ \cite{Art13,GI18,Li24}, \cite[Theorem~3.14]{Ish24}.
For even orthogonal pure inner forms, this follows from \cite[Theorem~2.6]{CZ25}
and the restriction compatibility in Section~\ref{ss:lp}.

\begin{rem}\label{rem:ga}
Let $\pi$ be a globally generic cuspidal representation of a symplectic or quasi-split
special orthogonal group, and let $M$ be its discrete global $A$-parameter. The
standard lift of $\pi$ to a general linear group is an isobaric sum of pairwise
distinct unitary cuspidal representations \cite[Theorems~1.1 and~6.1]{CPS11} (see also
\cite{CKPS04} for split groups). For $\Sp_{2k}$ and split $\SO_m$, this is the
isobaric representation attached to $M$ by \cite[Theorem~B.1]{AHKO25}. For nonsplit
quasi-split $\SO_{2k}$, the identification follows from \eqref{eqgs} and strong
multiplicity one \cite{JS81}. In particular, the summands of $M$ have trivial Arthur
$\SL_2$-factor, so $M$ is tempered.
\end{rem}

\subsection{\texorpdfstring{$L$-functions of $A$-parameters}{L-functions of A-parameters}}

\subsubsection{\texorpdfstring{Definitions of local and global $L$-functions}{Definitions of local and global L-functions}}

Following \cite[\S 9]{GGP20}, we recall the definitions of the $L$-functions
associated with discrete global $A$-parameters. Let $\Pi_1$ and $\Pi_2$ be irreducible
cuspidal automorphic representations of $\GL_n(\A)$ and $\GL_m(\A)$, respectively, and
let $d_1,d_2$ be positive integers. For each place $v$ of $F$, we define the following
local $L$-functions:
\begin{align*}
&L(s,(\Pi_{1,v}\times\Pi_{2,v})\boxtimes[d_1])
\coloneqq
\prod_{i=0}^{d_1-1}
L\left(s+\frac{d_1-1}{2}-i,\Pi_{1,v}\times\Pi_{2,v}\right),\\[10pt]
&L(s,(\Pi_{1,v}\boxtimes[d_1])\times(\Pi_{2,v}\boxtimes[d_2]))\\
&\qquad\coloneqq
\prod_{k=0}^{\min\{d_1,d_2\}-1}
L\left(s,(\Pi_{1,v}\times\Pi_{2,v})\boxtimes[d_1+d_2-1-2k]\right).
\end{align*}
Here, $L(s,\Pi_{1,v}\times\Pi_{2,v})$ denotes the local Rankin--Selberg $L$-function,
equivalently the Artin $L$-function of the tensor product of the Weil--Deligne
representations associated with $\Pi_{1,v}$ and $\Pi_{2,v}$ under the local Langlands
correspondence.

For the trivial character $\II_v$ of $\GL_1(F_v)$, we set
\[
L(s,\Pi_{1,v}\boxtimes[d_1])
\coloneqq
\prod_{i=0}^{d_1-1}
L\left(s+\frac{d_1-1}{2}-i,\Pi_{1,v}\times\II_v\right).
\]

Let $\Sym^2$ and $\wedge^2$ denote the symmetric and exterior square representations,
respectively. For $\gamma\in\{\Sym^2,\wedge^2\}$, we define
\[
L(s,\gamma(\Pi_{1,v})\boxtimes[d])
\coloneqq
\prod_{i=0}^{d-1}
L\left(s+\frac{d-1}{2}-i,\gamma\circ\Pi_{1,v}\right),
\]
where $\Pi_{1,v}$ is identified with its Weil--Deligne representation.

Taking the product over all places, including the archimedean ones, we define the
completed $L$-functions by
\[
L(s,\cdot)\coloneqq\prod_v L(s,\cdot_v).
\]
In particular, we set
\[
L(s,\gamma(\Pi_1)\boxtimes[d])
\coloneqq
\prod_v L(s,\gamma(\Pi_{1,v})\boxtimes[d]),
\]
where $\gamma(\Pi_1)$ is understood as formal notation for the corresponding local
factors.

When $d_1=d_2=1$, the $L$-functions $L(s,\Pi_1\times\Pi_2)$ and $L(s,\gamma(\Pi_1))$
recover the standard completed Rankin--Selberg and symmetric/exterior square
$L$-functions, respectively. We also use the partial $L$-functions
\[
L^S(s,\cdot)\coloneqq\prod_{v\notin S}L(s,\cdot_v),
\]
where $S$ is a finite set of places containing all archimedean and relevant ramified
places.

For a cuspidal representation $\rho$ of $\GL_n$ and a finite-dimensional
representation $W$ of $\SL_2(\CC)$, we use the following formal decompositions:
\begin{align*}
\Sym^2(\rho\boxtimes W)
&\coloneqq
\left(\Sym^2(\rho)\boxtimes\Sym^2(W)\right)
\oplus
\left(\wedge^2(\rho)\boxtimes\wedge^2(W)\right),\\
\wedge^2(\rho\boxtimes W)
&\coloneqq
\left(\Sym^2(\rho)\boxtimes\wedge^2(W)\right)
\oplus
\left(\wedge^2(\rho)\boxtimes\Sym^2(W)\right).
\end{align*}

Now let $M=\bigoplus_\alpha V_\alpha$ and $N=\bigoplus_\beta W_\beta$ be two discrete
global $A$-parameters. We define the formal exterior and symmetric square
decompositions of $M$ by
\begin{align*}
\wedge^2(M)
&\coloneqq
\bigoplus_\alpha\wedge^2(V_\alpha)
\oplus
\bigoplus_{\alpha<\beta}(V_\alpha\otimes V_\beta),\\
\Sym^2(M)
&\coloneqq
\bigoplus_\alpha\Sym^2(V_\alpha)
\oplus
\bigoplus_{\alpha<\beta}(V_\alpha\otimes V_\beta).
\end{align*}

The product $L$-function associated with $M$ and $N$ is defined by
\[
L(s,M\times N)
\coloneqq
\prod_{\alpha,\beta}L(s,V_\alpha\times W_\beta).
\]
Similarly, the decompositions above define $L(s,\Sym^2(M))$ and $L(s,\wedge^2(M))$ by
multiplicativity over the formal direct-sum terms. The same conventions apply to
partial $L$-functions.

\subsubsection{\texorpdfstring{Extended central $L$-value}{Extended central L-value}}

Let $(M,N)$ be a relevant pair, with $M$ orthogonal and $N$ symplectic. Following
\cite[\S 9]{GGP20}, we define
\begin{equation}\label{eqecv}
L(s,M,N)
\coloneqq
\frac{L(s+\frac12,M\times N)}
{L(s+1,\wedge^2(M))\,L(s+1,\Sym^2(N))}.
\end{equation}
When the ratio is regular at $s=0$, its value $L(0,M,N)$ is called the
\textbf{extended central $L$-value}.

For symplectic $M$ and orthogonal $N$, define $L(s,M,N)\coloneqq L(s,N,M)$.
Then
\[
L(s,M,N)
=
\frac{L(s+\frac12,M\times N)}
{L(s+1,\Sym^2(M))\,L(s+1,\wedge^2(N))}.
\]
Thus $L(s,M,N)=L(s,N,M)$ for every relevant pair.

We recall the following definition and result from \cite{GGP20}, using the common
indexing of relevant pairs introduced in Section~\ref{ss:rp}.

\begin{defn}[{\cite[Definition~9.6]{GGP20}}]
\label{def:sp}
Let
\[
M=\bigoplus_{i=1}^{t}M_i\boxtimes[n_i],
\qquad
N=\bigoplus_{i=1}^{t}M_i\boxtimes[m_i]
\]
be a relevant pair of discrete global $A$-parameters, with the $M_i$ pairwise
inequivalent. An unordered pair of distinct indices $\{i,j\}$ is called
\textbf{special} if
\[
(n_i,m_i)=(m_j,n_j).
\]
Equivalently,
\[
\{(n_i,m_i),(n_j,m_j)\}
=
\{(k,k+1),(k+1,k)\}
\]
for some integer $k\ge0$. We denote by $\mc{S}(M,N)$ the set of special pairs.
\end{defn}

\begin{thm}[{\cite[Theorem~9.7]{GGP20}}]
\label{thm:ecv}
Let $(M,N)$ be a relevant pair of discrete global $A$-parameters with pairwise
inequivalent cuspidal data in the common indexing above, with $M$ orthogonal and $N$
symplectic. Then $L(s,M,N)$ is holomorphic at $s=0$, and
\[
\operatorname{ord}_{s=0}L(s,M,N)
=
\sum_{\{i,j\}\in\mc{S}(M,N)}
\operatorname{ord}_{s=1/2}
L(s,M_i\times M_j),
\]
where each unordered pair is counted once. In particular, if $\mc{S}(M,N)$ is empty,
then $L(0,M,N)\ne0$.
\end{thm}

By the symmetry of the definitions, Theorem~\ref{thm:ecv} also applies when $M$ is
symplectic and $N$ is orthogonal.

\subsection{The Bessel conjecture and the smaller packet}\label{sec:bcp}
Gan, Gross, and Prasad assume a canonical equivariant extension of the Bessel
period beyond the cuspidal spectrum \cite[Conjecture~9.1]{GGP20}. We take the Bessel Fourier coefficient
first and then integrate over the smaller group, as in Section~\ref{sec:bp}
and \cite[\S23]{GGP12}. Proposition~\ref{prop:rb} proves convergence for the
residual lifts used below. We state the necessity and existence assertions
for these periods. The conjecture for a fixed member also requires nonzero
local multiplicities at every place.

Let $V_m\subset V_n$ be nondegenerate quadratic spaces over $F$ of dimensions $m$ and
$n$, respectively, with $n>m$ and $n-m$ odd, and put $k=(n-m+1)/2$. Assume that the
orthogonal complement $V_m^\perp$ in $V_n$ is split, of Witt index $k-1$. Write
$\SO(V_n)$ and $\SO(V_m)$ for the corresponding special orthogonal groups.

A pair $\SO(V_n')\times\SO(V_m')$ is called a \textbf{relevant pure inner form} of
$\SO(V_n)\times\SO(V_m)$ if $V_m'\subset V_n'$ is a nondegenerate embedding, $V_n'$
and $V_m'$ have the same dimensions and discriminants as $V_n$ and $V_m$,
respectively, and $(V_m')^\perp\simeq V_m^\perp$ as quadratic spaces.

For the pair $\SO(V_n^0)\times\SO(V_3)$ of Section~\ref{sec:bpi}, the relevant pure
inner forms are precisely the pairs $\SO(V')\times\SO(V_3')$ considered there, up to
isometry of the embedded quadratic spaces: the orthogonal complement of $V_3'$ is
isometric to $V^\natural$, and $V_3'$ has the same discriminant as $V_3$.

For a discrete global $A$-parameter $M\times N$ of $\SO(V_n)\times\SO(V_m)$, let
\[
\Pi_{M\times N}^{\mathrm{rel}}\subseteq \Pi_M^A\times\Pi_N^A
\]
denote the set of pairs $(\pi_1',\pi_2')$ for which $\pi_1'$ and $\pi_2'$ are
automorphic members of the respective global Arthur packets on some relevant pure
inner form $\SO(V_n')\times\SO(V_m')$. As in Section~\ref{ss:gp}, the global Arthur
packets include representations on all pure inner forms. For each relevant pair,
write $(V_m')^\perp=\overline{V_{k-1}}\oplus Fe$ and use the Bessel period
$\mc B_{V_n',e,\psi}$ of Section~\ref{sec:bp}, with $r=k-1$ and $V_H=V_m'$.
For the pairs $\SO(V')\times\SO(V_3')$ used below, this is the period $\mc B_{V'}$
of Proposition~\ref{prop:bwi}.

For the Bessel pair, define the \textbf{relevant automorphic $L$-packet} by
\[
\Pi_{M\times N}^{\mathrm{rel},L}
\coloneqq
\Pi_{M\times N}^{\mathrm{rel}}
\cap\bigl(\Pi_M^L\times\Pi_N^L\bigr).
\]
Thus relevance of the underlying pure inner forms is imposed in addition to the
condition $\pi_v\in\Pi_{M_v^L}$ at every place. The global conjecture below is
formulated for Arthur packets. The necessity assertion of Theorem~\ref{thm:ggpSO} is
proved in that generality, and its existence assertion produces a member of this
smaller set.

\begin{con1}[Necessity and existence assertions of {\cite[Conjecture~9.1]{GGP20}}]\label{conj:bggp}
Let $M\times N$ be a discrete global $A$-parameter of a relevant orthogonal pair as
above.
\begin{enumerate}
\item If a member of $\Pi_{M\times N}^{\mathrm{rel}}$ has a nonzero Bessel period,
then $(M,N)$ is relevant.
\item If $(M,N)$ is relevant, then a Bessel-distinguished automorphic member of
$\Pi_{M\times N}^{\mathrm{rel}}$ exists if and only if $L(0,M,N)\ne0$.
\end{enumerate}
\end{con1}

For $N=[2]$, the automorphic $L$-packet of the smaller group is the singleton
$\{\II_{\SO_3(\A)}\}$ on split $\SO_3$. On an anisotropic local $\SO_3$ all
irreducible representations are tempered, so its local $L$-packet attached to $N_v^L$
is empty. Hasse--Minkowski therefore excludes every nonsplit global smaller space from
the relevant automorphic $L$-packet, whose associated larger group is the quasi-split
$\SO(V_n^0)$.

The Arthur packet is larger. Let $V_3'$ be a three-dimensional quadratic space with
the discriminant of the smaller space $V_3$ of the quasi-split pair. Then
$\Pi_N^A(\SO(V_3'))=\{\II\}$. Indeed, the trivial representation lies in the discrete
spectrum and has the Satake parameters $\{q_v^{1/2},q_v^{-1/2}\}$ at almost all
places. By the Jacquet--Langlands correspondence \cite{JL70} and the known bounds
towards the Ramanujan conjecture for $\GL_2$, no infinite-dimensional discrete
automorphic representation of $\SO(V_3')(\A)$ has these Satake parameters at almost
all places. A one-dimensional automorphic representation comes from a quadratic
Hecke character via the reduced norm. These Satake parameters force that character
to be trivial at almost all places, hence trivial by class field theory. Thus
$\Pi^{\mathrm{rel}}_{M\times N}$ consists of the pairs $\pi'\boxtimes\II$ with
$\pi'\in\Pi_M^A(\SO(V'))$, where $V'=V_3'\oplus V^\natural$ runs over the larger
spaces of Proposition~\ref{prop:bwi}.

We will use the following analytic fact.
\begin{fac}[{\cite[Section~9]{JPSS83}, \cite[Theorem~2.4]{CPS04RS}, \cite[Theorem~5.2]{Sha81}}]\label{fact:rs}
Let $\sigma_1$ and $\sigma_2$ be unitary cuspidal automorphic representations of
$\GL_n(\A)$ and $\GL_m(\A)$, respectively. Then the completed Rankin--Selberg
$L$-function $L(s,\sigma_1\times\sigma_2)$ satisfies the following properties:
\begin{itemize}
    \item It admits a meromorphic continuation to $\CC$ and has no zeros in
    $\operatorname{Re}(s)\ge1$.
    \item It is entire unless $n=m$ and
    $\sigma_2\simeq\sigma_1^\vee\otimes|\det|^{it}$ for some $t\in\RR$. In that case,
    its only poles are simple, at $s=-it$ and $s=1-it$.
    \item In particular, if $\sigma_1$ and $\sigma_2$ are self-dual, then
    $L(s,\sigma_1\times\sigma_2)$ has a pole at $s=1$ (equivalently, at $s=0$) if and
    only if $n=m$ and $\sigma_2\simeq\sigma_1$; the poles are then simple.
\end{itemize}
\end{fac}

We abbreviate $\mc B_{n-1,\psi}^0$ to $\mc B$; for the larger spaces $V'$ of
Proposition~\ref{prop:bwi} the Bessel period is $\mc B_{V'}$, and
$\mc B_{V_n^0}=\mc B$.

\subsubsection{\texorpdfstring{The case $\SO_{2n} \times \SO_3$}{The case SO(2n) x SO(3)}}
For $N=[2]$, relevance permits precisely the two parameter shapes in part (i) below:
the summand paired with $[2]$ has size $1$ or $3$, and every summand paired with $[0]$
has size $1$ (Section~\ref{ss:rp}).

\begin{thm}\label{thm:ggpSO}
Let $n\ge2$, let $M$ be a discrete global $A$-parameter of $\SO(V_n^0)=\SO_{2n}$, and
put $N=[2]$ for $\SO_3$.
\begin{enumerate}
\item \emph{Necessity.} Let $V'=V_3'\oplus V^\natural$ define a relevant pure inner
form, as in Proposition~\ref{prop:bwi}. Suppose that
$\pi'\boxtimes\II\in\Pi_{M\times N}^{\mathrm{rel}}$, $\pi'$ is cuspidal, and
$\mc B_{V'}(\pi')\ne0$. Then $(M,N)$ is relevant.

More precisely, the first occurrence index $k_0$ of $\pi'$ in the tower $\{W_k\}$ is
either $n-1$ or $n-2$, and
\[
 M=
 \begin{cases}
 \II_{\GL_1}\oplus M',
     & \text{if } k_0=n-1,\\[3pt]
 (\II_{\GL_1}\boxtimes[3])\oplus M'',
     & \text{if } k_0=n-2.
 \end{cases}
\]
In the first case $\chi_d M'$ is a discrete tempered $A$-parameter of $\Sp_{2n-2}$
and $\II_{\GL_1}\not\subset M'$. In the second case $\chi_d M''$ is a discrete
tempered $A$-parameter of $\Sp_{2n-4}$ for $n\ge3$, and $\chi_d M''=\II_{\GL_1}$
for $n=2$.

If $\pi'_v$ is generic at a finite place where $\SO(V')$ is quasi-split, then
$k_0=n-1$ and $M$ is tempered. In particular, a cuspidal member
$\pi\boxtimes\II\in\Pi_{M\times N}^{\mathrm{rel},L}$ with nonzero Bessel period and
$\pi_v$ $\mu_{0,v}$-generic at some finite place has tempered $M$.

\item \emph{Existence and uniqueness.}
If $(M,N)$ is relevant, then $L(0,M,N)\ne0$.
There is a representation $\pi$ of $\SO(V_n^0)(\A)$ with
\[
 \pi\boxtimes\II\in\Pi_{M\times N}^{\mathrm{rel},L},
 \qquad \mc B(\pi)\ne0.
\]
Moreover, $\pi\boxtimes\II$ is the unique member of $\Pi_{M\times N}^{\mathrm{rel},L}$
admitting a local Bessel model at every place. If $M$ is tempered, $\pi$ is cuspidal
and globally $\mu_0$-generic.

If $M$ is non-tempered, $\pi$ is residual with a nonzero constant Bessel Fourier
coefficient on $\SO(V_3)(\A)$; its iterated period has an absolutely convergent outer
integral. In this case, for $n=2$ one may take $\pi=\II_{\Hgp_2^0}$.

Thus a distinguished member also exists in $\Pi_{M\times N}^{\mathrm{rel}}$.
\end{enumerate}
\end{thm}

\begin{proof}[Proof of the necessity and existence assertions]
We first prove (i). Suppose that $\mc B_{V'}$ is nonzero on $\pi'$, and choose the
split symplectic Witt tower $\{W_k\}_{k\ge0}$. By Proposition~\ref{prop:fob}, the
first occurrence index $k_0$ of $\pi'$ is $n-1$ or $n-2$.

Suppose first that $k_0=n-1$. By Proposition~\ref{prop:fob}(i), the lift
$\Theta_{\psi,V',W_{n-1}}(\pi')$ to $\Sp_{2n-2}(\A)$ is nonzero, cuspidal and
$(\psi,c)$-generic. Since the cuspidal spectrum is semisimple, we may choose an
irreducible $(\psi,c)$-generic cuspidal constituent $\sigma$ of this lift. By
Remark~\ref{rem:ga}, $\sigma$ has a discrete tempered global $A$-parameter $N'$. At
almost all places $v$, the space $V'_v$ is isometric to $V_{n,v}^0$. As in the proof
of Lemma~\ref{lem:nl}, the local correspondence pairs $\sigma_v$ with a full
orthogonal representation whose restriction contains $(\pi'_v)^\vee$, since the theta
integral uses the source form without complex conjugation. The standard Satake
multisets of $(\pi'_v)^\vee$ and $\pi'_v$ agree, since the eigenvalues of an orthogonal
matrix are invariant as a multiset under inversion. Kudla's unramified correspondence
\cite{Ku86}, \cite[Chapter~VI, Proposition~3.2]{Ku96} thus gives
$M_v^L=\II_v\oplus\chi_{d,v}\phi_{\sigma_v}$. By Section~\ref{ss:gp}, this yields
$M=\II_{\GL_1}\oplus\chi_d N'$, so $N'$ is independent of the choice of $\sigma$.
Discreteness of $M$ gives $\II_{\GL_1}\not\subset\chi_d N'$. Consequently, $M$ is
tempered and $(M,N)$ is relevant.

Suppose $k_0=n-2$. By Proposition~\ref{prop:fob}(ii), the first lift has an
irreducible globally generic cuspidal constituent $\sigma_0$. For $n\ge3$, let
$N_0$ be its discrete tempered $A$-parameter, as in Remark~\ref{rem:ga}.
For $n=2$, put $N_0=\II_{\GL_1}$. At almost all places we have
\[
 M_v^L=|\cdot|_v\oplus\II_v\oplus|\cdot|_v^{-1}
            \oplus\chi_{d,v}\phi_{\sigma_{0,v}}.
\]
For $n\ge3$, this follows from the same unramified calculation with $(\pi'_v)^\vee$
at rank $n-2$. For $n=2$, we have $\pi'=\II$ by Proposition~\ref{prop:fob}(ii) and
$V'_v\simeq V_{2,v}^0$ at almost all places. The formula then follows from
Remark~\ref{rem:so4}, with $\phi_{\sigma_{0,v}}=\II_v$ at rank zero. Comparing
unramified parameters gives
\[
 M=(\II_{\GL_1}\boxtimes[3])\oplus\chi_dN_0.
\]
This parameter is relevant: index $\II_{\GL_1}\boxtimes[3]$ against
$\II_{\GL_1}\boxtimes[2]$ and the summands of $M''=\chi_dN_0$ against $0$.

If $\pi'_v$ is generic at a finite place at which $\SO(V')$ is quasi-split, then
$k_0=n-1$ by Proposition~\ref{prop:bwi}(ii). If
$\pi\boxtimes\II\in\Pi_{M\times N}^{\mathrm{rel},L}$, then the smaller space is split,
$V'=V_n^0$, and the hypothesis on $\pi_v$ is the one stated. This completes the proof
of assertion (i).

For (ii), first suppose that $M$ is tempered. Relevance gives $M=\II_{\GL_1}\oplus M'$
as in (i). The pairs of sizes $(1,2)$ and $(1,0)$ yield no special pair, so
$L(0,M,N)\ne0$ by Theorem~\ref{thm:ecv}.

The isobaric representation of $\GL_{2n}(\A)$ attached to $M$ has distinct orthogonal
cuspidal summands and central character $\chi_d$. By \cite[Theorem~9.2]{GRS11} with
$\alpha=d$, its descent is nonzero and cuspidal on $\SO(D_d)$, where
$D_d=\overline{V_{n-1}}\oplus V_{1/2,d}$. Scaling the form on $V_n^0$ by $(2c)^{-1}$
and taking $2ce_i^*$ as the dual vectors identifies $\SO(D_d)$ with $\Hgp_n^0$, with
the same standard Satake parameters. By \cite[Theorem~10.1]{GRS11}, an irreducible
descent constituent is generic for the transported datum. Remark~\ref{rem:wt} and
Lemma~\ref{lem:wt} give a $\mu_0$-generic cuspidal representation $\pi_1$ with the
prescribed Satake parameters at almost all places, hence with parameter $M$
(Section~\ref{ss:gp}). Since $M$ is tempered and $\Pi_N^L=\{\II\}$, we have
$\pi_1\boxtimes\II\in\Pi_{M\times N}^{\mathrm{rel},L}$. Corollary~\ref{cor:lm} gives
$\mc B(\pi_1)\ne0$ by relevance.

It remains to treat $M=(\II_{\GL_1}\boxtimes[3])\oplus M''$. Write
$\Lambda_F(s)=L(s,\II_{\GL_1})$ for the completed Dedekind zeta function. The
decompositions
\[
\begin{aligned}
 M\otimes[2]&=[4]\oplus[2]\oplus(M''\boxtimes[2]),\\
 \wedge^2M\oplus\Sym^2[2]
   &=2[3]\oplus(M''\boxtimes[3])\oplus\wedge^2M''
\end{aligned}
\]
give, after cancellation in \eqref{eqecv},
\[
 L(s,M,[2])=
 \frac{\Lambda_F(s-1)}
 {\Lambda_F(s+2)L(s+2,M'')L(s+1,\wedge^2M'')}.
\]
Write $M''=\bigoplus_i T_i$, with the $T_i$ pairwise distinct and of orthogonal type.
In $L(s,\wedge^2M'')=\prod_iL(s,\wedge^2T_i) \prod_{i<j}L(s,T_i\times T_j)$, the cross
factors are holomorphic and nonzero at $s=1$ by Fact~\ref{fact:rs}. The same holds for
each exterior-square factor, since $L(s,T_i\times T_i)=L(s,\Sym^2T_i)L(s,\wedge^2T_i)$
and the Rankin--Selberg and symmetric-square functions both have simple poles at $1$.
The factors at $s+2$ are holomorphic and nonzero at $s=0$, and the functional equation
makes $\Lambda_F(-1)$ finite and nonzero. Thus $L(s,M,[2])$ is holomorphic and nonzero
at $s=0$. For $n=2$, the determinant condition gives $M''=\chi_d$, and
Remark~\ref{rem:so4} below proves the assertion using the constant representation.
Henceforth let $n\ge3$ and put $r=n-2$.

The quadratic twist $N_0=\chi_d M''$ has dimension $2r+1$, pairwise distinct unitary
cuspidal summands of orthogonal type, and determinant $\chi_d^{2r+1}\det M''=1$.
Global descent \cite[Theorems~9.1 and~10.1]{GRS11} and Lemma~\ref{lem:wt} give a
$(\psi,-c)$-generic irreducible cuspidal representation $\sigma_0$ of $\J_r$ with
parameter $N_0$.

Put $\Theta_i=\Theta_{\psi,W_r,V_i^0}(\sigma_0)$ in the fixed tower of type $(d,c)$.
By Proposition~\ref{prop:rb} with $\beta=1$ and $\dim V_\circ=2$, the special
orthogonal restriction of $\Theta_{r+1}$ is $\mu_0$-generic. Lemma~\ref{lem:rl2}(i)
gives first occurrence at $k=r$ or $r+1$. The first lift $\Theta_k$ is cuspidal by the
tower property and irreducible by Lemma~\ref{lem:ti}.

Let $Q$ be the discrete global $A$-parameter of $\Theta_k$ given by
\cite[Theorem~2.1]{CZ25}, whose setting includes dimension two (see \cite[\S2]{CZ25}).
When $k=r=1$, $V_1^0$ is anisotropic by the proof of Lemma~\ref{lem:rl2}(ii). At
almost all finite places $v$, Kudla's unramified correspondence
\cite[Chapter~VI, Proposition~3.2 and \S4]{Ku96} gives
\[
 \begin{aligned}
 \phi_{(\Theta_k)_v}&=\II_v\oplus M''_v &&\text{if } k=r+1,\\
 \II_v\oplus\phi_{(\Theta_k)_v}&=M''_v &&\text{if } k=r,
 \end{aligned}
\]
using $N_0=\chi_d M''$. Here the local theta correspondence uses $\sigma_{0,v}^\vee$,
whose standard Satake multiset agrees with that of $\sigma_{0,v}$. Since the summands
of $M''$ have trivial Arthur factor, Section~\ref{ss:lp} gives $|\alpha|<q_v^{1/2}$
for every standard Satake eigenvalue $\alpha$ of $(\Theta_k)_v$ at these places.
If $Q$ had a summand $Q_i\boxtimes[d_i]$ with $d_i\ge2$, then at a common unramified
place the Satake eigenvalues $c_{m,i,v}$ of $Q_{i,v}$ would satisfy
$\prod_m|c_{m,i,v}|=1$ by unitarity of its central character.
Some $|c_{m,i,v}|$ would then be at least $1$, and \eqref{eqgs} would give an
eigenvalue of absolute value at least $q_v^{1/2}$. This contradiction shows that $Q$
is tempered.

By strong multiplicity one for the associated isobaric sums \cite{JS81}, for $k=r+1$
the multiset of cuspidal summands of $Q$ is obtained from that of $M''$ by adjoining
$\II_{\GL_1}$. Since $Q$ is discrete and tempered, those summands are distinct. Thus
$\II_{\GL_1}\not\subset M''$ and $Q=\II_{\GL_1}\oplus M''$ in this case. For $k=r$,
the same comparison gives $M''=\II_{\GL_1}\oplus Q$, and we put $M_2=Q$. Applying
\cite[Theorem~2.6]{CZ25} to $Q$ with the standard parameter convention of
Section~\ref{ss:lp} gives
\[
 \phi_{(\Theta_k)_v}=Q_v^L=
 \begin{cases}
  \II_v\oplus M''_v & \text{if } k=r+1,\\
  M_{2,v} & \text{if } k=r
 \end{cases}
\]
at every place $v$. These parameters are almost tempered by Section~\ref{ss:lp}.

By Theorem~\ref{thm:rb}, $\wt\pi=\Theta_{r+2}$ is irreducible and residual, with a
nonzero iterated Bessel period arising from a constant coefficient and an absolutely
convergent outer integral. Set $G=\Ogp(V_{r+2}^0)$ and $j=r+2-k$, and write
$\tau=|\det|^{(j-3)/2}\boxtimes\Theta_k$. Choose $\K_\infty$ compatible with $M_j$, so
that $\K_\infty\cap P_j(F_\infty)=\K_\infty\cap M_j(F_\infty)$. By
Lemma~\ref{lem:rl2}(ii), $C_j:\wt\pi\to\tau$ is nonzero. In the compact realization of
normalized induction, set
\[
 T_F(\kappa g_f)=C_j(\mf R(\kappa g_f)F),
 \qquad \kappa\in\K_\infty,\quad g_f\in G(\A_f).
\]
These translates belong to $\wt\pi$, so the values lie in $\tau$. The Levi covariance
of the constant term and its left $N_j(\A)$-invariance give the transformation rule of
normalized induction on $(\K_\infty\cap P_j(F_\infty))\times P_j(\A_f)$. For each
$g_f$ the values as $\kappa$ varies come from the finite-dimensional compact span of
$\mf R(g_f)F$. The extension by $G(F_\infty)=P_j(F_\infty)\K_\infty$ and the smooth
realization of $\tau$ is thus a $\K_\infty$-finite section. In this realization, for
$g\in G(\A)$ and $m\in M_j(\A)$,
\[
 T_F(g)(m)=\delta_{P_j}^{-1/2}(m)F_{N_j}(mg).
\]
Point evaluations are continuous on the smooth Levi realization at each finite level
by local Sobolev estimates. The formula shows equivariance for
$\K_\infty\times G(\A_f)$ and for the Lie algebra action, since right differentiation
commutes with integration over the compact quotient $[N_j]$. Hence $F\mt T_F$ is an
intertwining map in the category of Section~\ref{sec:bn}. It is nonzero because
$T_F(\one)=C_j(F)$, and injective by irreducibility of $\wt\pi$.

The target is the restricted tensor product of the local normalized inductions in the
same category. At a fixed place $v$, fix a pure tensor in the source away from $v$ and
take a linear functional on the complementary factors of the target, chosen so that
the resulting local map is nonzero. Irreducibility then gives
$\wt\pi_v\hookrightarrow |\det|_v^{(j-3)/2}\rtimes(\Theta_k)_v$ for every $v$.
Lemma~\ref{lem:lqp}(i) for $j=1$ and Lemma~\ref{lem:lqp}(ii) for $j=2$ give
\begin{equation}\label{eqrlp}
 \phi_{\wt\pi_v}
 =|\cdot|_v\oplus\II_v\oplus M''_v\oplus|\cdot|_v^{-1}
 =M_v^L .
\end{equation}
The special orthogonal restriction is residual, since the cuspidal projection on
$\Ogp(V_n^0)$ is computed cosetwise. Choose an irreducible constituent $\pi$ of this
restriction with nonzero period. By \eqref{eqrlp} and Section~\ref{ss:lp}, the
standard parameter of $\pi_v$ is $M_v^L$ at every place. The unramified parameters
identify its global parameter as $M$ (Section~\ref{ss:gp}), so $\pi\in\Pi_M^L$. As
$\II\in\Pi_N^L$, we obtain $\pi\boxtimes\II\in\Pi_{M\times N}^{\mathrm{rel},L}$.
\end{proof}

\begin{proof}[Uniqueness in Theorem~\ref{thm:ggpSO}]
For relevant $(M,N)$, the description of $\Pi_N^L$ reduces uniqueness
to the pair $V=V_n^0$, $H=\SO(V_3)$. At each place $v$, set $\phi=M_v^L$.
For a pair of admissible representations $(\pi_v,\rho_v)$, write
\[
 m_v(\pi_v,\rho_v)
 \coloneqq \dim\Hom_{D_{V,e}(F_v)}
 (\pi_v\boxtimes\rho_v,\mu_{V,e,\psi_v})
\]
for the Bessel multiplicity, with the Bessel datum understood. We first show that
\begin{equation}\label{eqgul}
 \sum_{\tau\in\Pi_{\phi}(\SO(V)(F_v))}m_v(\tau,\II_v)\le1.
\end{equation}
By relevance, $\phi$ contains the trivial representation. A reflection in its
nondegenerate trivial isotypic subspace centralizes $\phi$ and has determinant $-1$.
Thus its $\Ogp_{2n}(\CC)$-conjugacy class is a single $\SO_{2n}(\CC)$-conjugacy class.

Suppose first that $v$ is non-archimedean. The multiplicity bound of
\cite[Lemma~7.2]{CCW26} is stated for the full even orthogonal group
(cf.~\cite[Proposition~1.1]{MW12}). Since $\phi$ contains an odd-dimensional
orthogonal summand, each $\tau$ in its special orthogonal packet is the irreducible
restriction of a member $\wt\tau$ of the full orthogonal packet, which also contains
$\wt\tau\otimes\det$ \cite[Theorem~4.4(7),(8)]{CZ21}. If $m_v(\tau,\II_v)\ne0$, the
involution $\epsilon_H$ acting as $-\mathrm{Id}$ on $V_3$ and trivially on $V_3^\perp$
normalizes the Bessel subgroup and preserves the Bessel character. Thus the map
\[
 \ell\longmapsto\ell\circ\wt\tau(\epsilon_H)
\]
defines an involution on the one-dimensional space of Bessel functionals on $\tau$ and
hence acts by a sign. After a determinant twist if necessary, this sign is $1$. Thus
$\wt\tau$ admits a full orthogonal Bessel model with respect to the trivial
representation of $\Ogp(V_3)(F_v)$. Distinct $\tau$ give distinct such $\wt\tau$, so
\cite[Lemma~7.2]{CCW26} and local multiplicity one give \eqref{eqgul}.

Suppose next that $v$ is archimedean. Write
$\phi=\phi^+\oplus\phi_0\oplus(\phi^+)^\vee$, where $\phi^+$ consists of the summands
with positive Langlands exponents and $\phi_0$ is tempered. Put $a=\dim\phi^+$. Since
$\phi_0$ contains the trivial summand, $a\le n-1$, and the preceding reflection
argument applies to $\phi_0$ as well. Write $V_3=\Ha\oplus W_0$ with $\dim W_0=1$ and
take $V_0=W_0\oplus F_ve\oplus\Ha^{n-a-1}$, so that $V\simeq\Ha^a\oplus V_0$ and
$(V_0,W_0)$ is a Bessel pair. By the compatibility of the local Langlands
correspondence with Langlands classification, the members $\tau$ of $\Pi_\phi$ on
$\SO(V)(F_v)$ are Langlands quotients of standard modules $I(\tau_0)$ induced from
fixed general linear factors and $\tau_0\in\Pi_{\phi_0}(\SO(V_0)(F_v))$, with a fixed
standard parabolic subgroup. Distinct quotients correspond to distinct $\tau_0$. Let
$I_H$ be the standard module of $\II_v$ on $H(F_v)$, given by normalized induction of
$|\cdot|_v^{1/2}$ on its Borel Levi. By the quotient maps and \cite[Theorem~A]{Che23},
\[
 m_v(\tau,\II_v)\le m_v(I(\tau_0),I_H)
 =m_v(\tau_0,\II_{\SO(W_0)}).
\]
The last multiplicity is for the reduced Bessel datum. For $\dim V_0>2$, the
tempered local Gan--Gross--Prasad theorem \cite[Theorem~8.3.2]{Luo20} bounds the sum
of these multiplicities by one. If $\dim V_0=2$, the packet consists of a single
character of the torus $\SO(V_0)(F_v)$, and the reduced Bessel subgroup is trivial.
This gives \eqref{eqgul} in either case.

Let $\pi^\ast$ be the larger representation constructed above. In the residual case
with $n\ge3$, the constancy of the Bessel Fourier coefficient in Theorem~\ref{thm:rb}
extends to $(\pi^\ast)^\infty$ by continuity and density. Thus, by
Section~\ref{sec:bp}, the nonzero Bessel period of $\pi^\ast$ is continuous on
$(\pi^\ast)^\infty$ at each fixed finite level in both the cuspidal and residual cases
(the case of the trivial representation is immediate), and $\pi_v^\ast$ admits a local
Bessel model at every place $v$.

Now if $\pi'\boxtimes\II\in\Pi_{M\times N}^{\mathrm{rel},L}$ admits a local Bessel
model at every place, then \eqref{eqgul} gives $\pi'_v\simeq\pi_v^\ast$ for all $v$.
Thus $\pi'\simeq\pi^\ast$.
\end{proof}

\begin{rem}\label{rem:uniq}
The uniqueness assertion in Theorem~\ref{thm:ggpSO}(ii) concerns isomorphism classes
in the relevant automorphic $L$-packet $\Pi_{M\times N}^{\mathrm{rel},L}$, rather than
their multiplicities in the discrete spectrum. By contrast, global uniqueness fails on
the larger Arthur packet $\Pi_{M\times N}^{\mathrm{rel}}$ (cf.~\cite{GGP20}): already
for $n=2$ and $M=(\II_{\GL_1}\boxtimes[3])\oplus\chi_d$, the trivial pair
$\II_{\SO(V')}\boxtimes\II_{\SO(V_3')}$ lies in $\Pi_{M\times N}^{\mathrm{rel}}$ and
has nonzero Bessel period $\operatorname{vol}([\SO(V_3')])$ on every relevant pure
inner form $\SO(V')\times\SO(V_3')$ (cf.~Remark~\ref{rem:so4}), including anisotropic
forms $V'$, where $\II_{\SO(V')}$ is cuspidal. Within
$\Pi_{M\times N}^{\mathrm{rel},L}$, the smaller group must be split, so only the
quasi-split pair occurs among these examples.
\end{rem}

\begin{rem}\label{rem:so4}
Suppose that $n=2$ and $M=(\II_{\GL_1}\boxtimes[3])\oplus\chi_d$. Put $G=\Hgp_2^0$ and
$T_v=\SO(V_{c,d})(F_v)$. The parabolic subgroup $P_v$ stabilizing $F_ve_1$ has Levi
subgroup $F_v^\times\times T_v$ and modulus $\delta_{P_v}(a)=|a|_v^2$. The trivial
representation embeds in $|\cdot|_v^{-1}\rtimes\II_{T_v}$. Taking contragredients
identifies $\II_{G(F_v)}$ with the Langlands quotient of $|\cdot|_v\rtimes\II_{T_v}$,
since $\II_{T_v}$ is tempered. The standard parameter of $\II_{T_v}$ is
$\II_v\oplus\chi_{d,v}$. Hence the standard $L$-parameter of $\II_{G(F_v)}$ is
\[
 |\cdot|_v\oplus\II_v\oplus\chi_{d,v}
 \oplus|\cdot|_v^{-1}=M_v^L.
\]
Since $G$ is semisimple, its trivial representation is discrete automorphic by
\cite[Theorem~5.6(i)]{Bo63}, and is residual since $G$ has a proper $F$-parabolic
subgroup. Thus $\II_G\in\Pi_M^L$. Moreover, since $\U_{2,0}^0$ is trivial, we have
\[
 \mc B(\II_G)
 =\int_{[\SO(V_3)]}dh
 =\operatorname{vol}([\SO(V_3)])\ne0,
\]
where the volume is finite by the same theorem. This proves the existence assertion of
Theorem~\ref{thm:ggpSO}(ii) for non-tempered $M$ when $n=2$.
\end{rem}
\appendix
\section{Local test functions and unramified orbit integrals}\label{app:oi}
For the nonvanishing arguments in Sections~\ref{ch:wbt} and~\ref{ch:bso3}, we
construct test functions at the ramified places and compute the unramified orbit
integrals. The symplectic calculation applies to Proposition~\ref{prop:rb}. For
related constructions, see \cite[proof of Proposition~2]{FM17} and \cite[\S4.7]{Wa25}.

\subsection{Test functions on local orbits}

\begin{lem}\label{lem:tf}
Let $\mc X$ be a nondegenerate quadratic or symplectic space over $F_v$ and $G$ its
isometry group over $F_v$. In the quadratic case we may also take $G=\SO(\mc X)(F_v)$.
Let $H$ be the stabilizer in $G$ of a linearly independent tuple
$\mathbf x_0\in\mc X^m$.
\begin{enumerate}
\item The orbit $\mc O=G\mathbf x_0$ is locally closed in $\mc X^m$, and
$Hg\mt g^{-1}\mathbf x_0$ is a homeomorphism from $H\bs G$ onto $\mc O$.
\item Let $\Lambda\colon H\bs G\to\CC$ be continuous with $\Lambda(H)\ne0$. For every
open neighborhood $U$ of $\mathbf x_0$ there is a nonnegative $\phi\in C_c^\infty(U)$
such that
\[
 \int_{H\bs G} \phi(g^{-1}\mathbf x_0)\,\Lambda(Hg)\,d\dot g \ne 0 .
\]
The integral converges absolutely.
\end{enumerate}
\end{lem}

\begin{proof}
For the full isometry group, Witt's extension theorem identifies $\mc O$ with the
independent tuples having the same Gram matrix as $\mathbf x_0$. The Gram equations
are closed and independence is open, so $\mc O$ is locally closed. Since $G$ is
$\sigma$-compact and $\mc O$ is locally compact, the orbit map induces the
homeomorphism in (i) by \cite[Proposition~2.46]{Fol16}. The determinant-one subgroup
in the quadratic case is open of index at most two, so each of its orbits is open and
closed in the full orbit and has the same quotient description.

To see that the quotient measure of Section~\ref{sec:bn} applies, use a Witt
decomposition adapted to the span of the tuple. The full stabilizer then has a full
orthogonal or symplectic Levi factor, and the determinant of its action on the Lie
algebra of the unipotent radical is an algebraic character of that factor. Such
characters have order at most two for full orthogonal groups and are trivial for
symplectic groups. Thus the action preserves Haar measure on the unipotent radical, so
the full stabilizer is unimodular, as is its open determinant-one subgroup in the
quadratic case.

For (ii), scale $\Lambda$ so that $\Lambda(H)=1$. By (i), choose an open ball
$B\subset U$ about $\mathbf x_0$ such that $\mc O\cap B$ is closed in $B$ and
$\Re\Lambda>1/2$ there. Take $0\le\phi\in C_c^\infty(B)$ positive at $\mathbf x_0$ and
extend it by zero. At a finite place one may take the characteristic function of a
compact open ball. On the orbit, $\phi$ has compact support and positive integral, so
the integral in (ii) converges absolutely and has positive real part.
\end{proof}

At an archimedean place the test functions in (ii) need not be finite under the
maximal compact subgroup. The next lemma passes from the smooth theta lift to the
theta lift of Section~\ref{sec:gt}.

\begin{lem}\label{lem:kf}
Let $\varrho$, $\Theta(\varrho)$ and $\Theta^\infty(\varrho)$ be as in
Section~\ref{sec:gt}. Assume that the source quotient is compact or that the
source forms in $\varrho$ are rapidly decreasing on it. Let $N$ be a unipotent
subgroup of the target, $\chi$ a
character of $N(\A)$ trivial on $N(F)$, and $g$ a point of the target. If
$\int_{[N]}\mc F(ng)\chi^{-1}(n)\,dn\ne0$ for some $\mc F\in\Theta^\infty(\varrho)$,
then the same holds for some $\mc F\in\Theta(\varrho)$. In particular,
$\Theta(\varrho)\ne0$ if and only if $\Theta^\infty(\varrho)\ne0$.
\end{lem}

\begin{proof}
By linearity, it suffices to consider $\mc F=\theta(\phi,f)$ with
$\phi=\phi_\infty\otimes\phi_f$. Put
\[
L(\phi_\infty)=\int_{[N]}\mc F(ng)\chi^{-1}(n)\,dn
 =\int_{[N]}\theta(\phi_\infty\otimes\phi_f,f)(ng)\chi^{-1}(n)\,dn.
\]
In this proof we write the target variable $x$ first and the source variable $h$
second in the theta kernel. For $x=ng$ with $n$ ranging over compact representatives
of $[N]$, the kernel satisfies
\[
|\theta(\phi_\infty\otimes\phi_f;x,h)|
\le p(\phi_\infty)(1+\|h\|)^d,
\]
for some continuous seminorm $p$ and $d\ge0$, uniformly in $x$. By rapid decay of
$f$ or compactness of the source quotient, integration over that quotient gives
\[
\sup_{n\in[N]}|\mc F(ng)|
\le C_f p(\phi_\infty)
\]
for some constant $C_f$. Compactness of $[N]$ now gives
$|L(\phi_\infty)|\le C p(\phi_\infty)$ for some constant $C$. Thus $L$ is continuous
on the archimedean Schwartz space of the Weil representation. The Fourier
isomorphisms between the Schr\"odinger and mixed models are continuous for
the Schwartz topologies, so the same conclusion holds in the mixed models of
Section~\ref{ch:bso3}. The Weil action of $\K_\infty$ is continuous and the
$\K_\infty$-finite vectors are dense by Peter--Weyl. If $L\ne0$, it is therefore
nonzero on some $\K_\infty$-finite vector.
\end{proof}

\subsection{The unramified orthogonal orbit integral}\label{sec:oiO}
The ramified functions from Lemma~\ref{lem:tf} are completed by spherical data outside
a finite set. The lattice condition and the Bessel character bound the torus
coordinates in opposite directions, reducing the orbit integral to the compact
subgroup.

We retain the notation of the proof of Theorem~\ref{thm:bw}. Thus
$\mathbf{e}_0=(e_1,\dots,e_{k-1},e)$ with $k=n+\ve-1$ or $n+\ve$, the group
$\R_k^{\ve}$ is the stabilizer of $\mathbf{e}_0$ in $\G_n^{\ve}$, and
$v \colon Z_k \raw \G_n^{\ve}$ is the map defined there. Two properties of $v$ are
immediate from the explicit matrices given in that proof: for $z \in Z_k$,
\begin{equation}\label{eqvzo}
v(z)^{-1} \cdot \mathbf{e}_0=\mathbf{e}_0 \, z^{-1}
\qquad \text{and} \qquad
\mu_{k,\ve}\big(v(z)\big)=\psi\big(z_{1,2}+z_{2,3}+\dots+z_{k-1,k}\big).
\end{equation}
In particular $v(Z_k)$ normalizes $\R_k^{\ve}$: indeed $\R_k^{\ve}$ is the pointwise
stabilizer of $\mathbf{e}_0$, hence of its $F$-span $U$, and $v(z)U=U$ by
\eqref{eqvzo}.

Let $\T_k$ be the split torus acting by $e_i\mt t_i e_i$ and $e_i^*\mt t_i^{-1}e_i^*$
for $1\le i\le k-1$, and trivially on
\[
V_\circ\coloneqq (X_{k-1}\oplus X_{k-1}^*)^\perp=Fe\oplus V_{n,k}^{\ve}.
\]
We embed $\Ogp(V_\circ)$ in $\G_n^\ve$ by fixing $X_{k-1}\oplus X_{k-1}^*$. For $k=1$
the spaces $X_0,X_0^*$ are zero and $\T_1$ is trivial.

\begin{lem}\label{lem:bdec}
We have the factorization of sets
\[
\U_{n,k-1}^{\ve}
 =(\R_k^\ve\cap\U_{n,k-1}^{\ve})\,v(Z_k).
\]
Consequently, for every place $w$,
\begin{equation}\label{eqiwo}
\G_n^\ve(F_w)
 =\R_k^\ve(F_w)\,v(Z_k(F_w))\,\T_k(F_w)\,
   \Ogp(V_\circ)(F_w)\,\K_{n,w}^{\ve}.
\end{equation}
\end{lem}

\begin{proof}
The action of $\U_{n,k-1}^{\ve}$ on the ordered tuple $\mathbf e_0$ gives a surjective
homomorphism to $Z_k$, with kernel $\R_k^\ve\cap\U_{n,k-1}^{\ve}$; the matrices $v(z)$
give a section by \eqref{eqvzo}. The parabolic stabilizing the flag
$X_1\subset\cdots\subset X_{k-1}$ has Levi factor $\T_k\times\Ogp(V_\circ)$. Its
Iwasawa decomposition gives \eqref{eqiwo}. When $k=1$ this is the identity
$\G_n^\ve=\Ogp(V_\circ)$.
\end{proof}

\begin{lem}\label{lem:oiO}
Let $w$ be a finite place of $F$ with odd residue characteristic such that:
\begin{itemize}
\item the conductor of $\psi_w$ is $\OO_w$, and $c,d \in \OO_w^{\times}$, so that
$\lambda_{\ve} \in \OO_w^{\times}$;
\item $V(\OO_w)$ is the self-dual lattice with $\OO_w$-basis
\[
\begin{cases}
\{e_1,\dots,e_{n-1},e,e',e_{n-1}^*,\dots,e_1^*\},&\ve=0,\\
\{e_1,\dots,e_n,e,e_n^*,\dots,e_1^*\},&\ve=1,
\end{cases}
\]
and $L_w \coloneqq V(\OO_w)^k$ is the corresponding standard lattice of
$(V \otimes Y_k^*)(F_w) \simeq V(F_w)^k$; in particular $\mathbf{e}_0 \in L_w$;
\item $\wt{\varphi}'_w$ is fixed by $\K_{n,w}^{\ve}$, and
$\Lambda_w=\mc B_{k,\psi_w}^{\ve,+}(\wt{\varphi}'_w)$ is normalized so that
$\Lambda_w(\one)=1$.
\end{itemize}
Let $\phi_{0,w}$ be the characteristic function of $L_w$. Then
\[
F(g) \coloneqq \phi_{0,w}\big(g^{-1} \cdot \mathbf{e}_0\big) \, \Lambda_w(g), \qquad g \in \G_n^{\ve}(F_w),
\]
is the characteristic function of $\R_k^\ve(F_w)\K_{n,w}^\ve$. Its support
modulo $\R_k^\ve(F_w)$ is compact. Thus the orbit integral converges absolutely
and satisfies
\[
\mc{I}_w(\phi_{0,w})=\mathrm{vol}\big(\R_k^{\ve}(\OO_w) \bs \K_{n,w}^{\ve}\big)=1 ,
\]
since $\R_k^\ve(F_w)\cap\K_{n,w}^{\ve}=\R_k^\ve(\OO_w)$ and both integral subgroups
have volume $1$ with the compatible measures of Section~\ref{sec:bn}. If
$V_{n,k}^\ve\ne0$, the same holds for the special orthogonal Bessel model,
intersecting the stabilizer and compact subgroup with $\Hgp_n^\ve(F_w)$.
\end{lem}

\begin{proof}
Since $\K_{n,w}^{\ve}$ preserves $L_w$ and fixes $\wt{\varphi}'_w$, the function $F$
is left $\R_k^{\ve}(F_w)$-invariant and right $\K_{n,w}^{\ve}$-invariant, and
$\Lambda_w \equiv 1$ on $\K_{n,w}^{\ve}$. If $g=r\kappa$ with $r \in \R_k^{\ve}(F_w)$
and $\kappa \in \K_{n,w}^{\ve}$, then
$\phi_{0,w}(g^{-1} \cdot \mathbf{e}_0)=\phi_{0,w}(\kappa^{-1} \cdot \mathbf{e}_0)=1$
and $\Lambda_w(g)=1$; hence $F \equiv 1$ on $\R_k^{\ve}(F_w)\K_{n,w}^{\ve}$.

Conversely, suppose $F(g)\ne0$. By \eqref{eqiwo}, write $g=r\,v(z)t\alpha\kappa$,
where $r\in\R_k^\ve(F_w)$, $z\in Z_k(F_w)$, $t\in\T_k(F_w)$,
$\alpha\in\Ogp(V_\circ)(F_w)$ and $\kappa\in\K_{n,w}^{\ve}$. For $\Hgp_n^\ve(F_w)$ use
Iwasawa decomposition for the same flag with $\alpha\in\SO(V_\circ)(F_w)$ and
$r,\kappa$ of determinant $1$. Since $r$ fixes $\mathbf e_0$ and $\kappa$ preserves
the lattice,
\[
\alpha^{-1}t^{-1}\cdot(\mathbf e_0z^{-1})\in L_w.
\]
The $i$-th entry of $\mathbf e_0z^{-1}$ is $\sum_{j\le i}(z^{-1})_{j,i}e_j$ for $i<k$,
and its last entry is $e+\sum_{j<k}(z^{-1})_{j,k}e_j$. Thus the coefficient of $e_i$
in the $i$-th entry gives
\begin{equation}\label{eqlco}
|t_i|_w\ge1\qquad(1\le i<k),
\end{equation}
while projection of the last entry to $V_\circ$ gives
$y\coloneqq\alpha^{-1}e\in V_\circ(\OO_w)$.

We claim that $\alpha$ can be absorbed into $\R_k^\ve(F_w)$ and $\K_{n,w}^{\ve}$.
Indeed, $(y,y)=(e,e)=2\lambda_\ve$ is a unit. The identity
\[
(y-e,y-e)+(y+e,y+e)=4(e,e)
\]
shows that at least one of $y-e,y+e$ has unit norm. Reflection in a vector of unit
norm preserves the integral lattice. Reflection in $y-e$ sends $y$ to $e$; if $y+e$
has unit norm, reflection in $y+e$, followed by reflection in $e$, does so. Thus
$\kappa_\circ y=e$ for some $\kappa_\circ\in\Ogp(V_\circ)(\OO_w)$. In the special
orthogonal case, left multiplication by $\e_k$ if necessary gives $\det\kappa_\circ=1$
while preserving this equality and the lattice. Write $\alpha=h_\circ\kappa_\circ$
with $h_\circ e=e$. The element $h_\circ$ lies in $\R_k^\ve(F_w)$ and commutes with
$v(z)t$, by their explicit matrices. Absorbing $h_\circ$ and $\kappa_\circ$ gives
$g=r\,v(z)t\kappa$. If $k=1$, it already gives $g\in\R_1^\ve(F_w)\K_{n,w}^{\ve}$;
henceforth assume $k\ge2$.

Now $v(Z_k) \subset \U_{n,k-1}^{\ve}$, so the left $\R_k^\ve(F_w)$-invariance and
right $\K_{n,w}^{\ve}$-invariance of $\Lambda_w$ give
$\Lambda_w(g)=\mu_{k,\ve,w}(v(z))\Lambda_w(t)$ and therefore $\Lambda_w(t) \ne 0$.
Recall that
\[
\mu_{k,\ve,w}(u)=\psi_w\big((ue_2,e_1^*)+\dots+(ue_{k-1},e_{k-2}^*)+
(ue,e_{k-1}^*)\big).
\]
For $a\in\OO_w$ and $1\le i\le k-1$, put $u_i(a)=v(\one+aE_{i,i+1})$. The explicit
matrices and $2\lambda_\ve\in\OO_w^\times$ show that
$u_i(a)\in\U_{n,k-1}^\ve(\OO_w)\subset\K_{n,w}^{\ve}$. Its $i$-th character coordinate
is $a$ and the other character coordinates vanish, so conjugation by $t$ gives
\[
\mu_{k,\ve,w}\big(t\,u_i(a)\,t^{-1}\big)=
\begin{cases}
\psi_w\big(t_it_{i+1}^{-1}a\big), & 1 \le i \le k-2,\\
\psi_w\big(t_{k-1}a\big), & i=k-1,
\end{cases}
\]
since $t$ acts by $e_j \mt t_je_j$ and fixes $e$. The right
$\K_{n,w}^{\ve}$-invariance of $\Lambda_w$ and its covariance under $\U_{n,k-1}^{\ve}$
give
\begin{align*}
\Lambda_w(t)&=\Lambda_w\big(t\,u_i(a)\big)=\Lambda_w\big((t\,u_i(a)\,t^{-1})\,t\big)\\
&=\mu_{k,\ve,w}\big(t\,u_i(a)\,t^{-1}\big)\Lambda_w(t).
\end{align*}
Since $\Lambda_w(t) \ne 0$ and $\psi_w$ has conductor $\OO_w$, this forces
$t_it_{i+1}^{-1} \in \OO_w$ for $i \le k-2$ and $t_{k-1} \in \OO_w$, that is,
\begin{equation}\label{eqbco}
|t_1|_w\le |t_2|_w\le\dots\le |t_{k-1}|_w\le1.
\end{equation}
Combining \eqref{eqlco} and \eqref{eqbco} gives $t \in \T_k(\OO_w)$. Then $t^{-1}$
preserves $L_w$, so that $\phi_{0,w}$ does not vanish at $\mathbf{e}_0z^{-1}$, which
by the description of the entries above forces $(z^{-1})_{j,i} \in \OO_w$ for all
$j<i$, that is $z \in Z_k(\OO_w)$. Hence
$g=r\,v(z)t\kappa\in\R_k^\ve(F_w)\K_{n,w}^{\ve}$, as required.
\end{proof}

\subsection{The unramified symplectic orbit integral}\label{sec:oiSp}

Let $1\le r\le m$, put $\mathbf f_r=(f_1,\dots,f_r)\in W_m^r$, and let $\R_{m,r}'$ be
its pointwise stabilizer in $\J_m$. Let $\N_{m,r}'$ be the unipotent radical of the
parabolic stabilizing $Y_r$. In the notation of Section~\ref{sec:sp},
\[
 \R_{m,r}'=\Sp(W_{m,r})\ltimes\N_{m,r}'.
\]
For $r=m$ this is the Siegel unipotent subgroup $N_m'$. Embed $Z_r$ in $\J_m$ by
letting $v_r'(z)$ act as $z$ on $Y_r$, as its inverse transpose on $Y_r^*$, and
trivially on $W_{m,r}$. View $\T_r'$ as the subgroup with elements
$t=a(t_1,\dots,t_r)$ acting by
\[
 tf_i=t_if_i,\qquad tf_i^*=t_i^{-1}f_i^*\quad(1\le i\le r),
\]
and trivially on $W_{m,r}$. Put $\nu_r(v_r'(z))=\psi(z_{1,2}+\cdots+z_{r-1,r})$. For
$r=m$ the notation $v_m'(z)$ agrees with $v'(z)$ of Section~\ref{sec:wd}.

\begin{lem}\label{lem:sdec}
The subgroup $v_r'(Z_r)$ normalizes $\R_{m,r}'$, and
\begin{equation}\label{eqvzs}
 (v_r'(z))^{-1}\mathbf f_r=\mathbf f_rz^{-1}.
\end{equation}
For every place $w$ of $F$,
\begin{equation}\label{eqiws}
 \J_m(F_w)=\R_{m,r}'(F_w)\,v_r'(Z_r(F_w))\,
                 \T_r'(F_w)\,\K_w'.
\end{equation}
\end{lem}

\begin{proof}
The matrix action gives \eqref{eqvzs}. Since $v_r'(z)$ preserves the span of the
frame, it normalizes its pointwise stabilizer. The parabolic stabilizing $Y_r$ has
Levi $\GL(Y_r)\times\Sp(W_{m,r})$. Its Iwasawa decomposition, followed by the Iwasawa
decomposition $\GL_r(F_w)=Z_r(F_w)\T_r'(F_w)K_{\GL_r,w}$, gives \eqref{eqiws}: the
remaining symplectic factor lies in $\R_{m,r}'$, and $K_{\GL_r,w}$ embeds in $\K_w'$.
\end{proof}

\begin{lem}\label{lem:oiSp}
Let $w$ be a finite place at which $\psi_w$ has conductor $\OO_w$. Put
$L_w=W_m(\OO_w)^r$ and let $\phi_{1,w}$ be its characteristic function. Let
$\Lambda_w$ be a continuous function on $\R_{m,r}'(F_w)\bs\J_m(F_w)$ that is right
$\K_w'$-invariant, with $\Lambda_w(\one)=1$. Assume that
\begin{equation}\label{eqld}
\begin{split}
 \Lambda_w(v_r'(z)g)&=\nu_{r,w}(v_r'(z))\Lambda_w(g),\\
 \Lambda_w(t)&=\eta_w(t)\phi_{2,w}^0(t^{-1}\y_0)
                         \Lambda_w^0(t),\qquad t\in\T_r'(F_w),
\end{split}
\end{equation}
where $\eta_w(t)\ne0$, $\Lambda_w^0(\one)=1$, and $\phi_{2,w}^0$ is the characteristic
function of a lattice $L_w^0$ in a finite-dimensional $\T_r'$-module. Here $\y_0$ is a
nonzero primitive vector of $L_w^0$, that is, $L_w^0\cap F_w\y_0=\OO_w\y_0$, and
$t^{-1}\y_0=t_r\y_0$. Then
\[
 g\longmapsto\phi_{1,w}(g^{-1}\mathbf f_r)\Lambda_w(g)
\]
is the characteristic function of $\R_{m,r}'(F_w)\K_w'$. Consequently the orbit
integral converges absolutely and
\[
 \int_{\R_{m,r}'(F_w)\bs\J_m(F_w)}
   \phi_{1,w}(g^{-1}\mathbf f_r)\Lambda_w(g)\,dg
 =\operatorname{vol}\bigl(\R_{m,r}'(\OO_w)\bs\K_w'\bigr)=1.
\]
\end{lem}

\begin{proof}
The integrand is left $\R_{m,r}'(F_w)$-invariant and right $\K_w'$-invariant, and
equals $1$ on $\R_{m,r}'(F_w)\K_w'$. Suppose it is nonzero at $g$. By
Lemma~\ref{lem:sdec}, write $g=b\,v_r'(z)t\kappa$ with $b\in\R_{m,r}'(F_w)$,
$z\in Z_r(F_w)$, $t=a(t_1,\dots,t_r)$, and $\kappa\in\K_w'$. Since $\kappa$ preserves
the lattice, the frame condition is $t^{-1}(\mathbf f_rz^{-1})\in L_w$. Its $i$-th
entry has $f_i$-coefficient $t_i^{-1}$, so
\begin{equation}\label{eqlcs}
 |t_i|_w\ge1\qquad(1\le i\le r).
\end{equation}
The covariance gives $\Lambda_w(t)\ne0$. For $i<r$ and $a\in\OO_w$, put
$u_i(a)=v_r'(\one+aE_{i,i+1})\in\K_w'$. Right invariance and the first identity in
\eqref{eqld} give
\[
 \Lambda_w(t)=\Lambda_w(tu_i(a))
 =\psi_w(t_it_{i+1}^{-1}a)\Lambda_w(t).
\]
The conductor condition therefore implies
\begin{equation}\label{eqsrc}
 |t_1|_w\le\cdots\le|t_r|_w.
\end{equation}
By the second identity in \eqref{eqld}, $t_r\y_0\in L_w^0$. Primitivity gives
$|t_r|_w\le1$. Together with \eqref{eqlcs} and \eqref{eqsrc}, this puts $t$ in
$\T_r'(\OO_w)$. The frame condition now gives $\mathbf f_rz^{-1}\in L_w$. Its entries
force $z^{-1}\in Z_r(\OO_w)$, hence $g\in\R_{m,r}'(F_w)\K_w'$.

Finally, $\R_{m,r}'=\Sp(W_{m,r})\ltimes\N_{m,r}'$ is unimodular: its factors are
unimodular and the determinant of the action on $\Lie(\N_{m,r}')$ is an algebraic
character of the symplectic factor, hence trivial. Its intersection with $\K_w'$ is
$\R_{m,r}'(\OO_w)$. The quotient measure of Section~\ref{sec:bn}, with both integral
subgroups of volume $1$, gives the asserted integral.
\end{proof}

\section{Full and special orthogonal theta lifts}\label{app:os}
We compare Whittaker--Bessel periods and theta lifts under restriction from $\Ogp(V)$
to $\SO(V)$. This comparison is used in Sections~\ref{ch:wbt} and~\ref{ch:blf}; in odd
dimension it accounts for every automorphic extension of an $\SO(V)$-representation.

\begin{lem}\label{lem:osg}
Let $\ve \in \{0,1\}$ and let $\wt{\pi}$ be an automorphic representation of
$\G_n^{\ve}(\A)$. Then $\wt{\pi}$ is $\mu_{\ve}$-generic if and only if
$\Res(\wt{\pi})=\wt{\pi}|_{\Hgp_n^{\ve}(\A)}$ is $\mu_{\ve}$-generic as an automorphic
representation of $\Hgp_n^{\ve}(\A)$.
\end{lem}

\begin{proof}
For $\wt{\varphi} \in \mc{A}(\G_n^{\ve})$ put
\[
\begin{aligned}
g_{\wt{\varphi}}(\bt) &\coloneqq \int_{[\U_{n,n+\ve-1}^{\ve}]} \mu_{\ve}^{-1}(u)\,
\wt{\varphi}\big(u\,(\bt \cdot \e_{n+\ve})\big) \, du\\
&= W_{\psi}^{\ve}\Big(\Res\big(\mf{R}(\bt \cdot \e_{n+\ve})\wt{\varphi}\big)\Big),
\qquad \bt \in \mu_2(\A),
\end{aligned}
\]
so that $g_{\wt{\varphi}}(1)=W_{\psi}^{\ve}(\Res(\wt{\varphi}))$, while by the
definition of $\mc{B}_{n+\ve,\psi}^{\ve,\TT}$ (recall that $\Hgp_{n,n+\ve}^{\ve}$ is
trivial),
\begin{equation}\label{eqgt}
W_{\psi}^{\ve,\TT}(\wt{\varphi})=\int_{\mu_2(\A)} g_{\wt{\varphi}}(\bt)\,
\mathrm{sgn}_{\TT}(\bt \cdot \e_{n+\ve}) \, d\bt.
\end{equation}
Since $\e_{n+\ve}$ is rational, normalizes $\U_{n,n+\ve-1}^{\ve}$ and preserves
$\mu_{\ve}$, the change of variables $u \mt \e_{n+\ve}u\e_{n+\ve}^{-1}$ shows that
$g_{\wt{\varphi}}$ is invariant under $\mu_2(F)$ and hence descends to the compact
group $[\mu_2]$. By smoothness at the finite places, $\wt{\varphi}$ is right invariant
under $\big(\prod_{v\notin S}\mu_2(F_v)\big)\cdot\e_{n+\ve}$ for some finite set $S$
containing all archimedean places. Here we use that $\e_{n+\ve}$ is integral at almost
all finite places. Thus $g_{\wt{\varphi}}$ factors through the corresponding finite
quotient $Q_S$ of $[\mu_2]$.

When $\ve=1$ we have $\e_{n+1}=\mathrm{Id}$, so $g_{\wt{\varphi}}$ is constant and
\eqref{eqgt} reads $W_{\psi}^{1,\TT}(\wt{\varphi})=W_{\psi}^{1}(\Res(\wt{\varphi}))$
for every $\TT$, which proves the assertion in this case. When $\ve=0$, the map
$\bt \mt \bt \cdot \e_{n}$ is injective and
$\mathrm{sgn}_{\TT}(\bt \cdot \e_n)=\prod_{v \in \TT}\bt_v$, so the characters of
$Q_S$ are exactly the $\mathrm{sgn}_{\TT}$ with $\TT\subset S$ of even cardinality.
The probability Haar measure on $\mu_2(\A)$ induces the probability measure on
$Q_S$. Fourier inversion gives
\begin{equation}\label{eqgti}
W_{\psi}^{0}\big(\Res(\wt{\varphi})\big)=g_{\wt{\varphi}}(1)
=\sum_{\TT\subset S,\,|\TT|\text{ even}}W_{\psi}^{0,\TT}(\wt{\varphi}).
\end{equation}
If the left-hand side is nonzero for some $\wt{\varphi} \in \wt{\pi}$, then \eqref{eqgti} produces a
$\TT \in \mf{T}$ with $W_{\psi}^{0,\TT}(\wt{\varphi})\ne0$; conversely, if
$W_{\psi}^{0,\TT}(\wt{\varphi})\ne0$ for some $\TT$, then $g_{\wt{\varphi}}(\bt)\ne0$
for some $\bt \in \mu_2(\A)$ by \eqref{eqgt}, and
$\mf R(\bt\cdot\e_n)\wt{\varphi}$ again lies in $\wt\pi$. Indeed, $\e_n$ belongs
to the standard $\K_{n,v}^0$ at each archimedean place, since it changes the sign
of $e'$ in the orthogonal basis of the binary summand used to define this subgroup.
\end{proof}

\begin{lem}\label{lem:ost}
Let $\ve\in\{0,1\}$, let $\wt\pi$ be an irreducible cuspidal automorphic
representation of $\G_n^\ve(\A)$, and let $\wt f\in\wt\pi$. Put $f=\Res(\wt f)$.
Assume the theta integrals of Section~\ref{sec:gt} converge absolutely for these
source representations. Then for every Schwartz function $\phi$,
\begin{equation}\label{eqosf}
\theta_{\psi,V_n^\ve,W}(\phi,f)
 =\frac{1}{\operatorname{vol}(C)}\sum_{\TT\in\mf T}
   \theta_{\psi,V_n^\ve,W}^{\TT}(\phi,\wt f),
\end{equation}
where $C \coloneqq \mu_2(F)\bs\mu_2(\A)$ as in Section~\ref{ch:wbt} and the sum is
finite for fixed data. In particular, if an irreducible constituent $\pi$ of
$\Res(\wt\pi)$ has a nonzero special orthogonal theta lift, then
$\Theta_{\psi,V_n^\ve,W}^{\TT}(\wt\pi)\ne0$ for some $\TT\in\mf T$.

If $\ve=1$, then $\G_n^1(\A)=\Hgp_n^1(\A)\times\mu_2(\A)$ and $\pi=\Res(\wt\pi)$ is
irreducible. All automorphic extensions of $\pi$ are
$\wt\pi\otimes\mathrm{sgn}_{\TT}$, and
\begin{equation}\label{eqoss}
\Theta_{\psi,V_n^1,W}(\pi)
 =\sum_{\TT\in\mf T}
   \Theta_{\psi,V_n^1,W}
      (\wt\pi\otimes\mathrm{sgn}_{\TT})
\end{equation}
as spaces of automorphic forms.
\end{lem}

\begin{proof}
For fixed $\phi,\wt f$, choose an open subgroup of $\mu_2(\A)$ which fixes both $\phi$
under the Weil action and $\wt f$ under right translation. Since the two members of
the dual pair commute, the same subgroup works for every $\wt h'$. The function
on $C$ given by
\[
\bt\longmapsto
\int_{[\Hgp_n^\ve]}
\theta_{\psi,V_n^\ve,W}
 (\phi;h(\bt\cdot\e),\wt h')
 \wt f(h(\bt\cdot\e))\,dh
\]
is invariant under this open subgroup and hence factors through a fixed finite
quotient of $C$. Fourier inversion therefore involves only finitely many characters,
uniformly in $\wt h'$. The character group of $C$ is
$\{\mathrm{sgn}_{\TT}:\TT\in\mf T\}$. With the measure $d\bt$ in
Section~\ref{sec:gt}, the integral against $\mathrm{sgn}_{\TT}$ is
$\theta_{\psi,V_n^\ve,W}^{\TT}(\phi,\wt f)$. Divide by $\operatorname{vol}(C)$
to obtain the Fourier coefficient for probability Haar measure. Evaluation at the
identity proves \eqref{eqosf}, as well as the asserted nonvanishing implication after choosing $\wt f$
whose restriction lies in the given constituent.

Suppose now that $\ve=1$. Then $\e=-\mathrm{Id}_{V_n^1}$ is central, so
$\G_n^1(\A)=\Hgp_n^1(\A)\times\mu_2(\A)$ and the central factor acts on the
irreducible representation $\wt\pi$ by a character $\mathrm{sgn}_{\TT_2}$ for some
$\TT_2\in\mf T$; consequently $\Res(\wt\pi)$ is irreducible, and the characters of $C$
give precisely its automorphic extensions $\wt\pi\otimes\mathrm{sgn}_{\TT}$.
Formula~\eqref{eqosf} gives the inclusion
$\Theta_{\psi,V_n^1,W}(\pi)\subset\sum_{\TT}\Theta_{\psi,V_n^1,W} (\wt\pi\otimes\mathrm{sgn}_{\TT})$.

For the reverse inclusion, fix $\TT_1\in\mf T$, $\wt f\in\wt\pi$ and $\phi$, and
consider the corresponding element
\[
\wt h'\longmapsto \int_{C}\int_{[\Hgp_n^1]}
\theta_{\psi,V_n^1,W}\big(\phi;h(\bt\cdot\e),\wt h'\big)\,
\wt f\big(h(\bt\cdot\e)\big)\,\mathrm{sgn}_{\TT_1}(\bt\cdot\e)\,dh\,d\bt
\]
of $\Theta_{\psi,V_n^1,W}(\wt\pi\otimes\mathrm{sgn}_{\TT_1})$. Since $\bt\cdot\e$ is
central we have $\wt f(h(\bt\cdot\e))=\mathrm{sgn}_{\TT_2}(\bt\cdot\e)\,f(h)$ with
$f=\Res(\wt f)\in\pi$, and
\[
\theta_{\psi,V_n^1,W}\big(\phi;h(\bt\cdot\e),\wt h'\big)
=\theta_{\psi,V_n^1,W}\big(\omega_{\psi,V_n^1,W}(\bt\cdot\e,\one)\phi;h,\wt h'\big).
\]
Let $\TT_3\in\mf T$ be the symmetric difference of $\TT_1$ and $\TT_2$, so that
$\mathrm{sgn}_{\TT_1}\mathrm{sgn}_{\TT_2}=\mathrm{sgn}_{\TT_3}$. To average the
Schwartz datum, use the compact group $\mu_2(\A)$ with its probability Haar measure
$d\bt_{\A}$ and put
\[
\phi'\coloneqq\operatorname{vol}(C)
 \int_{\mu_2(\A)}
 \omega_{\psi,V_n^1,W}(\bt\cdot\e,\one)\phi\,
 \mathrm{sgn}_{\TT_3}(\bt\cdot\e)\,d\bt_{\A}.
\]
This is a finite average of Schwartz functions. The theta series, as a function of
$\bt$, is invariant under the rational central element $\e$, and
$\mathrm{sgn}_{\TT_3}$ is trivial on $\mu_2(F)$. The pushforward of $d\bt_{\A}$ is the
probability measure on $C$, so the factor $\operatorname{vol}(C)$ gives exactly the
quotient integral above. The displayed element is therefore
$\theta_{\psi,V_n^1,W}(\phi',f)$ and lies in $\Theta_{\psi,V_n^1,W}(\pi)$. This proves
the reverse inclusion.
\end{proof}

\begin{rem}\label{rem:sot}
Rallis' tower property also applies to the lift from $\Hgp_n^\ve(\A)$ to the
symplectic tower. With $V$ fixed, the constant term along a parabolic unipotent
radical of $\J_k$ is computed using the symplectic action in the Weil
representation. When $\ve=1$, use the canonical lift of that radical to $\wt\J_k$.
The theta kernel is left $\Hgp_n^\ve(F)$-invariant, so the computation applies
with the outer integral over $[\Hgp_n^\ve]$. When $\ve=1$, one may
alternatively deduce the same cuspidality statement from \eqref{eqoss}. Indeed, if
$k_0$ is the first occurrence index of the special orthogonal lift, then every full
orthogonal extension $\wt\pi\otimes\mathrm{sgn}_{\TT}$ has zero theta lift to $W_k$
for $k<k_0$, while every summand which is nonzero at $k_0$ has first occurrence there.
Rallis' tower property for the full orthogonal group makes each such summand cuspidal,
and hence their sum \eqref{eqoss} is cuspidal as well.
\end{rem}

\section{\texorpdfstring{Completed $L$-functions and local Langlands quotients}{Completed L-functions and local Langlands quotients}}\label{app:lf}

We compare completed $L$-functions on $\Pi_M^L$ and prove the local Langlands-quotient
statements used in Theorem~\ref{thm:ggpSO}(ii). Proposition~\ref{prop:clf} provides an
identity used here in Corollary~\ref{cor:lm} and in the companion paper \cite{HK-FJ}.
For this reason we treat the orthogonal, symplectic, and metaplectic cases together.
Metaplectic packets and factors are relative to $\psi$, whose subscript we suppress.

\subsection{\texorpdfstring{Completed $L$-functions}{Completed L-functions}}\label{sec:clf}

\begin{lem}\label{lem:oid}
Over a non-archimedean local field $F_v$ of characteristic zero, the standard
doubling $\gamma$-factor of a tempered representation of an odd special orthogonal
group agrees with the Artin $\gamma$-factor of its standard parameter, with any
$\GL_1$ twist.
\end{lem}

\begin{proof}
For the split group this follows from \cite[Remark~A.4.2(2)]{AGIKMS}. Let $G$ be the
nonsplit odd special orthogonal group over $F_v$ in question, and let $\tau$ be a
square-integrable representation of $G(F_v)$. By \cite[Lemma~6.1]{Ish24} with $r_0=2$,
choose a totally real field $\dot F$ with a finite place $u$ such that
$\dot F_u\simeq F_v$ and with two distinct real places $v_2$ and $v_\infty$. Applying
\cite[Lemma~6.3]{Ish24} at $u$ and $v_2$ gives an inner form $\dot G$ over $\dot F$
such that $\dot G_u\simeq G$, $\dot G_{v_2}$ is non-quasi-split, and $\dot G_w$ is
split for every $w\notin\{u,v_2\}$. In particular, $\dot G_{v_\infty}$ is split. By
\cite[Lemma~6.4]{Ish24}, applied with $V=\{u\}$ and a sufficiently regular
discrete-series representation at $v_\infty$, we obtain a cuspidal automorphic
representation $\dot\tau$ of $\dot G(\A_{\dot F})$ with $\dot\tau_u\simeq\tau$. As in
\cite[\S6.5, p.~66]{Ish24}, this regularity forces the global Arthur parameter of
$\dot\tau$ to have trivial Arthur $\SL_2$. By \cite[Theorem~3.14]{Ish24}, its
localization at every place is the $L$-parameter of the local component of $\dot\tau$.

After extending the prescribed local twist to a Hecke character, we compare the
standard doubling functional equation \cite[Theorem~4(10)]{LR05} with the product of
the functional equations for the general-linear summands of the global parameter. The
partial $L$-functions agree by unramified standard transfer. The local
$\gamma$-factors agree at the other finite places by the split comparison and at the
real places by \cite[Theorem~4(9)]{LR05}. Cancelling these factors gives the identity
at $v$, and the change-of-character formulas give it for any local additive character.
For a general tempered representation, realize it as a constituent of normalized
tempered induction from square-integrable data. Multiplicativity of the doubling
factor \cite[Theorem~4(2)]{LR05}, compatibility of tempered induction with the local
correspondence \cite[Theorems~3.11 and~3.14]{Ish24}, and the general-linear factor
comparison give the result.
\end{proof}

\begin{lem}\label{lem:rmd}
For a tempered genuine representation of $\Mp_{2n}(\RR)$, the standard doubling
$\gamma$-factor agrees with the Artin $\gamma$-factor of its standard parameter, with
any $\GL_1$ twist.
\end{lem}

\begin{proof}
For a genuine discrete series or limit of discrete series, the Harish--Chandra
coordinates have absolute values $a_j\in\tfrac12+\mathbb{Z}_{\ge0}$ by
\cite[\S3]{AB98}, and the equal-rank correspondence with trivial discriminant
preserves these coordinates \cite[Theorem~3.3]{AB98}. The nonzero half-integral
coordinates give a bounded standard parameter that is a sum of two-dimensional
$W_\RR$-representations induced from the characters $(z/|z|)^{2a_j}$ of $\CC^\times$.
Reversing an angular weight gives the same induced representation.

By \cite[Theorem~8.1(vi)]{Gan12}, the genuine representation embeds in a normalized
principal series. Its infinitesimal character determines the real exponents up to sign
and order, so the inducing characters can be written
$\operatorname{sgn}^{e_j}|\cdot|^{a_j}$, $e_j\in\{0,1\}$, in the paired Tate factors
of that theorem. Write $R(s)=\Gamma_\RR(s)$ and take the standard real additive
character. For $a\in\tfrac12+\mathbb{Z}_{\ge0}$ and $e\in\{0,1\}$, the two Tate
$\gamma$-factors give
\[
 (-1)^e\frac{R(1-s-a+e)R(1-s+a+e)}
                 {R(s+a+e)R(s-a+e)}
 =(-1)^{a+1/2}\frac{\Gamma_\CC(1-s+a)}{\Gamma_\CC(s+a)}.
\]
For each value of $e$, cancel the common ratio of $R$-factors and use
$R(z)R(2-z)=1/\sin(\pi z/2)$ and $\Gamma_\CC(z)=R(z)R(z+1)$. The right side is the
Artin $\gamma$-factor of the block of angular weight $2a$. A sign twist changes $e$
modulo two and fixes that Artin block up to isomorphism. An absolute-value twist
shifts $s$. Tate's change-of-character formula gives the same comparison for the
chosen nontrivial additive character.

For general tempered representations use normalized tempered induction and the
inducing data of \cite[\S4 and Theorem~5.1]{AB98}. The general-linear blocks
contribute the two standard factors for the block and its dual by
\cite[Proposition~7.2 and Theorem~8.1(i)]{Gan12}. The remaining metaplectic factor is
the discrete-series or limit-of-discrete-series comparison just proved, or the trivial
rank-zero factor.
\end{proof}

\begin{prop}\label{prop:clf}
Let $G_n$ be one of the classical groups $\SO_{2n}$, $\Sp_{2n}$, $\SO_{2n+1}$, or the
metaplectic group $\Mp_{2n}$. In the metaplectic case, fix the additive character
$\psi$ used to define the corresponding packets and $L$-factors. Let
\[
M = \bigoplus_{i=1}^{r} M_{i} \boxtimes [d_i], \quad d_i \ge 1
\]
be a global discrete $A$-parameter of $G_n$, where each $M_i$ is an irreducible
unitary cuspidal automorphic representation of $\GL_{n_i}(\A)$. Assume that $M$
satisfies one of the following conditions:
\begin{enumerate}
    \item Each $M_{i}$ is tempered (i.e., everywhere locally tempered);
    \item For every $i$ with $d_i \ge 2$, the representation $M_i$ is tempered.
\end{enumerate}
For $\pi\in\Pi_M^L$ and any automorphic character $\chi$ of $\GL_1(\A)$ we have the
equality of completed $L$-functions
\[
L(s, \pi \times \chi) = L(s, M \times \chi).
\]
\end{prop}
\begin{proof}
Condition (i) is a special case of (ii), so we work under (ii). Fix a place $v$ and
put $\phi_v=M_v^L$. The definition in Section~\ref{ch:ggp} gives
\begin{equation}\label{eqapl}
L(s,M_v\times\chi_v)
 =L(s,\phi_v\otimes\chi_v),\qquad
\phi_v=\bigoplus_i\bigoplus_{j=0}^{d_i-1}
 M_{i,v}|\cdot|^{(d_i-1)/2-j}.
\end{equation}
Here parameters are interpreted through the LLC, and the factor on the right is the
standard Artin local factor, including the usual Gamma factors at archimedean places.
We may assume $\chi_v$ unitary, since twisting it by $|\cdot|^u$ shifts $s$ by $u$ on
both sides.

For $d_i\ge2$, the parameter $M_{i,v}$ is tempered by hypothesis. For $d_i=1$, it is
almost tempered, as recalled in Section~\ref{sec:at}. Decomposing these parameters
into real twists of tempered summands, pair the positive exponents with the
negative ones. Group the summands of each positive exponent into a single tempered
general linear parameter to obtain
\[
\phi_v=
 \bigoplus_{a=1}^{e}N_{a,v}|\cdot|^{s_a}
 \oplus N_{0,v}\oplus
 \bigoplus_{a=1}^{e}N_{a,v}^{\vee}|\cdot|^{-s_a},
 \qquad s_1>\cdots>s_e>0,
\]
where the $N_{a,v}$ are tempered general linear parameters and $N_{0,v}$ is a tempered
parameter for a smaller group of the same type. All exponent-zero summands are
included in $N_{0,v}$. Let $\tau_{a,v}$ be the tempered general linear representation
corresponding to $N_{a,v}$. Compatibility of the LLC with Langlands classification
writes every $\pi_v\in\Pi_{\phi_v}$ as the Langlands quotient of
$\tau_{1,v}|\det|^{s_1}\times\cdots\times\tau_{e,v}|\det|^{s_e}\rtimes\sigma_{0,v}$,
where $\sigma_{0,v}\in\Pi_{N_{0,v}}$ is tempered.

At a finite place the tempered standard $L$-factor is the inverse of the normalized
numerator of the standard $\gamma$-factor, written as a reduced rational function of
$q_v^{-s}$ up to a nonzero monomial. For unitary $\chi_v$, the poles of the Artin
factors $L(s,\phi\otimes\chi_v)$ and $L(1-s,(\phi\otimes\chi_v)^\vee)$ for a tempered
parameter $\phi$ lie in $\Re(s)\le0$ and $\Re(s)\ge1$, respectively, so there is no
cancellation. This is the comparison of normalizations in
\cite[\S10]{LR05} and \cite[\S7.7]{Yam14}. For symplectic groups the Artin comparison
is \cite[Remark~A.4.2(2)]{AGIKMS}. For even orthogonal groups use
\cite[Theorem~4.4(11) and Lemma~5.2]{CZ21}, together with the full-to-special
orthogonal comparison in Section~\ref{sec:lf}. For odd orthogonal groups use
Lemma~\ref{lem:oid}. For the metaplectic group, the parameter is that of the odd
special orthogonal representation under the equal-rank Shimura correspondence
\cite[Corollary~1.2]{GS12}. The doubling $L$-factors, including their $\GL_1$ twists,
agree by \cite[Theorem~1.3(vii)]{GS12}.

At archimedean places we use the standard Gamma-factor normalization of
\cite[Theorem~4(9) and \S10]{LR05} for the linear groups. This specifies the
normalization within the entire-unit ambiguity of
\cite[Theorem~5.2 and Remark~7.2]{Yam14}. For a tempered metaplectic representation
over $\CC$, the principal-series formula of \cite[Theorem~8.1(vi)]{Gan12} gives the
Tate factors for the pairs of characters of the standard parameter in the complex
correspondence \cite[Theorem~2.8]{AB95}. At real metaplectic places use
Lemma~\ref{lem:rmd}. The poles of the tempered Artin factors in the functional
equation are in disjoint half-planes as at finite places. Hence the standard Artin
Gamma product is the normalized archimedean doubling factor.

We now apply the product formula for the doubling $L$-factor of a Langlands quotient
\cite[Theorem~7.1 and Remark~7.2]{Yam14}, using the standard normalization just
specified. For each general-linear block we use local Langlands compatibility with the
Godement--Jacquet factor.

It follows that
\begin{align*}
L(s,\pi_v\times\chi_v)
 &=L(s,\sigma_{0,v}\times\chi_v)
   \prod_{a=1}^{e}L(s+s_a,\tau_{a,v}\times\chi_v)
                      L(s-s_a,\tau_{a,v}^{\vee}\times\chi_v)\\
 &=L(s,N_{0,v}\otimes\chi_v)
   \prod_{a=1}^{e}L(s+s_a,N_{a,v}\otimes\chi_v)
                      L(s-s_a,N_{a,v}^{\vee}\otimes\chi_v)\\
 &=L(s,\phi_v\otimes\chi_v)=L(s,M_v\times\chi_v).
\end{align*}
For any $\pi\in\Pi_M^L$ in the proposition, define the completed $L$-function by
the product $\prod_v L(s,\pi_v\times\chi_v)$ in the right half-plane of absolute
convergence. The local identities give equality there with $L(s,M\times\chi)$,
a finite product of shifted standard $L$-functions of the cuspidal $M_i\otimes\chi$.
This proves absolute convergence for $\Re(s)$ sufficiently large and gives the
completed identity by meromorphic continuation, including for residual $\pi$.
\end{proof}

For tempered parameters, Proposition~\ref{prop:clf} gives the following form of
Theorem~\ref{thm:bcSO}.

\begin{cor}\label{cor:lm}
Let $\ve\in\{0,1\}$ and $n\ge2-\ve$, and let $M=\bigoplus_i M_i$ be a discrete
tempered global $A$-parameter of the quasi-split group $\Hgp_n^\ve$. Let
$\pi\in\Pi_M^A$ be a $\mu_\ve$-generic cuspidal representation of $\Hgp_n^\ve(\A)$.
Then the equivalent conditions of Theorem~\ref{thm:bcSO} hold if and only if
\begin{enumerate}
\item for $\ve=0$, $L(s,M)$ has a pole at $s=1$, or equivalently, $\II_{\GL_1}$ is a
summand of $M$;
\item for $\ve=1$,
\[
 L\left(\tfrac12,M\right)
 =\prod_i L\left(\tfrac12,M_i\right)\ne0.
\]
\end{enumerate}
In particular, for $\ve=0$, the Bessel period $\mc B_{n-1,\psi}^0$ is nonzero on $\pi$
if and only if $(M,[2])$ is relevant.
\end{cor}

\begin{proof}
Since $M$ is tempered, $\Pi_M^A=\Pi_M^L$. By Proposition~\ref{prop:clf} with
$\chi=\II$, we have
\[
 L(s,\pi)=L(s,M)=\prod_i L(s,M_i).
\]
By Fact~\ref{fact:rs}, each factor $L(s,M_i)$ is nonzero at $s=1$ and has a pole there
if and only if $M_i\simeq\II_{\GL_1}$. For $\ve=0$, this gives a pole of $L(s,M)$ at
$s=1$ precisely when $\II_{\GL_1}$ is a summand of $M$.

For $\ve=1$, each $M_i$ is of symplectic type and hence is not a character. Thus every
$L(s,M_i)$ is entire by Fact~\ref{fact:rs}. The first two assertions now follow from
Theorem~\ref{thm:bcSO}(i).

The last assertion follows from Section~\ref{ss:rp}, since for tempered $M$, the pair
$(M,[2])$ is relevant if and only if $\II_{\GL_1}$ is a summand of $M$.
\end{proof}

\subsection{Two local quotient calculations}
\label{sec:lq}

We record two consequences of Langlands classification for the residual lifts.
Inductions are normalized, and almost tempered has the convention of
Section~\ref{sec:at}.

\begin{lem}\label{lem:lqp}
Let $K$ be a local field of characteristic zero, let $\nu=|\cdot|_K$, and let $\rho$
be an irreducible unitary representation of an even orthogonal group with almost
tempered standard parameter $\phi_\rho$. Use the full orthogonal groups in the
inductions below.
\begin{enumerate}
\item If an irreducible representation $\tau$ embeds into $\nu^{-1}\rtimes\rho$, then
\[
 \phi_\tau=\nu\oplus\phi_\rho\oplus\nu^{-1}.
\]
\item If an irreducible representation $\tau$ embeds into
$\nu^{-1/2}\circ\det\rtimes\rho$, with a $\GL_2$ factor, then
\[
 \phi_\tau=\nu\oplus\II_K\oplus\II_K
                          \oplus\phi_\rho\oplus\nu^{-1}.
\]
\end{enumerate}
\end{lem}

\begin{proof}
Put $\rho'=\rho^\vee$. In the standard parameter convention of Section~\ref{ss:lp},
$\phi_{\rho'}=\phi_\rho^\vee=\phi_\rho$, since $\phi_\rho$ is orthogonal. Grouping
summands with the same positive exponent, write the almost tempered parameter as
\[
 \phi_{\rho'}=
 \bigoplus_{i=1}^t
  \bigl(\phi_i\nu^{s_i}\oplus\phi_i^\vee\nu^{-s_i}\bigr)
 \oplus\phi_0,
 \qquad \tfrac12>s_1>\cdots>s_t>0,
\]
where the $\phi_i$ are tempered general linear parameters and $\phi_0$ is a tempered
parameter for a smaller even orthogonal group. The case $t=0$ is allowed. Let
$\delta_i$ be the tempered general linear representation corresponding to $\phi_i$,
and let $\rho_0$ be the tempered representation uniquely determined (up to
isomorphism) by the Langlands datum of $\rho'$. In particular $\phi_{\rho_0}=\phi_0$.
Compatibility of the local correspondence with Langlands classification, together with
irreducibility of almost tempered induction \cite[Lemma~6.5]{CZ25}, gives
\begin{equation}\label{eqate}
 \rho'\simeq
 \delta_1\nu^{s_1}\times\cdots\times
 \delta_t\nu^{s_t}\rtimes\rho_0.
\end{equation}
Here we use compatibility with parabolic induction for the full orthogonal packets
of \cite{AG17,CZ25}.

We first justify the unitary induction needed for (ii). The normalized induction
$\II_K\rtimes\rho_0$ is tempered and unitary, hence is a finite direct sum of
irreducible tempered representations $\rho_{0,a}$. Compatibility of tempered packets
with parabolic induction gives
\[
 \phi_{\rho_{0,a}}=\phi_0\oplus\II_K\oplus\II_K
 \qquad\text{for every }a.
\]
For each $i$, the general linear inductions $\II_K\times\delta_i\nu^{s_i}$ and
$\delta_i\nu^{s_i}\times\II_K$ are irreducible for $0<s_i<\tfrac12$: at
non-archimedean places the tempered segments of $\delta_i$, shifted by $s_i$, are not
linked to the singleton segment of $\II_K$ \cite{Zel80}; at archimedean places this
follows from the standard irreducibility criterion \cite{SV80}. The meromorphic
standard intertwining family for the block permutation is not identically zero; its
first nonzero Laurent coefficient at $s=s_i$ is a nonzero intertwiner, hence an
isomorphism by irreducibility. Applying these isomorphisms successively and using
induction in stages and \eqref{eqate},
\[
 \II_K\rtimes\rho'
 \simeq\bigoplus_a
 \delta_1\nu^{s_1}\times\cdots\times
 \delta_t\nu^{s_t}\rtimes\rho_{0,a}.
\]
Each summand is irreducible by the almost tempered irreducibility theorem
\cite[Lemma~6.5]{CZ25}. Consequently,
\begin{equation}\label{equzi}
 \II_K\rtimes\rho'=\bigoplus_a\rho_a,
 \qquad
 \phi_{\rho_a}=\phi_{\rho'}\oplus\II_K\oplus\II_K.
\end{equation}

For (i), taking contragredients of the given embedding yields a surjection
\[
 \nu\rtimes\rho'\ \twoheadrightarrow\ \tau^\vee.
\]
By \eqref{eqate}, its source is
\[
 \nu\times\delta_1\nu^{s_1}\times\cdots\times
 \delta_t\nu^{s_t}\rtimes\rho_0.
\]
The exponents are in decreasing order, so this is a standard module. Its unique irreducible
quotient is therefore $\tau^\vee$, with standard parameter
$\nu\oplus\phi_{\rho'}\oplus\nu^{-1}$. Taking dual parameters proves (i).

For (ii), dualizing the embedding gives
\[
 (\nu^{1/2}\circ\det)\rtimes\rho'
 \ \twoheadrightarrow\ \tau^\vee.
\]
The normalized $\GL_2(K)$ principal series $\nu\times\II_K$ has the quotient
$\nu^{1/2}\circ\det$ at every place. Thus $\tau^\vee$ is a quotient of
\[
 \nu\rtimes(\II_K\rtimes\rho').
\]
By \eqref{equzi}, it is a quotient of $\nu\rtimes\rho_a$ for some $a$. Expanding
$\rho_a$ as above shows that this is a standard module, since its other positive
exponents are all strictly less than $\tfrac12$. Its Langlands quotient has parameter
\[
 \nu\oplus\phi_{\rho'}\oplus\II_K\oplus\II_K
 \oplus\nu^{-1}.
\]
Dualizing proves (ii).
\end{proof}

\end{document}